\documentclass[11pt,letterpaper]{article}
\usepackage{fontspec}
\usepackage{amsmath,amssymb,amsthm,mathtools,mathrsfs}
\usepackage{tikz}
\usepackage{graphicx,array,booktabs,enumitem,needspace,longtable,float}
\usepackage[margin=1in,headheight=0pt,headsep=0pt,footskip=30pt]{geometry}
\usepackage[titles]{tocloft}

\usepackage[noadjust]{cite}
\usepackage[hidelinks,pdfversion=1.7]{hyperref}
\hypersetup{pdftitle={Finite-time Blowup of Navier-Stokes with Gevrey Forcing},pdfauthor={Zhen Lei and Xiao Ren},pdfsubject={Finite-time blowup with Gevrey forcing for the three-dimensional incompressible Navier-Stokes equations}}
\numberwithin{equation}{section}
\newtheorem{theorem}{Theorem}[section]
\newtheorem{lemma}[theorem]{Lemma}
\newtheorem{proposition}[theorem]{Proposition}
\newtheorem{corollary}[theorem]{Corollary}
\theoremstyle{definition}
\newtheorem{definition}[theorem]{Definition}
\theoremstyle{remark}
\newtheorem{remark}[theorem]{Remark}
\newcommand{\NS}{\operatorname{NS}}
\newcommand{\dd}{\,\mathrm d}
\newcommand{\RR}{\mathbb R}
\newcommand{\supp}{\operatorname{supp}}
\newcommand{\Div}{\operatorname{div}}
\newcommand{\curl}{\operatorname{curl}}
\setlist[enumerate]{leftmargin=2em,itemsep=4pt,topsep=5pt}
\setlist[itemize]{leftmargin=1.8em,itemsep=3pt,topsep=4pt}
\hypersetup{bookmarksdepth=3}
\makeatletter
\renewcommand{\@seccntformat}[1]{%
  \@ifundefined{#1@cntformat}
    {\csname the#1\endcsname\quad}
    {\csname #1@cntformat\endcsname}}
\newcommand{\section@cntformat}{Section~\thesection.\quad}
\makeatother
\allowdisplaybreaks[1]
\begin{document}
\begin{center}
{\Large\bfseries Finite-time Blowup of Navier-Stokes with Gevrey Forcing\par}
\vspace{1em}
\begingroup\renewcommand{\thefootnote}{\fnsymbol{footnote}}
{\large Zhen Lei\footnotemark[1]\qquad Xiao Ren\footnotemark[2]\par}
\footnotetext[1]{\raggedright Center for Applied Mathematics \& School of Mathematical
Sciences, Fudan University, Shanghai 200433, P.~R.~China.
Email: zlei@fudan.edu.cn.}
\footnotetext[2]{\raggedright Center for Applied Mathematics, Fudan University,
Shanghai 200433, P.~R.~China. Email: xren@fudan.edu.cn.}
\endgroup

\vspace{.6em}14 December 2026
\end{center}
\begin{abstract}
We construct a finite-time blowup solution of the three-dimensional
incompressible Navier--Stokes equations with a compactly supported force
of Gevrey class in space and time.
The solution has zero initial data and finite energy and develops a
Type~II singularity at \((t,x)=(1,0)\). All derivatives of the force
vanish at the singularity. This strengthens the result of OpenAI
for smooth forcing~\cite{ref73}. Retaining two ideas of OpenAI, we join an exact unforced core to an exact
mixed exterior by a finite construction with \(E_B=0\), reducing the number of radial profile
pieces from more than 20 to 6. To obtain Gevrey forcing, we increase the pulse duration in
fast time from quadratic to exponential in the dyadic index. Then, we study a unified pulse
construction scheme in which we solve one finite quadratic system on each dyadic band.
We also obtain the same Type~II blowup rate with smooth nonzero
initial data and a uniformly small Gevrey force.
\end{abstract}

\vspace*{23.5pt}
\tableofcontents
\clearpage
\section{Introduction}\label{intro:section}

In this paper we prove finite-time blowup for the three-dimensional
incompressible Navier--Stokes equations with Gevrey forcing,
\begin{equation}\label{intro:NS}
 \partial_t u+(u\cdot\nabla)u+\nabla p=\Delta u+f,
 \qquad \nabla\cdot u=0.
\end{equation}
The force belongs to \(\mathcal G_c^s\) in space and time for some finite \(s>1\). The solution starts from rest,
satisfies the energy identity and develops a Type~II singularity at \((t,x)=(1,0)\).

In September 2026, OpenAI announced finite-time blowup for
\eqref{intro:NS} with smooth forcing~\cite{ref73}. They construct a
singular axisymmetric background with an admissible stress and use oscillatory
perturbations to cancel the singular force. Our earlier papers \cite{ref64,ref65}
give a two-part exposition of this construction.

In this article we give a self-contained proof. We retain two essential ideas from
OpenAI's construction. First, to localize the construction, we fix the pressure on the axis
and match the five exterior moments in \eqref{ue:right-moments} for every \(Z\).
Second, we lift the Navier--Stokes equations to a higher-dimensional space by introducing
an auxiliary variable \(Y\in\mathbb T^2\). Then we use the instability and cone conditions
to match the stress by a positive linear combination of two pulse fluxes averaged
over \(\theta\) and \(Y\).

We simplify the background construction by joining the exact inner core to an exact mixed
exterior in finitely many steps, reducing the number of radial profile pieces from more than
20~to~6. Moreover, the resulting background satisfies \(E_B=0\). To obtain Gevrey forcing, we increase
the pulse duration in fast time from quadratic to exponential in the dyadic index.
Then we solve one finite quadratic system on each dyadic band and compare the solutions
on overlapping bands with a common approximation. Finally, by restarting and rescaling,
we obtain the small-force assertion of Theorem~\ref{intro:blowup}.

\subsection{Background and main results}\label{intro:main-results}

Let \((r,\theta,z)\) be cylindrical coordinates with frame
\((e_r,e_\theta,e_z)\). We introduce the similarity variables \((R,Z)\)
and the leading profiles \((U^r,U^\theta,U^z,P)\) as in \eqref{pr:coordinates}--\eqref{pr:physical}.
Denote, for \(\mathsf T=(\mathsf T^\theta,\mathsf T^z)\),
\[
\begin{aligned}
 \NS(u,p)&=\partial_t u+(u\cdot\nabla)u+\nabla p-\Delta u,\\
 \mathcal D\mathsf T
 &=\left(\partial_r+\frac2r\right)\mathsf T^\theta e_\theta
   +\left(\partial_r+\frac1r\right)\mathsf T^z e_z.
\end{aligned}
\]
For the complete background \((u_B^r,u_B^\theta,u_B^z,p_B)\), define
\begin{equation}\label{intro:physical-shear}
\begin{gathered}
 U_B^r=\lambda u_B^r,\qquad
 U_B^\theta=\lambda^{1+\delta}u_B^\theta,\qquad
 U_B^z=\lambda^{1+\delta}u_B^z,\qquad
 F_B=\frac{U_B^\theta}{\sqrt{2R}},\\
 \mathcal S_B=(2R\partial_R F_B,\sqrt{2R}\partial_R U_B^z),\qquad
 \mathcal S_B^\perp=(-\mathcal S_B^z,\mathcal S_B^\theta),\\
 \kappa_B=-\frac{|\mathcal S_B|^2}{F_B\mathcal S_B^\theta},\qquad
 \mathcal T_B=\lambda^{2+\delta}\mathsf T_B.
\end{gathered}
\end{equation}
Here the normalized background profiles \((U_B^r,U_B^\theta,U_B^z)\)
depend on \((\lambda,R,Z)\), while the leading profiles
\((U^r,U^\theta,U^z,P)\) depend only on \((R,Z)\).
Let \(\mathscr D^{\le m}\) denote compositions of at most \(m\) operators
from \(\{\lambda\partial_\lambda,R\partial_R,\partial_Z\}\).
On a fixed stress annulus \(R_{\mathrm{in}}<R<R_{\mathrm{ex}}\) set
\begin{equation}\label{intro:edge-weight}
\begin{aligned}
 d_{\rm edge}&=\min\{1,\log(R/R_{\mathrm{in}}),\log(R_{\mathrm{ex}}/R)\},\\
 \omega&=\exp[-c_{\mathrm{in}}/\log^2(R/R_{\mathrm{in}})
                  -c_e/\log^2(R_{\mathrm{ex}}/R)],
 \qquad c_{\mathrm{in}},c_e>0.
\end{aligned}
\end{equation}
The quantitative flat-edge bounds are
\begin{equation}\label{intro:stress-bounds}
 C_0|\mathcal T_B|\ge\omega,\qquad
 |\mathscr D^{\le m}\mathcal T_B|\le C_m\omega d_{\rm edge}^{-q_m},
\end{equation}
for fixed positive \(C_0\) and finite \(C_m>0\), \(q_m\ge0\), with \(q_0=3\).

\begin{definition}[Uniform admissibility]\label{intro:admissibility}
We call the background uniformly admissible if \(F_B\) and
\(-\mathcal S_B^\theta\) have fixed positive lower bounds on the closed
annulus \([R_{\mathrm{in}},R_{\mathrm{ex}}]\), and there is a fixed
\(c_{\mathrm{cone}}\in(0,1)\) such that, for \(R_{\mathrm{in}}<R<R_{\mathrm{ex}}\),
\begin{equation}\label{intro:uniform-cone}
 \kappa_B\ge 2+2c_{\mathrm{cone}}^2,\qquad
 \mathcal T_B\cdot(-\mathcal S_B)>0,\qquad
 \sqrt{\frac{\kappa_B-2}{2}}
 \left|\frac{\mathcal T_B\cdot\mathcal S_B^\perp}
                  {\mathcal T_B\cdot\mathcal S_B}\right|\le1-c_{\mathrm{cone}}.
\end{equation}
In \eqref{intro:uniform-cone} the first inequality is the uniform instability condition and the other two are the
cone conditions.
\end{definition}

The bounds \eqref{intro:stress-bounds} give smooth extension by zero at
both stress edges. We write the background equations with remainder \(E_B\) as
\begin{equation}\label{intro:prior-equation}
 \Div u_B=0,\qquad \NS(u_B,p_B)=-\mathcal D\mathsf T_B+E_B.
\end{equation}
For the leading profile we use the shear and instability parameter in \eqref{intro:physical-shear} and the conditions in
\eqref{intro:uniform-cone} without the subscript \(B\), with \(F=U^\theta/\sqrt{2R}\) and \(\mathcal T=\mathcal I+\mathcal S\).

For \(s>1\), we write \(\mathcal G^s\) for the Gevrey class of functions satisfying
\[
 \|D^\alpha f\|_\infty\le C^{1+|\alpha|}(|\alpha|!)^s
\]
on each compact set, with \(C\) independent of \(\alpha\). For \(f=f(t,x)\),
\(D^\alpha\) denotes the space--time derivative
\(\partial_t^{\alpha_0}\partial_x^{\alpha'}\), where \(\alpha=(\alpha_0,\alpha')\).
We write \(\mathcal G_c^s\) for the compactly supported functions in this class.

\begin{theorem}[Exact Gevrey background]\label{intro:background}
Let \(P_0(Z)=-3P_*^2/(1+Z^2)^2\). For every sufficiently large \(P_*\), there exist
\(j_0,h_\infty,\epsilon_{\rm em}>0\), \(0<\delta<1/200\) and
\(0<R_{\rm in}<R_{\rm ac}<5<R_{\rm en}<R_\theta<R_{\rm ex}\) with the following properties.

\textup{(i) The leading profile.} There exists a pair \((U^\theta,U^z)\) with
\((U^\theta/\sqrt{2R},U^z)\in\mathcal G^2([0,R_0]\times[-1,1])\) for every \(R_0>0\).
It agrees with the leading inner profile on \([0,R_{\rm ac}]\) and the exact mixed exterior on
\([R_{\rm ex},\infty)\), and is real analytic in \(R\) on \((R_{\rm ac},R_{\rm ex})\).
The axis pressure is \(P_0\). For every \(|Z|\le1\), the five moments in
\eqref{pr:moments} agree with \eqref{ue:right-moments} at \(R_{\rm ex}\) and hence for all \(R\ge R_{\rm ex}\).

\textup{(ii) The exact background.} There exist \(\lambda_*>0\) and real axisymmetric fields
\((u_B,p_B,\mathsf T_B)\) on \(0<\lambda\le\lambda_*\), \(R\ge0\), \(|Z|\le1\).
With \(F_0\) as in \eqref{ic:axis-data}, the axis data are
\begin{equation}\label{intro:axis-data}
 \lambda^{2+\delta}\left.\frac{u_B^\theta}{r}\right|_{r=0}=F_0(Z),
 \qquad \lambda^{1+\delta}u_B^z(t,0,z)=4Z+j_0,
 \qquad \lambda^{2+2\delta}p_B(t,0,z)=P_0(Z).
\end{equation}
The fields satisfy
\begin{equation}\label{intro:exact}
 \Div u_B=0,\qquad \NS(u_B,p_B)=-\mathcal D\mathsf T_B.
\end{equation}
In Cartesian coordinates, the fields are locally \(\mathcal G^2\) in space and time up to
\(t=1\), except at \((t,x)=(1,0)\). Both \(\mathcal T\) and \(\mathcal T_B\) vanish outside
\([R_{\rm in},R_{\rm ex}]\), vanish to infinite order at both endpoints and are nonzero
and strictly admissible in the interior. Moreover, the physical background is uniformly
admissible and satisfies \eqref{intro:stress-bounds}.

For every integer \(m\ge0\), one has
\(\big|\mathscr D^{\le m}(U_B^r,U_B^\theta,U_B^z)\big|\le C_m\).
Moreover, for every \(R_0>0\) and \(0\le R\le R_0\),
\[
 \big|\mathscr D^{\le m}(U_B^r-U^r,U_B^\theta-U^\theta,U_B^z-U^z)\big|
 \le C_{m,R_0}\lambda^{2\delta}(1+|\log\lambda|).
\]
\end{theorem}

Our main result is the following.

\begin{theorem}[Blowup with Gevrey forcing]\label{intro:blowup}
There exist \(1<s<\infty\), \(0<t_0<1\), a compact set
\(K\subset\mathbb R^3\), real fields
\(u,p\in C^\infty(\mathbb R^3\times[0,1))\), and
\(f\in \mathcal G_c^s(\mathbb R^3\times(0,\infty);\mathbb R^3)\) such that
\eqref{intro:NS} holds, \(u=p=0\) for \(0\le t\le t_0\), and
\(\supp u(t)\cup\supp p(t)\subset K\). All space--time derivatives
of \(f\) vanish at \((t,x)=(1,0)\). Moreover,
\begin{equation}\label{intro:energy}
 \sup_{0\le t<1}\|u(t)\|_{L^2}
       +\|\nabla u\|_{L^2(\mathbb R^3\times(0,1))}<\infty,\qquad
 \|u(t)\|_{L^\infty}\ge j_0(1-t)^{-(1+\delta)/2}
\end{equation}
for all \(t\) sufficiently close to \(1\), with \(j_0>0\).

For each \(\varepsilon>0\), we also obtain a solution satisfying
\eqref{intro:energy} with smooth, compactly supported, nonzero initial
velocity \(u_0\) and a force
\(f\in \mathcal G^s(\mathbb R^3\times[0,1];\mathbb R^3)\) such that
\[
 u(0,x)=u_0(x),\qquad
 \|f\|_{L^{4/3}(0,1;L^2(\mathbb R^3))}^{2}
 +\|f\|_{L^\infty((0,1)\times\mathbb R^3)}<\varepsilon.
\]
\end{theorem}

Let \(Q_\rho=(1-\rho^2,1)\times B_\rho(0)\). For the force in Theorem~\ref{intro:blowup}
and any integer \(m\ge0\) and \(N>0\), there exist \(C_{m,N},\rho_{m,N}>0\) such that
\begin{equation}\label{intro:parabolic}
 \max_{2j+|\beta|\le m}
 \rho^{2j+|\beta|}\|\partial_t^j\partial_x^\beta f\|_{L^\infty(Q_\rho)}
 \le C_{m,N}\rho^N,\qquad 0<\rho\le\rho_{m,N}.
\end{equation}
For fixed geometry, cutoffs and margins, both \(C_{m,N}\) and \(\rho_{m,N}\) depend only on
finite-order derivative bounds for the normalized velocity and weighted stress. See Appendix~\ref{app:tools}.

\subsection{Main ideas of the construction}

We first choose the data on the axis and solve the unforced equations
up to $R_{\rm in}=4/\Lambda$. In choosing these data we require that
$\kappa>2$ at $R_{\rm in}$ for every $Z$. In fact, the angular shear
suffices except near the zero of $H_0$, where we use the axial shear.

At $R_{\rm in}$ we have
$\mathcal I+\mathcal S=0$. If we multiply the shear by a number
slightly less than one and leave $\mathcal I$ unchanged, the stress
will point in the direction of $-\mathcal S$. In changing
the shear we also change $\mathcal I$. But we can make the latter
change of lower order by taking $R_{\rm ac}-R_{\rm in}$ sufficiently
small. This gives strict admissibility on $(R_{\rm in},R_{\rm ac}]$.

Then we join the leading profile at $R_{\rm ac}$ to the mixed exterior.
Since the pressure on the axis is given, by Lemma~\ref{pr:matching}
we have to satisfy five conditions at $R_{\rm ex}$ for each $Z$,
namely \eqref{ue:right-moments}. Note that in choosing
$\epsilon_{\rm em}$ we can vary
$M_{\rm ex}^{z\theta}=-\epsilon_{\rm em}\mathcal J_{\rm ex}^\theta$
without changing the pressure.

We first adjust the shear up to $R=5$. Then we choose $U^\theta$
on $[5,R_{\rm en}]$ to match the pressure moment. To match
$M^{z\theta}$ we change $U^z$ on $[R_{\rm en},R_\theta]$.
We require that the change have zero integral against both $1$ and
$\sqrt{2R}\,U^\theta$, so that $M^z,M^{\theta z}$ at $R_\theta$
remain unchanged. On $[R_\theta,R_{\rm ex}]$ we choose $U^\theta,U^z$
to make the other three errors small after normalization.

There is a reason for leaving the final matching to the end.
On part of the interval we have so far required only \eqref{pr:relaxed}.
We still have to introduce oscillations in the shear to obtain strict
admissibility and to approximate the resulting velocities by Gevrey
functions with the prescribed derivatives at both ends. In either step
the changes in the velocities and the five moments can be made
arbitrarily small, but none of the five equalities is assured.
Hence we correct all five moments at once.

To insert the exact core, we cut off the differences in swirl and streamfunction between the core
and its leading profile. This preserves incompressibility and the axial moment. Four angular
corrections restore the other four moments. Thus we obtain \(E_B=0\).

To obtain Gevrey forcing, we increase the duration of the pulses in the fast time.
On a dyadic band \(\lambda\asymp 2^{-k}\), let \(\tau_{\rm max}\) be the duration of a
pulse and \(h_\pm^r\) its radial amplitude before the time cutoff. Then one has
\[
 \log\frac{h_\pm^r(\tau_{\rm max}/2)}{h_\pm^r(0)}
 \asymp \tau_{\rm max}\asymp
 \begin{cases}
    k^2 & \text{in OpenAI's construction},\\
    2^{\nu\delta k} & \text{in our construction}.
 \end{cases}
\]
For OpenAI's construction, we use
\cite[(6.1), (6.11), (7.16) and (7.21)]{ref73} with \(Q=2^{-2k}\).
In our construction, we fix \(\nu>0\) sufficiently small and use
\eqref{s5:eq:18}, \eqref{s5:eq:56} and \eqref{s5:eq:59}.

Note that on the support of the derivative of the time cutoff, one has
\[
 \left|\tau-\frac{\tau_{\rm max}}2\right|\geq\frac{\tau_{\rm max}}5,
 \qquad
 \frac{h_\pm^r(\tau)}{h_\pm^r(\tau_{\rm max}/2)}
 \leq Ce^{-c\tau_{\rm max}},
\]
where the second inequality follows from the first and the Gaussian estimate.
Each physical derivative costs at most a factor \(2^{Ck}\), which \(e^{-ck^2}\) absorbs
at any fixed order \(n\). However, completing the square in \(k\), one has
\[
 \sup_{k\ge k_0}2^{Cnk}e^{-ck^2}\asymp e^{C'n^2}\qquad(n\to\infty).
\]
This grows faster than any fixed power of \(n!\), so this estimate alone does not give
Gevrey regularity. With our choice of \(\tau_{\rm max}\), one has
\[
 \sup_{k\ge k_0}2^{Cnk}\exp(-c2^{\nu\delta k})
 \le C_1^{n+1}(n!)^{C/(\nu\delta)}.
\]
We decrease the size $h_k$ of the boxes in the slow variables to
$\tau_{\rm max}^{-2}$ up to a constant factor and change the radial
frequency accordingly. At a distance $d$ in $\log R$ from either
end of the annulus the Gaussian factor in the stress is $e^{-c/d^2}$.
Hence by \eqref{intro:edge-weight}--\eqref{intro:stress-bounds} we take
$d\asymp\tau_{\rm max}^{-1/2}$ where we differentiate the radial cutoff.
Then we have the same exponential decay as for the time cutoff.

It remains to estimate the error in solving the correction equation.
On a given band we include all the pulses meeting this band.
Once the source is given, the velocity correction depends linearly
on it and the pressure correction is at most quadratic in it.
Thus, cutting off the Fourier series, we have to solve one finite
quadratic system for the force and the three moment defects.
We choose the number of modes so that the factors $2^{-\delta k}$
to positive powers in our estimates compensate for the derivatives
we lose. Then we solve the system by contraction.

There is still a difficulty in putting the solutions together.
For example, let $g_j$ be a component of the source on the $j$-th band.
In differentiating $\sum_j\zeta_j^2g_j$ we have to differentiate
$\zeta_j^2$. Since $\sum_j\partial_z\zeta_j^2=0$, for any $g$
independent of $j$ we have
\[
 \partial_z\sum_j\zeta_j^2g_j
 =\sum_j\zeta_j^2\partial_zg_j
  +\sum_j(\partial_z\zeta_j^2)(g_j-g).
\]
Thus we need a good approximation $g$ to all the $g_j$ on the overlap.

The numbers of modes retained on two bands may be different.
Even the covers may be different. However, in integrating in $r$
we keep $t,z$ fixed, and in integrating in the fast time we keep
the slow variables fixed. Hence, on a common cover, before the Fourier
cutoff we have the same equation on the overlap. We use this equation
to find $g$ so that the differences $g_j-g$ and their derivatives
are exponentially small in $\tau_{\rm max}$. This also enables us
to estimate the products of corrections from different bands.
We add the sources with weights $\zeta_j^2$ and reconstruct the
velocity and pressure only once.

\subsection{Differences from the original construction}\label{intro:count}

In \cite[Section~5]{ref73}, the background is constructed by successive corrections
and their infinite sum. Here we obtain \(E_B=0\) by a finite construction.
The mixed exterior allows us to balance the energy moment at fixed pressure
and eliminate the steepening and waiting stages.

We reduce the number of radial profile pieces from more than 20~to~6.
In \cite[Appendices~A--B]{ref73}, we count the two shear transitions after
\(X=100\) and the constant-slope interval up to \(X=110\) separately.
In both constructions we include the exit collar with the core and exclude
local cutoff and moment correction intervals.

We combine the auxiliary and moment corrections in a single axisymmetric field.
On each dyadic band we determine all velocity corrections and the pressure by
solving one finite quadratic system. This replaces the successive corrections
and cutoff summation in \cite[Sections~9.3--9.5]{ref73}.

In \cite{ref73}, the force vanishes to infinite order at the singularity.
For this last assertion it suffices to estimate each derivative
of $f$ separately. To obtain the Gevrey regularity of $f$ we need
in addition the dependence on $n=j+|\beta|$. In fact, on the $k$-th
band near $(1,0)$ we shall obtain
\[
 |\partial_t^j\partial_x^\beta f|
 \le C^{n+1}(n!)^2\,2^{C(1+n)k}e^{-c2^{\nu\delta k}},
\]
with the same $C,c$ for all $n,k$. Applying the estimate in the
preceding subsection with $n+1$ in place of $n$, one obtains
the assertion of Theorem~\ref{intro:blowup} on the force.

\subsection{Related results}\label{intro:literature}

For the global existence of weak solutions with finite energy we
refer to Leray \cite{ref67}. As for the regularity of these solutions,
we recall the Prodi--Serrin criterion and its limiting case
$L^\infty_tL^3_x$ \cite{ref45,ref76,ref80,ref81}.
For suitable weak solutions one has the partial regularity theorem
of Caffarelli, Kohn and Nirenberg \cite{ref20}. See also
Lin \cite{ref69} and Lei and Ren \cite{ref61}. 
For backward self-similar solutions, Ne\v{c}as,
R\r{u}\v{z}i\v{c}ka and \v{S}ver\'ak \cite{ref72} showed that
if the profile is in $L^3(\mathbb R^3)$, it must be zero.
Tsai \cite{ref87} proved the same under local energy estimates.
For regularity criteria for axisymmetric solutions, see
\cite{ref24,ref30,ref31,ref59,ref62,ref63,ref74,ref93} and also \cite{ref34}.

Albritton, Bru\'e and Colombo \cite{ref1,ref2} constructed distinct Leray--Hopf
solutions with zero initial data and the same force, which is singular at the initial time.
Using an AI-assisted viscous cascade construction, Hou, Qin, Song and Zhang
\cite{hou-cascade} obtained a continuum of suitable Leray--Hopf solutions to the
unforced equations with the same nonzero initial data.
For forced singularities in related equations, see \cite{ref35,ref36,ref37}.
For shear waves and instability criteria, see \cite{ref38,ref47,ref82}, and for
centrifugal instability in vortices and jets, see \cite{ref11,ref12,ref66}.
For Type~I concentration and possible Type~II growth, see \cite{ref10,ref78}.

Alp\"oge and Buckmaster \cite{ref5} announced Type~I blowup for the unforced
Navier--Stokes equations with smooth initial data using a backward discretely
self-similar profile. In the version dated 20~November 2026, the authors state
that they plan to release the numerical certificate. In our construction,
the axis data in \eqref{intro:axis-data} give the Type~II blowup rate in \eqref{intro:energy}.

For other related results, see, for instance,
\cite{ref46,ref48,ref51,ref57,ref58,ref60,ref83,ref85,ref86}
on regularity and localization,
\cite{ref3,ref13,ref14,ref22,ref23,ref52,ref55,ref75,ref79,ref88}
on self-similarity and concentration, and
\cite{ref4,ref15,ref17,ref18,ref19,ref32,ref33,ref39,ref40,ref41,ref50,ref54,ref56,ref89,ref90}
on instability and nonuniqueness. For singularities in related fluid
equations and models, see
\cite{ref9,ref16,ref21,ref27,ref28,ref29,ref43,ref44,ref68,ref70,ref71,ref84}.
For numerical profiles and computer-assisted proofs, see
\cite{ref49,ref91,ref92}.

\subsection{Organization}

In Section~2 we introduce the notation, moment identities and correction
tools. In Sections~3--4 we construct the exact exterior, the inner core
and the intermediate connection and prove the Gevrey estimates for the
background. In Section~5 we construct the primary pulses. In Section~6 we derive
the quadratic correction equation and prove the uniform estimates for it.
In Section~7 we solve the finite systems, compare their solutions on
overlapping bands and prove Theorem~\ref{intro:blowup}.
\section{Preliminaries}
\label{pr:section}

In constructing the leading profile we need only prescribe $U^\theta$
and $U^z$. We first express $U^r$ and $P$ in terms of these two
functions. Then we introduce five moments in $R$ and use them to
compute the stress and verify its admissibility.

\subsection{The equations and coordinates}
For $u=u^re_r+u^\theta e_\theta+u^ze_z$ independent of $\theta$
in cylindrical components, let
$\Delta=\partial_r^2+r^{-1}\partial_r+\partial_z^2$.
In these coordinates one has
\begin{equation}\label{pr:NS}
\begin{aligned}
\NS^r&=\partial_t u^r+u^r\partial_r u^r+u^z\partial_z u^r-(u^\theta)^2/r+\partial_r p
                 -(\Delta-r^{-2})u^r,\\
\NS^\theta&=\partial_t u^\theta+u^r\partial_r u^\theta+u^z\partial_z u^\theta+u^ru^\theta/r
                 -(\Delta-r^{-2})u^\theta,\\
\NS^z&=\partial_t u^z+u^r\partial_r u^z+u^z\partial_z u^z+\partial_z p-\Delta u^z.
\end{aligned}
\end{equation}
The equation $\Div u=0$ reads $\partial_r(ru^r)+\partial_z(ru^z)=0$.

Let $0<\delta<1/200$. We introduce $\lambda,R,Z$ by
\begin{equation}\label{pr:coordinates}
R=\frac{r^2}{2\lambda^2},\qquad Z=\frac z{\lambda^{1-\delta}},\qquad
1-t=\lambda^2(1-Z^2),\qquad L=1-Z^2,\quad L_\delta=1-\delta Z^2.
\end{equation}
Indeed, for given $t<1$ and $z$, we need only solve
\[
 \lambda^2-z^2\lambda^{2\delta}=1-t,\qquad
 \lambda>|z|^{1/(1-\delta)}.
\]
The left hand side increases from zero to infinity, with derivative
$2\lambda L_\delta>0$. Hence $\lambda$ is uniquely determined and
depends smoothly on $t,z$. For fixed $t<1$, as $(r,z)$ varies in
$[0,\infty)\times\RR$, $(R,Z)$ varies in $[0,\infty)\times(-1,1)$.
The inverse is given by $\lambda=\sqrt{(1-t)/L}$,
$r=\lambda\sqrt{2R}$ and $z=\lambda^{1-\delta}Z$.

For $t=1$ and $z\ne0$, one has $\lambda=|z|^{1/(1-\delta)}$ and
$Z=z/|z|$. Note that $L_\delta=1-\delta$ there, so that we can still
apply the implicit function theorem. If $z=0$ and $r>0$ is fixed,
then $R=r^2/(2(1-t))\to\infty$ as $t\uparrow1$.

We write the leading terms in the form
\begin{equation}\label{pr:physical}
 u^\theta_{(0)}=\frac{U^\theta}{\lambda^{1+\delta}},\quad
 u^z_{(0)}=\frac{U^z}{\lambda^{1+\delta}},\quad
 u^r_{(0)}=\frac{U^r}{\lambda},\quad
 p_{(0)}=\frac{P}{\lambda^{2+2\delta}},\quad
 F=\frac{U^\theta}{\sqrt{2R}}.
\end{equation}
Here $U^r,U^\theta,U^z,P$ are functions of $R,Z$. We omit the
subscript $(0)$ on the profiles.

At $r=0$ we require that $u^r/r,u^\theta/r,u^z,p$ be smooth in
$(r^2,t,z)$. Thus $U^r/\sqrt R,F,U^z,P$ should be smooth in $(R,Z)$
at $R=0$. Similarly, since $Q^\theta/r,Q^z$ in
\eqref{pr:conservative-inertia} are smooth in $(r^2,t,z)$, it follows
from \eqref{pr:inertia-primitives} that $\mathcal I^\theta/R$ and
$\mathcal I^z/\sqrt R$ are smooth at $R=0$. We shall impose the
support and admissibility conditions on the stress separately.

Differentiating first the equation for $\lambda$ and then those for
$Z,R$ in \eqref{pr:coordinates}, one obtains
\begin{equation}\label{pr:derivatives}
\begin{aligned}
\partial_t\lambda&=-\frac1{2\lambda L_\delta},\quad&
\partial_z\lambda&=\frac{\lambda^\delta Z}{L_\delta},\quad&
\partial_t Z&=\frac{(1-\delta)Z}{2\lambda^2L_\delta},\quad&
\partial_z Z&=\frac{L}{\lambda^{1-\delta}L_\delta},\\
\partial_t R&=\frac{R}{\lambda^2L_\delta},\quad&
\partial_z R&=-\frac{2RZ}{\lambda^{1-\delta}L_\delta},\quad&
\partial_r R&=\frac{\sqrt{2R}}\lambda.
\end{aligned}
\end{equation}
For $G=G(R,Z)$ and any real $\beta$, the chain rule gives
\begin{equation}\label{pr:chain-rules}
\begin{aligned}
\partial_t(\lambda^\beta G)
 &=\frac{\lambda^{\beta-2}}{L_\delta}
   \left(-\frac\beta2G+\frac{1-\delta}2Z\partial_Z G+R\partial_R G\right),\\
\partial_z(\lambda^\beta G)
 &=\frac{\lambda^{\beta-1+\delta}}{L_\delta}
   (\beta ZG+L\partial_Z G-2ZR\partial_R G),\\
\partial_r(\lambda^\beta G)&=\lambda^{\beta-1}\sqrt{2R}\,\partial_R G.
\end{aligned}
\end{equation}

\subsection{Five moments and reconstruction}
For fixed $Z$, define the five cumulative moments by
\begin{equation}\label{pr:moments}
\begin{aligned}
M^\theta(R,Z)&=\int_0^R\sqrt{2\rho}\,U^\theta(\rho,Z)\dd\rho,\quad&
M^z(R,Z)&=\int_0^R U^z(\rho,Z)\dd\rho,\\
M^{\theta z}(R,Z)&=\int_0^R\sqrt{2\rho}\,U^\theta U^z(\rho,Z)\dd\rho,\quad&
M^{z\theta}(R,Z)&=\int_0^R\bigl((U^z)^2-\tfrac12(U^\theta)^2\bigr)\dd\rho,\\
M^p(R,Z)&=\int_0^R F(\rho,Z)^2\dd\rho.
\end{aligned}
\end{equation}
On a subinterval we integrate from either endpoint, using \eqref{ue:right-moments} at $R_{\rm ex}$ for every $Z$.
At leading order the radial equation balances $\partial_r p$ with
$(u^\theta)^2/r$. Thus, with $P_0(Z)=P(0,Z)$,
\begin{equation}\label{pr:pressure}
\partial_R P=F^2,\qquad P=P_0+M^p.
\end{equation}
To determine $U^r$, we integrate the divergence equation from the axis.
Since $r\,dr=\lambda^2\,dR$ for fixed $t,z$, one has
\[
 r\Psi_{(0)}=\int_0^r s u_{(0)}^z\,ds=\lambda^{1-\delta}M^z(R,Z),
 \qquad ru_{(0)}^r=-\partial_z(r\Psi_{(0)}).
\]
Note that in taking $\partial_z$ we fix $t,r$. Hence, using
$\partial_RM^z=U^z$ and \eqref{pr:derivatives}, we obtain
\begin{equation}\label{pr:radial}
U^r=\frac{2ZRU^z-(1-\delta)ZM^z-L\partial_Z M^z}
              {L_\delta\sqrt{2R}}.
\end{equation}
We take $P(\infty,Z)=0$. Then $P_0(Z)=-M^p(\infty,Z)$ and
$P(R,Z)=-\int_R^\infty F^2\,d\rho$.

For the physical background we require that the moments in
\eqref{assembly:eq82} satisfy \eqref{assembly:eq85}. In taking the
finite part, if $b$ is the upper limit in $r$ and $A$ that in $R$,
then $b=\lambda\sqrt{2A}$. In particular,
$\tfrac12\log b=\tfrac14\log(2\lambda^2A)$.

\subsection{Inertia, shear, and the actual stress}
To write $\mathcal D\mathsf T$ in Section~\ref{intro:main-results}
as the divergence of a symmetric tensor, we take
\begin{equation}\label{pr:tensor}
\mathbb T=\mathsf T^\theta(e_r\otimes e_\theta+e_\theta\otimes e_r)
 +\mathsf T^z(e_r\otimes e_z+e_z\otimes e_r)
 +r\partial_z\mathsf T^z e_\theta\otimes e_\theta.
\end{equation}
Indeed, in the radial component of $\Div\mathbb T$ one has
$\partial_z\mathsf T^z-\mathbb T_{\theta\theta}/r=0$.
The other two components give precisely $\mathcal D\mathsf T$.

By incompressibility, the angular and axial inertial terms, including the
axial pressure gradient, have the conservation form
\begin{equation}\label{pr:conservative-inertia}
\begin{aligned}
Q^\theta
 &=\partial_tu^\theta+\partial_z(u^zu^\theta)
                    +(\partial_r+2/r)(u^ru^\theta),\\
Q^z
 &=\partial_tu^z+\partial_z\bigl((u^z)^2+p\bigr)
                    +(\partial_r+1/r)(u^ru^z).
\end{aligned}
\end{equation}
Define the inertial primitive $\mathcal I=(\mathcal I^\theta,\mathcal I^z)$ by
\begin{equation}\label{pr:inertia-primitives}
\lambda^{-2-\delta}\mathcal I^\theta
 =-\frac1{r^2}\int_0^r s^2Q^\theta(t,s,z)\dd s,\qquad
\lambda^{-2-\delta}\mathcal I^z
 =-\frac1r\int_0^r sQ^z(t,s,z)\dd s.
\end{equation}

Using \eqref{pr:chain-rules} and integrating by parts in \eqref{pr:inertia-primitives}, we obtain
\begin{equation}\label{pr:angular-integrations}
\begin{aligned}
\int_0^R\sqrt{2\rho}\,\rho \partial_\rho U^\theta\dd\rho
 &=R\sqrt{2R}\,U^\theta-\tfrac32M^\theta,\\
\int_0^R\sqrt{2\rho}\,\rho\partial_\rho(U^zU^\theta)\dd\rho
 &=R\sqrt{2R}\,U^zU^\theta-\tfrac32M^{\theta z}.
\end{aligned}
\end{equation}
and hence
\begin{equation}\label{pr:inertia-theta}
\begin{aligned}
\mathcal I^\theta={}&
 \frac{(1-\delta/2)M^\theta-\frac{1-\delta}{2}Z\partial_Z M^\theta
              -R\sqrt{2R}U^\theta}{2L_\delta R}\\
&+\frac{(2\delta-1)ZM^{\theta z}-L\partial_Z M^{\theta z}
               +2R\sqrt{2R}ZU^zU^\theta}{2L_\delta R}
 -U^rU^\theta.
\end{aligned}
\end{equation}
Similarly, using \eqref{pr:pressure} and $\int_0^R\rho\partial_\rho U^z\dd\rho=RU^z-M^z$, we have
\begin{equation}\label{pr:pressure-integral}
 \int_0^R P\dd\rho=RP-\tfrac12\int_0^R(U^\theta)^2\dd\rho,
 \qquad
 \int_0^R\bigl((U^z)^2+P\bigr)\dd\rho=M^{z\theta}+RP.
\end{equation}
Hence
\begin{equation}\label{pr:inertia-z}
\begin{aligned}
\mathcal I^z={}&\frac{\frac{1-\delta}{2}(M^z-Z\partial_Z M^z)-RU^z
                 +2\delta ZM^{z\theta}-L\partial_Z M^{z\theta}}
                  {L_\delta\sqrt{2R}}\\
&+\frac{R\{2(1+\delta)ZP-L\partial_Z P+2Z(U^z)^2\}}
                  {L_\delta\sqrt{2R}}-U^rU^z.
\end{aligned}
\end{equation}
Eliminating $U^r$ by \eqref{pr:radial} yields
\begin{equation}\label{pr:moment-inertia}
\begin{aligned}
\mathcal I^\theta={}&\frac{U^\theta[-R+(1-\delta)ZM^z+L\partial_Z M^z]}
                         {L_\delta\sqrt{2R}}\\
&+\frac{(1-\delta/2)M^\theta-\frac{1-\delta}{2}Z\partial_Z M^\theta
        -L\partial_Z M^{\theta z}+(2\delta-1)ZM^{\theta z}}{2RL_\delta},\\
\mathcal I^z={}&\frac{1}{L_\delta\sqrt{2R}}
 \bigl\{[-R+(1-\delta)ZM^z+L\partial_Z M^z]U^z
       +\tfrac{1-\delta}{2}(M^z-Z\partial_Z M^z)\\
&\hspace{3em}+2\delta ZM^{z\theta}-L\partial_Z M^{z\theta}
       +R[2(1+\delta)Z-L\partial_Z]P\bigr\}.
\end{aligned}
\end{equation}
Define the radial shear and normalized stress by
\begin{equation}\label{pr:shear}
\mathcal S=(\mathcal S^\theta,\mathcal S^z)=(2R\partial_R F,\sqrt{2R}\,\partial_R U^z),\qquad
\mathcal T=\mathcal I+\mathcal S,\qquad \mathsf T_{(0)}=\lambda^{-2-\delta}\mathcal T.
\end{equation}
The physical radial derivatives of the leading velocities satisfy
\begin{equation}\label{pr:radial-viscosity}
 \bigl(\partial_r u^\theta-u^\theta/r,\ \partial_r u^z\bigr)
 =\lambda^{-2-\delta}\bigl(2R\partial_R F,\sqrt{2R}\,\partial_R U^z\bigr)
 =\lambda^{-2-\delta}\mathcal S .
\end{equation}
Here $2R\partial_R F=\sqrt{2R}\,\partial_R U^\theta-U^\theta/\sqrt{2R}$.
We write the radial parts of the two viscous terms as
\[
 \partial_r^2+r^{-1}\partial_r-r^{-2}
   =(\partial_r+2/r)(\partial_r-1/r),\qquad
 \partial_r^2+r^{-1}\partial_r=(\partial_r+1/r)\partial_r .
\]
We obtain
\begin{equation}\label{pr:leading-residual}
\begin{aligned}
\NS^\theta(u_{(0)},p_{(0)})
 &=- (\partial_r+2/r)\mathsf T_{(0)}^\theta-\partial_z^2u_{(0)}^\theta,\\
\NS^z(u_{(0)},p_{(0)})
 &=- (\partial_r+1/r)\mathsf T_{(0)}^z-\partial_z^2u_{(0)}^z,\\
\NS^r(u_{(0)},p_{(0)})&=O(\lambda^{-3}).
\end{aligned}
\end{equation}
Indeed, on a compact set in $(R,Z)$, applying $\partial_z^2$
to either tangential velocity gives a term of order at most
$\lambda^{-3+\delta}$. Compared with $\lambda^{-3-\delta}$
for the radial viscosity, we gain a factor $\lambda^{2\delta}$.

Differentiating the two integrals in \eqref{pr:inertia-primitives} gives
\begin{equation}\label{pr:radial-stress}
R\partial_R \mathcal I^\theta+\mathcal I^\theta=N^\theta,\qquad
R\partial_R \mathcal I^z+\tfrac12 \mathcal I^z=N^z,
\qquad N^j=-\lambda^{3+\delta}\sqrt{R/2}\,Q^j.
\end{equation}
The identity $\mathcal T=0$ is equivalent to
\begin{equation}\label{pr:stress-free}
2R\partial_R F=-\mathcal I^\theta,\qquad \sqrt{2R}\,\partial_R U^z=-\mathcal I^z,
\end{equation}
together with \eqref{pr:moments}, \eqref{pr:pressure}, and
\eqref{pr:radial}.
Applying $R\partial_R+1$ to the angular equation and
$R\partial_R+1/2$ to the axial equation gives
\begin{equation}\label{pr:stress-free-differential}
2R(R\partial_R^2 F+2\partial_R F)=-N^\theta,\qquad
\sqrt{2R}(R\partial_R^2 U^z+\partial_R U^z)=-N^z.
\end{equation}
\subsection{Instability, cone conditions, and admissibility}
We omit the subscript $B$ in \eqref{intro:physical-shear}.

Figure~\ref{fig:shear-circle} shows the \emph{instability condition} $\kappa>2$.
The direction and angle inequalities define the open stress cone, shown in
Figure~\ref{fig:stress-cone} for $\kappa=4$.
We impose these inequalities where $\mathcal T\ne0$.
We define relaxed admissibility by
\begin{equation}\label{pr:relaxed}
\begin{cases}
\mathcal T\cdot\mathcal S<0,\quad
(\kappa-2)(\mathcal T\cdot\mathcal S^\perp)^2<2(\mathcal T\cdot\mathcal S)^2,
&\kappa>2,\\
-\mathcal T\cdot \mathcal S>-F\mathcal S^\theta(2-\kappa),&\kappa\le2.
\end{cases}
\end{equation}
Since $F\mathcal S^\theta<0$,
\[
\kappa>2\quad\Longleftrightarrow\quad
(\mathcal S^\theta+F)^2+(\mathcal S^z)^2>F^2.
\]
For $\mathcal S=F(-a,b)$, one has $a>0$, $\kappa=(a^2+b^2)/a$.
For $\kappa\le2$, the second branch of \eqref{pr:relaxed} reduces to
$a\mathcal I^\theta-b\mathcal I^z>2aF$, which also gives
$\mathcal T\cdot\mathcal S<0$.

\begin{figure}[H]
\centering
\begin{minipage}[t]{0.485\textwidth}
\centering
\resizebox{\linewidth}{!}{%
\begin{tikzpicture}[x=1bp,y=1bp,inner sep=0pt,font=\small]
  \useasboundingbox (0,0) rectangle (227.52,203.04);
  \definecolor{shearBlue}{RGB}{21,92,167}
  \definecolor{shearRed}{RGB}{190,29,36}
  \definecolor{shearOrange}{RGB}{200,76,19}
  \definecolor{shearInk}{RGB}{31,39,49}
  \definecolor{shearShade}{RGB}{236,241,247}
  \begin{scope}[shift={(183.9,98.6)}]
    \fill[shearShade] (-171.55,-85.8) rectangle (0,85.8);
    \fill[white] (-39,0) circle[radius=39bp];
    \draw[shearBlue,line width=1.05bp,dash pattern=on 4.2bp off 3.15bp]
      (-78,0) circle[radius=78bp];
    \draw[shearRed,line width=1.25bp] (-39,0) circle[radius=39bp];
    \draw[shearOrange,line width=.95bp,dash pattern=on 2.9bp off 2.3bp]
      (-19.5,0) circle[radius=19.5bp];
    \draw[shearInk,line width=.78bp,line cap=round] (-171.55,0)--(20,0) (0,-85.8)--(0,84);
    \fill[shearInk] (23.8,0)--(19.45,2.2)--(19.45,-2.2)--cycle
                    (0,87.4)--(-2.2,83)--(2.2,83)--cycle;
    \fill[shearRed] (-39,0) circle[radius=2.05bp];
    \draw[shearInk,fill=white,line width=.82bp] (0,0) circle[radius=1.87bp];
    \node at (31.5,1.1) {$\mathcal S^\theta$};
    \node at (8.7,90.5) {$\mathcal S^z$};
    \node at (6.3,-10.2) {$0$};
    \node[shearInk] at (-48.8,11.5) {$-F$};
    \node[shearBlue] at (-131,73.5) {$\kappa=4$};
    \node[shearRed] at (-43.5,49.5) {$\kappa=2$};
    \node[shearOrange] at (-24.3,-25.5) {$\kappa=1$};
    \node[shearBlue] at (-136.7,-69.5) {$\kappa>2$};
  \end{scope}
\end{tikzpicture}%
}
\caption{Circles of constant $\kappa$ for fixed $F>0$. The shaded
region has $\mathcal S^\theta<0$ and $\kappa>2$.}
\label{fig:shear-circle}
\end{minipage}\hfill
\begin{minipage}[t]{0.485\textwidth}
\centering
\resizebox{\linewidth}{!}{%
\begin{tikzpicture}[x=1bp,y=1bp,inner sep=0pt,font=\small]
  \useasboundingbox (0,0) rectangle (227.52,203.04);
  \definecolor{coneBlue}{RGB}{21,92,167}
  \definecolor{coneRed}{RGB}{190,29,36}
  \definecolor{coneInk}{RGB}{31,39,49}
  \definecolor{coneGray}{RGB}{138,147,156}
  \definecolor{coneShade}{RGB}{229,236,244}
  \begin{scope}[shift={(66.1,98.6)}]
    \fill[coneShade] (0,0)--(87.7,87.7)--(87.7,-87.7)--cycle;
    \draw[coneBlue,line width=1.2bp,dash pattern=on 4.5bp off 3.1bp]
      (0,0)--(87.7,87.7) (0,0)--(87.7,-87.7);
    \draw[coneGray,line width=.78bp,line cap=round] (0,-85.8)--(0,84);
    \fill[coneGray] (0,87.4)--(-2.2,83)--(2.2,83)--cycle;
    \draw[coneInk,line width=.9bp] (-40.8,0)--(114.4,0);
    \fill[coneInk] (-44.3,0)--(-39.55,2.45)--(-39.55,-2.45)--cycle
                   (118.5,0)--(114,2.25)--(114,-2.25)--cycle;
    \draw[coneRed,line width=1.9bp] (0,0)--(72.6,31.2);
    \fill[coneRed,rounded corners=.55bp] (76.8,33.2)--(69.9,33.65)--(72.3,27.6)--cycle;
    \draw[coneInk,fill=white,line width=.82bp] (0,0) circle[radius=1.87bp];
    \node at (-45.3,11.6) {$\mathcal S$};
    \node at (128.6,1) {$-\mathcal S$};
    \node at (13.7,91.5) {$-\mathcal S^\perp$};
    \node at (-7.7,-10) {$0$};
    \node[coneBlue] at (95.1,65.5) {$\kappa=4$};
    \node[coneRed] at (86.2,36.1) {$\mathcal T$};
  \end{scope}
\end{tikzpicture}%
}
\caption{Open stress cone for $\kappa=4$, with axis $-\mathcal S$ and half-angle $\pi/4$.}
\label{fig:stress-cone}
\end{minipage}\hspace*{\fontdimen2\font}%
\end{figure}

\subsection{Local matching and flat cutoffs}
\begin{lemma}[Moment matching]\label{pr:matching}
Suppose two leading pairs have the same axis pressure and the same
$U^\theta,U^z$ on $[R_1,R_2]$, and their five cumulative moments
at $R_1$ agree as functions of $Z$. Then their moments, pressure,
radial velocity, inertia, shear, and stress agree throughout the interval.
\end{lemma}
\noindent The densities agree by \eqref{pr:moments}, so the moments agree throughout the interval. Now apply
\eqref{pr:pressure}, \eqref{pr:radial} and \eqref{pr:inertia-theta}--\eqref{pr:shear}.

For flat cutoffs we use
\begin{equation}\label{pr:cutoffs}
 \sigma_{\rm step,\infty}(s)=\begin{cases}e^{-1/s^2},&s>0,\\0,&s\le0,\end{cases}
 \qquad \sigma_{\rm step}(s)=\frac{\sigma_{\rm step,\infty}(s)}{\sigma_{\rm step,\infty}(s)+\sigma_{\rm step,\infty}(1-s)}
\end{equation}
and their translates and dilates.

\paragraph{Gaussian integrals at a flat edge.}
For $c>0$, $j\in\RR$ and smooth $a=a(s,\lambda,Z)$ with $\lambda>0$,
substituting $s^{-2}=d^{-2}+\tau$ gives
\begin{equation}\label{fin:gaussian-smooth-quotient}
\begin{aligned}
 &e^{c/d^2}d^{j-3}\int_0^d e^{-c/s^2}s^{-j}a(s,\lambda,Z)\,ds\\
 &\qquad=\frac12\int_0^\infty e^{-c\tau}
 (1+d^2\tau)^{(j-3)/2}
 a\!\left(\frac{d}{\sqrt{1+d^2\tau}},\lambda,Z\right)d\tau.
\end{aligned}
\end{equation}
Differentiated integrands are bounded by polynomials in $\tau$ times
$e^{-c\tau}$. Hence for $\lambda>0$ the right side is smooth in $(d,\lambda,Z)$ up to
$d=0$, where it equals $a(0,\lambda,Z)/(2c)$.
On $0\le d\le d_0$, $|Z|\le1$, bounds for fixed compositions of
$\partial_d,\lambda\partial_\lambda,\partial_Z$ follow from the
corresponding bounds for $a$ on $0\le s\le d_0$.
For $0<d\le d_0$, putting $v=1/s^2-1/d^2$, one has
\[
 \int_0^d e^{-c/s^2}s^{-j}\,ds
 =\frac{e^{-c/d^2}d^{3-j}}2
 \int_0^\infty e^{-cv}(1+d^2v)^{(j-3)/2}\,dv .
\]
The last integral is bounded independently of $d$. Hence
\begin{equation}\label{fin:gaussian-primitive}
 \int_0^d e^{-c/s^2}s^{-j}\,ds
       \le C_j e^{-c/d^2}d^{3-j}.
\end{equation}
Here $C_j$ may depend also on $c,d_0$.

Let $j\in\RR$ be fixed. For $0<s\le d_0$ we take a disk of radius
$c_0s$ centered at $s$ so small that $\Re(c/w^2)\ge c'/s^2$
on this disk. Using Cauchy's estimate and then maximizing
$s^{-n-j}e^{-c'/(2s^2)}$ in $s$, we obtain
\begin{equation}\label{gev:gaussian-derivative}
 \left|\partial_s^n(s^{-j}e^{-c/s^2})\right|
 \le C^{n+1}n!s^{-n-j}e^{-c'/s^2}
 \le C_1^{n+1}(n!)^{3/2}e^{-c'/(2s^2)}.
\end{equation}
In particular the cutoffs in \eqref{pr:cutoffs} belong to $\mathcal G^2$.
If $a$ varies in a bounded family in $\mathcal G^2$, the quotient
in \eqref{fin:gaussian-smooth-quotient} is uniformly $\mathcal G^2$
in all its variables up to $d=0$. See Appendix~\ref{app:tools}.
We shall also use that products, integrals over fixed compact intervals
and analytic functions of $\mathcal G^2$ data are $\mathcal G^2$, with the range of the
data in a compact subset of the domain of analyticity.

\subsection{Admissibility tests and radial equations}\label{oc:calculus-section}
Here $y=\log R$. Later we specify its reference radius, as in $y=\log(R/R_{\rm in})$. Set
\begin{equation}\label{oc:normalized}
\begin{aligned}
 a&=1-2\partial_y\log U^\theta,\quad & b&=2\partial_yU^z/U^\theta,\quad &
 \zeta&=\partial_Z\log U^\theta,\\
 \mathcal{I}^{z\theta}&=\mathcal I^z/\mathcal I^\theta,\quad &
 \widetilde I^\theta&=\frac{2L_\delta\mathcal I^\theta}{\sqrt{2R}U^\theta},\quad &
 \widetilde I^z&=\frac{2L_\delta\mathcal I^z}{\sqrt{2R}(U^\theta)^2},\\
 \Pi&=\frac{2(1+\delta)ZP-L\partial_Z P}{(U^\theta)^2},\quad &
 W&=1-\frac{(1-\delta)ZM^z+L\partial_ZM^z}{R}.
\end{aligned}
\end{equation}
In each coordinate $\partial_y=R\partial_R$. We have
$\mathcal I^\theta/F=R\widetilde I^\theta/L_\delta$,
$\mathcal S=F(-a,b)$ and $\kappa=a+b^2/a$. Where $\mathcal I^\theta\ne0$,
we have $\mathcal{I}^{z\theta}=U^\theta\widetilde I^z/\widetilde I^\theta$
and $\mathcal T/F=(\mathcal I^\theta/F-a,\mathcal I^z/F+b)$.

\begin{lemma}[Uniform admissibility test]\label{oc:cone-test}
For this lemma and its proof only, set
\[
 d=a-b\mathcal I^{z\theta},\qquad
 \gamma=2-2b\mathcal I^{z\theta}-b^2/a-(a-2)(\mathcal I^{z\theta})^2 .
\]
Suppose $a>0$, $\widetilde I^\theta>0$, and
\begin{equation}\label{oc:cone-test-conditions}
 a-b\mathcal I^{z\theta}>0,\qquad
 2b\mathcal I^{z\theta}+b^2/a+(a-2)(\mathcal I^{z\theta})^2<2.
\end{equation}
Then \eqref{pr:relaxed} holds for sufficiently large $\mathcal I^\theta/F$,
and the stress is strictly admissible if $\kappa>2$.
The threshold is uniform if $a,b^2,a-b\mathcal I^{z\theta}$ are bounded above
and both inequalities in \eqref{oc:cone-test-conditions} have positive uniform margins.
For $b=0$ and $0<a\leq2$, relaxed admissibility is exactly $\mathcal I^\theta/F>2$.
In particular, a sufficient condition for \eqref{pr:relaxed}, and for
strict admissibility when $\kappa>2$, is
\[
 1\le a\le4,\qquad \mathcal I^\theta/F\ge16,\qquad
 b^2/a+b\mathcal I^{z\theta}+(a-2)_+(\mathcal I^{z\theta})^2\le\tfrac12 .
\]
\end{lemma}
\begin{proof}
\renewcommand{\qedsymbol}{}
Using \eqref{oc:normalized}, we obtain
\begin{equation}\label{oc:detail-cone-algebra}
 \frac{\mathcal T\cdot\mathcal S}{F^2}=a\kappa-d\frac{\mathcal I^\theta}{F},\qquad
 \frac{\mathcal T^\theta\mathcal S^z-\mathcal T^z\mathcal S^\theta}{F^2}
   =\frac{\mathcal I^\theta}{F}(a\mathcal I^{z\theta}+b).
\end{equation}
For $\kappa\le2$, \eqref{pr:relaxed} reduces to $\mathcal I^\theta/F>2a/d$.
For $\kappa>2$, the direction condition is $\mathcal I^\theta/F>a\kappa/d$.
Dividing the angle condition by $F^2(\mathcal I^\theta)^2$ gives
\[
 2\left(d-a\kappa\frac{F}{\mathcal I^\theta}\right)^2
 -(\kappa-2)(a\mathcal I^{z\theta}+b)^2>0.
\]
The identity
\[
 2d^2-(\kappa-2)(a\mathcal I^{z\theta}+b)^2
 =(a^2+b^2)\{2-2b\mathcal I^{z\theta}-b^2/a-(a-2)(\mathcal I^{z\theta})^2\}
 =a\kappa\gamma
\]
gives $a\kappa[\gamma-4d(F/\mathcal I^\theta)+2a\kappa(F/\mathcal I^\theta)^2]$
for the left-hand side.
If $\mathcal I^\theta/F>\max\{2a/d,a\kappa/d,8d/\gamma\}$, both direction bounds hold
and this expression is at least $a\kappa\gamma/2$.
The assumed margins make this threshold uniform.
Under the last sufficient condition, we have $b\mathcal I^{z\theta}\le1/2$, so
$d\ge a/2$ and $a\kappa\le4(a+b^2/a)\le4d+2\le8d$. Moreover,
$4\gamma-d\ge6-a-3b\mathcal I^{z\theta}\ge1/2$.
Thus $\mathcal I^\theta/F>\max\{2a/d,a\kappa/d\}$ and
$\gamma-4d(F/\mathcal I^\theta)\ge1/8$, which proves the claim.
\end{proof}

Using \eqref{pr:radial} and $\partial_y M^z=RU^z$, we obtain
\begin{equation}\label{oc:detail-W-identity}
 W=1-2ZU^z+L_\delta\sqrt{2/R}\,U^r,\qquad
 \partial_y W=1-W-(1-\delta)ZU^z-L\partial_Z U^z.
\end{equation}
By \eqref{pr:moment-inertia}, we have
\begin{align*}
 R\sqrt{2R}U^\theta(\widetilde I^\theta+W)
 ={}&(1-\delta/2)M^\theta-\tfrac{1-\delta}{2}Z\partial_Z M^\theta\\
 &-L\partial_Z M^{\theta z}+(2\delta-1)ZM^{\theta z},\\
 (U^\theta)^2\widetilde I^z={}&-WU^z+\frac{1-\delta}{2R}(M^z-Z\partial_Z M^z)\\
 &+\frac{2\delta ZM^{z\theta}-L\partial_Z M^{z\theta}}{R}
 +(U^\theta)^2\Pi.
\end{align*}
We differentiate at fixed $Z$, using $\partial_y M^j=R\partial_R M^j$ and \eqref{pr:moments}. The logarithmic derivatives are
\[
 \partial_y\log\!\bigl(R\sqrt{2R}\,U^\theta\bigr)=2-\frac a2,\qquad
 \partial_y\log\!\left(\frac1{R(U^\theta)^2}\right)=a-2.
\]
The undifferentiated moments cancel. By \eqref{pr:pressure}, we have
\[
 \partial_y\Pi-(a-1)\Pi=(1+\delta)Z-L\zeta.
\]
Together with \eqref{oc:detail-W-identity}, this gives the radial equations
\begin{equation}\label{oc:radial-system}
\begin{aligned}
 \partial_y\widetilde I^\theta+(2-a/2)\widetilde I^\theta&=-W(1-a/2)-\tfrac\delta2(1-2ZU^z)
 -\bigl(\tfrac{1-\delta}{2}Z+LU^z\bigr)\zeta,\\
 \partial_y\widetilde I^z+(2-a)\widetilde I^z&=Z+\Pi-\frac{1}{(U^\theta)^2}
 \bigl[W \partial_y U^z+\tfrac{1+\delta}{2}(1-2ZU^z)U^z
 +\bigl(\tfrac{1-\delta}{2}Z+LU^z\bigr)\partial_Z U^z\bigr].
\end{aligned}
\end{equation}

\subsection{A finite correction of the five moments}
\label{rp:local-correction-section}

Differentiating the five moment densities with respect to $(U^\theta,U^z)$
gives the vector weights
\begin{equation}\label{rr:rows}
\begin{aligned}
 \omega_\theta&=(\sqrt{2R},0),\quad&
 \omega_z&=(0,1),\quad&
 \omega_{\theta z}&=(\sqrt{2R}U^z,\sqrt{2R}U^\theta),\\
 \omega_{z\theta}&=(-U^\theta,2U^z),\quad&
 \omega_p&=(U^\theta/R,0).
\end{aligned}
\end{equation}
\begin{lemma}[Finite moment correction]\label{rp:local-correction}
Let $m\ge1$ and let $\chi\ge0$ be a smooth cutoff supported in
$J\Subset(R_-,R_+)$. Assume that the uncorrected profile is smooth on
$J\times[-1,1]$. Evaluate the five weights in \eqref{rr:rows} at the
uncorrected profile. For each $Z\in[-1,1]$, assume they are linearly
independent as functions of $R$ on $\{\chi>0\}$.
Put
\begin{equation}\label{rp:moment-matrix}
 A_{j\ell}(Z)=\int_J\chi(R)\,\omega_j(R,Z)\cdot\omega_\ell(R,Z)\,dR .
\end{equation}
For each of the five increments $M^j(R_+,Z)-M^j(R_-,Z)$, subtract
its present value from the prescribed one. Denote the resulting vector
by $m_{\rm def}$, in the order of \eqref{rr:rows}.
For $\|m_{\rm def}\|_{C_Z^m}$ sufficiently small, we can make all
five increments equal to their prescribed values by taking
\begin{equation}\label{rp:local-velocity-correction}
 (\Delta U^\theta,\Delta U^z)
                  =\chi(R)\sum_{\ell=1}^5c_\ell(Z)\omega_\ell(R,Z),
 \qquad \|c\|_{C_Z^m}\le C\|m_{\rm def}\|_{C_Z^m}.
\end{equation}
There is only one such choice of small $c_\ell$. The $c_\ell$
are smooth if the data are smooth and belong to $\mathcal G^2$
if the data belong to $\mathcal G^2$.
\end{lemma}

\begin{proof}
Substituting \eqref{rp:local-velocity-correction} in \eqref{pr:moments},
we see that the coefficient of $c_\ell$ in the change of the $j$-th
moment is $\int_J\chi\,\omega_j\cdot\omega_\ell\,dR=A_{j\ell}$.
Only $M^{\theta z},M^{z\theta}$ and $M^p$ have quadratic terms.
Hence the equation for $c$ is
\begin{equation}\label{rp:quadratic-moment-map}
 Ac+Q(c,c)=m_{\rm def}.
\end{equation}
For $v\ne0$, by the linear independence of the five rows one has
\begin{equation}\label{rp:local-gram}
 v^\top A(Z)v=\int_J\chi(R)\left|\sum_{j=1}^5v_j\omega_j(R,Z)\right|^2\,dR>0
 \qquad (0\ne v\in\mathbb R^5).
\end{equation}
Thus the least eigenvalue of $A(Z)$ has a positive minimum on $[-1,1]$.
Since $C_Z^m$ is an algebra and $A^{-1}$ is smooth, we can apply
Lemma~\ref{pr:quadratic} to obtain \eqref{rp:local-velocity-correction}
and uniqueness for small $c$.

Note that the derivative of the left hand side of
\eqref{rp:quadratic-moment-map} in $c$ is $A$ at $c=0$.
It is therefore invertible also at the small solution.
By the implicit function theorem, $c$ depends analytically on
the entries of $A,Q,m_{\rm def}$ in a neighborhood of each set of
their values. In particular $c$ is smooth, or $\mathcal G^2$,
if the data are so.
\end{proof}

\noindent
Since we have changed $U^\theta,U^z$ only in $J$, their derivatives
at the two ends are unchanged. For $U^r$ we have to take into account also the change in $M^z$
in \eqref{pr:radial}. This change is zero to the right of $J$
if we keep $M^z$ fixed at the right endpoint. More generally, once
$P_0$ and the five moments at this endpoint are given, we can use
Lemma~\ref{pr:matching} to the right of $J$.

Note that in computing $U^r$ and $\mathcal I$ we differentiate
the moments in $Z$ at most once. Hence by
\eqref{rp:local-velocity-correction} with $m=1$, the changes in
the fields, $\mathcal S$ and $\mathcal I$ are bounded in $C^0$
by $C\|m_{\rm def}\|_{C_Z^1}$ on compact intervals in $R>0$.
Thus the strict admissibility inequalities are preserved
if they hold with a uniform margin and the error is sufficiently small.


\section{Exact mixed exterior, inner core and its admissible exit}\label{profiles:section}
In this section we first construct an exact mixed exterior for $R\ge R_{\rm ex}\gg1$.
Then we construct an exact unforced inner core for $0\le R\le R_{\rm in}\ll1$ and extend
its leading profile to $R_{\rm ac}\ll1$. The stress of this profile vanishes in the core,
is flat at $R_{\rm in}$, and is strictly admissible on $R_{\rm in}<R\le R_{\rm ac}$.

\subsection{Exact mixed exterior}
\label{ue:section}

Let $0<\delta\le1/20$, $h_\infty>0$ and $\epsilon_{\rm em}\ge0$, with $h_\infty$ and
$\epsilon_{\rm em}$ independent of $Z$. With $L$ and $L_\delta$ as in \eqref{pr:coordinates},
we define the exterior profiles by
\begin{equation}\label{ue:heat-factor}
\begin{gathered}
 U_{\rm ex}^\theta(R,Z)=h_\infty R^{-(1+\delta)/2}H_{\rm ex}(2L/R),\\
 U_{\rm ex}^z=\sqrt{\frac{1+\epsilon_{\rm em}}2}U_{\rm ex}^\theta,\qquad
 U_{\rm ex}^r=-\frac1{\sqrt{2R}},\\
 H_{\rm ex}(\xi)=\frac{1}{\Gamma(\delta/2)}\int_0^\infty
 e^{-v}v^{\delta/2-1}(1+\xi v)^{-(1+\delta)/2}\,dv .
\end{gathered}
\end{equation}

By \eqref{ue:right-moments}, one has $M_{\rm ex}^{z\theta}=-\epsilon_{\rm em}\mathcal J_{\rm ex}^\theta$.
We will choose $\epsilon_{\rm em}$ in Section~\ref{sec:intermediate} to match the energy moment.

\begin{proposition}[Exact exterior solution]\label{ue:exact}
For $r>0$ and $t<1$, set
\begin{equation}\label{ue:physical}
\begin{aligned}
u_{\rm ex}^r&=-1/r,
 &\qquad u_{\rm ex}^\theta&=h_\infty(r^2/2)^{-(1+\delta)/2}
                   H_{\rm ex}\bigl(4(1-t)/r^2\bigr),\\
 u_{\rm ex}^z&=\frac{\sqrt{1+\epsilon_{\mathrm{em}}}}{\sqrt2}u_{\rm ex}^\theta,
 &\qquad p_{\rm ex}&=-\frac1{2r^2}-\int_r^\infty
                    \frac{(u_{\rm ex}^\theta(t,s))^2}{s}\,ds.
\end{aligned}
\end{equation}
Then $\Div u_{\rm ex}=0$ and $\NS(u_{\rm ex},p_{\rm ex})=0$. Since $r^2=2\lambda^2 R$,
\eqref{ue:physical} gives
\[
 \lambda^{2+2\delta}p_{\rm ex}(t,r)=P_{\rm ex}(R,Z)-\frac{\lambda^{2\delta}}{4R},
\]
where
\begin{equation}\label{ue:pressure}
 P_{\rm ex}(R,Z)=-\frac12\int_R^\infty(U_{\rm ex}^\theta(\rho,Z))^2\frac{d\rho}{\rho}.
\end{equation}
The five leading exterior moments at $R=R_{\rm ex}$ are
\begin{equation}\label{ue:right-moments}
\begin{aligned}
 M_{\rm ex}^\theta={}&\frac{\sqrt2h_\infty}{1-\delta/2}R^{1-\delta/2}
 -\int_R^\infty\sqrt{2\rho}
       [U_{\rm ex}^\theta-h_\infty\rho^{-(1+\delta)/2}]\,d\rho,\\
 M_{\rm ex}^z={}&\frac{\sqrt{2(1+\epsilon_{\mathrm{em}})} h_\infty}{1-\delta}R^{(1-\delta)/2}+Z
 -\frac{\sqrt{1+\epsilon_{\mathrm{em}}}}{\sqrt2}\int_R^\infty
       [U_{\rm ex}^\theta-h_\infty\rho^{-(1+\delta)/2}]\,d\rho,\\
 M_{\rm ex}^{\theta z}={}&\frac{\sqrt{1+\epsilon_{\mathrm{em}}} h_\infty^2}{1/2-\delta}R^{1/2-\delta}
 -\sqrt{1+\epsilon_{\mathrm{em}}}\int_R^\infty\sqrt\rho
       [(U_{\rm ex}^\theta)^2-h_\infty^2\rho^{-1-\delta}]\,d\rho,\\
 M_{\rm ex}^{z\theta}={}&-\epsilon_{\mathrm{em}}\mathcal J_{\rm ex}^\theta(R,Z),\qquad
 \mathcal J_{\rm ex}^\theta(R,Z):=\frac12\int_R^\infty(U_{\rm ex}^\theta)^2\,d\rho,\qquad M_{\rm ex}^p=P_{\rm ex}-P_0.
\end{aligned}
\end{equation}
\end{proposition}

\begin{proof}
Differentiating the integral for $H_{\rm ex}$ in \eqref{ue:heat-factor}, one obtains
\[
\begin{aligned}
 &\xi^2\partial_\xi^2H_{\rm ex}+
 \bigl[1+(\tfrac32+\delta)\xi\bigr]\partial_\xi H_{\rm ex}+
 \tfrac{\delta(1+\delta)}4 H_{\rm ex}\\
 &\qquad=\frac{1+\delta}{2\Gamma(\delta/2)}
  \int_0^\infty\partial_v\!\left[e^{-v}v^{\delta/2}
                (1+\xi v)^{-(3+\delta)/2}\right]\,dv=0 .
\end{aligned}
\]
Hence, by \eqref{ue:physical}, one has
\[
 \partial_t u_{\rm ex}^\theta=\partial_r^2u_{\rm ex}^\theta+\frac2r\partial_r u_{\rm ex}^\theta.
\]
The same holds for $u_{\rm ex}^z$ since it is proportional to $u_{\rm ex}^\theta$.
Clearly, $\Div u_{\rm ex}=0$. Note that
\[
 \left(\partial_r^2+\frac1r\partial_r-\frac1{r^2}\right)u_{\rm ex}^r=0,\qquad
 u_{\rm ex}^r\partial_ru_{\rm ex}^r=-\frac1{r^3},\qquad
 \partial_rp_{\rm ex}=\frac1{r^3}+\frac{(u_{\rm ex}^\theta)^2}r.
\]
Hence the radial equation is also satisfied. Using $r^2=2\lambda^2R$ in \eqref{ue:physical},
one obtains \eqref{ue:pressure}.

Differentiating \eqref{ue:right-moments} in $R$, one obtains the five moment densities in
\eqref{pr:moments}. The normalizations at infinity determine the constants of integration.
Since $H_{\rm ex}(0)=1$ and $H_{\rm ex}$ is smooth at zero, one has
$H_{\rm ex}(2L/R)-1=O_{C_Z^m}(R^{-1})$ for every fixed $m\ge0$.
Hence the integrals in \eqref{ue:right-moments} converge together with their $Z$ derivatives.

Note that $M_{\rm ex}^z-Z,M_{\rm ex}^\theta,M_{\rm ex}^{\theta z},M_{\rm ex}^{z\theta},P_{\rm ex}$
are even in $Z$ and homogeneous in $(R,L)$ of degrees
\[
 \frac{1-\delta}2,\quad 1-\frac\delta2,\quad
 \frac12-\delta,\quad-\delta,\quad-1-\delta,
\]
respectively. Using the homogeneity of $M_{\rm ex}^z-Z$ and the identities
$\partial_R M_{\rm ex}^z=U_{\rm ex}^z$ and $(1-\delta)Z^2+L=L_\delta$, one obtains
\[
 (1-\delta)ZM_{\rm ex}^z+L\partial_Z M_{\rm ex}^z=2ZRU_{\rm ex}^z+L_\delta.
\]
Substituting this identity into \eqref{pr:radial}, one has $U_{\rm ex}^r=-1/\sqrt{2R}$.

By the homogeneity of $M_{\rm ex}^{\theta z}$, the quadratic terms in \eqref{pr:inertia-theta} cancel.
Similarly, using the homogeneity of $M_{\rm ex}^{z\theta}$ and $P_{\rm ex}$ in \eqref{pr:inertia-z}, one obtains
\[
\begin{aligned}
 2\delta ZM_{\rm ex}^{z\theta}-L\partial_Z M_{\rm ex}^{z\theta}
   &=-2ZR\bigl((U_{\rm ex}^z)^2-(U_{\rm ex}^\theta)^2/2\bigr),\\
 R\{2(1+\delta)ZP_{\rm ex}-L\partial_Z P_{\rm ex}+2Z(U_{\rm ex}^z)^2\}
   &=2ZR\bigl((U_{\rm ex}^z)^2-(U_{\rm ex}^\theta)^2/2\bigr).
\end{aligned}
\]
The two right-hand sides cancel. It remains to compute the linear terms.
For $v=U_{\rm ex}^\theta,U_{\rm ex}^z$, one has
$-\partial_L v=2R\partial_R^2v+3\partial_R v$.
Integrating \eqref{pr:moments} with respect to $R$ with the weights and using
the normalizations in \eqref{ue:right-moments}, one obtains
\begin{equation*}\tag{\theequation a}\label{ue:linear-L}
 \partial_L M_{\rm ex}^\theta=-2R\sqrt{2R}\,\partial_R U_{\rm ex}^\theta,\qquad
 \partial_L(M_{\rm ex}^z-Z)=-2R\partial_R U_{\rm ex}^z-U_{\rm ex}^z.
\end{equation*}
Substituting these identities into \eqref{pr:inertia-theta} and \eqref{pr:inertia-z},
with $F_{\rm ex}=U_{\rm ex}^\theta/\sqrt{2R}$, one has
$\mathcal I_{\rm ex}^\theta=-2R\partial_R F_{\rm ex}$ and
$\mathcal I_{\rm ex}^z=-\sqrt{2R}\partial_R U_{\rm ex}^z$.
Hence $\mathcal T_{\rm ex}=\mathcal I_{\rm ex}+\mathcal S_{\rm ex}=0$.
\end{proof}

For fixed $R$, since $\mathcal J_{\rm ex}^\theta(R,Z)$ is of order $1/\delta$
as $\delta\downarrow0$, we write $\epsilon_{\rm em}=\delta\widehat\epsilon_{\rm em}$.

\begin{lemma}[The exterior moments at $\delta=0$]\label{ue:regularized-tail}
Fix $\widehat\epsilon_{\rm em}$. On every compact interval in $R>0$, the exterior
velocity profiles and the five moments in \eqref{ue:right-moments} can be smoothly
extended in $(R,Z,\delta)$ to $\delta=0$ for $|Z|\le1$. At $\delta=0$, one has
\[
 M_{\rm ex}^z=Z+\sqrt{2R}\,h_\infty,\qquad
 M_{\rm ex}^\theta=\sqrt2h_\infty(R+1-Z^2),\qquad
 M_{\rm ex}^{z\theta}=-\frac{\widehat\epsilon_{\rm em}h_\infty^2}2.
\]
The velocity profiles are real analytic in $R$ for $R>0$.
For fixed $\delta>0$, the profiles and all five moments are jointly $\mathcal G^2$
in $(R,Z)$ on these compact sets. In the physical variables we have $(u_{\rm ex},p_{\rm ex})\in
\mathcal G^2_{\rm loc}$ up to $t=1$ for $r>0$. We have also, uniformly
in $|Z|\le1$,
\begin{equation}\label{rr:exterior-input}
 U_{\rm ex}^\theta=h_\infty R^{-(1+\delta)/2}[1+O(\delta/R)]\qquad(R\to\infty).
\end{equation}
\end{lemma}
\begin{proof}
To let $\delta$ go to zero in \eqref{ue:heat-factor}, we first
interchange the roles of $\delta/2$ and $(1+\delta)/2$ in that formula.
Indeed, putting $a=(1+\delta)/2$ and $b=\delta/2$, one has
\[
 \Gamma(a)\Gamma(b)H_{\rm ex}(\xi)
 =\int_0^\infty\!\int_0^\infty
 e^{-v-w-\xi vw}v^{b-1}w^{a-1}\,dw\,dv .
\]
Since the integrand is nonnegative, we can integrate first in $v$.
Then changing the notation $w$ to $v$, we obtain
\[
 H_{\rm ex}(\xi)=\frac1{\Gamma((1+\delta)/2)}
 \int_0^\infty e^{-v}v^{(\delta-1)/2}(1+\xi v)^{-\delta/2}\,dv .
\]
Now the integral converges also for $\delta=0$. Indeed, for bounded $\xi\ge0$
and $0\le\delta\le1/20$, the integrand together with its derivatives of order
at most $m$ in $\xi,\delta$ is bounded by
$C_m e^{-v/2}(1+v^{-1/2})(1+|\log v|^m)$.
Also, taking $\xi=2L/R$, we see that the integral is holomorphic in $1/R$
for $\Re(1/R)>0$.

Note that $H_{\rm ex}(0)=1$ for every $\delta$, whereas
$H_{\rm ex}(\xi)=1$ for every $\xi\ge0$ if $\delta=0$.
In particular, $H_{\rm ex}''=O_{C^m([0,2])}(\delta)$.
Since $H_{\rm ex}'(0)=-\delta(1+\delta)/4$, by Taylor's formula one has

\[
 H_{\rm ex}(2L/\rho)=1-\frac{\delta(1+\delta)L}{2\rho}
             +O_{C_Z^m}(\delta/\rho^2),\qquad \rho\ge1,
\]
for each fixed $m\ge0$. In particular we have \eqref{rr:exterior-input}.

We write the energy integral in such a way that we can pass to the
limit also in $\delta\mathcal J_{\rm ex}^\theta$.
Let $\delta>0$ and $\xi=2L/R$. Making the change of variables
$s=R/\rho$ and integrating by parts, one has
\[
\begin{aligned}
 \frac{\delta\mathcal J_{\rm ex}^\theta(R,Z)}{R(U_{\rm ex}^\theta(R,Z))^2}
 &=\frac{1}{2H_{\rm ex}(\xi)^2}\int_0^1 H_{\rm ex}(\xi s)^2\,d(s^\delta)\\
 &=\frac12-\frac{\xi}{H_{\rm ex}(\xi)^2}
   \int_0^1 s^\delta H_{\rm ex}(\xi s)H_{\rm ex}'(\xi s)\,ds .
\end{aligned}
\]
Note that the factor $\xi$ is zero at the two poles and that
$H_{\rm ex}'$ is identically zero for $\delta=0$.
In either case we are left with $1/2$. Moreover, we can
differentiate the last integral in $\delta$ as many times as we wish, since
$\int_0^1|\log s|^m\,ds=m!$. For $R\ge1$ we have $0\le\xi\le2$ and
$H_{\rm ex}(\xi)$ is bounded away from zero. Hence the bounds for the
$Z,\delta$ derivatives of the quotient are uniform for $R\ge1$.
The same argument applies on any compact interval in $R>0$.
Recalling that $M_{\rm ex}^{z\theta}=-\widehat\epsilon_{\rm em}\,\delta\mathcal J_{\rm ex}^\theta$
and that $R(U_{\rm ex}^\theta)^2=h_\infty^2$ at $\delta=0$, we obtain the desired limit.

To compute $M_{\rm ex}^\theta$ and $M_{\rm ex}^z$ at $\delta=0$, we use
\eqref{ue:linear-L}. By the homogeneity of $M_{\rm ex}^\theta$ and $M_{\rm ex}^z-Z$,
one has

\[
\begin{aligned}
 (1-\tfrac\delta2)M_{\rm ex}^\theta
   &=R\sqrt{2R}\bigl(U_{\rm ex}^\theta-2L\partial_R U_{\rm ex}^\theta\bigr),\\
 \tfrac{1-\delta}2(M_{\rm ex}^z-Z)
   &=(R-L)U_{\rm ex}^z-2LR\partial_R U_{\rm ex}^z.
\end{aligned}
\]
At $\delta=0$, $2R\partial_R U_{\rm ex}^\theta=-U_{\rm ex}^\theta$
and $2R\partial_R U_{\rm ex}^z=-U_{\rm ex}^z$. Hence
\[
 M_{\rm ex}^\theta=\sqrt{2R}(R+L)U_{\rm ex}^\theta,\qquad
 M_{\rm ex}^z-Z=2RU_{\rm ex}^z.
\]
For $M_{\rm ex}^{\theta z}$ and $P_{\rm ex}$ one can simply differentiate
the integrals in \eqref{ue:right-moments} and \eqref{ue:pressure}.
After $m$ differentiations in $Z,\delta$, the integrands are bounded by
$C_m\rho^{-3/2}(1+\log\rho)^m$ for $\rho\ge1$.

It remains to prove the $\mathcal G^2$ regularity for fixed $\delta>0$.
Differentiating \eqref{ue:heat-factor} $n$ times in $\xi$, one has

\[
 |H_{\rm ex}^{(n)}(\xi)|\le |H_{\rm ex}^{(n)}(0)|
 =\big((1+\delta)/2\big)_n(\delta/2)_n\le C^{n+1}(n!)^2,\qquad \xi\ge0,
\]
where $(a)_n=\prod_{j=0}^{n-1}(a+j)$.
In \eqref{ue:pressure} and \eqref{ue:right-moments} we make the change of
variables $\rho=Rv$. For $H=H_{\rm ex}$ or $H_{\rm ex}^2$, note that
\[
 H\left(\frac{2L}{Rv}\right)-1
 =\frac{2L}{Rv}\int_0^1 H'\left(\frac{2sL}{Rv}\right)\,ds .
\]

Thus even after differentiating in $R,Z$ we still have the factor $1/v$.
For $R_1\le R\le R_2$, the derivatives of order $n$ of the integrands are
therefore bounded by $C^{n+1}(n!)^2v^{-1-\delta/2}$. Integrating in $v$
and using the analyticity of $P_0$, one obtains the desired estimates.
Similarly, setting $s=rv$ in \eqref{ue:physical}, we obtain the estimates
in the physical variables up to $t=1$ for $r>0$.

\end{proof}

\begin{lemma}[Tail energy and fixed pressure]\label{ue:budget}
For $R\ge R_{\rm ex}>1$ and $|Z|\le1$, one has
\begin{equation}\label{ue:tail-bounds}
\begin{aligned}
 \frac{h_\infty^2}{2\delta}R^{-\delta}
       \left(1-\frac{\delta^2L}{R}\right)
 &\le \mathcal J_{\rm ex}^\theta(R,Z)
 \le\frac{h_\infty^2}{2\delta}R^{-\delta},\\
 \frac{h_\infty^2}{2(1+\delta)}R^{-1-\delta}
 \left(1-\frac{\delta(1+\delta)^2L}{(2+\delta)R}\right)
 &\le-P_{\rm ex}(R,Z)
 \le\frac{h_\infty^2}{2(1+\delta)}R^{-1-\delta}.
\end{aligned}
\end{equation}
In particular, uniformly in $Z$,
\begin{equation}\label{ue:tail-scales}
 \mathcal J_{\rm ex}^\theta=\frac{R(U_{\rm ex}^\theta)^2}{2\delta}\,[1+O(\delta/R)],\qquad
 -P_{\rm ex}=\frac{(U_{\rm ex}^\theta)^2}{2(1+\delta)}\,[1+O(\delta/R)].
\end{equation}
We also have
\begin{equation}\label{ue:forward-tail}
 \int_R^\infty\bigl((U_{\rm ex}^z)^2-(U_{\rm ex}^\theta)^2/2\bigr)\,d\rho
       =\epsilon_{\mathrm{em}}\mathcal J_{\rm ex}^\theta(R,Z).
\end{equation}
For fixed $R,Z,h_\infty$ and $\delta>0$, by varying $\epsilon_{\rm em}\ge0$
we can make $M_{\rm ex}^{z\theta}$ take any value in $(-\infty,0]$
without changing the pressure.

\end{lemma}

\begin{proof}
For $\xi,v\ge0$, by convexity one has
\[
 1-\frac{1+\delta}{2}\xi v\le (1+\xi v)^{-(1+\delta)/2}\le1.
\]
Then integrating in \eqref{ue:heat-factor} and using
$\Gamma(1+\delta/2)/\Gamma(\delta/2)=\delta/2$, one obtains
\[
 1-\frac{\delta(1+\delta)}4\xi\le H_{\rm ex}(\xi)\le1.
\]
Thus $0\le1-H_{\rm ex}(2L/\rho)^2\le\delta(1+\delta)L/\rho$.
Integrating against $h_\infty^2\rho^{-1-\delta}/2$ and
$h_\infty^2\rho^{-2-\delta}/2$, respectively, we obtain \eqref{ue:tail-bounds}.
Since $H_{\rm ex}(2L/R)=1+O(\delta/R)$, we have \eqref{ue:tail-scales}.
Finally, \eqref{ue:forward-tail} follows from
$2(U_{\rm ex}^z)^2=(1+\epsilon_{\rm em})(U_{\rm ex}^\theta)^2$.
Note that $P_{\rm ex}$ depends only on $U_{\rm ex}^\theta$.

\end{proof}

Suppose a middle profile joins pressure $P_a(Z)<0$ at $R_{\rm in}$ to
the exterior at $R_{\rm ex}$. The pressure and energy conditions are
\begin{equation}\label{ue:global-budgets}
\begin{aligned}
 \int_{R_{\rm in}}^{R_{\rm ex}}\frac{(U^\theta)^2}{2R}\,dR-P_{\rm ex}(R_{\rm ex},Z)&=-P_a(Z),\\
 M_a^{z\theta}(Z)+\int_{R_{\rm in}}^{R_{\rm ex}}\bigl((U^z)^2-(U^\theta)^2/2\bigr)\,dR
               +\epsilon_{\mathrm{em}}\mathcal J_{\rm ex}^\theta(R_{\rm ex},Z)&=0.
\end{aligned}
\end{equation}
\begin{remark}[Determination of $\epsilon_{\rm em}$]
The pressure condition gives $-P_{\rm ex}(R_{\rm ex},Z)\le-P_a(Z)$.
The fields $U_{\rm ex}^\theta,P_{\rm ex},M_{\rm ex}^\theta$ are independent of $\epsilon_{\rm em}$.
By \eqref{ue:right-moments},
\[
\begin{aligned}
 M_{\rm ex}^z&=Z+\sqrt{1+\epsilon_{\rm em}}\,\left.(M_{\rm ex}^z-Z)\right|_{\epsilon_{\rm em}=0},\\
 M_{\rm ex}^{\theta z}&=\sqrt{1+\epsilon_{\rm em}}\,M_{\rm ex}^{\theta z}\Big|_{\epsilon_{\rm em}=0}.
\end{aligned}
\]
For a fixed middle profile, the energy condition gives
\[
 \epsilon_{\mathrm{em}}=
 \frac{-M_a^{z\theta}(Z)-\int_{R_{\rm in}}^{R_{\rm ex}}
       \bigl((U^z)^2-(U^\theta)^2/2\bigr)\,dR}{\mathcal J_{\rm ex}^\theta(R_{\rm ex},Z)}.
\]
Hence a single value of $\epsilon_{\rm em}$ satisfies this equation for all $Z$ exactly when the ratio is
nonnegative and independent of $Z$.
\end{remark}
\subsection{Exact inner core and its admissible exit}
\label{ic:section}

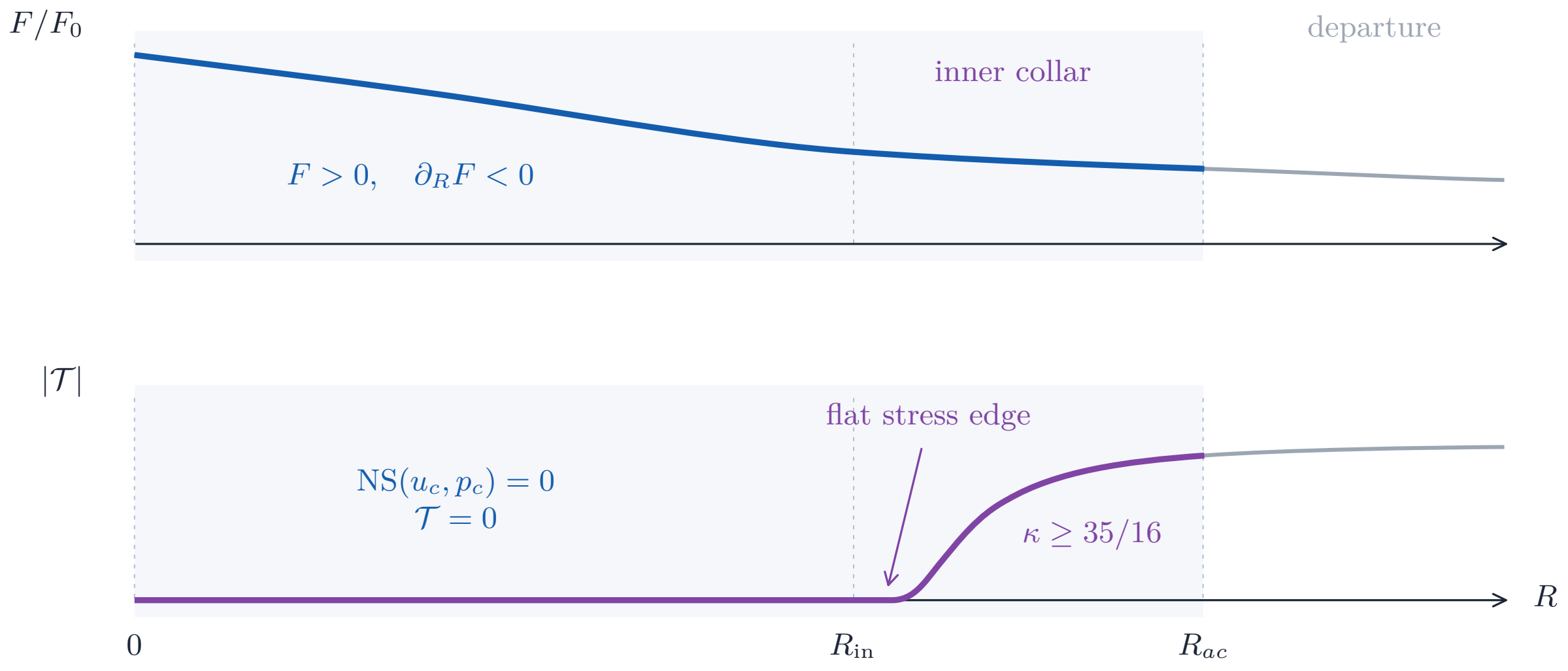
\begin{figure}[H]
\centering
\resizebox{.982\linewidth}{!}{%
\begin{tikzpicture}[
  x=.5184bp,y=-.5184bp,
  every node/.style={inner sep=0pt,outer sep=0pt,font=\footnotesize},
  axis/.style={draw=coreink,line width=.60bp,line cap=round,line join=round},
  guide/.style={draw=coregrid,line width=.38bp,dash pattern=on 1.15bp off 1.7bp},
  profile/.style={line cap=butt,line join=round,line width=1.75bp},
  continuation/.style={draw=coregray,line width=1.15bp,line cap=butt}
]
  \definecolor{coreink}{HTML}{1C2534}
  \definecolor{coreblue}{HTML}{145DAE}
  \definecolor{corepurple}{HTML}{8044A5}
  \definecolor{coregray}{HTML}{9CA6B3}
  \definecolor{coregrid}{HTML}{ADBED3}
  \definecolor{corefill}{HTML}{F5F7FA}
  \path[use as bounding box] (0,0) rectangle (900,433.33333);
  \begin{scope}
  \clip (0,0) rectangle (900,433.33333);
  \foreach \topedge/\bottomedge/\baseline in {35/164/154.5,234/364/354.5}{
    \fill[corefill] (76.5,\topedge) rectangle (676.8,\bottomedge);
    \foreach \radius in {76.5,480.5,676.8}
      \draw[guide] (\radius,{\topedge+7}) -- (\radius,\baseline);
    \draw[axis] (77.5,\baseline) -- (847,\baseline);
    \draw[axis] (839.7,{\baseline-3.5}) -- (847,\baseline) -- (839.7,{\baseline+3.5});
  }
  \draw[continuation] (676.8,112.3) .. controls (739,114.4) and (805,117.8) .. (846,118.6);
  \draw[profile,coreblue] (76.5,48.4)
    .. controls (136,56.0) and (204,64.0) .. (265,73.0)
    .. controls (338,84.0) and (418,98.5) .. (480.5,102.8)
    .. controls (543,107.4) and (614,110.0) .. (677.5,112.3);
  \node[coreink,anchor=base east] at (48,36) {\(F/F_0\)};
  \node[coreblue,anchor=base] at (231.5,121) {\(F>0,\quad \partial_R F<0\)};
  \node[corepurple,anchor=base] at (570,63) {inner collar};
  \node[coregray,anchor=base] at (773,38) {departure};
  \draw[continuation] (676.8,273.3) .. controls (724,270.0) and (801,268.8) .. (846,268.5);
  \draw[profile,corepurple] (76.5,354.5) -- (502,354.5)
    .. controls (514.0,354.5) and (520,345) .. (528,335)
    .. controls (540,320.5) and (550,307.0) .. (567,298.0)
    .. controls (594.5,282.0) and (632,276.6) .. (677.5,273.3);
  \node[coreink,anchor=base east] at (48,236) {\(\lvert\mathcal T\rvert\)};
  \node[coreblue,anchor=base] at (257,293) {\(\operatorname{NS}(u_c,p_c)=0\)};
  \node[coreblue,anchor=base] at (257,314) {\(\mathcal T=0\)};
  \node[corepurple,anchor=base] at (522.5,256) {flat stress edge};
  \draw[corepurple,line width=.62bp,line cap=round,line join=round]
    (518.6,269.5) -- (500,346) (498,338.5) -- (500,346) -- (505.3,340.4);
  \node[corepurple,anchor=base] at (614.5,322) {\(\kappa\ge 35/16\)};
  \node[coreink,anchor=base] at (76.5,385) {\(0\)};
  \node[coreink,anchor=base] at (480,385) {\(R_{\mathrm{in}}\)};
  \node[coreink,anchor=base] at (677,385) {\(R_{ac}\)};
  \node[coreink,anchor=base] at (869,358) {\(R\)};
  \end{scope}
\end{tikzpicture}%
}
\caption{Exact core and exit collar. The upper curve shows the normalized swirl
\(F/F_0\). Below, \(\mathcal T=0\) for \(R\le R_{\mathrm{in}}\) and
\(\mathcal T\ne 0\) for \(R_{\mathrm{in}}<R\le R_{ac}\). It vanishes to
every order at \(R_{\mathrm{in}}\).}
\label{fig:inner}
\end{figure}

The core fixes the axial trace $u^z(t,0,0)=j_0(1-t)^{-(1+\delta)/2}$. Figure~\ref{fig:inner} shows the exit collar.

\subsubsection{Prescribed axis pressure}
\label{ap:section}

As in~\cite[Section~3.2.1]{LeiRenSimplified},
for $P_*\ge1$ we set
\begin{equation}\label{ap:datum}
 P_0(Z)=-\frac{3P_*^2}{(1+Z^2)^2}.
\end{equation} 
In Section~\ref{sec:intermediate} we take $P_*$ sufficiently large.

\begin{lemma}[Pressure shape]\label{ap:shape}
Let $P_0$ be given by \eqref{ap:datum}. Then $P_0$ is even and
holomorphic on the strip $|\operatorname{Im}Z|<1/4$. For real $|Z|\le1$, one has
\begin{equation}\label{ap:bounds}
\begin{aligned}
 \frac{5P_*^2}{2(1+Z^2)^2}&\le -P_0(Z)
 \le\frac{7P_*^2}{2(1+Z^2)^2},\\
 Z\partial_ZP_0(Z)&=\frac{12P_*^2Z^2}{(1+Z^2)^3}
 \ge\frac{10P_*^2Z^2}{(1+Z^2)^3}.
\end{aligned}
\end{equation}
With $C_m$ independent of $P_*$, one has
\begin{equation}\label{ap:derivative-bounds}
 \|\partial_Z^mP_0\|_{L^\infty([-1,1])}\le C_mP_*^2
       \qquad (m\ge0).
\end{equation}
In particular, $\|P_0\|_{C_Z^1}\le10P_*^2$.
\end{lemma}
\begin{proof}
Direct differentiation gives \eqref{ap:bounds}. Since $2|Z|\le1+Z^2$,
we have $|P_0|\le3P_*^2$ and $|\partial_ZP_0|\le6P_*^2$.
On this strip, $\operatorname{Re}(1+Z^2)
=1+(\operatorname{Re}Z)^2-(\operatorname{Im}Z)^2>15/16$.
Thus $P_0$ is holomorphic there and
Cauchy's estimate gives \eqref{ap:derivative-bounds}.
\end{proof}

\subsubsection{Axis data and the inner construction}

We choose the axis data  to obtain the exit bounds needed for the connection. The exponential swirl profile $F_0(Z)$ is designed to produce the angular shear,
while the axial shift $j_0$ and pressure gradient give the axial shear bound where the angular shear 
contribution is weak. We shall choose the data in such a way that the neighborhood of
$[-1,1]$ on which they are holomorphic, as well as their bounds
there, can be fixed before choosing $\Lambda,C_*$.

Let $0<j_0\le1/20$ be at most one eighth of the given tolerance
for the axial velocity. We take $P_*\ge1$ and $\mu$ as in
\eqref{vfour:4.20}. For the given orders of differentiation we
choose $\Lambda\ge\max\{500,j_0^{-2}\}$ sufficiently large and put
$R_{\rm in}=4/\Lambda$. Then we take $C_*$ sufficiently large.
The estimates for the leading terms below are uniform for
$0\le\delta\le1/200$. Finally, we take $\delta>0$ sufficiently small.
Put $U_0^z=4Z+j_0$ and define
\begin{equation}\label{ic:axis-data}
\begin{aligned}
&\begin{aligned}
 H_0&=\tfrac{1-\delta}{2}Z+LU_0^z,
 &\quad\sigma_0&=j_0/500,
 &\quad\chi_c&=\frac{H_0^2}{H_0^2+\sigma_0^2},
 \end{aligned}\\
 &\begin{aligned}
 G(Z)&=\int_{Z_0}^Z\frac{L_\delta(w)H_0(w)}{H_0(w)^2+\sigma_0^2}\dd w,
 &\quad\beta&=\frac{3-\delta/2+j_0Z}{L_\delta},
 &\quad F_0&=C_*^{-1}e^{-\Lambda G},
 \end{aligned}\\
 &\begin{aligned}
 g&=-\tfrac{1+\delta}{2}(1-2ZU_0^z)U_0^z-4H_0
          +2(1+\delta)ZP_0-L\partial_Z P_0.
 \end{aligned}
\end{aligned}
\end{equation}
Here $Z_0$ is the zero of $H_0$ in $(-1,1)$. In fact,
\[
 \frac{H_0}{L}=4Z+j_0+\frac{(1-\delta)Z}{2(1-Z^2)}
\]
is strictly increasing and takes opposite signs at $-j_0/4$ and $-j_0/5$.
Thus $-j_0/4<Z_0<-j_0/5$. By the choice of the lower limit in
\eqref{ic:axis-data}, $G(Z)\ge G(Z_0)=0$. Clearly, $29/10<\beta<31/10$.

We shall take $\Lambda$ large. Note that among the three axis data only $F_0$ depends on $\Lambda$.
Since $H_0$ has a simple zero at $Z_0$, $Z_0$ is analytic in $\delta$.
Also, $L_\delta$ and $H_0^2+\sigma_0^2$ are bounded away from zero for
$|Z|\le1$, $0\le\delta\le1/200$. Hence $P_0,G,1/L_\delta$ and
$1/(H_0^2+\sigma_0^2)$ are holomorphic in a fixed complex neighborhood
of this rectangle. We take the neighborhood small enough that $\Re G\ge-3$.
Denote the neighborhood of $[-1,1]$ in the $Z$ variable by $\Omega$
and choose $r_\Omega>0$ so that $\{Z:\operatorname{dist}(Z,[-1,1])\le r_\Omega\}
\subset\Omega$.

For $\Lambda\ge1$, we take $C_*$ so large that
\begin{equation}\label{ic:complex-smallness}
\begin{aligned}
C_*&\ge\Lambda^2e^{3\Lambda},
 &\quad\sup_\Omega|F_0|&\le\Lambda^{-2}.
\end{aligned}
\end{equation}
Indeed, the second inequality follows from the first one since
$|e^{-\Lambda G}|\le e^{3\Lambda}$. In this way all three data on the axis
are bounded in the same complex neighborhood independently of $\Lambda$ and $C_*$.

\subsubsection{An exact analytic Navier--Stokes core}
\label{ex:appendix}

We first solve the Navier--Stokes equations near the axis with the data
\eqref{intro:axis-data}, where $F_0$ is given by \eqref{ic:axis-data}.
The point here is that we can take the same $R_0$ for all $(t,z)$
even when $\lambda(t,z)$ tends to zero.

\begin{theorem}[Uniform exact core]\label{ex:core}\label{ex:local}
Let $0<\delta\le1/200$ and assume \eqref{ic:complex-smallness}.
Then there exist $R_0,\varsigma_0>0$, independent of $\Lambda\ge1$ and $C_*$,
such that the axis data \eqref{intro:axis-data} determine an exact unforced
solution $(u_c,p_c)$ for
\[
0\le R\le R_0,\qquad |Z|\le1,\qquad 0<\lambda^{2\delta}\le\varsigma_0/2.
\]
In other words, $0\le r\le\lambda(t,z)\sqrt{2R_0}$.
One has $\Div u_c=0$ and $\NS(u_c,p_c)=0$. Moreover, the four functions
\begin{equation}\label{ex:normalized}
 \left(
 \lambda^{2+\delta}\frac{u_c^\theta}{r},\
 \lambda^{1+\delta}u_c^z,\
 \lambda^2\frac{u_c^r}{r},\
 \lambda^{2+2\delta}p_c
 \right)
\end{equation}
extend to jointly holomorphic functions of the independent variables $(\varsigma,R,Z,\delta)$
on a fixed neighborhood of $\{0\}\times[0,R_0]\times[-1,1]\times[0,1/200]$.
We recover the physical solution by setting $\varsigma=\lambda^{2\delta}$.
On smaller neighborhoods, every fixed derivative has a bound independent of $\Lambda$ and $C_*$. At $\varsigma=0$, the leading coefficients extend smoothly to $\delta=0$.
\end{theorem}

\begin{remark}

For $\Lambda>4.1/R_0$, the core contains $R\le R_{\rm in}=4/\Lambda$, equivalently,
\[
 \frac{r}{\lambda(t,z)}\le\sqrt{2R_{\rm in}}=\sqrt{\frac8\Lambda},
\]
and the collar $R_{\rm in}<R\le4.1/\Lambda$.
\end{remark}

\begin{proof}
In this proof we write $s=r^2/2$ and use the temporary notation $A,B,C,D$. We expand
\begin{equation}\label{ex:series}
 \left(\frac{u_c^\theta}{r},\frac{u_c^r}{r},u_c^z,p_c\right)=(A,B,C,D)
 =\sum_{n\ge0}(A_n,B_n,C_n,D_n)(t,z)s^n.
\end{equation}
In the next three identities, $h$ denotes any smooth scalar function of $s$.
\[
\begin{gathered}
 \partial_r h(s)=r\partial_s h,\qquad
 (\partial_r^2+r^{-1}\partial_r)h(s)=2s\partial_s^2 h+2\partial_s h,\\
 (\partial_r^2+r^{-1}\partial_r-r^{-2})(rh(s))=r(2s\partial_s^2 h+4\partial_s h).
\end{gathered}
\]
Incompressibility and the two tangential equations become
\begin{equation}\label{ex:regular-system}
\begin{aligned}
2B+2s\partial_s B+\partial_z C&=0,\\
\partial_t A+C\partial_z A+2B(A+s\partial_s A)&=2s\partial_s^2 A+4\partial_s A+\partial_z^2 A,\\
\partial_t C+C\partial_z C+2sB\partial_s C+\partial_z D&=2s\partial_s^2 C+2\partial_s C+\partial_z^2 C.
\end{aligned}
\end{equation}
Comparing the coefficients of $s^n$, we obtain
\begin{equation}\label{ex:div-rec}
 B_n=-\frac{\partial_z C_n}{2(n+1)},
\end{equation}
\begin{equation}\label{ex:theta-rec}
 2(n+1)(n+2)A_{n+1}
 =(\partial_t-\partial_z^2)A_n
 +\sum_{i+k=n}\bigl[C_i\partial_zA_k+2(k+1)B_iA_k\bigr],
\end{equation}
\begin{equation}\label{ex:z-rec}
 2(n+1)^2C_{n+1}
 =(\partial_t-\partial_z^2)C_n+\partial_zD_n
 +\sum_{i+k=n}\bigl[C_i\partial_zC_k+2kB_iC_k\bigr].
\end{equation}
The pressure equation is $\Delta p_c=-\operatorname{tr}((\nabla u_c)^2)$.
In the orthonormal cylindrical frame, one has
\begin{equation}\label{ex:gradient-matrix}
\nabla u_c=
\begin{pmatrix}
B+2s\partial_s B&-A&r\partial_z B\\
A+2s\partial_s A&B&r\partial_z A\\
r\partial_s C&0&\partial_z C
\end{pmatrix}.
\end{equation}
Thus
\[
\operatorname{tr}((\nabla u_c)^2)
 =(B+2s\partial_s B)^2+B^2+(\partial_z C)^2-2A(A+2s\partial_s A)+4s(\partial_z B)(\partial_s C).
\]
Comparing the coefficients of $s^n$ in the pressure equation, we obtain
\begin{equation}\label{ex:p-rec}
 \begin{aligned}
 &2(n+1)^2D_{n+1}
 =-\partial_z^2D_n
       +2\sum_{i+k=n}(1+2k)A_iA_k\\
 &-\sum_{i+k=n}\left\{
       \bigl[(1+2i)(1+2k)+1\bigr]B_iB_k
       +(\partial_zC_i)(\partial_zC_k)
       +4k(\partial_zB_i)C_k\right\}.
 \end{aligned}
\end{equation}
Note that $B_0$ is also known. In fact, $A_0,C_0,D_0$ are prescribed
and $2B_0=-\partial_z C_0$. In general, once $A_n,C_n,D_n$ are known,
we use \eqref{ex:div-rec} to find $B_n$. Then
\eqref{ex:theta-rec}--\eqref{ex:p-rec} give $A_{n+1},C_{n+1},D_{n+1}$.

It remains to show that the four series converge for
$r^2/2\le R_0\lambda^2$. To this end, recall that
\[
 \varsigma=\lambda^{2\delta},\qquad
 R=\frac{r^2}{2\lambda^2},\qquad
 Z=\frac{z}{\lambda^{1-\delta}},
 \qquad L=1-Z^2,\quad L_\delta=1-\delta Z^2.
\]
We first regard $\varsigma$ as an independent variable and put
\[
 \tilde{A}=\lambda^{2+\delta}\frac{u_c^\theta}{r},
 \qquad \tilde{B}=\lambda^2\frac{u_c^r}{r},
 \qquad \tilde{C}=\lambda^{1+\delta}u_c^z,
 \qquad \tilde{D}=\lambda^{2+2\delta}p_c.
\]
Then we write
\begin{equation}\label{ex:normalized-series}
 (\tilde{A},\tilde{B},\tilde{C},\tilde{D})=\sum_{n\geq0}(\tilde{A}_n,\tilde{B}_n,\tilde{C}_n,\tilde{D}_n)(\varsigma,Z,\delta)\,R^n.
\end{equation}
By \eqref{intro:axis-data} and \eqref{ic:axis-data},
$(\tilde A_0,\tilde C_0,\tilde D_0)=(F_0,4Z+j_0,P_0)$.

For a real exponent $\mu$, define the operators
\begin{equation}\label{ex:operators}
 \mathcal T_\mu =-\delta\varsigma\partial_{\varsigma}
   -\frac{\mu}{2}
   +\frac{1-\delta}{2}Z\partial_Z,\quad
 \mathcal Z_\mu =2\delta Z\varsigma\partial_{\varsigma}
   +\mu Z+L\partial_Z,\quad
 \mathcal H_\mu =\mathcal Z_{\mu-1+\delta}
       \circ L_\delta^{-1}\circ\mathcal Z_\mu.
\end{equation}
In the definition of $\mathcal H_\mu$, the operators act by composition, with
the outer operator acting on the entire expression to
its right. Direct differentiation gives, for any
holomorphic $h=h(\varsigma,Z,\delta)$,
\begin{equation}\label{ex:chain-rule}
 \partial_t(\lambda^\mu h) =\frac{\lambda^{\mu-2}}{L_\delta}\mathcal T_\mu h,\quad
 \partial_z(\lambda^\mu h) =\frac{\lambda^{\mu-1+\delta}}{L_\delta}
       \mathcal Z_\mu h,\quad
 \partial_z^2(\lambda^\mu h) =\frac{\lambda^{\mu-2+2\delta}}{L_\delta}
       \mathcal H_\mu h.
\end{equation}

For the four coefficient families, put
\begin{equation}\label{ex:weights}
 \mu_n^A=-2-\delta-2n,\quad
 \mu_n^B=-2-2n,\quad
 \mu_n^C=-1-\delta-2n,\quad
 \mu_n^D=-2-2\delta-2n.
\end{equation}
Thus
\[
 A_n=\lambda^{\mu_n^A}\tilde{A}_n,\quad
 B_n=\lambda^{\mu_n^B}\tilde{B}_n,\quad
 C_n=\lambda^{\mu_n^C}\tilde{C}_n,\quad
 D_n=\lambda^{\mu_n^D}\tilde{D}_n.
\]
Substituting \eqref{ex:chain-rule}--\eqref{ex:weights} into the coefficient
identities \eqref{ex:div-rec}--\eqref{ex:p-rec}, we obtain
\begin{equation}\label{ex:scaled-div-rec}
 \tilde{B}_n=-\frac{1}{2(n+1)L_\delta}
          \mathcal Z_{\mu_n^C}\tilde{C}_n,
\end{equation}
\begin{equation}\label{ex:scaled-theta-rec}
 2(n+1)(n+2)L_\delta \tilde{A}_{n+1}
 =(\mathcal T_{\mu_n^A}
       -\varsigma\mathcal H_{\mu_n^A})\tilde{A}_n
 +\sum_{i+k=n}
 \left(\tilde{C}_i\mathcal Z_{\mu_k^A}\tilde{A}_k
       +2(k+1)L_\delta \tilde{B}_i \tilde{A}_k\right),
\end{equation}
\begin{equation}\label{ex:scaled-z-rec}
 2(n+1)^2L_\delta \tilde{C}_{n+1}
 =(\mathcal T_{\mu_n^C}
       -\varsigma\mathcal H_{\mu_n^C})\tilde{C}_n
       +\mathcal Z_{\mu_n^D}\tilde{D}_n
 +\sum_{i+k=n}
 \left(\tilde{C}_i\mathcal Z_{\mu_k^C}\tilde{C}_k
       +2kL_\delta \tilde{B}_i \tilde{C}_k\right),
\end{equation}
and
\begin{multline}\label{ex:scaled-p-rec}
 2(n+1)^2L_\delta \tilde{D}_{n+1}
 =-\varsigma\mathcal H_{\mu_n^D}\tilde{D}_n
       +2L_\delta\sum_{i+k=n}(1+2k)\tilde{A}_i \tilde{A}_k
-\varsigma L_\delta\sum_{i+k=n}
       \big((1+2i)(1+2k)+1\big)\tilde{B}_i \tilde{B}_k\\
-\frac{\varsigma}{L_\delta}\sum_{i+k=n}
       (\mathcal Z_{\mu_i^C}\tilde{C}_i)
       (\mathcal Z_{\mu_k^C}\tilde{C}_k)
-4\varsigma\sum_{i+k=n}
       k(\mathcal Z_{\mu_i^B}\tilde{B}_i)\tilde{C}_k.
\end{multline}
As in the original equations, we determine $\tilde B_n$ from $\tilde C_n$
and then $\tilde A_{n+1},\tilde C_{n+1},\tilde D_{n+1}$.
Note that we can take $\varsigma=0$ in all these identities.
We shall estimate the coefficients for complex $\varsigma$ near zero.

Let $\mathcal U_{\varsigma},\mathcal U_Z,\mathcal U_\delta$ be complex
neighborhoods of
\[
 [0,\varsigma_0]\,,\qquad [-1,1]\,,\qquad
 [0,1/200],
\]
respectively, with $\mathcal U_Z\Subset\Omega$.
By our choice of $\Omega$ and \eqref{ic:complex-smallness}, we may take
these neighborhoods independent of $\Lambda,C_*$ so that $L_\delta$ does
not vanish and the axis data, $1/L_\delta$ and the coefficients in
\eqref{ex:operators}, together with their derivatives used below, are bounded.
Denote
\[
 \mathcal U=
 \mathcal U_{\varsigma}\times
 \mathcal U_Z\times\mathcal U_\delta.
\]
For a holomorphic function $h$ on $\mathcal U$, set
\[
 \rho(\varsigma,Z,\delta)
 =\min\{1,\operatorname{dist}
 ((\varsigma,Z,\delta),\partial\mathcal U)\},
 \qquad
 \|h\|_k=\sup_{\mathcal U}\rho^k|h|.
\]
Cauchy's estimates imply
\begin{equation}\label{ex:cauchy-bounds}
 \begin{aligned}
 \|\partial_{\varsigma}h\|_{k+1}
 +\|\partial_Zh\|_{k+1}
 &\leq C(k+1)\|h\|_k,\\
 \|\partial_{\varsigma}^2h\|_{k+2}
 +\|\partial_{\varsigma}\partial_Zh\|_{k+2}
 +\|\partial_Z^2h\|_{k+2}
 &\leq C(k+1)(k+2)\|h\|_k,
 \end{aligned}
\end{equation}
as well as
\[
 \|fg\|_{k+l}\leq\|f\|_k\|g\|_l,
 \qquad
 \|h\|_{k+1}\leq\|h\|_k.
\]

Define
\[
 m_n=\max\{\|\tilde{A}_n\|_{2n},
            \|\tilde{C}_n\|_{2n},
            \|\tilde{D}_n\|_{2n}\}.
\]
Since $\mathcal Z_{\mu_n^C}$ is a first-order operator
with coefficients bounded by $C(n+1)$, one derives from \eqref{ex:scaled-div-rec} that
\begin{equation}\label{ex:b-bound}
 \|\tilde{B}_n\|_{2n+1}\leq C m_n.
\end{equation}
For $k\in\{2n,2n+1\}$ and each exponent $\mu_n$ in \eqref{ex:weights},
one can use \eqref{ex:operators} and \eqref{ex:cauchy-bounds} to give the following bounds:
\begin{equation}\label{ex:operator-bounds}
 \|\mathcal T_{\mu_n}h\|_{k+1} \leq C(n+1)\|h\|_k,\quad
 \|\mathcal Z_{\mu_n}h\|_{k+1} \leq C(n+1)\|h\|_k,\quad
 \|\mathcal H_{\mu_n}h\|_{k+2} \leq C(n+1)^2\|h\|_k.
\end{equation}
Here the constants are uniform on $\mathcal U$;
in particular, $\varsigma$ is bounded there and
$L_\delta^{-1}$ and its derivatives are uniformly bounded.

We record the estimates for the quadratic terms.
For $i+k=n$, \eqref{ex:b-bound}--\eqref{ex:operator-bounds} and the product inequality
give
\begin{equation}\label{ex:velocity-products}
 \begin{gathered}
 \|\tilde{C}_i\mathcal Z_{\mu_k^A}\tilde{A}_k\|_{2n+1} \leq C(k+1)m_im_k,\qquad
 \|\tilde{B}_i \tilde{A}_k\|_{2n+1} \leq C m_im_k,\\
 \|\tilde{C}_i\mathcal Z_{\mu_k^C}\tilde{C}_k\|_{2n+1} \leq C(k+1)m_im_k,\qquad
 \|\tilde{B}_i \tilde{C}_k\|_{2n+1} \leq C m_im_k.
 \end{gathered}
\end{equation}
For the pressure terms, we similarly have
\begin{equation}\label{ex:pressure-products}
 \begin{gathered}
 \|\tilde{A}_i \tilde{A}_k\|_{2n+2} \leq m_im_k,\qquad
 \|\tilde{B}_i \tilde{B}_k\|_{2n+2} \leq C m_im_k,\\
 \|(\mathcal Z_{\mu_i^C}\tilde{C}_i)
       (\mathcal Z_{\mu_k^C}\tilde{C}_k)\|_{2n+2} \leq C(i+1)(k+1)m_im_k,\qquad
 \|(\mathcal Z_{\mu_i^B}\tilde{B}_i)\tilde{C}_k\|_{2n+2} \leq C(i+1)m_im_k.
 \end{gathered}
\end{equation}
In particular, since $i+k=n$,
\[
 (i+1)(k+1)\leq C(n+1)^2,\qquad
 k(i+1)\leq C(n+1)^2.
\]
Thus every quadratic contribution in \eqref{ex:scaled-theta-rec}--\eqref{ex:scaled-p-rec}
is bounded by
\[
 C(n+1)^2\sum_{i+k=n}m_im_k
\]
in the corresponding weighted norm.

It remains to estimate the linear terms. By \eqref{ex:operator-bounds},
each of them is bounded by $C(n+1)^2m_n$, including the term
$\mathcal Z_{\mu_n^D}\tilde D_n$ in \eqref{ex:scaled-z-rec}.
Since the coefficients on the left of
\eqref{ex:scaled-theta-rec}--\eqref{ex:scaled-p-rec} are bounded below
in absolute value by $c(n+1)^2$, one has
\begin{equation}\label{ex:majorant-rec}
 m_{n+1}\leq C m_n+
       C\sum_{i+k=n}m_im_k.
\end{equation}
Here $C$ is independent of $\Lambda,C_*$. By \eqref{ic:complex-smallness},
the same is true of the bound for $m_0$. Take $M\ge1$ so that $m_0\le M$
and choose $r_*>0$ so small that
\[
 Cr_*(2M+4M^2)\le M.
\]
Then for every $n\ge0$, one has
\[
 \sum_{j=0}^n m_jr_*^j\le2M.
\]
Indeed, if this holds for $n$, multiplying \eqref{ex:majorant-rec} by
$r_*^{j+1}$ with $n$ replaced by $j$ and summing over $0\le j\le n$, we obtain
\[
 \sum_{j=0}^{n+1}m_jr_*^j
 \le m_0+Cr_*\left[\sum_{j=0}^nm_jr_*^j+
              \left(\sum_{j=0}^nm_jr_*^j\right)^2\right]\le2M.
\]
Now take a smaller neighborhood $\mathcal U'\Subset\mathcal U$ of the
three real intervals above and put $\eta=\inf_{\mathcal U'}\rho>0$.
By the definition of $m_n$ and \eqref{ex:b-bound}, the $n$th term of each
series in \eqref{ex:normalized-series} is bounded on $\mathcal U'$ by
\[
 \frac C\eta\,m_n\left(\frac{|R|}{\eta^2}\right)^n .
\]
Thus we can take $R_0=\eta^2r_*/2$. The four series converge normally for
$|R|<2R_0$ and their sums are holomorphic in $(\varsigma,R,Z,\delta)$
in a fixed neighborhood of
\[
 \{0\}\times[0,R_0]\times[-1,1]\times[0,1/200].
\]
One obtains the uniform bounds for the derivatives of each fixed order
by Cauchy's estimate.

For $0<\delta\le1/200$, we now take $\varsigma=\lambda^{2\delta}$ and set
\[
 u_c^\theta=r\lambda^{-2-\delta}\tilde{A},\quad
 u_c^r=r\lambda^{-2}\tilde{B},\quad
 u_c^z=\lambda^{-1-\delta}\tilde{C},\quad
 p_c=\lambda^{-2-2\delta}\tilde{D}.
\]
So far we have used the equation for the pressure in place of the
radial equation. To recover the latter, note that by
\eqref{ex:scaled-div-rec}--\eqref{ex:scaled-p-rec} we have
\[
 \Div u_c=0,\qquad
 \NS^\theta(u_c,p_c)=\NS^z(u_c,p_c)=0 .
\]
On the other hand, the pressure equation says that
$\Div\NS(u_c,p_c)=0$. Hence $r\NS^r(u_c,p_c)$ is constant in $r$.
Taking $r=0$, we see that this constant is zero.

The recursion proves uniqueness among regular solutions analytic in
$r^2$. Putting $\varsigma=0$ in \eqref{ex:normalized-series}, we obtain
the leading terms of the exact solution.
\end{proof}

\subsubsection{The leading profile and bounds at its exit}
\label{ic:core-section}

We now show that for $R_{\rm in}=4/\Lambda$ one has
\[
 \kappa_c(R_{\rm in},Z)\ge\frac52,\qquad -1\le Z\le1 .
\]
Recall that $\chi_c(Z_0)=0$ since $H_0(Z_0)=0$. For
$\chi_c\le99/100$ we shall use the axial shear and for
$\chi_c\ge99/100$ the angular shear. We first derive the equations
satisfied by the leading terms of the solution in
Theorem~\ref{ex:core}.
In the radial equation we have
\[
 \partial_r p_c-(u_c^\theta)^2/r
 =\lambda^{-3-2\delta}\sqrt{2R}
 \left[\partial_R\tilde D-\tilde A^2\right].
\]
Dividing by the factor in front of the bracket, we see from
\eqref{ex:normalized} that each of the remaining terms is
$\varsigma$ times a function regular at $R=0$. Hence
$\partial_RP=F^2$. Integrating from the axis with $P(0,Z)=P_0(Z)$,
one obtains \eqref{pr:pressure}.

Similarly, taking $\varsigma=0$ in the other two equations, one has
\begin{align}
 2L_\delta(R\partial_R^2 F+2\partial_R F)
 &=W(F+R\partial_R F)+\tfrac\delta2(1-2ZU^z)F+H\partial_Z F,\label{ic:core-equations}\\
 2L_\delta(R\partial_R^2 U^z+\partial_R U^z)
 &=WR\partial_R U^z+\tfrac{1+\delta}{2}(1-2ZU^z)U^z+H\partial_Z U^z
       \notag\\
 &\quad+L\partial_Z P-2(1+\delta)ZP-2ZRF^2,\notag\\
 W&=1-\frac{(1-\delta)ZM^z+L\partial_Z M^z}{R},\qquad
 H=\tfrac{1-\delta}{2}Z+LU^z.\notag
\end{align}
\begin{proposition}[Bounds at the core exit]\label{ic:core-exit}
We first take $\Lambda$ large and then take $C_*$ sufficiently large.
On $0\le R\le4.1/\Lambda$ the leading core exists and satisfies
$F_c>0$ and $-\partial_R\log F_c\ge1/64$. At $R_{\rm in}=4/\Lambda$, one has
\begin{equation}\label{ic:kappa-exit}
 \kappa_c=-2R_{\rm in}\frac{\partial_R F_c}{F_c}
             +\frac{(\partial_R U_c^z)^2}{-F_c\partial_R F_c}\ge\frac52.
\end{equation}
For $\chi_c\ge99/100$, the angular term alone exceeds $5/2$. For $\chi_c\le99/100$, one has
$-2L_\delta \partial_R U_c^z(R_{\rm in})\ge3j_0/10$. Moreover,
\begin{align}
 |\partial_Z\log F_c(R_{\rm in})+\Lambda\partial_Z G|
       &\le B(\sqrt{\chi_c}+\Lambda^{-1}),\label{ic:exit-z}\\
 \|C_*F_c\|_{C^k}+\|(C_*F_c)^{-1}\|_{C^k}
        +\|U_c^z\|_{C^k}&\le B_{k,\Lambda}.
 \label{ic:core-norms}
\end{align}
In \eqref{ic:core-norms} we take the norms in $(R/R_{\rm in},Z)\in[0,e^{1/100}]\times[-1,1]$.
The lower bound required on $\Lambda$ and the constants in these estimates are independent of $C_*$.
\end{proposition}

\begin{proof}
For each fixed $Z$, we introduce the linear model
\[
\begin{aligned}
q(R)&=\tfrac R2\bigl(\Lambda\chi_c(Z)+\beta(Z)\bigr),
 &B(q)&=\sum_{n\ge0}\frac{(-q)^n}{n!(n+1)!},\\
 F^m&=F_0B(q),
 &U^{z,m}&=U_0^z-\frac{gR}{2L_\delta}.
\end{aligned}
\]
Let $W_0=1-(1-\delta)ZU_0^z-4L$. Setting $R=0$ in \eqref{ic:core-equations} and using
$W_0+\delta(1-2ZU_0^z)/2=-L_\delta\beta$ and
$H_0\partial_Z F_0=-\Lambda L_\delta\chi_cF_0$, we obtain
\[
\begin{aligned}
\partial_R F(0)&=-\tfrac14(\Lambda\chi_c+\beta)F_0,
 &\partial_R U^z(0)&=-g/(2L_\delta).
\end{aligned}
\]
\paragraph{Bounds for the model series.}
For $\Lambda\ge\max\{500,j_0^{-2}\}$ and $\Lambda R\le4.1$, we have $0\le q<21/10$. We claim that
\begin{equation}\label{ic:bessel-bounds}
\begin{aligned}
\tfrac14&<B(q)\le1,
 &\tfrac18&<-B'(q)\le\tfrac12,\\
 -2qB'(q)/B(q)&>3\qquad (19/10\le q\le21/10).
\end{aligned}
\end{equation}
For $B$ and $-B'$ the ratios of successive absolute terms are $q/((n+1)(n+2))$
and $q/((n+1)(n+3))$, respectively. For $3B+2qB'$ the ratio is
$\frac{2n+5}{2n+3}\frac{q}{(n+1)(n+2)}\le1/2$ for $n\ge1$.
We use the first two terms for $-B'$, the first four for $B$ and
the first five for $3B+2qB'$. By the signs of the remainders one has
\[
\begin{aligned}
 -B'(q)&\in[1/2-q/6,\,1/2],\\
 B(q)&\ge1-q/2+q^2/12-q^3/140,\\
 3B(q)+2qB'(q)&\le3-\tfrac52q+\tfrac7{12}q^2
                                    -\tfrac1{16}q^3+\tfrac1{250}q^4.
\end{aligned}
\]
On $[0,21/10]$ the derivative of the cubic is at most $-3/20$.
Hence its minimum is attained at $21/10$, where it is greater than $1/4$. The derivative of the quartic satisfies
\[
 -5/2+7q/6-q^2(3/16-2q/125)\le-1/20,\qquad 19/10\le q\le21/10,
\]
and the value of the quartic at $19/10$ is less than $-1/50$. Also $B(0)=1$.
Hence \eqref{ic:bessel-bounds} follows.
\paragraph{Angular and axial contributions.}
At $R=R_{\rm in}$, we have $q=2\chi_c+2\beta/\Lambda$. In the strong sector
$\chi_c\ge99/100$, $q\ge1.98$. By \eqref{ic:bessel-bounds},
$-2R_{\rm in}\partial_R F^m/F^m=-2qB'(q)/B(q)>3$.
In the weak sector $\chi_c\le99/100$, we have $|H_0|\le\sqrt{99}\,\sigma_0<j_0/50$.
Since $H_0=(1-\delta)Z/2+L(4Z+j_0)$, we have
\[
\begin{aligned}
 H_0&\le-(1-\delta)j_0/8<-j_0/50 &&(-1\le Z\le-j_0/4),\\
 H_0&\ge j_0+(9/2-\delta/2)Z-j_0Z^2\ge j_0/10-j_0^3/25>j_0/50
                                      &&(-j_0/5\le Z\le0),\\
 H_0&\ge3j_0/4                          &&(0\le Z\le1/2),\\
 H_0&\ge(1-\delta)/4>j_0/50              &&(1/2\le Z\le1).
\end{aligned}
\]
It follows that $-j_0/4\le Z\le-j_0/5$ in the weak sector. On this interval,
$0\le U_0^z\le j_0/5$, $H_0\le j_0/5$ and $|Z|\le1/80$.
To bound $g$ from below, we first note that
\[
 \tfrac{1+\delta}{2}(1-2ZU_0^z)U_0^z
 \le\tfrac{1+\delta}{2}(1+j_0^2/10)j_0/5\le j_0/5,\qquad
 4H_0\le4j_0/5.
\]
On the other hand, the pressure gradient satisfies
\[
 -L\partial_Z P_0\ge\frac{10P_*^2|Z|(1-Z^2)}{(1+Z^2)^3}
                  \ge8|Z|,
\]
while $2(1+\delta)ZP_0\ge0$. Thus
\begin{equation}\label{ic:weak-sector}
 g\ge-j_0/5-4j_0/5+8|Z|\ge3j_0/5.
\end{equation}
Using $\partial_R U^{z,m}=-g/(2L_\delta)$, \eqref{ic:bessel-bounds} and $F_0\le\Lambda^{-2}$, we obtain
\[
\begin{aligned}
\frac{(\partial_R U^{z,m})^2}{-F^m\partial_R F^m}
 &\ge\frac{(2j_0/5)^2}{F_0^2(\Lambda\chi_c+\beta)}
 \ge\frac{(2j_0/5)^2\Lambda^3}{1+4/\Lambda}\\
 &\ge\frac{2j_0^2\Lambda^3}{25}\ge\frac2{25j_0^4}>3
 \qquad\hbox{on }\{\chi_c\le99/100\}.
\end{aligned}
\]
\paragraph{The rescaled model equations.}
Let $0<h<r_\Omega/4$ be fixed independently of $\Lambda,C_*$.
We take $\Lambda$ so large that $4.1/\Lambda<R_0$.
In what follows the constants may depend on $h$ and the bounds on
$\Omega$ of the holomorphic functions
$P_0,1/L_\delta,1/(H_0^2+\sigma_0^2),\chi_c,\beta,g/L_\delta$.
These bounds are independent of $\Lambda,C_*$ under
\eqref{ic:complex-smallness}.

Put $x=\Lambda R$ and $\varepsilon=1/\Lambda$.
Writing $F^m=F_0\Phi^m$ and $U^{z,m}=U_0^z+\varepsilon\Psi^m$,
we have
\begin{equation}
\begin{aligned}
 2(x\partial_{x}^2
       +2\partial_{x})\Phi^m
       +(\chi_c+\varepsilon\beta)\Phi^m&=0,\\
 2(x\partial_{x}^2
       +\partial_{x})\Psi^m&=-g/L_\delta,\\
 \Phi^m(0,Z)=1,\qquad \Psi^m(0,Z)&=0.
\end{aligned}\label{ic:detail-model}
\end{equation}

\paragraph{The analytic space and radial inversion.}
We have to estimate the $Z$-derivatives on the right of
\eqref{ic:core-equations} after integrating in $x$.
For this purpose, for $f=\sum_{n\ge0}f_n(Z)x^n$,
$f_n\in C^\infty([-1,1])$, put
\begin{equation}
 \|f\|_h
 =\sup_{\substack{n,m\ge0\\Z\in[-1,1]}}
 \frac{20^n h^m(n+1)^2(m+1)^2
              |\partial_Z^m f_n(Z)|}
      {m!\binom{n+m}{m}}.
 \label{ic:analytic-norm}
\end{equation}
Let $\mathcal X_h=\{f:\|f\|_h<\infty\}$. To see that $\mathcal X_h$
is complete, let $f^{(j)}$ be a Cauchy sequence. For each $n$,
$f_n^{(j)}$ has a limit $f_n$ in every $C^m([-1,1])$.
If $\|f^{(j)}-f^{(i)}\|_h\le\epsilon$ for $i,j\ge j_1$,
letting $i\to\infty$ for each $n,m$ in \eqref{ic:analytic-norm},
we have $\|f^{(j)}-f\|_h\le\epsilon$ for $j\ge j_1$.

For $|Z_*|\le1$, $|Z-Z_*|<h/2$ and $|x|<5$, one has
\[
 \sum_{n,m\ge0}\frac{|\partial_Z^m f_n(Z_*)|}{m!}
             |Z-Z_*|^m|x|^n
 \le\|f\|_h\sum_{n,m\ge0}\binom{n+m}m4^{-n}2^{-m}
 =\frac{\|f\|_h}{1-1/4-1/2}=4\|f\|_h .
\]
Since the expansions agree where both are defined, we can apply
Cauchy's estimate on a fixed neighborhood of $[0,4.1]\times[-1,1]$
to obtain
\begin{equation}
 \|f\|_{C^k([0,4.1]\times[-1,1])}
       \le K_{k,h}\|f\|_h
       \qquad(k\ge0).
 \label{ic:detail-analytic-3}
\end{equation}
Here and below the derivatives in the $C^k$ norm are taken in $x,Z$.

For fixed $Z$, put $(\mathcal M_xf)(x,Z)=x^{-1}\int_0^x f(v,Z)\,dv$, with the value at $x=0$ given by continuity.
In this proof we denote by $\mathcal T_\nu f$, $\nu=1,2$, the regular solution of $xu''+\nu u'=f$
with $u(0)=0$, where the primes denote $x$-derivatives. Then
\[
\begin{aligned}
(\mathcal T_\nu f)_{n+1}&=\frac{f_n}{(n+1)(n+\nu)},
 &(\mathcal T_\nu f)_0&=0,\\
 \mathcal T_\nu f
   &=\int_0^{x}s^{-\nu}
            \int_0^s t^{\nu-1}f(t,Z)\,dt\,ds.
\end{aligned}
\]
We claim that
\begin{equation}
\begin{aligned}
 &\|fk\|_h\le K\|f\|_h\|k\|_h,\qquad
 \|\mathcal M_x f\|_h\le\|f\|_h,\qquad
 \|x\mathcal M_x f\|_h\le80\|f\|_h,\\
 &\|\mathcal T_\nu((\partial_Zf)k)\|_h
 +\|\mathcal T_\nu(fx\partial_{x}k)\|_h
 +\|\mathcal T_\nu((\partial_Zf)x
                  \partial_{x}k)\|_h
 \le K_h\|f\|_h\|k\|_h.
\end{aligned}\label{ic:analytic-algebra}
\end{equation}
Let $f_{n,m}(Z)=\partial_Z^m f_n(Z)/m!$ denote the $m$th Taylor coefficient
of $f_n$ at $Z$, and set
$w_{n,m}=\binom{n+m}{m}/((n+1)^2(m+1)^2)$.
Then $|f_{n,m}(Z)|\le
\|f\|_h20^{-n}h^{-m}w_{n,m}$.
Splitting a convolution at its midpoint, one obtains
\[
 \sum_{i=0}^n\frac1{(i+1)^2(n-i+1)^2}
 \le\frac8{(n+1)^2}\sum_{i=0}^\infty\frac1{(i+1)^2}
 \le\frac{16}{(n+1)^2}.
\]
For $i+i'=n$ and $p+q=m$, one term in Vandermonde's identity gives
\[
 \binom{i+p}{p}\binom{i'+q}{q}\le\binom{n+m}{m}.
\]
Thus, using the preceding estimate twice, we have
$\sum_{i+i'=n,\ p+q=m} w_{i,p}w_{i',q}\le16^2w_{n,m}$.
Applying Leibniz's rule to $\partial_Z^m(fk)_n$ gives the
product estimate. We have still to see how the two derivatives in
$(\partial_Z f)x\partial_x k$ are compensated for by $\mathcal T_\nu$.
In fact, the coefficient of $x^{n+1}$ after applying
$\partial_Z^m/m!$ to $\mathcal T_\nu((\partial_Z f)x\partial_x k)$ is
\[
 \sum_{\substack{i+i'=n\\p+q=m}}
 \frac{(p+1)i'}{(n+1)(n+\nu)}f_{i,p+1}(Z)k_{i',q}(Z).
\]
The point is that we can replace the shift in $p$ by a shift in $i$.
Indeed,
\[
 (p+1)\binom{i+p+1}{p+1}=(i+1)\binom{i+p+1}{p},
 \qquad (p+1)w_{i,p+1}\le4(i+1)w_{i+1,p}.
\]
Since $(i+1)i'\le(n+1)(n+\nu)$, the absolute value of the above
coefficient is at most
\[
 \frac{4}{20^nh^{m+1}}\|f\|_h\|k\|_h
 \sum_{i+i'=n,\ p+q=m} w_{i+1,p}w_{i',q}
 \le \frac{4\cdot16^2}{20^nh^{m+1}}\|f\|_h\|k\|_h w_{n+1,m}.
\]
This is the desired estimate by \eqref{ic:analytic-norm}. For $\mathcal T_\nu((\partial_Z f)k)$
we replace $i'$ by $1$. If only $k$ is differentiated, we have $i'f_{i,p}k_{i',q}$
in the numerator. In this case it suffices to use
$i'\le(n+1)(n+\nu)$ and $w_{n,m}\le4w_{n+1,m}$.

In taking the average $\mathcal M_xf$ we divide $f_n$ by $n+1$.
On multiplying by $x$, the weight in \eqref{ic:analytic-norm}
increases by at most $20(n+2)^2/(n+1)^2\le80$.
Thus we have the two bounds for $\mathcal M_xf$ and $x\mathcal M_xf$
in \eqref{ic:analytic-algebra}. The same calculation gives
\[
 \|\mathcal T_\nu f\|_h\le
 \frac{80}{(k+1)(k+\nu)}\|f\|_h
 \quad\hbox{if } f_0=\cdots=f_{k-1}=0 .
\]

Let $a=a(Z)$ be bounded and holomorphic on $\Omega$.
For $|Z|\le1$ we take the radius $r_\Omega/2$ in Cauchy's estimate.
Since $2h/r_\Omega<1/2$, one has
\begin{equation}
 \|a\|_h
 \le\sup_{m\ge0}(m+1)^2(2h/r_\Omega)^m
                    \sup_\Omega|a|
 \le K_h\sup_\Omega|a|.
 \label{ic:detail-analytic-5}
\end{equation}
Thus $\|af\|_h\le K_h\sup_\Omega|a|\,\|f\|_h$ by
\eqref{ic:analytic-algebra}.

\paragraph{The inverse of the model operator.}
For $0\le\varepsilon\le1/500$ let
\begin{equation}
 \mathcal A_\varepsilon f
    =\tfrac12\mathcal T_2((\chi_c+\varepsilon\beta)f).
 \label{ic:detail-analytic-6}
\end{equation}
We need to invert $I+\mathcal A_\varepsilon$. Suppose that $f$
vanishes to order at least $k$ at $x=0$. By \eqref{ic:detail-analytic-5}
and the estimate for $\mathcal T_2$ just proved,
\[
 \|\mathcal A_\varepsilon f\|_h\le\frac{K_h}{(k+1)(k+2)}\|f\|_h .
\]
Moreover, $\mathcal A_\varepsilon f$ vanishes to order at least $k+1$.
Thus for the $n$ successive applications of $\mathcal A_\varepsilon$
we may take $k=0,1,\ldots,n-1$, respectively. It follows that
\begin{equation}
 \|\mathcal A_\varepsilon^n\|
 \le\frac{K_h^n}{n!(n+1)!},\qquad
 (I+\mathcal A_\varepsilon)^{-1}
     =\sum_{n=0}^\infty(-\mathcal A_\varepsilon)^n.
\label{ic:detail-analytic-7}
\end{equation}
In particular the inverse is bounded independently of $\varepsilon$.
Applying $\mathcal T_2$ and $\mathcal T_1$ to the two equations in
\eqref{ic:detail-model}, respectively, and using the data at $x=0$, one has
\begin{equation}\label{ic:detail-analytic-8}
\begin{aligned}
\Phi^m&=(I+\mathcal A_\varepsilon)^{-1}1,
 &\quad\Psi^m&=-\frac{g}{2L_\delta}x.
\end{aligned}
\end{equation}
Comparing coefficients in \eqref{ic:detail-model}, we recover
$\Phi^m=B((\chi_c+\varepsilon\beta)x/2)$.
Thus $X^m=(\Phi^m,\Psi^m)$ is uniformly bounded in
$\mathcal X_h\times\mathcal X_h$.
\paragraph{The equation for the difference.}

Set
\begin{equation}\label{ic:detail-analytic-10}
\begin{aligned}
F(R,Z)&=F_0(Z)\Phi(x,Z),
 &\quad U^z(R,Z)&=U_0^z(Z)+\varepsilon\Psi(x,Z),
\end{aligned}
\end{equation}
where $\Phi(0,Z)=1$ and $\Psi(0,Z)=0$. Substituting \eqref{ic:detail-analytic-10} into
\eqref{pr:moments}, \eqref{pr:pressure} and \eqref{ic:core-equations}, we obtain the following
identities, with $M^z/R$ extended to the axis by continuity.
\begin{equation}
\begin{aligned}
 M^z(\varepsilon x,Z)
     &=\varepsilon x U_0^z+\varepsilon^2 x\mathcal M_x\Psi,\\
 P(\varepsilon x,Z)&=P_0+\varepsilon\mathcal P,
       \qquad \mathcal P=x F_0^2\mathcal M_x(\Phi^2),\\
 W&=W_0-\varepsilon((1-\delta)Z\mathcal M_x\Psi
                              +L\partial_Z\mathcal M_x\Psi),\\
 H&=H_0+\varepsilon L\Psi.
\end{aligned}\label{ic:detail-analytic-11}
\end{equation}
As at the axis, $W_0+\delta(1-2ZU_0^z)/2=-L_\delta\beta$.
Substituting into \eqref{ic:core-equations}, we obtain
\begin{equation}
\begin{aligned}
 2(x\partial_{x}^2\Phi
           +2\partial_{x}\Phi)+\chi_c\Phi
       &=\varepsilon E_\theta,\\
 2(x\partial_{x}^2\Psi
           +\partial_{x}\Psi)
       &=-\frac g{L_\delta}+\varepsilon E_z,
\end{aligned}\label{ic:normalized-core}
\end{equation}
where
\begin{equation}
\begin{aligned}
 E_\theta={}&\frac1{L_\delta}
 \left[W(\Phi+x\partial_{x}\Phi)
       +\frac\delta2(1-2Z(U_0^z+\varepsilon\Psi))\Phi
       +H\partial_Z\Phi\right]
       -\frac{LH_0}{H_0^2+\sigma_0^2}\Psi\Phi,\\
 E_z={}&\frac1{L_\delta}\left[
       Wx\partial_{x}\Psi
       +\left(\frac{1+\delta}{2}(1-4ZU_0^z)+4L\right)\Psi
       -\varepsilon(1+\delta)Z\Psi^2+H\partial_Z\Psi\right.\\
     &\hspace{4em}\left.
       +L\partial_Z\mathcal P-2(1+\delta)Z\mathcal P
       -2Zx F_0^2\Phi^2\right].
\end{aligned}\label{ic:detail-analytic-13}
\end{equation}
Here $\partial_R=\varepsilon^{-1}\partial_x$ and
$\partial_Z\log F_0=-\varepsilon^{-1}L_\delta H_0/(H_0^2+\sigma_0^2)$.
The term $H_0\partial_Z\log F_0$ contributes $-\chi_c\Phi$ before we move it to the left.
In the axial equation, the terms of order zero in $\varepsilon$, including the pressure terms, sum to $-g/L_\delta$.
Put $X=(\Phi,\Psi)$ and $Y=X-X^m$. To compare the first equation
in \eqref{ic:normalized-core} with that in \eqref{ic:detail-model},
we add $\varepsilon\beta\Phi$ to both sides. Then
\begin{equation}
\begin{aligned}
 G_\theta(X)&=E_\theta(X)+\beta\Phi\\
 &=\frac1{L_\delta}\left[
   (W-W_0-\varepsilon\delta Z\Psi)\Phi
    +Wx\partial_{x}\Phi
    +H\partial_Z\Phi\right]
       -\frac{LH_0}{H_0^2+\sigma_0^2}\Psi\Phi.
\end{aligned}\label{ic:detail-analytic-14}
\end{equation}
Subtracting \eqref{ic:detail-model} and using $Y(0,Z)=0$, we obtain
\begin{equation}
 \begin{aligned}
 Y&=\varepsilon\mathcal N_{\varepsilon,C_*}(X^m+Y),\\
 \mathcal N_{\varepsilon,C_*}(X)
   &=\tfrac12\bigl((I+\mathcal A_\varepsilon)^{-1}\mathcal T_2G_\theta(X),
                         \mathcal T_1E_z(X)\bigr).
 \end{aligned}\label{ic:detail-analytic-15}
\end{equation}
We solve \eqref{ic:detail-analytic-15} for $Y$ in the closed unit ball
$\mathbb B$ of $\{Y\in\mathcal X_h\times\mathcal X_h:Y(0,Z)=0\}$
with the sum norm. Let $X=X^m+Y$. In estimating $\mathcal N_{\varepsilon,C_*}$,
we need only pay attention to the terms containing two derivatives and the pressure.
The former are products of $\partial_Z\mathcal M_x\Psi$ with
$x\partial_x\Phi$ or $x\partial_x\Psi$. After applying $\mathcal T_\nu$
we have precisely the last estimate in \eqref{ic:analytic-algebra}.
Here factors depending only on $Z$ commute with $\mathcal T_\nu$.

As for the pressure, by \eqref{ic:complex-smallness},
$\sup_\Omega|F_0|\le C_*^{-1}e^{3\Lambda}\le\varepsilon^2$.
Thus $\|F_0^2\|_h\le K_h\varepsilon^4$ by \eqref{ic:detail-analytic-5}.
Since $\mathcal P(\Phi)=xF_0^2\mathcal M_x(\Phi^2)$, one has
\[
 \|\mathcal P(\Phi_1)-\mathcal P(\Phi_2)\|_h
 \le K_h\varepsilon^4(\|\Phi_1\|_h+\|\Phi_2\|_h)\|\Phi_1-\Phi_2\|_h.
\]
Taking $k\equiv1$ in \eqref{ic:analytic-algebra}, we have the same estimate
up to a constant for $\mathcal T_1\partial_Z(\mathcal P(\Phi_1)-\mathcal P(\Phi_2))$.
Estimating the differences of the other products in the same way, we obtain,
for $X_i=X^m+Y_i$, $Y_i\in\mathbb B$,
\begin{equation}
 \|\mathcal N_{\varepsilon,C_*}(X_1)\|\le K_*,\qquad
 \|\mathcal N_{\varepsilon,C_*}(X_1)
       -\mathcal N_{\varepsilon,C_*}(X_2)\|
       \le K_*\|Y_1-Y_2\|.
 \label{ic:detail-analytic-16}
\end{equation}
Here $K_*$ is independent of $\Lambda,C_*$. We take
$\Lambda\ge\max\{500,j_0^{-2},2K_*\}$. Then $\varepsilon K_*\le1/2$. The map in \eqref{ic:detail-analytic-15}
preserves $\mathbb B$ and has Lipschitz
constant at most $1/2$. Its fixed point has real coefficients and satisfies
\begin{equation}
 \|\Phi-\Phi^m\|_h
       +\|\Psi-\Psi^m\|_h
       \le K_*\varepsilon.
 \label{ic:comparison}
\end{equation}
Taking $x=\Lambda R$ in the solution just constructed, we have an
analytic solution of \eqref{ic:core-equations} on a neighborhood of
$[0,4.1/\Lambda]\times[-1,1]$. We have to check that the solution just obtained is the leading term
of the exact core. In \eqref{ic:normalized-core}, $\mathcal M_x$ and
$x\partial_x$ preserve the degree of a monomial, and $x\mathcal M_x$
raises it by one. Hence the coefficients through degree $n$ determine
those of degree $n+1$, the two divisors being $2(n+1)(n+2)$ and
$2(n+1)^2$. Since the data at $x=0$ agree, we recover successively
all the coefficients obtained in Theorem~\ref{ex:core} by putting $\varsigma=0$. Thus the two solutions agree near the axis and hence, by analyticity,
on the whole connected component of their common domain containing the axis.

Combining \eqref{ic:comparison} with \eqref{ic:detail-analytic-3}, we obtain, for every fixed $k\ge0$,
\begin{equation}
 \|\Phi-\Phi^m\|_{C^k}
       +\|\Psi-\Psi^m\|_{C^k}
       \le K_k\varepsilon.
 \label{ic:detail-analytic-18}
\end{equation}
These norms are taken over $(x,Z)\in[0,4.1]\times[-1,1]$. Hence, at $R=x/\Lambda$, one has
\begin{equation}
 \left\|\frac{F-F^m}{F_0}\right\|_{C^2}
       +\Lambda\|U^z-U^{z,m}\|_{C^2}
       \le\frac{K_2}{\Lambda}.
 \label{ic:detail-analytic-19}
\end{equation}
In the first norm, $\partial_Z$ acts on the entire quotient $(F-F^m)/F_0$.

\paragraph{Comparison of radial slopes.}
At $Z=Z_0$, $\chi_c=0$ and $-\partial_x\Phi^m$ is of order $\varepsilon$. To estimate the relative
error in the slope, we need a sharper bound for $\partial_xD$, where $D=\Phi-\Phi^m$.
Subtracting the two angular equations and multiplying by $x/2$, one has
\[
 \partial_x(x^2\partial_xD)=\tfrac12x[-(\chi_c+\varepsilon\beta)D+\varepsilon G_\theta(X)].
\]
We estimate $G_\theta(X)$ before integrating this identity. In estimating $G_\theta$ in \eqref{ic:detail-analytic-14} we
have to retain the smallness of $H_0$ near $Z_0$. Indeed,
\[
 |H_0|+\frac{|H_0|}{H_0^2+\sigma_0^2}
 =\left(\sqrt{H_0^2+\sigma_0^2}
       +\frac1{\sqrt{H_0^2+\sigma_0^2}}\right)\sqrt{\chi_c}
 \le K\sqrt{\chi_c}.
\]
Hence by \eqref{ic:detail-analytic-11},
$|H|\le K(\sqrt{\chi_c}+\varepsilon)$ and $|W-W_0|\le K\varepsilon$.
By \eqref{ic:detail-analytic-18}, $\Phi,\Psi$ and their first
$Z$-derivatives are bounded, and
$|\partial_x\Phi|\le|\partial_x\Phi^m|+K\varepsilon
\le K(\chi_c+\varepsilon)$. Thus
$|G_\theta(X)|\le K(\sqrt{\chi_c}+\varepsilon)$.
Using also $|D|\le K\varepsilon$ and $\chi_c\le\sqrt{\chi_c}$,
we obtain by integration from $0$ to $x$
\[
 x^2|\partial_xD|\le
 K(\varepsilon\sqrt{\chi_c}+\varepsilon^2)\int_0^x s\,ds .
\]
Cancelling $x^2$ and taking the limit also at $x=0$, one obtains
\begin{equation}
 |\partial_{x}\Phi
           -\partial_{x}\Phi^m|
       \le K(\varepsilon\sqrt{\chi_c}+\varepsilon^2).
 \label{ic:relative-slope}
\end{equation}
On the other hand, by \eqref{ic:bessel-bounds} and $\beta>1$,
$-\partial_x\Phi^m\ge(\chi_c+\varepsilon\beta)/16
\ge(\chi_c+\varepsilon)/16$.
Dividing \eqref{ic:relative-slope}
by $|\partial_x\Phi^m|$ and cancelling the common factor
$\Lambda F_0$ in $\partial_RF/\partial_RF^m$, we obtain
\begin{equation}
 \left|\frac{\partial_RF}{\partial_RF^m}-1\right|
 \le K\frac{\varepsilon\sqrt{\chi_c}+\varepsilon^2}
              {\chi_c+\varepsilon}
 \le K\sqrt{\varepsilon}.
 \label{ic:detail-analytic-21}
\end{equation}
Here we used $2\sqrt{\varepsilon\chi_c}\le\varepsilon+\chi_c$.
In particular, at $Z_0$ the absolute error in $\partial_x\Phi$ is
$O(\varepsilon^2)$ and the relative error is $O(\varepsilon)$.
Increase $\Lambda$ so that the last relative error is at most
$1/2$. Together with
$-\partial_{x}\Phi^m
\le(\chi_c+\varepsilon\beta)/4$ and $\beta<4$, this proves
\begin{equation}
 \frac1{32}(\chi_c+\varepsilon)
       \le-\partial_{x}\Phi
       \le2(\chi_c+\varepsilon).
 \label{ic:detail-analytic-22}
\end{equation}
Moreover, $1/4<\Phi^m\le1$ and \eqref{ic:detail-analytic-18} give
$1/8\le\Phi\le2$ and $F/F^m=1+O(\varepsilon)$.
Thus $F>0$ and $\partial_RF<0$. For $R>0$, we have
$U^\theta=\sqrt{2R}F>0$ and $\mathcal S^\theta=2R\partial_RF<0$.
In particular, one has
\[
 c_0(\Lambda\chi_c+1)
       \le-\frac{\partial_RF}{F}
       =-\Lambda\frac{\partial_{x}\Phi}{\Phi}
       \le K(\Lambda\chi_c+1).
\]

\paragraph{The exit and its continuation.}
By \eqref{ic:weak-sector}, $g\ge3j_0/5>2j_0/5$ on $[-j_0/4,-j_0/5]$, which contains the weak sector.
Using $\partial_RU^z=\partial_x\Psi$ and \eqref{ic:detail-analytic-18}, we obtain
\begin{equation}\label{ic:detail-analytic-23}
\begin{aligned}
 \partial_RU^z(R,Z)&=-\frac{g(Z)}{2L_\delta(Z)}+O(\varepsilon),\\
 \partial_RU^z(R,Z)&\le-\frac{j_0}{10}\qquad (-j_0/4\le Z\le-j_0/5).
\end{aligned}
\end{equation}
Indeed, the model slope is at most $-j_0/5$ there and the error
is at most $j_0/10$ for $\Lambda\ge10K/j_0$. At $R_{\rm in}$, the ratios
of the angular and axial contributions to their respective model values are
\[
 \frac{\partial_RF}{\partial_RF^m}\frac{F^m}{F}
       =1+O(\sqrt\varepsilon),\qquad
 \left(\frac{\partial_RU^z}{\partial_RU^{z,m}}\right)^2
 \frac{F^m\partial_RF^m}{F\partial_RF}=1+O(\sqrt\varepsilon)
\]
on $\chi_c\ge99/100$ and $\chi_c\le99/100$, respectively.
In the latter case we have used \eqref{ic:detail-analytic-23} to bound
the relative error in the axial slope by $5K\varepsilon/j_0$. We now take $\Lambda\ge100K/j_0$ so large that each ratio is greater
than $5/6$ on the corresponding set. Since each of the two model
terms there is greater than $3$, one has
\begin{equation}
 \begin{aligned}
 -2R_{\rm in}\frac{\partial_RF}{F}&>\frac52
       &&(\chi_c\ge99/100),\\
 \frac{(\partial_RU^z)^2}{-F\partial_RF}&>\frac52
       &&(\chi_c\le99/100)
 \end{aligned}
 \qquad\text{at }R=R_{\rm in}=4/\Lambda.
 \label{ic:detail-analytic-24}
\end{equation}
The two sets cover $[-1,1]$. Since neither term in
\eqref{ic:kappa-exit} is negative, we have
$\kappa_c(R_{\rm in},Z)\ge5/2$ for every $Z$. By compactness
we can take $\eta>0$ independent of $Z$ so that $\kappa_c>2$ on
$[R_{\rm in},R_{\rm in}+\eta]\subset[R_{\rm in},4.1/\Lambda]$. Since $4e^{1/100}<4.1$ and $1/8\le\Phi\le2$, applying \eqref{ic:detail-analytic-18} to
$C_*F_c=e^{-\Lambda G}\Phi$ and $U_c^z=U_0^z+\Lambda^{-1}\Psi$,
we obtain \eqref{ic:core-norms} uniformly in $C_*$ for fixed $\Lambda$.
By \eqref{ic:detail-analytic-22}, $-\partial_R\log F_c\ge1/64$.
On the weak sector, \eqref{ic:weak-sector} and \eqref{ic:detail-analytic-23}
give $-2L_\delta\partial_RU_c^z=g+O(\varepsilon)\ge3j_0/10$ for large $\Lambda$.
Evaluating the axial profile and its radial average at $R_{\rm in}$, we obtain

\[
\begin{gathered}
U^z_c(R_{\mathrm{in}})=4Z+j_0-\frac{2g}{\Lambda L_{\delta}}+O_{C^2_Z}(\Lambda^{-2}), \\
\frac{M^z_c(R_{\mathrm{in}})}{R_{\mathrm{in}}}=4Z+j_0-\frac{g}{\Lambda L_{\delta}}+O_{C^2_Z}(\Lambda^{-2}).
\end{gathered}
\]
Finally, since $F_c= C_*^{-1}e^{-\Lambda G}\Phi$ and
$\Lambda R_{\rm in}=4$, we have by \eqref{ic:detail-analytic-18}
\[
 \partial_Z\log F_c(R_{\rm in},Z)+\Lambda\partial_ZG
 =\frac{\partial_Z\Phi(4,Z)}{\Phi(4,Z)}
 =\frac{\partial_Z\Phi^m(4,Z)}{\Phi^m(4,Z)}+O(\varepsilon).
\]
Here we have used the positive lower bounds for $\Phi,\Phi^m$.
Note that
\[
 |\partial_Z\chi_c|
 =\frac{2\sigma_0^2|H_0\partial_ZH_0|}{(H_0^2+\sigma_0^2)^2}
 \le B\sqrt{\chi_c}.
\]Hence by \eqref{ic:bessel-bounds},
\[
|\partial_Z\log\Phi^m|=\left|\frac{B'(q)}{B(q)}\frac{x}{2}(\partial_Z\chi_c+\varepsilon\partial_Z\beta)\right|\le B(\sqrt{\chi_c}+\varepsilon)
\]
which proves \eqref{ic:exit-z}.
\end{proof}

By the leading equations, $\partial_R(R\mathcal T^{\theta})=\partial_R(\sqrt{R}\,\mathcal T^z)=0$. Since $R\mathcal T^\theta$ and $\sqrt R\,\mathcal T^z$ vanish at the axis, $\mathcal T =0$
throughout the core.

\subsubsection{The difference between the exact and leading core profiles}
Let $G_c$ denote any of the four normalized quantities in \eqref{ex:normalized}.
By the recurrence and Proposition~\ref{ic:core-exit}, setting $\varsigma=0$ gives the leading core on $0\le R\le4.1/\Lambda$.

\begin{proposition}[Estimate for the core remainder]\label{result:3.8}
We have
\begin{equation}\label{vfour:3.60}
G_c(\varsigma,R,Z)-G_c(0,R,Z)=\varsigma\int^1_0(\partial_{\varsigma}G_c)(s\varsigma,R,Z)\,\mathrm{d}s.
\end{equation}
The integral in \eqref{vfour:3.60} is jointly holomorphic in $(\varsigma,R,Z)$ on a fixed neighborhood of
$\{0\}\times[0,4.1/\Lambda]\times[-1,1]$. Fix $P_*,j_0,\Lambda,C_*$. On a smaller neighborhood we can bound
the derivatives of order $n$ of both $G_c$ and the integral in
\eqref{vfour:3.60} by $C^{n+1}n!$, with the same $C$ for
$0\le\delta\le1/200$. For real variables, taking $\delta>0$ and
$\varsigma=\lambda^{2\delta}$, one has for $i,j,k\ge0$,
\begin{equation}\label{vfour:3.61}
(\lambda\partial_{\lambda})^i\partial^j_R\partial^k_Z\big[G_c(\lambda^{2\delta},R,Z)-G_c(0,R,Z)\big]=O_{i,j,k}(\lambda^{2\delta}).
\end{equation}
\end{proposition}

\begin{proof}
Integrating $\frac{d}{ds}G_c(s\varsigma,R,Z)$ from $0$ to $1$ gives
\eqref{vfour:3.60}. The derivative bounds follow from
Theorem~\ref{ex:local} and Cauchy's estimate. Note that
\[
 \lambda\partial_\lambda(\varsigma f)
 =2\delta\varsigma(f+\varsigma\partial_\varsigma f)
 \qquad(\varsigma=\lambda^{2\delta}).
\]
Thus the factor $\varsigma$ in \eqref{vfour:3.60} is retained after
any number of the differentiations in \eqref{vfour:3.61}.
\end{proof}

At $R_{\rm in}$ and $\varsigma=0$ we have $F_c>0$ and $\partial_RF_c<0$.
Hence the denominators in \eqref{ic:kappa-exit} stay away from zero
for small $\varsigma$. Using \eqref{vfour:3.61} and the lower bound
$5/2$ for the leading profile, we obtain, for $\lambda_*$ sufficiently small,
\begin{equation}\label{vfour:3.62}
\kappa_c(\lambda,R_{\mathrm{in}},Z)\ge\frac{9}{4}\qquad(0<\lambda\le\lambda_{\ast},|Z|\le1).
\end{equation}
By compactness we still have $\kappa_c>2$ on a fixed interval to the
right of $R_{\rm in}$ in $R<4.1/\Lambda$, for all $0<\lambda\le\lambda_*$
and $|Z|\le1$.

\subsubsection{An admissible extension of the leading core}
If we continue the core without changing the shear, the stress remains
zero. We decrease the shear slightly to the right of $R_{\rm in}$.
We keep the five moments at $R_{\rm in}$ and integrate
\eqref{pr:moments} with the new velocities. By taking the interval
short we shall make the change in $\mathcal I/F$ small compared with
the change in $\mathcal S/F$.

We first use \eqref{oc:normalized} and \eqref{ic:core-equations}
with $y=\log R$. In the next identity only we write
$\mathcal{P}w=2(1+\delta)Zw-L\partial_Zw$.
Differentiating the moment identities \eqref{pr:inertia-theta}--\eqref{pr:moment-inertia}, we obtain
\begin{equation}\label{vfour:3.63}
\begin{gathered}
\partial_y\widetilde{I}^{\theta}+(2-a/2)\widetilde{I}^{\theta}=\frac{L_{\delta}}{R}\bigg[\partial_y\bigg(\frac{\mathcal I^{\theta}}{F}\bigg)+(1-a/2)\frac{\mathcal I^{\theta}}{F}\bigg] \\
=-W(1-a/2)-\tfrac{\delta}{2}(1-2ZU^z)-H\zeta, \\
(\partial_y+1)\big[(U^{\theta})^2\widetilde{I}^z\big]=g[U^z]+\mathcal{P}(P-P_0)+Z(U^{\theta})^2-W\partial_yU^z, \\
g[U^z]=-\tfrac{1+\delta}{2}(1-2ZU^z)U^z-H\partial_ZU^z+\mathcal{P}P_0.
\end{gathered}
\end{equation}
Indeed, $\mathcal I^{\theta}/F=R\widetilde{I}^{\theta}/L_{\delta}$. Multiply the axial equation in \eqref{oc:radial-system} by $(U^{\theta})^2$ and use $2\partial_y\log U^{\theta}=1-a$.
This gives the axial identity since $(U^{\theta})^2\widetilde{I}^z=L_{\delta}\sqrt{2/R}\mathcal I^z$. At the axis, $g[U^z_0]=g$ by \eqref{ic:axis-data}.

\paragraph{Constants for the exit collar.} Define
\begin{equation}\label{vfour:3.64}
\begin{gathered}
A=10+ \sup_{0\le\delta\le1/200}\big(\Vert\log(C_{\ast}F_c)\Vert_{C^3}+\Vert U^z_c\Vert_{C^3}\big), \\
K=10^6+100+R^{-1}_{\mathrm{in}}+C_{\ast}+P_{\ast}+A \\
+ \sup_{0\le\delta\le1/200}\Bigg(\Vert F_c\Vert_{C^3}+\Vert1/F_c\Vert_{C^3}+\Vert P_0\Vert_{C^3_Z}+\sum_j \Vert M^j_c\Vert_{C^3}\Bigg).
\end{gathered}
\end{equation}
The sum $\sum_j$ runs over the five moments. The joint norms are taken over $(R/R_{\mathrm{in}},Z)\in[0,e^{1/100}]\times[-1,1]$.
For fixed $C_*$, we take the suprema over $0\le\delta\le1/200$. Thus $A,K$, the cutoff and the radii below are
independent of $\delta$. By \eqref{ic:core-norms}, $A=O_{\Lambda}(1)$ and $C_{\ast}\le K=O_{\Lambda}(C_{\ast})$. Let $\sigma_{\rm step}$ be given by \eqref{pr:cutoffs}, with
$0\le\sigma_{\rm step}'\le8$.

\paragraph{The leading core as a reference profile.}
Put $y=\log(R/R_{\mathrm{in}})$. On $0\le y\le (C_*K^{100})^{-1}$,
we use $(F_c,U_c^z)$ as the reference profile, with moments $M_c^j$ and pressure
$P_0+M_c^p$. This interval lies in the domain of the leading core since
$R_{\mathrm{in}}e^{1/(C_*K^{100})}<4.1/\Lambda$.
Let $\mathcal I_c$ denote $\mathcal I$ in \eqref{pr:moment-inertia} evaluated on this profile, and set
\begin{equation}\label{vfour:3.65}
 q=(q^\theta,q^z)=\frac{\mathcal I_c}{F_c}.
\end{equation}
Since the leading core has zero stress, its shear parameter in \eqref{ic:kappa-exit}
satisfies $\kappa_c=|q|^2/q^\theta$.

\begin{lemma}[Direction of the continued leading core]\label{result:3.9}
For sufficiently large $\Lambda$ and then sufficiently
large $C_{\ast}$, we have
\begin{equation}\label{vfour:3.66}
q^{\theta}\ge R_{\mathrm{in}}/64,\qquad\kappa_c\ge\frac{9}{4}\qquad\bigg(0\le y\le\frac{1}{C_{\ast}K^{100}}\bigg).
\end{equation}
For each fixed $m$ there is a constant $B_{m,\Lambda}$, independent of  $C_{\ast}$, such that
\[
\Vert q^{\theta}\Vert_{C^m_Z}+\Vert1/q^{\theta}\Vert_{C^m_Z}+C^{-1}_{\ast} \Vert q^z\Vert_{C^m_Z}\le B_{m,\Lambda}.
\]
\end{lemma}

\begin{proof}
Since the core stress vanishes,
\[
q^{\theta}=-2R\partial_R\log F_c,\quad q^z=-\sqrt{2R}\partial_RU^z_c/F_c.
\]
By \eqref{ic:core-norms}, all derivatives of $q^{\theta}$ and $-2L_{\delta}\partial_RU^z_c$ in $R,Z$ are bounded independently of $C_{\ast}$ at each
order. Integrating their $R$-derivatives from $R_{\rm in}$ to $R$, we see
that each varies by at most $B_{m,\Lambda}/(C_{\ast}K^{100})$
in $C_Z^m$. Recall that at $R_{\rm in}$ we have
$q^\theta\ge R_{\rm in}/32$ for all $Z$, $q^\theta>5/2$ if
$\chi_c\ge99/100$, and $-2L_\delta\partial_RU^z_c\ge3j_0/10$ if
$\chi_c\le99/100$. We take $C_{\ast}$ so large that
\[
\frac{B_{2,\Lambda}}{C_{\ast}K^{100}}\le\min\{ R_{\mathrm{in}}/64,1/8,j_0/30\}.
\]
Subtracting these errors from the three lower bounds, respectively,
we obtain throughout the collar
\begin{equation}\label{vfour:3.67}
q^{\theta}\ge R_{\mathrm{in}}/64,\qquad q^{\theta}\ge19/8\qquad(\chi_c\ge99/100),\qquad-2L_{\delta}\partial_RU^z_c\ge4j_0/15\qquad(\chi_c\le99/100).
\end{equation}
For larger $C_{\ast}$, $F_c\le B_{0,\Lambda}/C_{\ast}$ gives $q^z\ge9/8$ on the weak sector, hence $\kappa_c\ge2|q^z|\ge9/4$. On the
strong sector, $\kappa_c\ge q^{\theta}\ge19/8$. The remaining bounds follow by differentiating $1/q^{\theta}$ and the formula
for $q^z$.
\end{proof}

\paragraph{The actual connection.} For larger $C_{\ast}$, one has
\begin{equation}\label{vfour:3.68}
q^{\theta}\ge(2K)^{-1},\qquad|q|\le2K^3,\qquad\Vert q\Vert_{C^2_Z}\le K^7,\qquad\kappa_c\le K^{10}.
\end{equation}
Set
\begin{equation}\label{vfour:3.69}
\chi_b(y)=1-\bigg(1-\frac{1}{C_{\ast}K^{100}}\bigg)\sigma_{\rm step}(C_{\ast}K^{100}y).
\end{equation}
We choose the exit radius $R_{\mathrm{ac}}$ by
\begin{equation}\label{vfour:3.70}
t_{ac}=\sigma_{\rm step}^{-1}\,\bigg(\frac{1}{16K^{10}}\bigg),\qquad R_{ac}=R_{\mathrm{in}}\,\exp\bigg(\frac{t_{ac}}{C_{\ast}K^{100}}\bigg),\qquad0<t_{ac}<1.
\end{equation}
Starting from the core values at $R_{\rm in}$, we multiply both components of the normalized core
shear by $\chi_b$ and integrate in $y$ on $R_{\rm in}<R\le R_{\mathrm{ac}}$. This gives
\begin{equation}\label{vfour:3.72}
\begin{gathered}
F(y,Z)=F_c(R_{\mathrm{in}},Z)\exp\bigg[-\frac{1}{2}\int^y_0\chi_b(t)q^{\theta}(t,Z)\,\mathrm{d}t\bigg], \\
U^z(y,Z)=U^z_c(R_{\mathrm{in}},Z)-\int^y_0 \chi_b(t)\sqrt{R_{\mathrm{in}}e^t/2}F(t,Z)q^z(t,Z)\,\mathrm{d}t.
\end{gathered}
\end{equation}
Thus $\mathcal S=-\chi_bFq$ and $F>0$. We take the five core moments as initial values at $R_{\rm in}$ and keep
the axis pressure $P_0$ fixed. Then we obtain $\mathcal I$ from \eqref{pr:inertia-theta}–\eqref{pr:inertia-z}.
For the continued core, \eqref{vfour:3.72} holds with $\chi_b=1$. Put $\omega=1-\chi_b$ and $\ell=\log(F/F_c)$.
To estimate $e=\mathcal I/F-q$, we first subtract the equations for
the two velocities. One has
\[
\partial_y\ell=\tfrac{1}{2}\omega q^{\theta},\qquad\partial_y(U^z-U^z_c)=(\chi_be^{\ell}-1)\partial_yU^z_c.
\]
Both differences vanish at $y=0$. Since $\omega$ is increasing,
\[
 \int_0^y\omega(s)\,ds\le y\omega(y)
 \le\frac{\omega(y)}{C_{\ast}K^{100}} .
\]
Integrating in $y$, we use this bound and $\chi_be^{\ell}-1=-\omega+\chi_b(e^{\ell}-1)$.
We obtain
\[
\Vert\ell\Vert_{C^2_Z}+\Vert U^z-U^z_c\Vert_{C^2_Z}\le\frac{C\omega}{C_{\ast}K^{99}},\qquad\Vert F-F_c\Vert_{C^2_Z}\le\frac{C\omega}{C_{\ast}K^{98}}.
\]
In particular, throughout the actual collar,
\[
X(y):=\sup_{s\le y}\big(\Vert F-F_c\Vert_{C^1_Z}+\Vert U^z-U^z_c\Vert_{C^1_Z}\big)\le\frac{C\omega(y)}{C_{\ast}K^{98}}.
\]
Write $\Delta F=F-F_c$, $\Delta U^z=U^z-U_c^z$, and $\Delta M^j=M^j-M_c^j$. Subtracting \eqref{pr:moments}, with zero differences at $R_{\mathrm{in}}$, gives
\begin{equation}\label{vfour:3.73}
\begin{gathered}
\Delta M^{\theta}=2\int^R_{R_{\mathrm{in}}}\,\rho\Delta F\,\mathrm{d}\rho,\qquad\Delta M^z=\int^R_{R_{\mathrm{in}}}\,\Delta U^z\,\mathrm{d}\rho, \\
\Delta M^{\theta z}=2\int^R_{R_{\mathrm{in}}}\,\rho(U^z\Delta F+F_c\Delta U^z)\,\mathrm{d}\rho,\qquad\Delta M^p=\int^R_{R_{\mathrm{in}}}(F+F_c)\Delta F\,\mathrm{d}\rho, \\
\Delta M^{z\theta}=\int^R_{R_{\mathrm{in}}}[(U^z+U^z_c)\Delta U^z-\rho(F+F_c)\Delta F]\,\mathrm{d}\rho.
\end{gathered}
\end{equation}
Since $R\le R_{ac}<1$, the $C^1_Z$ product rule and the common $CK$ velocity bound give
\begin{equation}\label{vfour:3.74}
\sum_j \Vert\Delta M^j\Vert_{C^1_Z}+\Vert\Delta P\Vert_{C^1_Z}\le CKX(y),\qquad\Delta P=\Delta M^p.
\end{equation}
In \eqref{pr:moment-inertia}, $R^{-1}\le K$, $L^{-1}_{\delta} \le2$, $F^{-1}+F_c^{-1}\le CK$, and $|F^{-1}-F_c^{-1}|\le CK^2X$. The numerators of
the moment fractions are $O(K^3)$ and their differences are $O(K^2X)$ by \eqref{vfour:3.74}. For the remaining
angular term, taking differences after division by $F$ gives $|(1-\delta)Z\Delta M^z+L\partial_Z\Delta M^z|/L_{\delta}\le CKX$.
Hence
\[
|e|\le CK^6X(y)\le\frac{C\omega(y)}{C_{\ast}K^{84}}.
\]
By \eqref{vfour:3.68}, for sufficiently large $C_{\ast}$,
\begin{equation}\label{vfour:3.75}
|e|\le\min\bigg\{\frac{q^{\theta}}{16(1+|q|)},\frac{\omega|q|}{10\sqrt{1+\kappa_c}}\bigg\}.
\end{equation}
Hence
\[
\mathcal T/F=\omega q+e,\qquad\kappa=\chi_b\kappa_c,\qquad|\mathcal T|/F\ge\tfrac{9}{10}\omega|q|>0.
\]
For $R_{\rm in}<R\le R_{\rm ac}$ we have by \eqref{vfour:3.70}
\[
 \omega\kappa_c\le\sigma_{\rm step}(t_{ac})K^{10}\le1/16,
 \qquad \kappa=\kappa_c-\omega\kappa_c\ge35/16 .
\]
Since $\mathcal S=-\chi_bFq$, only $e$ contributes to
$\mathcal T\cdot\mathcal S^\perp$. Also $\omega|q|>|e|$.
Hence $-\mathcal T\cdot\mathcal S>0$ and by \eqref{vfour:3.75},
\begin{equation}\label{vfour:3.76}
\frac{|\mathcal T\cdot\mathcal S^{\perp}|}{-\mathcal T\cdot\mathcal S}\le\frac{|e|}{\omega|q|-|e|}\le\frac{1}{9\sqrt{1+\kappa_c}}<\sqrt{\frac{2}{\kappa-2}}.
\end{equation}
This proves strict admissibility. On $0<y\le y_0<\min\{1/2,t_{ac}\}/(C_{\ast}K^{100})$, $F|q|$ is bounded above and
below by positive constants, so uniformly for $|Z|\le1$,
\begin{equation}\label{vfour:3.77}
c\omega(y)\le|\mathcal T(R_{\mathrm{in}}e^y,Z)|\le C\omega(y),\qquad c,C>0.
\end{equation}

We now estimate the differences from the core profiles near $R_{\rm in}$. By \eqref{vfour:3.72} and the analyticity
of the core, $F,U^z$ are jointly $\mathcal G^2$ in $(R,Z)$ on the closed collar. Put
\[
 y_i=\log(R/R_{\rm in}),\qquad c_{\rm in}=(C_*^2K^{200})^{-1},
 \qquad W_i=e^{-c_{\rm in}/y_i^2}.
\]
By \eqref{vfour:3.69}, $\omega/W_i$ is positive and $\mathcal G^2$ up to $y_i=0$.
Integrating $\partial_y\ell=\omega q^\theta/2$ from zero and using
\eqref{fin:gaussian-smooth-quotient} gives $\ell/(W_i y_i^3)\in \mathcal G^2$.
Since $e^\ell-1=\ell\int_0^1e^{s\ell}\,ds$, the equation for $\Delta U^z$
and then \eqref{vfour:3.73} give
\[
 \frac{(\Delta F,\Delta U^z)}{W_i y_i^3}\in \mathcal G^2,\qquad
 \frac{\Delta M^j}{W_i y_i^6}\in \mathcal G^2,\qquad
 \frac{U^r-U_c^r}{W_i y_i^3}\in \mathcal G^2.
\]
The last assertion follows from \eqref{pr:radial} applied to the collar and the
continued core. Thus $e/(W_i y_i^3)\in \mathcal G^2$ by \eqref{pr:moment-inertia}.
Dividing $\mathcal T=F(\omega q+e)$
by $W_i$, we see that the quotient is $\mathcal G^2$ and its length
is bounded below near $y_i=0$ by \eqref{vfour:3.77}.
All jets at $R_{\rm in}$ agree with the core and, for each $i,k\ge0$,
\begin{equation}\label{vfour:3.78}
|\partial^i_y\partial^k_Ze|\le C_{ik}e^{-1/(C^2_{\ast}K^{200}y^2)}y^{-m_{ik}} \bigg(0<y<\frac{\min\{1/2,t_{ac}\}}{C_{\ast}K^{100}}\bigg).
\end{equation}
Here $m_{ik},C_{ik}$ may depend on the fixed profile.

\subsubsection{Velocity, pressure and five moments at \texorpdfstring{$R_{\mathrm{ac}}$}{Rac}}
We estimate the velocity, pressure and five moments of the leading profile at $R_{\mathrm{ac}}$. These exit data
depend smoothly on $\delta$ up to $\delta=0$. We insert the exact core in Section~\ref{assembly:section}.

\begin{lemma}[Bounds at the actual admissible exit]\label{result:3.10}
Fix $P_{\ast}\ge1$, an integer $m\ge2$, and a positive
tolerance for the axial errors. For $P_0$ as in \eqref{ap:datum}, choose $j_0>0$ sufficiently small, then $\Lambda$ and $C_{\ast}$
sufficiently large, in that order. For $0\le\delta\le1/200$, we have the following uniform bounds. In particular,
both axial errors in \eqref{vfour:3.79} are smaller than the prescribed tolerance.
\begin{equation}\label{vfour:3.79}
\sup_{0\le R\le R_{ac}}\Vert U^z(R)-4Z\Vert_{C^m_Z}<2j_0,\qquad\bigg\Vert\frac{M^z(R_{ac})}{R_{ac}}-4Z\bigg\Vert_{C^m_Z}<2j_0.
\end{equation}
On the same interval,
\begin{equation}\label{vfour:3.80}
\sup_{0\le R\le R_{ac}}\big(C_{\ast}\Vert F(R)\Vert_{C^m_Z}+C^{-1}_{\ast} \Vert F(R)^{-1}\Vert_{C^m_Z}+\Vert U^z(R)\Vert_{C^m_Z}\big)\le B_{m,\Lambda},
\end{equation}
and the five moments satisfy
\begin{equation}\label{vfour:3.81}
\begin{gathered}
\sup_{0\le R\le R_{ac}}\big(C_{\ast}\Vert M^{\theta}(R)\Vert_{C^m_Z}+C_{\ast}\Vert M^{\theta z}(R)\Vert_{C^m_Z}+\Vert M^z(R)\Vert_{C^m_Z} \\
+\Vert M^{z\theta}(R)\Vert_{C^m_Z}+C^2_{\ast}\Vert M^p(R)\Vert_{C^m_Z}\big)\le B_{m,\Lambda}.
\end{gathered}
\end{equation}
Here $P=P_0+M^p$ and $\Vert L_{\delta}\sqrt{2/R_{\mathrm{ac}}}\mathcal I^z(R_{\mathrm{ac}})\Vert_{C^m_Z}\le B_{m,\Lambda}$. Once $\Lambda$ is fixed, the scaled bounds \eqref{vfour:3.80}–
\eqref{vfour:3.81} and this axial bound hold at every fixed derivative order, with order-dependent constants. At
$R_{\mathrm{ac}}$ we also have
\begin{equation}\label{vfour:3.82}
\begin{gathered}
\Vert U^z(R_{ac})-(4Z+j_0)\Vert_{C^m_Z}+\Vert M^z(R_{ac})/R_{ac}-(4Z+j_0)\Vert_{C^m_Z}\le B_m/\Lambda, \\
\Vert M^z(R_{ac})-R_{ac}U^z(R_{ac})\Vert_{C^m_Z}\le B_m/\Lambda^2,
\end{gathered}
\end{equation}
and
\begin{equation}\label{vfour:3.83}
H(R_{ac},Z)\partial_Z\log F(R_{ac},Z)\le-\frac{3}{4}\Lambda L_{\delta}\chi_c(Z)+\frac{B}{\Lambda}.
\end{equation}
With $g[\cdot]$ as in \eqref{vfour:3.63}, we obtain
\begin{equation}\label{vfour:3.84}
\begin{gathered}
\frac{\mathcal I^{\theta}(R_{ac},Z)}{F(R_{ac},Z)}
\begin{cases}
>9/4, & \chi_c(Z)\geq 99/100,\\[2mm]
\geq R_{ac}/256, & \text{for all }Z\in[-1,1].
\end{cases}\\[2mm]
L_{\delta}\sqrt{2/R_{ac}}\mathcal I^z(R_{ac},Z)\ge j_0/5,\qquad g[U^z(R_{ac},Z)]\ge2j_0/5 (\chi_c\le99/100).
\end{gathered}
\end{equation}
The constants $B_m,B$ may depend on $P_{\ast},j_0,m$, and $B_{m,\Lambda}$ also on $\Lambda$. All are independent of $\delta$ and of
subsequent increases in $C_{\ast}$. For fixed $P_{\ast},j_0,\Lambda,C_{\ast}$, the radius $R_{ac}$ is
independent of $\delta$. On $0\le R\le R_{ac}$ the pair $(F,U^z)$
and the five moments are smooth in $(R,Z,\delta)$ down to $\delta=0$.
\end{lemma}

\begin{proof}
Let $0<j_0\le1/20$ be at most one eighth of the prescribed tolerance.
We first estimate $U^z-(4Z+j_0)$. Since
$U^{z,m}=4Z+j_0-gR/(2L_\delta)$ and $R\le4.1/\Lambda$,
by \eqref{ic:detail-analytic-18} one has in the continued core
\[
 \|U_c^z-(4Z+j_0)\|_{C_Z^m}\le B_m/\Lambda,\qquad
 \|\partial_R U_c^z\|_{C_Z^m}\le B_m .
\]
By \eqref{ic:core-norms} and Lemma~\ref{result:3.9}, the $C^m_Z$ norms of $C_{\ast}F_c$, $(C_{\ast}F_c)^{-1}$, $U^z_c$, $q^{\theta}$ and $q^z/C_{\ast}$ are bounded
independently of $C_{\ast}$. Since $\chi_b$ is independent of $Z$ and $0\le y\le1/(C_{\ast}K^{100})$, integrating
$\partial_y\ell=\omega q^{\theta}/2$ gives $\Vert\ell\Vert_{C^m_Z}\le B_{m,\Lambda}/(C_{\ast}K^{100})$. On the collar, substituting $F=F_ce^{\ell}$ in \eqref{vfour:3.72} gives
\[
C_{\ast}\Vert F-F_c\Vert_{C^m_Z}+\Vert U^z-U^z_c\Vert_{C^m_Z}\le\frac{B_{m,\Lambda}}{C_{\ast}K^{100}}.
\]
This proves \eqref{vfour:3.80} at any fixed order.

For the given $m$ we first take $\Lambda$ large. Then we take $C_*$
so large that \eqref{ic:complex-smallness} and \eqref{vfour:3.75}
hold and the last bound is at most $1/\Lambda$. Thus
$\|U^z-(4Z+j_0)\|_{C_Z^m}\le B_m/\Lambda$ on $[0,R_{ac}]$.
Taking the average in $R$, we have the same estimate for $M^z/R$
in place of $U^z$. This proves the first line of \eqref{vfour:3.82}
and also \eqref{vfour:3.79} if $B_m/\Lambda<j_0$.

For the second line we use $\partial_RU^z=\chi_be^\ell\partial_RU_c^z$
on the collar.
Here we have $\Vert e^{\ell}-1\Vert_{C^m_Z}\le B_{m,\Lambda}(C_{\ast}K^{100})^{-1}$.
The second line of \eqref{vfour:3.82} follows by integration by parts:
\[
M^z(R_{ac})-R_{ac}U^z(R_{ac})=-\int^{R_{ac}}_0 R\partial_RU^z(R)\,dR,\qquad R_{ac}<4.1/\Lambda.
\]

Integrating the five densities in \eqref{pr:moments} in $C^m_Z$ gives \eqref{vfour:3.81} at that order, with $P-P_0=M^p=
O_{m,\Lambda}(C^{-2}_{\ast} )$. The expression for $\mathcal I^z$ in \eqref{pr:moment-inertia} contains at most one axial derivative. Since $R_{\mathrm{ac}}\ge4/\Lambda$,
the moment bounds at order $m+1$ give the stated bound for $L_{\delta}\sqrt{2/R_{\mathrm{ac}}}\mathcal I^z(R_{\mathrm{ac}})$.

We use \eqref{ic:exit-z} and the core derivative bounds at $R_{\rm in}$ and integrate across the collar. At $R_{\mathrm{ac}}$, we obtain
\[
H(R_{ac},Z)=H_0+O(\Lambda^{-1}),\qquad\partial_Z\log F(R_{ac},Z)=-\Lambda\partial_ZG+O(\sqrt{\chi_c}+\Lambda^{-1}).
\]
Since $H_0\partial_ZG=L_{\delta}\chi_c$ and $|H_0|+|\partial_ZG|\le C\sqrt{\chi_c}$, multiplication gives
\[
H(R_{ac})\partial_Z\log F(R_{ac})\le-\Lambda L_{\delta}\chi_c+C(\chi_c+\sqrt{\chi_c}+\Lambda^{-1}).
\]
For $\Lambda$ large we can absorb $C\chi_c$ and $C\sqrt{\chi_c}$
in $\Lambda L_\delta\chi_c/4+B/\Lambda$ by Young's inequality.
This proves \eqref{vfour:3.83}.

To prove \eqref{vfour:3.84}, recall that
$\mathcal I^\theta/F=q^\theta+e^\theta$. By \eqref{vfour:3.67}
and \eqref{vfour:3.75}, one has
\[
 \mathcal I^\theta/F\ge15q^\theta/16>R_{ac}/256
 \quad\hbox{for all }Z,\qquad
 \mathcal I^\theta/F\ge19/8-1/16>9/4
 \quad\hbox{if }\chi_c\ge99/100 .
\]
Let now $\chi_c\le99/100$. Since $F/F_c=e^\ell\ge1$,
$q^z\ge9/8$ and $|e^z|\le1/16$, one has
\[
L_{\delta}\sqrt{2/R_{ac}}\mathcal I^z(R_{ac})=\frac{F}{F_c}(-2L_{\delta}\partial_RU^z_c)\bigg(1+\frac{e^z}{q^z}\bigg)\bigg|_{R=R_{ac}}\ge\frac{17}{18}\frac{4j_0}{15}>j_0/5.
\]
By \eqref{ic:weak-sector}, $g[4Z+j_0]\ge3j_0/5$.
Replacing $4Z+j_0$ by $U^z(R_{ac})$ changes this quantity by at most
$j_0/5$ for $\Lambda$ sufficiently large by \eqref{vfour:3.82}.

Finally, the normalized core is holomorphic in $\delta$ by
Theorem~\ref{ex:local}. We use the same constants in \eqref{vfour:3.64},
the same cutoff and the same $R_{ac}$ for all $\delta$. Hence in
\eqref{vfour:3.72} and \eqref{pr:moments} we can differentiate under
the integral sign in $\delta$ up to $\delta=0$.
\end{proof}

\begin{theorem}[Inner profile and its actual admissible exit]\label{result:3.11}
Let $P_0$ be as in \eqref{ap:datum}. Given the tolerance and $m$ in
\eqref{vfour:3.79}, we first choose $j_0>0$ small, then $\Lambda$
large and finally $C_*$ large. With $R_{\rm in}=4/\Lambda$ and
$R_{ac}$ as in \eqref{vfour:3.70}, there is a leading pair
$(F,U^z)\in\mathcal G^2([0,R_{ac}]\times[-1,1])$ which extends
analytically across $\{R_{ac}\}\times[-1,1]$.

For $0\le R\le R_{\rm in}$ it is the leading term of the exact core
in Theorem~\ref{ex:local} with the data \eqref{ic:axis-data} and $P_0$. Its stress vanishes in the core, is flat at $R_{\mathrm{in}}$, and is nonzero and strictly admissible
on $R_{\mathrm{in}}<R\le R_{ac}$, with $\kappa\ge35/16$. The axis pressure is $P_0$, and all five moments continue from
their core values at $R_{\mathrm{in}}$.

At $R_{\mathrm{ac}}$, we have the estimates of Lemma~\ref{result:3.10}. With $R_{\rm in}$ and $R_{\mathrm{ac}}$ fixed, the exit data depend smoothly on $\delta$ up to $\delta=0$.
\end{theorem}

\begin{proof}
Since $0<t_{ac}<1$, $\chi_b$ is analytic near the exit. The integrals in
\eqref{vfour:3.72} up to $R_{ac}$ are analytic in $Z$ by the core bounds.
Continuing the same formulas past $R_{ac}$ gives the joint analytic extension.
At $R_{\rm in}$ the jets agree, so the $\mathcal G^2$ bounds on the core and collar
hold across the interface. The remaining assertions follow from Theorem~\ref{ex:local},
Proposition~\ref{ic:core-exit}, \eqref{vfour:3.72}, \eqref{vfour:3.75}--\eqref{vfour:3.78}
and Lemma~\ref{result:3.10}.
\end{proof}

\section{The intermediate connection}
\label{sec:intermediate}
\begin{figure}[H]
\centering
\begin{tikzpicture}[x=.9988\linewidth,y=1bp,inner sep=0pt]
  \draw[line width=.5bp] (0,0) -- (1,0);
  \foreach \pos/\marktext in
    {.03419/R_{\mathrm{ac}},.26709/5,.5/R_{\mathrm{en}},
     .73291/R_\theta,.96581/R_{\mathrm{ex}}}
    {
      \draw[line width=.5bp] (\pos,-4) -- (\pos,4);
      \node at (\pos,-14) {\(\marktext\)};
    }
  \node at (.15064,16) {Entrance shear};
  \node at (.38355,16) {Pressure};
  \node at (.61645,18) {Energy};
  \node at (.84936,16) {Exterior Moments};
  \node at (.26709,-36) {logarithmic length};
  \node at (.61645,-38) {\(\mu^{-1}\)};
  \node at (.84936,-38) {\(\mu^{-1/2}\)};
\end{tikzpicture}
\caption{The intermediate connection, with \(R_{\mathrm{en}}\asymp C_*^{10}\).}
\label{fig:intermediate-connection}
\end{figure}
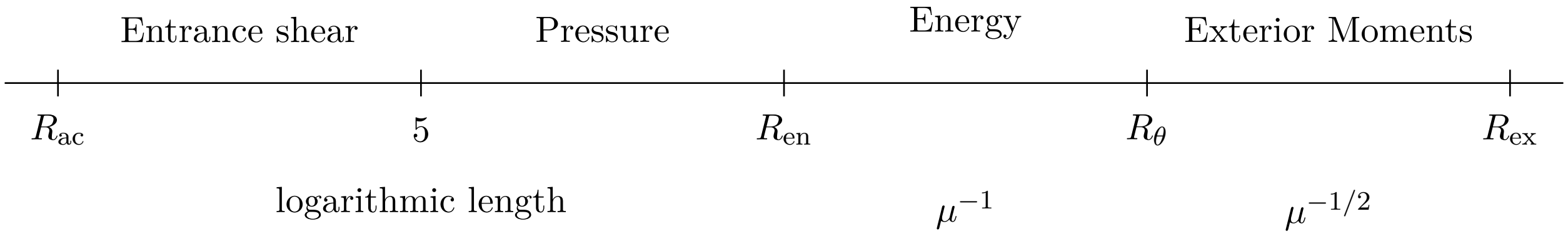

We join the inner exit at \(R_{\rm ac}\) to the exact mixed exterior at \(R_{\rm ex}\), matching all five moments and
all velocity derivatives there. Figure~\ref{fig:intermediate-connection} shows the construction.

\subsection{Construction of the three middle profiles}\label{middle:construction}
We integrate the moments from the axis up to \(R_\theta\) and from \(R_{\rm ex}\) back to \(R_\theta\).

Here the subscript \(5\) denotes evaluation at \(R=5\). For \(\delta>0\), the pressure and energy moments
must satisfy
\[
M^p_5+\frac{1}{2}\int_5^\infty (U^\theta)^2\frac{dR}{R}=-P_0,\qquad M^{z\theta}_5+\int_5^\infty [(U^z)^2-\tfrac12(U^\theta)^2]\,dR=0.
\]
With \(\epsilon_{\rm em}=\delta\widehat\epsilon_{\rm em}\), the exterior contribution to the second integral tends to
\(\widehat\epsilon_{\rm em}h_\infty^2/2\) as \(\delta\downarrow0\), by Lemma~\ref{ue:regularized-tail}.
We use this value at \(\delta=0\). We make the remaining three normalized moment defects small
and remove them by a single finite correction in Subsection~\ref{middle:analytic-connection}.

\subsubsection{Shear preparation at the inner exit}\label{middle:shear-preparation}
We choose the profile on \([R_{\rm ac},5]\) such that \(\mathcal I^\theta/F>3\) at \(R=5\).
This leaves a margin for the next interval, where \(b=0\) and \(0<a<2\).

For comparison, we keep the inner profile of Theorem~\ref{result:3.11} on \([0,R_{\rm ac}]\) and set
\(F^0(R,Z)=F(R_{\rm ac},Z)\) and \(U^{z,0}(R,Z)=U^z(R_{\rm ac},Z)\) for \(R_{\rm ac}\le R\le5\).
We compute the five moments in \eqref{pr:moments} by integrating from the axis and denote the resulting inertia by \(\mathcal I^0\).

\begin{proposition}[Bounds for the comparison profile]\label{middle:frozen-inertia}
Choose the parameters as in Lemma~\ref{result:3.10}.
Then, for \(0\le\delta\le1/200\) and \(|Z|\le1\), the comparison profile satisfies
\begin{equation}\label{vfour:4.5}
 \frac{\mathcal I^{\theta,0}}{F^0}>0,\qquad
 \frac{|\mathcal I^0|^2}{F^0\mathcal I^{\theta,0}}>2
 \quad(R_{\rm ac}\le R\le5),\qquad
 \frac{\mathcal I^{\theta,0}}{F^0}>3\quad\text{near }R=5.
\end{equation}
\end{proposition}

\begin{proof}
On \([R_{\rm ac},5]\), \(F^0\) and \(U^{z,0}\) are independent of \(R\). Differentiating the angular
inertia identity in \eqref{pr:moment-inertia} with respect to \(R\), we obtain
\begin{equation}\label{vfour:4.9}
\begin{gathered}
\partial_R\bigg(\frac{R\mathcal I^{\theta,0}}{F^0}\bigg)=\frac{R}{L_{\delta}}\bigg[-1-\frac{\delta}{2}+ZU^z(R_{\mathrm{ac}})+L\partial_ZU^z(R_{\mathrm{ac}}) \\
-\bigg(\frac{1-\delta}{2}Z+LU^z(R_{\mathrm{ac}})\bigg)\partial_Z\log F(R_{\mathrm{ac}})\bigg] \\
+\frac{[(1-\delta)Z+L\partial_Z][M^z(R_{\mathrm{ac}})-R_{\mathrm{ac}}U^z(R_{\mathrm{ac}})]}{L_{\delta}}.
\end{gathered}
\end{equation}
For large $\Lambda$, \eqref{vfour:3.82}–\eqref{vfour:3.84} give
\begin{equation}\label{vfour:4.10}
\partial_R\bigg(\frac{R\mathcal I^{\theta,0}}{F^0}\bigg)\ge2R+\frac{3}{4}\Lambda\chi_c(Z)R,\qquad\frac{\mathcal I^{\theta,0}(R_{\mathrm{ac}})}{F^0}\ge\frac{R_{\mathrm{ac}}}{256}.
\end{equation}
Indeed, one has \(ZU^z+L\partial_ZU^z=4+j_0Z+O(\Lambda^{-1})\).
We use \eqref{vfour:3.83} to bound \(H\partial_Z\log F\) at \(R_{\rm ac}\).
By \eqref{vfour:3.82}, the last term in \eqref{vfour:4.9} is \(O(\Lambda^{-2})\).
Since \(R\ge R_{\rm ac}>4/\Lambda\), it is \(O(R/\Lambda)\).
Integrating \eqref{vfour:4.10} from \(R_{\rm ac}\) to \(R\), we obtain
\[
 \frac{\mathcal I^{\theta,0}(R,Z)}{F^0}\ge R-\frac{255}{256}\frac{R_{\rm ac}^2}{R}>0.
\]
At \(R=5\) the right-hand side exceeds \(3\) since \(R_{\rm ac}<1\). Thus the same strict bound holds near \(R=5\).

For \(\chi_c\ge99/100\), \eqref{vfour:3.84} gives \(\mathcal I^{\theta,0}/F^0>9/4\) at \(R=R_{\rm ac}\).
Since \(\Lambda R>4\), \eqref{vfour:4.10} gives
\[
 \partial_R\!\left[R\left(\frac{\mathcal I^{\theta,0}}{F^0}-\frac94\right)\right]
 \ge 2R+\frac34\Lambda\chi_c R-\frac94>0.
\]
Hence \(\mathcal I^{\theta,0}/F^0>9/4\) throughout \([R_{\rm ac},5]\) on this sector.
Since \(|\mathcal I^0|^2\ge(\mathcal I^{\theta,0})^2\), we obtain the second inequality in \eqref{vfour:4.5}.

On $\{\chi_c\le99/100\}$, \eqref{vfour:3.63} gives
\begin{equation}\label{vfour:4.11}
\begin{gathered}
\partial_R(L_{\delta}\sqrt{2R}\mathcal I^{z,0})=-\frac{1+\delta}{2}(1-2ZU^z(R_{\mathrm{ac}}))U^z(R_{\mathrm{ac}}) \\
-\bigg(\frac{1-\delta}{2}Z+LU^z(R_{\mathrm{ac}})\bigg)\partial_ZU^z(R_{\mathrm{ac}}) \\
+[2(1+\delta)Z-L\partial_Z][P_0+M^p(R_{\mathrm{ac}})-R_{\mathrm{ac}}F(R_{\mathrm{ac}})^2] \\
+2R[(2+\delta)ZF(R_{\mathrm{ac}})^2-LF(R_{\mathrm{ac}})\partial_ZF(R_{\mathrm{ac}})].
\end{gathered}
\end{equation}
In \eqref{vfour:4.11}, the first two terms together with the contribution of \(P_0\) give \(g[U^z(R_{\rm ac})]\ge2j_0/5\).
The remaining terms are \(O_\Lambda(C_*^{-2})\). Choose \(C_*\) sufficiently large. Then the right-hand side of
\eqref{vfour:4.11} is at least \(j_0/5\). Integrating from \(R_{\rm ac}\) and using the axial bound in \eqref{vfour:3.84},
we obtain \(L_\delta\sqrt{2R}\mathcal I^{z,0}\ge Rj_0/5\).
Since \(F^0=O_\Lambda(C_*^{-1})\), we obtain \(\mathcal I^{z,0}/F^0>9/8\) and hence
\(|\mathcal I^0|^2/(F^0\mathcal I^{\theta,0})\ge2|\mathcal I^{z,0}|/F^0>9/4\). This proves \eqref{vfour:4.5}.
\end{proof}

\smallskip\noindent\emph{Choice of the shear on $[R_{\rm ac},5]$.}
Let $t=-b/a$. Then $(a,b)=\kappa(1,-t)/(1+t^2)$.
For $\kappa>2$, the two conditions for admissibility read
\begin{equation}\label{vfour:4.6}
\mathcal I^{\theta}+t\mathcal I^z>\kappa F,\qquad(\kappa-2)(\mathcal I^z-t\mathcal I^{\theta})^2<2(\mathcal I^{\theta}+t\mathcal I^z-\kappa F)^2.
\end{equation}
For $0<\kappa\le2$, we need only require that
$\mathcal I^\theta+t\mathcal I^z>2F$.

Note that for the comparison profile the last inequality holds if we take
$t=\mathcal I^{z,0}/\mathcal I^{\theta,0}$, by \eqref{vfour:4.5}.
This is how we choose the direction of the shear away from the two ends.

Put $y=\log(R/R_{\rm ac})$ and $Y=\log(5/R_{\rm ac})$.
We take $h>0$ so small that $4h<Y$ and that we can continue the inner
profile by \eqref{vfour:3.72} to $0\le y\le2h$. Denote its shear by
$(a_{\rm in},b_{\rm in})$. Let
\begin{equation}\label{vfour:4.7}
 (a_\varepsilon,b_\varepsilon)
 =\frac{\varepsilon_1}{F^0}\bigl(\mathcal I^{\theta,0},-\mathcal I^{z,0}\bigr),
\end{equation}
where we take $\varepsilon_1>0$ sufficiently small so that
\[
 \kappa(a_\varepsilon,b_\varepsilon)
 =\varepsilon_1\frac{|\mathcal I^0|^2}{F^0\mathcal I^{\theta,0}}<1
 \qquad(R_{\rm ac}\le R\le5).
\]
With $\sigma_{\rm step}$ as in \eqref{pr:cutoffs}, put
\[
 \chi_{\rm L}(y)=\sigma_{\rm step}\bigl((y-h)/h\bigr),\qquad
 \chi_{\rm R}(y)=\sigma_{\rm step}\bigl((y-Y+2h)/h\bigr).
\]
Then we take
\[
 (a,b)=
 \begin{cases}
 (1-\chi_{\rm L})(a_{\rm in},b_{\rm in})+\chi_{\rm L}(a_\varepsilon,b_\varepsilon),
     &0\le y\le 2h,\\
 (a_\varepsilon,b_\varepsilon), &2h<y<Y-2h,\\
 (1-\chi_{\rm R})(a_\varepsilon,b_\varepsilon)+\chi_{\rm R}(4/5,0),
     &Y-2h\le y\le Y.
 \end{cases}
\]
Thus we keep the inner shear up to $y=h$ and take $(a,b)=(4/5,0)$
for $Y-h\le y\le Y$. Integrating from $R_{\rm ac}$, one has
\begin{equation}\label{vfour:4.8}
\begin{gathered}
F(R,Z)=F(R_{\mathrm{ac}},Z)\exp\bigg[-\frac{1}{2}\int^R_{R_{\mathrm{ac}}}\,a(\rho,Z)\frac{d\rho}{\rho}\bigg], \\
U^z(R,Z)=U^z(R_{\mathrm{ac}},Z)+\frac{1}{2}\int^R_{R_{\mathrm{ac}}}\,b(\rho,Z)\sqrt{2\rho}F(\rho,Z)\frac{d\rho}{\rho}.
\end{gathered}
\end{equation}
\begin{proposition}[Relaxed admissibility on the entrance interval]\label{middle:entrance-cone}
For $h,\varepsilon_1>0$ sufficiently small, the pair in \eqref{vfour:4.8}
satisfies \eqref{pr:relaxed} for $R_{\rm ac}\le R\le5$, $|Z|\le1$.
We can take the same $h,\varepsilon_1$ on each compact set of the
remaining parameters.
\end{proposition}

\begin{proof}
Except on two intervals of total length $4h$ in $y$, both $a$ and $b$
are of order $\varepsilon_1$. The same is true after differentiation in $Z$.
Hence by \eqref{vfour:4.8}, as $h,\varepsilon_1\to0$, we have
\[
 F\longrightarrow F^0,\qquad U^z\longrightarrow U^{z,0}
 \quad\hbox{in } C^m_Z
\]
uniformly in $R$, for every fixed $m$. Integrating \eqref{pr:moments}
and estimating the moments in $C^{m+1}_Z$,
we obtain from \eqref{pr:moment-inertia} that
\[
 \sup_{R_{\rm ac}\le R\le5}
 \bigl\|\mathcal I(R,\cdot)-\mathcal I^0(R,\cdot)\bigr\|_{C^m_Z}
 \longrightarrow 0\qquad\text{as }h,\varepsilon_1\to0.
\]

We first consider the case $\kappa>2$. Since $a+b^2/a$ is convex for $a>0$,
this is possible only for $0\le y\le2h$. Moreover,
\[
 2<\kappa\le (1-\chi_{\rm L})\kappa(a_{\rm in},b_{\rm in})+\chi_{\rm L}.
\]
Thus $1-\chi_{\rm L}$ is bounded away from zero. Passing to a subsequence
as $h,\varepsilon_1\to0$, we have
\[
 R\to R_{\rm ac},\qquad 1-\chi_{\rm L}\to\alpha\in(0,1],\qquad
 (a,b)\to\alpha(a_{\rm in},b_{\rm in}).
\]
Hence $t\to t_{\rm in}=-b_{\rm in}/a_{\rm in}$ and $\kappa\to\alpha\kappa_{\rm in}\ge2$,
where $\kappa_{\rm in}=\kappa(a_{\rm in},b_{\rm in})$. Since the two profiles
agree at $R=R_{\rm ac}$, it suffices to prove that at this point
\[
 \begin{gathered}
 \mathcal I^\theta+t_{\rm in}\mathcal I^z>\alpha\kappa_{\rm in}F,\\
 (\alpha\kappa_{\rm in}-2)(\mathcal I^z-t_{\rm in}\mathcal I^\theta)^2
 <2(\mathcal I^\theta+t_{\rm in}\mathcal I^z-\alpha\kappa_{\rm in}F)^2.
 \end{gathered}
\]
By Theorem~\ref{result:3.11}, the inner profile satisfies \eqref{vfour:4.6},
which gives both inequalities for $\alpha=1$. As $\alpha$ decreases,
$\mathcal I^\theta+t_{\rm in}\mathcal I^z-\alpha\kappa_{\rm in}F$ increases
and $\alpha\kappa_{\rm in}-2$ decreases. This proves the assertion for
$\kappa>2$ by compactness.

Let now $\kappa\le2$. For the choice \eqref{vfour:4.7}, one has
\[
 \frac{\mathcal I^{\theta,0}+t\mathcal I^{z,0}}{F^0}
 =\frac{|\mathcal I^0|^2}{F^0\mathcal I^{\theta,0}}>2 .
\]
At $R_{\rm ac}$ the left hand side is also greater than $2$ for
$t=-b_{\rm in}/a_{\rm in}$, by \eqref{vfour:4.6}. At $R=5$ it is
greater than $3$ for $t=0$, by \eqref{vfour:4.5}.
Since $a>0$ for each of the shears being joined, $-b/a$ lies between
the two corresponding values of $t$. The expression on the left is
affine in $t$. Hence for small $h$ it is bounded below by $2+c$ on
the whole interval, with $c>0$ independent of $h,\varepsilon_1$.
Since $t$ is bounded, we can replace $F^0,\mathcal I^0$ by
$F,\mathcal I$ and still have the desired strict inequality.
All the choices can be made uniformly on compact sets of the parameters.
\end{proof}

We denote the odd and even parts in $Z$ by the superscripts $o$ and $e$, respectively.

\begin{proposition}[Entrance data at \(R=5\)]\label{middle:entrance-data}
Let $P_*,j_0$ be as in Lemma~\ref{result:3.10}. Fix an integer $m\ge4$
and $\epsilon_{\rm odd}>0$. We first take $\Lambda$ large. Then we take
$C_*$ large and finally $h,\varepsilon_1>0$ small.
For all sufficiently small $\delta\ge0$, the shear in
Proposition~\ref{middle:entrance-cone} is $(4/5,0)$ near $R=5$ and one has
\[
 \frac{\mathcal I_5^\theta}{F_5}>3,\qquad
 \Bigl[\frac Z2+(1-Z^2)U_5^z\Bigr]\partial_Z\log U_5^\theta\le\frac1{10}\qquad(|Z|\le1).
\]
For $V=U^z_5$ or $M^z_5/5$, one has
\[
 \|V^o-4Z\|_{C^4_Z}\le\epsilon_{\rm odd},\qquad \|V^e\|_{C^4_Z}\le2j_0 .
\]
The entrance data depend smoothly on \(\delta\) down to zero and satisfy
\[
 \bigl\|\bigl(C_\ast U_5^\theta,(C_\ast U_5^\theta)^{-1},U_5^z,
 C_\ast M_5^\theta,C_\ast M_5^{\theta z},M_5^z,M_5^{z\theta},C_\ast^2M_5^p\bigr)\bigr\|_{C_Z^m}
 \le B_{m,\Lambda}.
\]
\end{proposition}

\begin{proof}
The assertion about the shear follows from $\chi_{\rm R}=1$ near $R=5$.
By \eqref{vfour:4.5} and the convergence proved in
Proposition~\ref{middle:entrance-cone}, we have $\mathcal I_5^\theta>3F_5$.

Note that $U^{z,0}$ is independent of $R$ on $[R_{\rm ac},5]$. Thus
$U^{z,0}(5)=U^z(R_{\rm ac})$ and
\[
 \frac{M^{z,0}(5)}5=U^z(R_{\mathrm{ac}})+\frac{M^z(R_{\mathrm{ac}})-R_{\mathrm{ac}}U^z(R_{\mathrm{ac}})}5 .
\]
In either case, it follows from \eqref{vfour:3.82} that
\[
 \|V-(4Z+j_0)\|_{C^4_Z}\le C/\Lambda+o(1)\le\min\{\epsilon_{\mathrm{odd}},j_0\}.
\]
Here we first fix $\Lambda,C_*$ and let $h,\varepsilon_1$ tend to zero
in $o(1)$. Taking the odd part, we obtain the estimate of $V^o-4Z$.
Taking the even part, we have $\|V^e-j_0\|_{C^4_Z}\le j_0$.

For fixed $m$, we may assume by \eqref{vfour:4.8} that
\[
 \|\log(F/F^0)\|_{C^m_Z}+\|U^z-U^{z,0}\|_{C^m_Z}\le1 .
\]
Hence the bounds in \eqref{vfour:3.80} hold up to $R=5$.
Integrating \eqref{pr:moments} from $R_{\rm ac}$, we obtain
\eqref{vfour:3.81} at $R=5$ with a possibly larger $B_{m,\Lambda}$.
Recall that $U^\theta_5=\sqrt{10}F_5$. The smooth dependence on $\delta$
follows from Lemma~\ref{result:3.10} and the same integral formulas.

It remains to estimate
$T_5(\delta,Z)=[Z/2+(1-Z^2)U_5^z]\partial_Z\log U_5^\theta$.
We first take $\delta=0$. Then the bracket is $H(5,Z)$ and
$\partial_Z\log U^\theta_5=\partial_Z\log F_5$.
Since $F^0=F(R_{\rm ac},Z)$, by \eqref{vfour:4.8} and \eqref{vfour:3.83}
one has uniformly in $Z$
\[
 T_5(0,Z)=H(R_{\mathrm{ac}},Z)\partial_Z\log F(R_{\mathrm{ac}},Z)+o(1)
 \le -\tfrac34\Lambda\chi_c(Z)+B/\Lambda+o(1).
\]
We take $\Lambda$ so large that $B/\Lambda<1/40$ and then
$h,\varepsilon_1$ so small that $|o(1)|<1/40$.
Thus $T_5(0,Z)<1/20$ for all $|Z|\le1$. By continuity,
$T_5(\delta,Z)<1/10$ for all sufficiently small $\delta>0$.
\end{proof}

\subsubsection{Pressure, energy and the terminal connection}\label{middle:profiles}
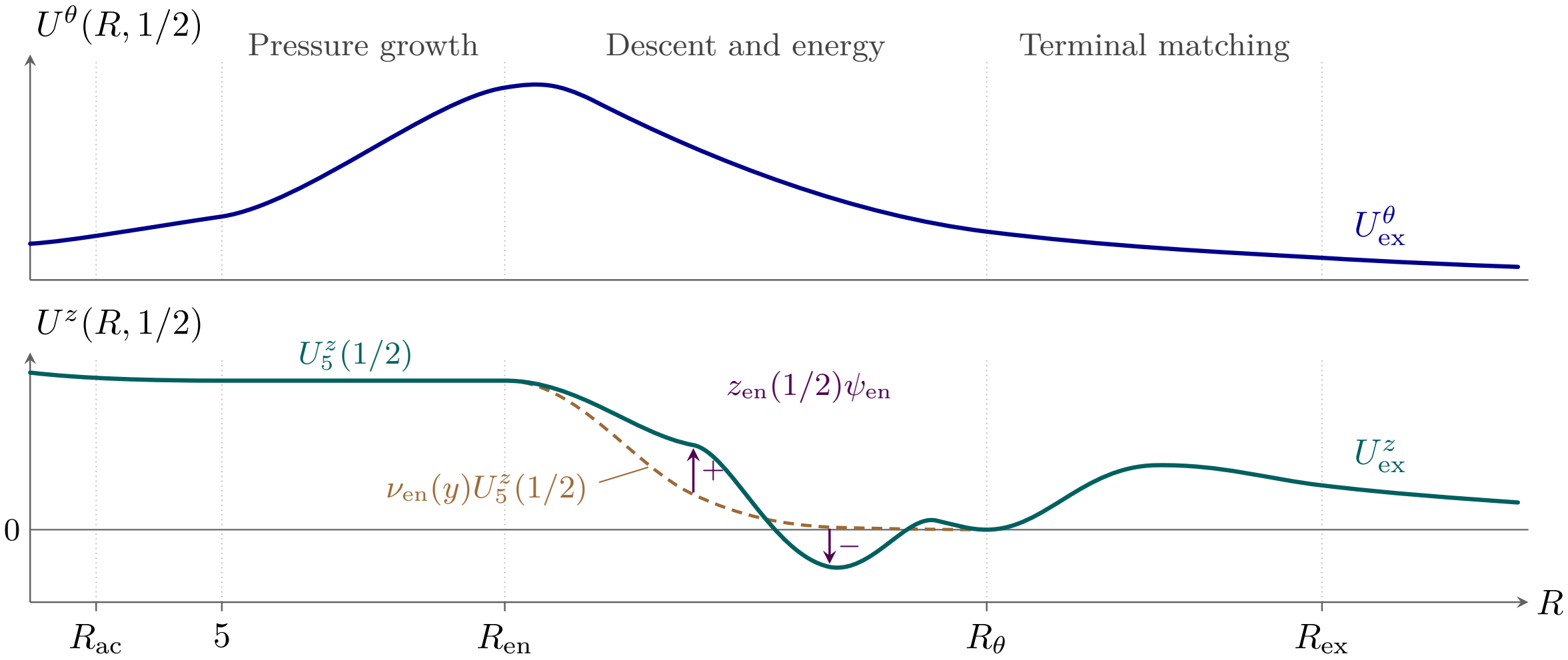
\begin{figure}[H]
\centering
\begin{tikzpicture}[x=1.04cm,y=1cm,>=stealth,
  every node/.style={font=\small,inner sep=2pt},
  swirl/.style={draw=blue!55!black,line width=1.2pt,line cap=round,line join=round},
  axial/.style={draw=teal!75!black,line width=1.2pt,line cap=round,line join=round},
  damping/.style={draw=brown!82!black,line width=.9pt,dash pattern=on 3pt off 2pt},
  difference/.style={draw=violet!63!black,->,line width=.65pt},
  guide/.style={draw=black!26,line width=.36pt,densely dotted},
  axis/.style={draw=black!62,line width=.46pt},
  zone/.style={font=\footnotesize,text=black!75}]
  \foreach \x in {.75,1.95,4.65,9.25,12.45}{
    \draw[guide] (\x,3.24) -- (\x,5.42);
    \draw[guide] (\x,.04) -- (\x,2.45);
    \draw[axis] (\x,.04) -- ++(0,-.09);
  }
  \draw[axis,->] (.12,3.24) -- (.12,5.48);
  \draw[axis] (.12,3.24) -- (14.42,3.24);
  \draw[axis,->] (.12,.04) -- (.12,2.52);
  \draw[axis,->] (.12,.04) -- (14.42,.04) node[right] {\(R\)};
  \draw[black!56,line width=.45pt] (.12,.76) -- (14.42,.76);
  \node[anchor=east,font=\footnotesize] at (.10,.76) {\(0\)};
  \node[anchor=south west] at (.10,5.50) {\(U^\theta(R,1/2)\)};
  \node[anchor=south west] at (.10,2.54) {\(U^z(R,1/2)\)};
  \node[zone] at (3.30,5.55) {Pressure growth};
  \node[zone] at (6.95,5.55) {Descent and energy};
  \node[zone] at (10.85,5.55) {Terminal matching};

  \draw[swirl] (.12,3.60)
    .. controls (.48,3.62) and (1.29,3.77) .. (1.95,3.87)
    .. controls (2.75,4.00) and (3.95,5.04) .. (4.65,5.15)
    .. controls (4.99,5.21) and (5.16,5.19) .. (5.48,5.03)
    .. controls (6.68,4.39) and (8.01,3.88) .. (9.25,3.72)
    .. controls (10.42,3.57) and (11.42,3.52) .. (12.45,3.46)
    .. controls (13.08,3.42) and (13.77,3.39) .. (14.32,3.37);
  \node[anchor=west,text=blue!55!black] at (12.68,3.78) {\(U^\theta_{\rm ex}\)};

  \draw[damping] (4.65,2.24)
    .. controls (5.35,2.24) and (5.87,1.39) .. (6.45,1.11)
    .. controls (6.90,.89) and (7.30,.81) .. (7.75,.785)
    .. controls (8.36,.765) and (8.94,.76) .. (9.25,.76);
  \draw[axial] (.12,2.32)
    .. controls (.61,2.26) and (1.28,2.24) .. (1.95,2.24)
    -- (4.65,2.24)
    .. controls (5.35,2.24) and (5.88,1.71) .. (6.45,1.60)
    .. controls (6.80,1.53) and (7.20,.51) .. (7.75,.39)
    .. controls (8.15,.31) and (8.48,.92) .. (8.77,.85)
    .. controls (8.98,.80) and (9.09,.76) .. (9.25,.76)
    .. controls (9.81,.76) and (10.16,1.39) .. (10.87,1.40)
    .. controls (11.49,1.41) and (11.94,1.26) .. (12.45,1.20)
    .. controls (13.08,1.12) and (13.77,1.07) .. (14.32,1.03);
  \node[anchor=west,text=teal!75!black] at (12.68,1.49) {\(U^z_{\rm ex}\)};
  \node[anchor=south,text=teal!75!black,font=\footnotesize] at (3.23,2.25)
    {\(U_5^z(1/2)\)};
  \node[anchor=east,text=brown!82!black,font=\footnotesize] at (5.52,1.16)
    {\(\nu_{\rm en}(y)U_5^z(1/2)\)};
  \draw[brown!82!black,thin] (5.55,1.23) -- (6.02,1.38);
  \node[text=violet!63!black,font=\footnotesize] at (7.56,2.18)
    {\(z_{\rm en}(1/2)\psi_{\rm en}\)};
  \draw[difference] (6.45,1.13) -- (6.45,1.57)
    node[midway,right,text=violet!63!black,font=\scriptsize] {\(+\)};
  \draw[difference] (7.75,.77) -- (7.75,.42)
    node[midway,right,text=violet!63!black,font=\scriptsize] {\(-\)};

  \foreach \x/\mark in {.75/R_{\rm ac},1.95/5,4.65/R_{\rm en},9.25/R_\theta,12.45/R_{\rm ex}}{
    \node[anchor=north] at (\x,-.10) {\(\mark\)};
  }
\end{tikzpicture}
\caption{Middle profiles at \(Z=1/2\). On \([R_{\rm en},R_\theta]\)
the arrows show the signed axial correction from the dashed damping profile
to the solid velocity. Both components join the exact exterior at \(R_{\rm ex}\).
Radial spacing and amplitudes are schematic.}
\label{fig:middle-profiles}
\end{figure}

Figure~\ref{fig:middle-profiles} shows \(U^\theta\) and \(U^z\) at \(Z=1/2\).

We take \(y_{\rm en}\) large and \(\epsilon_{\rm em}=\delta\widehat\epsilon_{\rm em}\) in the permitted small interval.
We give the profiles for fixed parameters. Section~\ref{middle:moments} determines these parameters from the moment equations for all
sufficiently small \(\delta\ge0\).

We use the entrance data of Proposition~\ref{middle:entrance-data} and the axis pressure \eqref{ap:datum}.

\paragraph{Part I. On $[5, R_{\rm en}]$: growth of $U^\theta$.} Set \(y=\log(R/5)\) and \(y_{\rm en}=\log(R_{\rm en}/5)\).
For \(0\le y\le y_{\rm en}\), set \(s=\sigma_{\rm step}(y/y_{\rm en})\) and take
\begin{equation}\label{growth:velocity-ansatz}
 U^\theta=U_5^\theta(Z)e^{y/10}\exp\bigg[s\log\frac{q(Z)U_5^\theta(1)}{U_5^\theta(Z)}\bigg],
 \qquad U^z=U_5^z(Z).
\end{equation}
Since \(q(1)=1\), the pole velocity grows according to
\(U^\theta(R,1)=U_5^\theta(1)(R/5)^{1/10}\), while \(U^z(R,Z)=U_5^z(Z)\) throughout the interval.
At \(R_{\rm en}\) the angular velocity is \(A_{\mathrm{en}}q(Z)\), where \(A_{\mathrm{en}}=U_5^\theta(1)e^{y_{\mathrm{en}}/10}\).
By \eqref{growth:velocity-ansatz}, $b=0$ and $a=1-2\partial_y\log U^\theta=4/5+O(y_{\mathrm{en}}^{-1})$, so $7/10<a<9/10$ for large $y_{\mathrm{en}}$.

We take $q$ smooth and positive on $[-1,1]$, with $q(1)=1$ and $q$ close to $2/(1+Z^2)$ in $C_Z^4$.

\paragraph{Part II. On $[R_{\rm en}, R_\theta]$: angular descent and axial energy correction.} Put $R_\theta=R_{\rm en}e^{1/\mu}$. On $R_{\mathrm{en}}\le R\le R_\theta$, write $y=\log(R/R_{\mathrm{en}})$. We take
\[
 U^\theta=A(y)q(Z),\qquad U^z=\nu_{\mathrm{en}}(y)U_5^z(Z)+z_{\mathrm{en}}(Z)\psi_{\mathrm{en}}(R).
\]
We choose the radial profile \(\psi_{\rm en}(R)\) so that
\begin{equation}\label{middle:energy-cancellations}
 \int_{R_{\rm en}}^{R_\theta}\psi_{\rm en}\,dR=0,\qquad
 \int_{R_{\rm en}}^{R_\theta}\sqrt{2R}\,A\psi_{\rm en}\,dR=0.
\end{equation}
By \eqref{middle:energy-cancellations}, we can vary \(z_{\rm en}(Z)\) to match \(M^{z\theta}\) without changing
\(M^z\) or \(M^{\theta z}\) at \(R_\theta\).

Choose \(\mu\) as in \eqref{vfour:4.20} and the entrance parameters
\(\Lambda,C_*,h,\varepsilon_1\) so that the normalized incoming and shape errors
are at most \(\mu^4\), as needed in Section~\ref{middle:moments}.
With these choices fixed, Proposition~\ref{middle:energy-matching} gives \(z_{\rm en}(Z)\asymp(\sqrt\mu+1-Z^2)^{1/2}\) uniformly for \(|Z|\le1\) and all sufficiently small \(\delta\ge0\).
On $0\le y\le\mu^{-1}$, we set
\[
\chi_{\mathrm{en}}(y)=1-\sigma_{\rm step}(\mu y),\qquad\nu_{\mathrm{en}}(y)=\chi_{\mathrm{en}}(y)\nu_{\infty}(y),
\]
where $\nu_\infty(y)$ is defined as follows. Fix $\eta>0$ sufficiently small for the later cone estimate \eqref{vfour:4.17}. Choose a smooth function $\nu_{\infty}$ on $[0,\infty)$ with $\nu_{\infty}(0)=1$,
$\nu_{\infty}-1$ flat at zero, $\nu'_{\infty}<0$ for $y>0$, Gaussian decay of every fixed derivative, and
\begin{equation}\label{vfour:4.12}
\sup_{y\ge0}(1+y)|\nu'_{\infty}(y)|\le\eta.
\end{equation}
For example, one can take
\[
 \nu_\infty(y)=(1+t(y))^{-\varepsilon}e^{-t(y)^2/T},\qquad
 t(y)=ye^{-1/y^2}\ (y>0),\quad t(0)=0,
\]
with $\varepsilon>0$ sufficiently small and then $T$ sufficiently large, since
$\sup_{y\ge0}(1+y)|\nu_\infty'(y)|\le C\varepsilon+CT^{-\varepsilon/2}$. We fix $\nu_\infty$ before taking $\mu$ sufficiently small.

We construct the other two profiles $A(y)$ and $\psi_{\rm en}(R)$ as follows.

\begin{proposition}[Descent amplitude and energy correction]\label{middle:descent-existence}
For sufficiently small $\mu>0$, define $A$ on $0\le y\le1/\mu$ by prescribing $\ell_A=-\partial_y\log(\sqrt R\,A)$ as follows.
\[
 A(0)=A_{\mathrm{en}},\qquad \frac{A'}{A}=-\frac12-\ell_A(y),\qquad
 \ell_A(y)=-\frac35+\Bigl(\frac35+\mu\Bigr)\sigma_{\rm step}\bigl(y\log(1/\mu)\bigr).
\]
Then $A$ is smooth and positive, and there exists a smooth $\psi_{\rm en}$ with the following properties.
\begin{enumerate}
\item We have $-3/5\le\ell_A\le\mu$, with $\ell_A=\mu$ for $y\ge1/\log(1/\mu)$. Uniformly on $0\le y\le1/\mu$,
\[
 A(y)=A_{\mathrm{en}}e^{-(1/2+\mu)y}\bigl(1+O(1/\log(1/\mu))\bigr).
\]
At $R_{\rm en}$ and $R_\theta$ it agrees to all orders with $A_{\mathrm{en}} e^{y/10}$ and $A_{\theta}(R/R_\theta)^{-(1/2+\mu)}$, respectively, where $A_{\theta}=A(1/\mu)$.
\item There exists a nonnegative $\varphi\in C^\infty([0,1])$, independent of $\mu$ and flat at both endpoints, such that
\[
 \varphi^2\le1,\qquad 4(\varphi^2)'-7\varphi^2\le1,\qquad \int_0^1 e^{-2s}\varphi(s)^2\,ds>\frac{1}{16}.
\]
With $\Phi(y)=\varphi(\mu y)$, take
\[
 \psi_{\mathrm{en}}(R)=\frac{A(y)}{\mu}(\partial_y+1/2-\ell_A)\big[\ell_A(\partial_y+1/2-2\ell_A)\Phi+2\ell_A'\Phi\big].
\]
Then \(\psi_{\rm en}\) is flat at \(R_{\rm en}\) and \(R_\theta\), satisfies \eqref{middle:energy-cancellations}, and obeys
\[
 \int_{R_{\rm en}}^{R_\theta}\psi_{\rm en}^2\,dR>\frac{R_\theta A_{\theta}^2}{64\mu}.
\]
\end{enumerate}
\end{proposition}

\paragraph{Part III. On $[R_\theta,R_{\mathrm{ex}}]$: connecting to the mixed exterior.}
Set \(R_{\rm ex}=R_\theta e^{1/\sqrt\mu}\), \(y=\log(R/R_\theta)\), \(s=\sqrt\mu\,y\) and
\(\beta=\sqrt{(1+\epsilon_{\rm em})/2}\).
The velocity must agree to all orders with
\[
 \begin{aligned}
 &(A_\theta q(Z)e^{-(1/2+\mu)y},\,0) &&\text{at } R=R_\theta,\\
 &U^\theta_{\rm ex}(R,Z)(1,\beta) &&\text{at } R=R_{\rm ex}.
 \end{aligned}
\]
Here \(A_\theta=U^\theta(R_\theta,1)\), and the incoming derivatives at \(R_\theta\) are independent of \(z_{\rm en}\).

For all sufficiently small \(\delta\ge0\), define
\begin{equation}\label{connection:eq56}
 \begin{aligned}
 (U^\theta,U^z)&=\left[\Phi_{\rm ex}^2 A+(1-\Phi_{\rm ex}^2)\frac{W_1}{W}U^\theta_{\rm ex}\right](\bar U^\theta,\beta\bar U_0^z),\\
 \bar U^\theta(y,Z)&=q(Z)^{\chi_\theta(s)}
 \bigl[1+\sqrt\mu\,(1+Q(s))\chi_\theta'(s)\log q(Z)\bigr].
 \end{aligned}
\end{equation}
The bracket interpolates between \(A(y)\) and \((W_1/W)U^\theta_{\rm ex}\).
At \(R_\theta\), we have \(\bar U^\theta=q(Z)\). At \(R_{\rm ex}\), we have \(\bar U^\theta=\bar U_0^z=1\).

\begin{figure}[H]
\centering
\begin{tikzpicture}[x=9.6cm,font=\small,>=stealth,
  axis/.style={black!75,thin,->}, tick/.style={black!65,thin},
  cutoff/.style={blue!65!black,dashed,line width=1pt},
  profile/.style={red!65!black,line width=1.15pt},
  blend/.style={teal!75!black,line width=1.05pt,
    dash pattern=on 4pt off 1.5pt on .8pt off 1.5pt}]
  \def\plotmu{0.05}
  \def\plotgamma{0.01}
  \newcommand{\figsixcutoff}[1]{\fpeval{round(
    exp(-1/(1-(#1))^2)/(exp(-1/(64*(#1)^2))+exp(-1/(1-(#1))^2)),8)}}
  \newcommand{\figsixprofile}[1]{\fpeval{round(
    (\plotmu/(1-\plotmu)+3*(1-\figsixcutoff{#1}))*
    exp(-\plotgamma*(1-\figsixcutoff{#1})/(1-(#1))^2),8)}}
  \newcommand{\figsixblend}[1]{\fpeval{round(
    exp(-(1+\plotgamma)/(1-(#1))^2)/
    (exp(-(1+\plotgamma)/(#1)^2)+exp(-(1+\plotgamma)/(1-(#1))^2)),8)}}

  \begin{scope}[yshift=3.18cm,y=.89cm]
  \foreach \level in {1,2,3}{
    \draw[black!15,very thin] (0,\level) -- (1,\level);
    \draw[tick] (0,\level) -- ++(-2pt,0) node[left=1pt] {\(\level\)};
  }
  \draw[tick] (0,0) -- (1.015,0);
  \draw[axis] (0,0) -- (0,3.27);
  \foreach \pos in {0,.25,.5,.75,1}{
    \draw[tick] (\pos,0) -- ++(0,-2pt);
  }
  \draw[cutoff] (0,1) -- plot[domain=.01:.99,samples=125]
    (\x,{\figsixcutoff{\x}}) -- (1,0);
  \draw[blend] (0,1) -- plot[domain=.01:.99,samples=125]
    (\x,{\figsixblend{\x}}) -- (1,0);
  \draw[profile] (0,{\fpeval{\plotmu/(1-\plotmu)}}) -- plot[domain=.01:.99,samples=125]
    (\x,{\figsixprofile{\x}}) -- (1,0);
  \node[red!65!black,above,inner sep=2pt] at (.52,2.89) {\(Q(s)\)};
  \node[blue!65!black,above right,inner sep=2pt] at (.23,.20) {\(\chi_\theta(s)\)};
  \node[teal!75!black,above,inner sep=2pt] at (.34,1.02) {\(\Phi_{\rm ex}(s)\)};
  \end{scope}

  \begin{scope}[y=.072cm]
  \foreach \level in {10,20,30}{
    \draw[black!15,very thin] (0,\level) -- (1,\level);
    \draw[tick] (0,\level) -- ++(-2pt,0) node[left=1pt] {\(\level\)};
  }
  \draw[axis] (0,0) -- (1.045,0) node[right] {\(s\)};
  \draw[axis] (0,0) -- (0,36.7);
  \foreach \pos/\ticklabel in {0/0,.25/{1/4},.5/{1/2},.75/{3/4},1/1}{
    \draw[tick] (\pos,0) -- ++(0,-2pt) node[below=1pt] {\(\ticklabel\)};
  }
  \foreach \j [remember=\fraction as \prevfraction (initially \plotmu),
               remember=\area as \prevarea (initially 0),
               remember=\heightvalue as \prevheight (initially 1)] in {1,...,200}{
    \edef\samplepos{\fpeval{\j/200}}
    \ifnum\j=200\relax
      \def\sampleQ{0}
    \else
      \edef\sampleQ{\figsixprofile{\samplepos}}
    \fi
    \edef\fraction{\fpeval{\sampleQ/(1+\sampleQ)}}
    \edef\area{\fpeval{\prevarea+(\prevfraction+\fraction)/400}}
    \edef\heightvalue{\fpeval{(1-\plotmu)*(1+\sampleQ)*exp(\area/sqrt(\plotmu))}}
    \draw[violet!72!black,line width=1.12pt,line cap=round]
       ({(\j-1)/200},\prevheight) -- (\samplepos,\heightvalue);
    \ifnum\j=200\relax
      \fill[violet!72!black] (1,\heightvalue) circle[radius=1.35pt]
        node[right=1pt] {\(W_1\)};
    \fi
  }
  \fill[violet!72!black] (0,1) circle[radius=1.35pt];
  \draw[violet!50!black,thin] (.10,6.2) -- (.014,1.3);
  \node[violet!72!black,above right,inner sep=1pt] at (.10,6.2)
    {\(W(0)=1\)};
  \node[violet!72!black,anchor=south east,inner sep=2pt] at (.70,26.5)
    {\(W(s/\sqrt\mu)\)};
  \end{scope}
\end{tikzpicture}
\caption{Terminal profiles for \(\mu=1/20\), \(\gamma=1/100\), and \(s=\sqrt\mu\,y\).
The upper panel shows \(Q,\chi_\theta,\Phi_{\rm ex}\) from \eqref{connection:eq21} and \eqref{connection:eq55}. Both cutoffs decrease from \(1\) to \(0\), with \(\chi_\theta(1/9)=\Phi_{\rm ex}(1/2)=1/2\), and \(Q(0)=\mu/(1-\mu)\), \(Q(1)=0\).
The lower panel shows \(W(y)\) from \eqref{connection:eq22}, with \(W_1\approx14.18\).}
\label{fig:terminal-cutoff-profiles}
\end{figure}
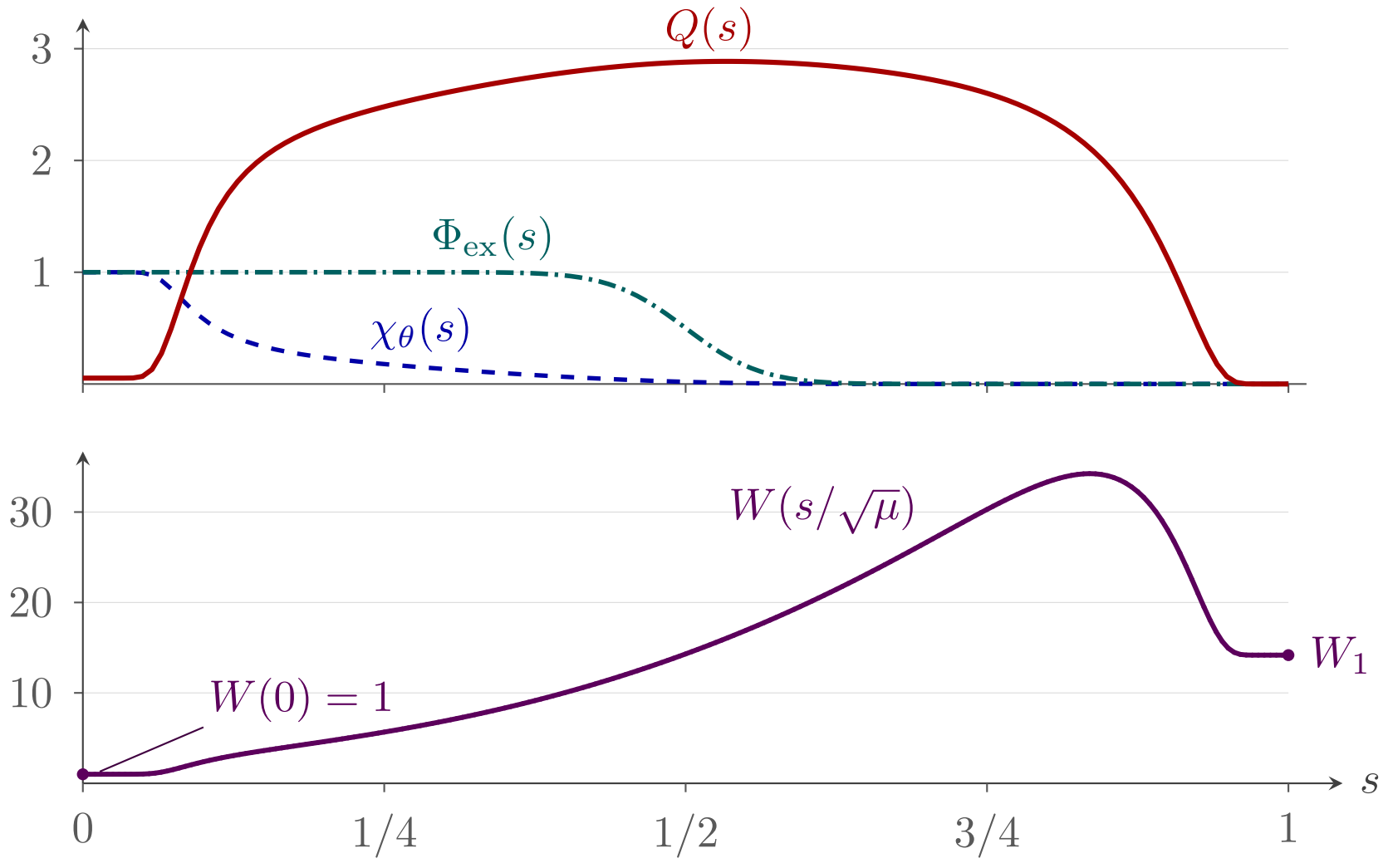

\smallskip\noindent\emph{The angular shape.} For \(0<s<1\), define
\begin{equation}\label{connection:eq21}
 \begin{gathered}
 \chi_\theta(s)=\frac{e^{-1/(1-s)^2}}{e^{-1/(64s^2)}+e^{-1/(1-s)^2}},
 \qquad Q(s)=\left(\frac{\mu}{1-\mu}+3(1-\chi_\theta(s))\right)e^{-\gamma(1-\chi_\theta(s))/(1-s)^2},\\
 \chi_\theta(0)=1,\quad\chi_\theta(1)=0,\qquad
 I=\int_0^1\frac{Q}{1+Q}\,ds>I_*>\frac12.
 \end{gathered}
\end{equation}
Fix \(\gamma\in(0,1/4)\) sufficiently small that \(I_*>1/2\) for all small \(\mu\).
The function \(Q\) increases and then decreases, as illustrated in Figure~\ref{fig:terminal-cutoff-profiles}.
Moreover, \(Q-\mu/(1-\mu)\) is flat at zero, and
\(e^{\gamma/(1-s)^2}Q\) extends smoothly and positively to one. We verify these properties in Appendix~\ref{app:terminal-control}.

Set
\begin{equation}\label{connection:eq22}
 \begin{gathered}
 W(y)=(1-\mu)\big(1+Q(\sqrt\mu\,y)\big)
 \exp\left(\int_0^y\frac{Q(\sqrt\mu\,t)}{1+Q(\sqrt\mu\,t)}\,dt\right),
 \qquad W_1=(1-\mu)e^{I/\sqrt\mu},\\
 \ell_A(y)=\frac{Q(s)+\sqrt\mu\,\partial_s Q(s)}{1+Q(s)},\qquad A(y)=A_\theta e^{-y/2}/W(y).
 \end{gathered}
\end{equation}
Thus \(W(0)=1\), \(W(\mu^{-1/2})=W_1\), and
\[
 W'=\ell_A W,\qquad \frac{A'}{A}=-\frac12-\ell_A,\qquad
 \frac{d}{dy}Q(\sqrt\mu\,y)=\ell_A(y)-(1-\ell_A(y))Q(\sqrt\mu\,y).
\]

\smallskip\noindent\emph{The normalized axial shape.} For \(0\le y\le\mu^{-1/2}\), set
\begin{equation}\label{connection:eq25}
 \bar U_0^z(y,Z)=-E(y,Z)-\frac{W(y)}2\int_0^y\frac{E(t,Z)}{W(t)}\,dt,
 \qquad E(y,Z)=\frac{Q(\sqrt\mu\,y)}{W_1}f(y,Z).
\end{equation}
Let \(M_0^z,M_0^{\theta z}\) be the increments in \eqref{pr:moments} from \(R_\theta\) to \(R\) for the reference velocity \(A(\bar U^\theta,\bar U_0^z)\).
For each \(Z\) we choose the minimum-norm control \(f(\cdot,Z)\) of Proposition~\ref{middle:terminal-control} subject to \eqref{connection:eq28}.
By that proposition, \(\bar U_0^z\) agrees to all orders with \(0\) at \(R_\theta\) and \(1\) at \(R_{\rm ex}\).

Choose \(h_\infty=A_\theta R_\theta^{(1+\delta)/2}/W_1\) in \eqref{ue:heat-factor}. For the interpolation in \eqref{connection:eq56}, take
\begin{equation}\label{connection:eq55}
 \Phi_{\rm ex}(s)=\frac{e^{-(1+\gamma)/(1-s)^2}}
 {e^{-(1+\gamma)/s^2}+e^{-(1+\gamma)/(1-s)^2}},
 \qquad \Phi_{\rm ex}(0)=1,\quad \Phi_{\rm ex}(1)=0.
\end{equation}

At \(s=0\), \(1-\Phi_{\rm ex}^2\), \(1-\chi_\theta\) and \(We^{-\mu y}-1\) are flat.
At \(s=1\), \(\Phi_{\rm ex}^2/Q\), \(\chi_\theta\) and \(W_1/W-1\) are flat.
Thus \eqref{connection:eq56} has the prescribed velocity derivatives at both ends.
Starting with \eqref{ue:right-moments}, we integrate backward to obtain \(M_{\leftarrow}^j\).

\begin{figure}[H]
\centering
\begin{tikzpicture}[x=11cm,y=1cm,font=\small,>=stealth,
  guide/.style={black!42,thin,densely dotted},
  axis/.style={black!66,thin,->},
  swirl/.style={blue!55!black,line width=1.15pt,line cap=round,line join=round},
  axial/.style={teal!75!black,line width=1.15pt,line cap=round,line join=round}]
  \foreach \x in {0,1}{\draw[guide] (\x,-.06) -- (\x,6.18);}
  \begin{scope}[yshift=1.20cm]
  \node[font=\footnotesize,anchor=south] at (1.095,4.96) {mixed exterior};
  \draw[axis] (-.12,2.68) -- (-.12,5.10);
  \node[anchor=south west,inner sep=1pt] at (-.12,5.12) {\(U^\theta(R,1)/A_\theta\)};
  \draw[black!22,thin] (-.12,4.75) -- (1.18,4.75);
  \node[left=2pt] at (-.12,4.75) {\(1\)};
  \begin{scope}[shift={(0,4.75)},y=.043cm]
    \draw[swirl] (-.12,2.60629) -- (0,0);
    \draw[swirl] plot coordinates {
    (0.00000,0.00000) (0.04000,-0.86902) (0.05000,-1.09592) (0.06000,-1.37647) (0.07000,-1.75283)
    (0.08000,-2.20490) (0.09000,-2.69301) (0.10000,-3.19517) (0.14000,-5.24281) (0.18000,-7.31851)
    (0.23000,-9.93962) (0.29000,-13.11397) (0.39000,-18.45521) (0.63000,-31.35880) (0.68000,-34.03029)
    (0.73000,-36.68368) (0.77000,-38.78445) (0.81000,-40.85030) (0.84000,-42.35848) (0.86000,-43.32974)
    (0.87000,-43.79978) (0.88000,-44.25560) (0.89000,-44.69309) (0.90000,-45.10672) (0.91000,-45.48920)
    (0.92000,-45.83164) (0.93000,-46.12551) (0.94000,-46.36923) (0.96000,-46.78590) (1.00000,-47.65264)
    };
    \draw[swirl] (1,-47.65264) -- (1.18,-51.56129);
  \end{scope}

  \end{scope}

  \draw[axis] (-.12,.04) -- (-.12,3.41);
  \node[anchor=south west,fill=white,inner sep=1pt] at (-.12,3.44)
    {\(U^z(R,1)/U^z(R_{\rm ex},1)\)};
  \draw[black!45,thin] (-.12,1.77) -- (1.18,1.77);
  \begin{scope}[shift={(0,1.77)},y=.061cm]
    \foreach \v/\mark in {-16.4343/{-10^{12}},-4.4343/{-1},0/{0},4.4343/{1},16.4343/{10^{12}}}{
      \draw[black!65,thin] (-.12,\v) -- ++(-2pt,0)
        node[left=1pt,font=\scriptsize,inner sep=.6pt] {\(\mark\)};
    }
    \draw[axial,densely dashed] (-.12,12) .. controls (-.077,11) and (-.038,0) .. (0,0);
    \draw[axial] plot coordinates {
    (0.00000000,0.00000) (0.00129397,-0.00062) (0.00134995,-0.07862) (0.00136897,-0.35624)
    (0.00143505,-2.42896) (0.00150342,-4.29912) (0.00155976,-5.65851) (0.00161897,-6.93652)
    (0.00168781,-8.25623) (0.00176058,-9.48565) (0.00183719,-10.62492) (0.00191897,-11.69302)
    (0.00200781,-12.70797) (0.00210158,-13.64187) (0.00230781,-15.30764) (0.00254219,-16.72699)
    (0.00280942,-17.92776) (0.00304219,-18.72292) (0.00330158,-19.41511) (0.00359103,-20.01355)
    (0.00391558,-20.52871) (0.00469024,-21.34010) (0.00568420,-21.91123) (0.00667050,-22.22244)
    (0.00790240,-22.43418) (0.01148420,-22.61362) (0.03295826,-22.11660) (0.03687739,-22.15822)
    (0.03912261,-22.45926) (0.04562492,-24.05046) (0.05045594,-24.90413) (0.05607670,-25.48059)
    (0.06186244,-25.67124) (0.06687739,-25.51286) (0.07095826,-25.07045) (0.07221072,-24.79688)
    (0.07304174,-24.49024) (0.07354406,-24.13831) (0.07370841,-23.92780) (0.07386244,-23.56464)
    (0.07392330,-23.25867) (0.07396354,-22.77803) (0.07397354,-22.47655) (0.07397854,-22.17530)
    (0.07398154,-21.77723) (0.07398254,-21.47615) (0.07398304,-21.17510) (0.07398334,-20.77715)
    (0.07398344,-20.47611) (0.07398349,-20.17508) (0.07398352,-19.77714) (0.07398353,-19.47611)
    (0.07398353,-19.17508) (0.07398354,-18.77714) (0.07398354,-18.47611) (0.07398354,-18.17508)
    (0.07398354,-17.77714) (0.07398354,-17.47611) (0.07398354,-17.17508) (0.07398354,-16.77714)
    (0.07398354,-16.47611) (0.07398354,-16.17508) (0.07398354,-15.77714) (0.07398354,-15.47611)
    (0.07398354,-15.17508) (0.07398354,-14.77714) (0.07398354,-14.47611) (0.07398354,-14.17508)
    (0.07398354,-13.77714) (0.07398354,-13.47611) (0.07398354,-13.17508) (0.07398354,-12.77714)
    (0.07398354,-12.47611) (0.07398354,-12.17508) (0.07398354,-11.77714) (0.07398354,-11.47611)
    (0.07398354,-11.17508) (0.07398354,-10.77714) (0.07398354,-10.47611) (0.07398354,-10.17508)
    (0.07398354,-9.77714) (0.07398354,-9.47611) (0.07398354,-9.17508) (0.07398354,-8.77714)
    (0.07398354,-8.47611) (0.07398354,-8.17508) (0.07398354,-7.77714) (0.07398354,-7.47611)
    (0.07398354,-7.17508) (0.07398354,-6.77714) (0.07398354,-6.47611) (0.07398354,-6.17508)
    (0.07398354,-5.77714) (0.07398354,-5.47611) (0.07398354,-5.17508) (0.07398354,-4.77714)
    (0.07398354,-4.47611) (0.07398354,-4.17508) (0.07398354,-3.77714) (0.07398354,-3.47611)
    (0.07398354,-3.17508) (0.07398354,-2.77714) (0.07398354,-2.47611) (0.07398354,-2.17508)
    (0.07398354,-1.77714) (0.07398354,-1.47611) (0.07398354,-1.17508) (0.07398354,-0.77714)
    (0.07398354,-0.47611) (0.07398354,-0.23909) (0.07398354,-0.09564) (0.07398354,-0.04782)
    (0.07398354,-0.02391) (0.07398354,-0.00956) (0.07398354,-0.00478) (0.07398354,-0.00239)
    (0.07398354,-0.00096) (0.07398354,-0.00048) (0.07398354,-0.00024) (0.07398354,-0.00010)
    (0.07398354,-0.00005) (0.07398354,-0.00002) (0.07398354,-0.00001) (0.07398354,-0.00000)
    (0.07398354,-0.00000) (0.07398354,-0.00000) (0.07398354,-0.00000) (0.07398354,-0.00000)
    (0.07398354,-0.00000) (0.07398354,-0.00000) (0.07398354,0.00000) (0.07398354,0.00000)
    (0.07398354,0.00000) (0.07398354,0.00000) (0.07398354,0.00000) (0.07398354,0.00000)
    (0.07398354,0.00000) (0.07398354,0.00000) (0.07398354,0.00001) (0.07398354,0.00002)
    (0.07398354,0.00005) (0.07398354,0.00010) (0.07398354,0.00024) (0.07398354,0.00048)
    (0.07398354,0.00096) (0.07398354,0.00239) (0.07398354,0.00478) (0.07398354,0.00956)
    (0.07398354,0.02391) (0.07398354,0.04782) (0.07398354,0.09564) (0.07398354,0.23909)
    (0.07398354,0.47611) (0.07398354,0.77714) (0.07398354,1.17508) (0.07398354,1.47611)
    (0.07398354,1.77714) (0.07398354,2.17508) (0.07398354,2.47611) (0.07398354,2.77714)
    (0.07398354,3.17508) (0.07398354,3.47611) (0.07398354,3.77714) (0.07398354,4.17508)
    (0.07398354,4.47611) (0.07398354,4.77714) (0.07398354,5.17508) (0.07398354,5.47611)
    (0.07398354,5.77714) (0.07398354,6.17508) (0.07398354,6.47611) (0.07398354,6.77714)
    (0.07398354,7.17508) (0.07398354,7.47611) (0.07398354,7.77714) (0.07398354,8.17508)
    (0.07398354,8.47611) (0.07398354,8.77714) (0.07398354,9.17508) (0.07398354,9.47611)
    (0.07398354,9.77714) (0.07398354,10.17508) (0.07398354,10.47611) (0.07398354,10.77714)
    (0.07398354,11.17508) (0.07398354,11.47611) (0.07398354,11.77714) (0.07398354,12.17508)
    (0.07398354,12.47611) (0.07398354,12.77714) (0.07398354,13.17508) (0.07398354,13.47611)
    (0.07398354,13.77714) (0.07398354,14.17508) (0.07398354,14.47611) (0.07398354,14.77714)
    (0.07398354,15.17508) (0.07398354,15.47611) (0.07398354,15.77714) (0.07398354,16.17508)
    (0.07398354,16.47611) (0.07398354,16.77714) (0.07398354,17.17508) (0.07398354,17.47611)
    (0.07398354,17.77714) (0.07398354,18.17508) (0.07398354,18.47611) (0.07398354,18.77714)
    (0.07398354,19.17508) (0.07398355,19.47611) (0.07398356,19.77714) (0.07398359,20.17507)
    (0.07398364,20.47610) (0.07398374,20.77713) (0.07398404,21.17505) (0.07398454,21.47606)
    (0.07398554,21.77705) (0.07398854,22.17485) (0.07399385,22.48907) (0.07400615,22.82933)
    (0.07403196,23.15897) (0.07407670,23.44114) (0.07413756,23.65673) (0.07429159,23.95071)
    (0.07458997,24.23090) (0.07504174,24.45083) (0.07652911,24.75429) (0.07898354,24.90210)
    (0.08532719,24.81329) (0.10578928,23.91553) (0.12392330,23.46013) (1.18000000,0.52564)
    };
  \end{scope}
  \draw[black!70,thin,->] (-.12,-.06) -- (1.20,-.06);
  \foreach \x/\ticktext in {0/{0},1/{\mu^{-1/2}}}{
    \draw[thin] (\x,-.06) -- ++(0,-2.5pt);
    \node[below=3pt] at (\x,-.06) {\(\ticktext\)};
  }
  \node[below=3pt] at (.53,-.06) {\(y=\log(R/R_\theta)\)};

  \begin{scope}[shift={(.22,.18)}]
    \filldraw[fill=white,draw=black!28,thin] (0,0) rectangle (.316,1.14);
    \node[font=\scriptsize,anchor=south,inner sep=1pt] at (.158,1.15) {Near \(R_\theta\)};
    \draw[black!40,thin] (.016,.57) -- (.301,.57);
    \node[left,inner sep=.7pt,font=\tiny] at (.016,.57) {\(0\)};
    \draw[axial,line width=.8pt] plot coordinates {
    (0.01800000,0.57000) (0.02051991,0.56852) (0.02055541,0.56330) (0.02067974,0.52404)
    (0.02080925,0.48844) (0.02102925,0.43812) (0.02129875,0.38971) (0.02160222,0.34771)
    (0.02195095,0.31094) (0.02234741,0.27947) (0.02279778,0.25282) (0.02331259,0.23036)
    (0.02428326,0.20223) (0.02550593,0.18143) (0.02706459,0.16650) (0.02908741,0.15622)
    (0.03328741,0.14763) (0.03999717,0.14483) (0.08605110,0.15388) (0.09116544,0.14749)
    (0.10734322,0.10956) (0.11950015,0.09344) (0.12736794,0.08850) (0.13537113,0.08751)
    (0.14314459,0.09056) (0.14965433,0.09736) (0.15265678,0.10344) (0.15463211,0.11116)
    (0.15558903,0.12016) (0.15587655,0.12698) (0.15600927,0.13427) (0.15606527,0.14177)
    (0.15608394,0.14744) (0.15609327,0.15310) (0.15609887,0.16059) (0.15610074,0.16625)
    (0.15610167,0.17191) (0.15610223,0.17939) (0.15610242,0.18505) (0.15610251,0.19071)
    (0.15610257,0.19819) (0.15610259,0.20385) (0.15610260,0.20951) (0.15610260,0.21699)
    (0.15610261,0.22265) (0.15610261,0.22831) (0.15610261,0.23579) (0.15610261,0.24145)
    (0.15610261,0.24711) (0.15610261,0.25459) (0.15610261,0.26025) (0.15610261,0.26591)
    (0.15610261,0.27339) (0.15610261,0.27905) (0.15610261,0.28471) (0.15610261,0.29219)
    (0.15610261,0.29785) (0.15610261,0.30351) (0.15610261,0.31099) (0.15610261,0.31665)
    (0.15610261,0.32231) (0.15610261,0.32979) (0.15610261,0.33545) (0.15610261,0.34111)
    (0.15610261,0.34859) (0.15610261,0.35991) (0.15610261,0.37305) (0.15610261,0.37871)
    (0.15610261,0.38619) (0.15610261,0.39185) (0.15610261,0.39751) (0.15610261,0.40499)
    (0.15610261,0.41065) (0.15610261,0.41631) (0.15610261,0.42379) (0.15610261,0.42945)
    (0.15610261,0.43511) (0.15610261,0.44259) (0.15610261,0.44825) (0.15610261,0.45391)
    (0.15610261,0.46139) (0.15610261,0.46705) (0.15610261,0.47271) (0.15610261,0.48019)
    (0.15610261,0.48585) (0.15610261,0.49151) (0.15610261,0.49899) (0.15610261,0.50465)
    (0.15610261,0.51031) (0.15610261,0.51779) (0.15610261,0.52345) (0.15610261,0.52911)
    (0.15610261,0.53659) (0.15610261,0.54225) (0.15610261,0.54791) (0.15610261,0.55539)
    (0.15610261,0.56105) (0.15610261,0.56551) (0.15610261,0.56820) (0.15610261,0.56910)
    (0.15610261,0.56955) (0.15610261,0.56982) (0.15610261,0.56991) (0.15610261,0.56996)
    (0.15610261,0.56998) (0.15610261,0.56999) (0.15610261,0.57000) (0.15610261,0.57000)
    (0.15610261,0.57000) (0.15610261,0.57000) (0.15610261,0.57000) (0.15610261,0.57000)
    (0.15610261,0.57000) (0.15610261,0.57000) (0.15610261,0.57000) (0.15610261,0.57000)
    (0.15610261,0.57000) (0.15610261,0.57000) (0.15610261,0.57000) (0.15610261,0.57000)
    (0.15610261,0.57000) (0.15610261,0.57000) (0.15610261,0.57000) (0.15610261,0.57000)
    (0.15610261,0.57000) (0.15610261,0.57000) (0.15610261,0.57000) (0.15610261,0.57000)
    (0.15610261,0.57000) (0.15610261,0.57000) (0.15610261,0.57000) (0.15610261,0.57001)
    (0.15610261,0.57002) (0.15610261,0.57004) (0.15610261,0.57009) (0.15610261,0.57018)
    (0.15610261,0.57045) (0.15610261,0.57090) (0.15610261,0.57180) (0.15610261,0.57449)
    (0.15610261,0.57895) (0.15610261,0.58461) (0.15610261,0.59209) (0.15610261,0.59775)
    (0.15610261,0.60341) (0.15610261,0.61089) (0.15610261,0.61655) (0.15610261,0.62221)
    (0.15610261,0.62969) (0.15610261,0.63535) (0.15610261,0.64101) (0.15610261,0.64849)
    (0.15610261,0.65415) (0.15610261,0.65981) (0.15610261,0.66729) (0.15610261,0.67295)
    (0.15610261,0.67861) (0.15610261,0.68609) (0.15610261,0.69175) (0.15610261,0.69741)
    (0.15610261,0.70489) (0.15610261,0.71055) (0.15610261,0.71621) (0.15610261,0.72369)
    (0.15610261,0.72935) (0.15610261,0.73501) (0.15610261,0.74249) (0.15610261,0.74815)
    (0.15610261,0.75381) (0.15610261,0.76129) (0.15610261,0.76695) (0.15610261,0.78009)
    (0.15610261,0.79141) (0.15610261,0.79889) (0.15610261,0.80455) (0.15610261,0.81021)
    (0.15610261,0.81769) (0.15610261,0.82335) (0.15610261,0.82901) (0.15610261,0.83649)
    (0.15610261,0.84215) (0.15610261,0.84781) (0.15610261,0.85529) (0.15610261,0.86095)
    (0.15610261,0.86661) (0.15610261,0.87409) (0.15610261,0.87975) (0.15610261,0.88541)
    (0.15610261,0.89289) (0.15610261,0.89855) (0.15610261,0.90421) (0.15610261,0.91169)
    (0.15610261,0.91735) (0.15610261,0.92301) (0.15610262,0.93049) (0.15610263,0.93615)
    (0.15610264,0.94181) (0.15610270,0.94929) (0.15610279,0.95495) (0.15610298,0.96061)
    (0.15610354,0.96809) (0.15610447,0.97375) (0.15610634,0.97941) (0.15611194,0.98689)
    (0.15612186,0.99279) (0.15613994,0.99819) (0.15619299,1.00539) (0.15639011,1.01475)
    (0.15683348,1.02216) (0.15736630,1.02638) (0.15916652,1.03271) (0.16196221,1.03647)
    (0.17161097,1.03812) (0.21905570,1.01850) (0.29800000,1.00037)
    };
  \end{scope}
  \begin{scope}[shift={(.632,.18)}]
    \filldraw[fill=white,draw=black!28,thin] (0,0) rectangle (.31,1.14);
    \node[font=\scriptsize,anchor=south,inner sep=1pt] at (.155,1.15) {Near \(R_{\rm ex}\)};
    \draw[black!40,thin] (.018,.57) -- (.294,.57);
    \node[left,inner sep=.7pt,font=\tiny] at (.018,.57) {\(1\)};
    \draw[guide] (.155,.11) -- (.155,1.03);
    \draw[axial,line width=.8pt] plot coordinates {
    (0.01800000,0.90006) (0.29200000,0.23994)
    };
  \end{scope}
\end{tikzpicture}
\caption{Schematic of the pole velocities for the \(\delta=0\) comparison at \(Z=1\).
The upper panel shows \(A(y)/A_\theta\) on a logarithmic scale. The lower panel shows the axial velocity in units of its exit value on a symmetric logarithmic scale, linear for absolute values below \(10^{-4}\) in these units. The dashed curve indicates the continuation from Part II.
The insets enlarge the entrance and the exit, where \(U^z\) joins \(\beta h_\infty R^{-1/2}\) to all orders.}
\label{fig:terminal-pole-velocity}
\end{figure}
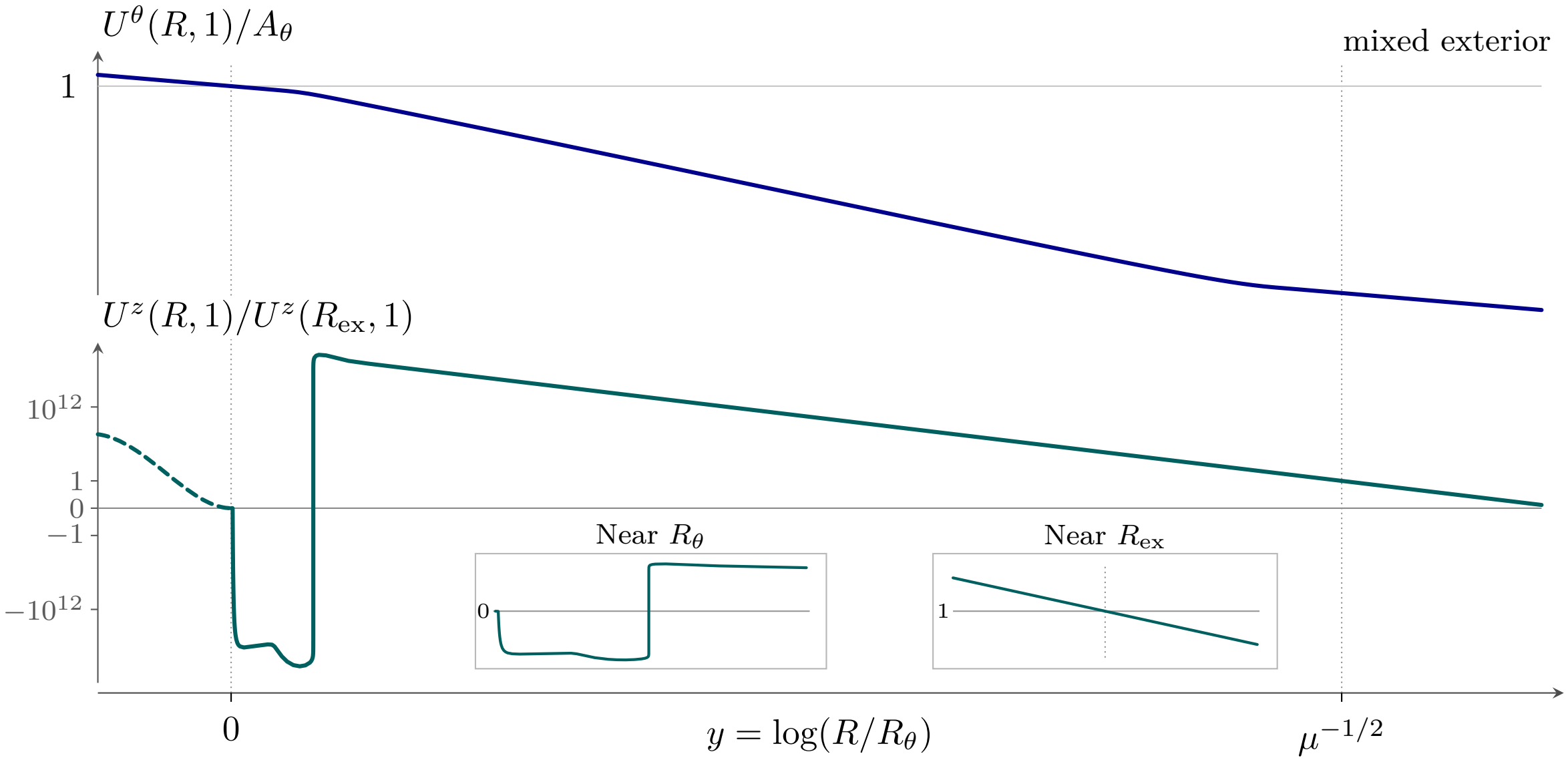

\smallskip\noindent\emph{The angular primitive at \(\delta=0\).}
Here \(U^\theta_{\rm ex}=h_\infty R^{-1/2}\), so \((W_1/W)U^\theta_{\rm ex}=A(y)\). Thus \eqref{connection:eq56} reduces to \((U^\theta,U^z)=A(\bar U^\theta,\beta\bar U_0^z)\), and \(U^\theta(R,1)=A(y)\).
The angular primitive of the comparison profile is
\begin{equation}\label{connection:eq23}
 M_0^\theta(R,Z)=R_\theta\sqrt{2R_\theta}\left[\frac{A_\theta q(Z)}{1-\mu}
 +\int_0^y e^{3t/2}U^\theta(R_\theta e^t,Z)\,dt\right]
 =R\sqrt{2R}\,A(1+Q)q^{\chi_\theta}.
\end{equation}
Since \(q(1)=1\), its angular shape and its growth at the pole are given by
\[
 \frac{M_0^\theta(R,Z)}{M_0^\theta(R,1)}=q(Z)^{\chi_\theta(s)},\qquad
 \frac{M_0^\theta(R,1)}{R\sqrt{2R}\,U^\theta(R,1)}=1+Q(s).
\]
The angular shape goes from \(q(Z)\) to \(1\). At the pole,
\(\partial_y\log M_0^\theta(R,1)=1/(1+Q(s))\), with endpoint values
\(1-\mu\) at \(R_\theta\) and \(1\) at \(R_{\mathrm{ex}}\).
Figure~\ref{fig:terminal-pole-velocity} shows both pole velocities. Since \(U^z(R_\theta,1)=0\) and
\(\partial_y U^z(R_{\rm ex},1)=-U^z(R_{\rm ex},1)/2<0\), \(U^z(R,1)\) attains a positive maximum in the interior.

\begin{proof}[Proof of Proposition~\ref{middle:descent-existence}]
Write \(y=\log(R/R_{\rm en})\) and \(\Phi(y)=\varphi(\mu y)\) as in Part II.
The bounds on $\ell_A$ follow from the definition of $\sigma_{\rm step}$, which also shows that $\ell_A+3/5$ is flat at $y=0$.
Integrating the equation for $A$ gives
\[
 0\le\log\frac{A(y)}{A_{\mathrm{en}}e^{-(1/2+\mu)y}}
 =\int_0^y(\mu-\ell_A(t))\,dt\le\frac{3/5+\mu}{\log(1/\mu)}.
\]
Exponentiating, we obtain the estimate in (1),
\[
 \sup_{0\le y\le1/\mu}
 \left|\frac{A(y)}{A_{\rm en}e^{-(1/2+\mu)y}}-1\right|
 \le \exp\!\left(\frac{3/5+\mu}{\log(1/\mu)}\right)-1
 \lesssim\frac1{\log(1/\mu)}.
\]
At $y=0$ ($R=R_{\rm en}$), $A'/A-1/10=-(\ell_A+3/5)$ is flat,
so $A(y)$ agrees to all orders with $A_{\rm en}e^{y/10}$.
On $1/\log(1/\mu)\le y\le1/\mu$, we have $\ell_A=\mu$.
Integrating back from $y=1/\mu$ ($R=R_\theta$) gives
$A(y)=A_\theta(R/R_\theta)^{-(1/2+\mu)}$ on this interval.

To construct $\varphi$ in (2), we use an integer $j\ge1$ to be chosen sufficiently large below.
We solve $4v'_j-7v_j=e^{-1/(js^2)}$, $v_j(0)=0$, and set $\varphi_j=e^{-1/(j(1-s)^2)}\sqrt{v_j}$.
For $0<s\le1$, we have $0<v_j(s)\le(e^{7s/4}-1)/7<1$, and differentiation gives the first two inequalities.
By \eqref{fin:gaussian-smooth-quotient}, $v_j(s)\sim(js^3/8)e^{-1/(js^2)}$ at zero, with the corresponding differentiated expansions.
Thus $\varphi_j$ extends smoothly and is flat at both endpoints. Moreover,
\[
\int^1_0e^{-2s}\varphi^2_j\,ds\longrightarrow\frac{4(1-e^{-1/4})-(1-e^{-2})/2}{7}>\frac{1}{16}.
\]
The last inequality follows from $e^{-1/4}<25/32$ and $e^{-2}>1/8$.
We fix a sufficiently large integer $j$ such that $\int_0^1e^{-2s}\varphi_j(s)^2\,ds>1/16$ and take $\varphi=\varphi_j$.

At both endpoints, the flatness of $\Phi$ gives the required flatness of $\psi_{\rm en}$. Differentiating the right hand sides below in $R$ and using
$R\partial_R=\partial_y$ and $A'/A=-1/2-\ell_A$, one obtains
\begin{equation}\label{middle:energy-primitives}
\begin{gathered}
\int^R_{R_{\mathrm{en}}}\,\psi_{\mathrm{en}}\,d\rho=\frac{RA}{\mu}[\ell_A(\partial_y+1/2-2\ell_A)\Phi+2\ell_A'\Phi], \\
\int^R_{R_{\mathrm{en}}}\,\sqrt{2\rho}\,A\psi_{\mathrm{en}}\,d\rho=\frac{R\sqrt{2R}A^2}{\mu}[\ell_A(\partial_y+1/2-\ell_A)\Phi+2\ell_A'\Phi].
\end{gathered}
\end{equation}
Indeed, both right hand sides vanish at $R_{\rm en}$ since $\Phi$
is flat there. At $R_\theta$ the right hand sides of \eqref{middle:energy-primitives} vanish for the same reason.
This proves \eqref{middle:energy-cancellations}.

For the energy integral we put $s=\mu y$. On $y\ge1/\log(1/\mu)$, the pure power law for $A$ gives
\[
 \frac{RA^2}{R_\theta A_\theta^2}=e^{2(1-s)},\qquad
 \frac{\psi_{\rm en}}{A}=(\mu\partial_s+1/2-\mu)(\mu\partial_s+1/2-2\mu)\varphi(s)
 =\tfrac14\varphi(s)+O(\mu).
\]
On $0\le y\le1/\log(1/\mu)$, we have $\|\partial_y^m\ell_A\|_\infty\le C_m(1+|\log\mu|)^m$ for each $m$.
Flatness of $\varphi$ at zero then gives $\psi_{\rm en}/A=O_N(\mu^N)$ for every $N$.
Since $\mu\,dR=R\,ds$, it follows that
\[
 \frac{\mu}{R_\theta A_{\theta}^2}\int_{R_{\rm en}}^{R_\theta}\psi_{\rm en}^2\,dR
 \longrightarrow \frac{e^2}{16}\int_0^1 e^{-2s}\varphi(s)^2\,ds>\frac{e^2}{256}>\frac{1}{64}.
\]
\end{proof}

\subsection{Moment matching and admissibility}\label{middle:matching-section}
\subsubsection{The moment and cone conditions}\label{middle:moments}\label{middle:cone}
We determine \(y_{\rm en}\) and \(q\) first, then \(f\), and finally \(\widehat\epsilon_{\rm em}\) and \(z_{\rm en}(Z)\).
The proofs of the four propositions below are given in Appendix~\ref{app:technical-proofs}.

By \eqref{pr:pressure}, at \(\delta=0\) the pole equation \(P(\infty,1)=0\) fixes \(y_{\rm en}\) since \(q(1)=1\).
Then we solve \(P(\infty,Z)=0\) for \(q(Z)\) at each latitude.

\begin{proposition}[Pressure matching]\label{middle:pressure-matching}
Fix \(P_*\) sufficiently large and choose \(\mu>0\) with \(\mu P_*^4\) sufficiently small.
Given \(Y>0\), we first choose the entrance parameters as in Proposition~\ref{middle:entrance-data} and then choose \(\delta_0>0\).
For each \(0\le\delta\le\delta_0\), there exist \(y_{\rm en}\ge Y\) and a smooth positive function \(q\) on \([-1,1]\),
with \(q(1)=1\), such that the angular profile of Section~\ref{middle:profiles} satisfies
\[
 \mathcal P_\delta(y_{\mathrm{en}},q)(Z):=P_0(Z)+M_5^p(Z)
   +\frac12\int_5^\infty (U^\theta(R,Z))^2\,\frac{dR}{R}=0\qquad (|Z|\le1).
\]
Uniformly for \(0\le\delta\le\delta_0\),
\[
 A_{\rm en}=U_5^\theta(1)e^{y_{\rm en}/10}\asymp P_*,
 \qquad \left\|q-\frac{2}{1+Z^2}\right\|_{C_Z^4}\le\mu^4.
\]
The pair \((y_{\rm en},q)\) depends smoothly on \(\delta\) in \(\mathbb R\times C_Z^4\).
\end{proposition}

For the remaining moments we take
\begin{equation}\label{vfour:4.20}
 \mu P_*^4\text{ fixed and sufficiently small},\qquad A_{\rm en}\asymp P_*.
\end{equation}
We first take $\Lambda$ large, then $C_*$ large and finally
$h,\varepsilon_1$ small as in Proposition~\ref{middle:entrance-data}.
By Appendix~\ref{app:pressure-matching}, we can make both the
normalized errors at $R_{\rm en}$ and the error in the pressure
shape at most $\mu^4$.

We explain why we have imposed the two conditions on $f$ at the
right endpoint in Section~\ref{middle:profiles}. For
$R_\theta\le R\le R_{\rm ex}$ put $y=\log(R/R_\theta)$ and
\[
 G=\frac{M_0^z}{2RA},\qquad K=\frac{M_0^{\theta z}}{R\sqrt{2R}A^2},\qquad G(0)=K(0)=0.
\]
Let $\epsilon_{\rm em}=\delta\widehat\epsilon_{\rm em}$ and take
$\delta=0$. Then $\beta=1/\sqrt2$ and
$(U^\theta,U^z)=A(\bar U^\theta,\beta\bar U_0^z)$ in
\eqref{connection:eq56}. Since the densities of $M^z$ and $M^{\theta z}$
are both linear in $U^z$, the increments from $R_\theta$ to $R$ are
$\beta M_0^z$ and $\beta M_0^{\theta z}$, respectively.
On the other hand, at $R=R_{\rm ex}$,
$A(\mu^{-1/2})=h_\infty R_{\rm ex}^{-1/2}$. Hence by
\eqref{ue:right-moments},
\[
 \frac{M_{\rm ex}^z-Z}{2RA}=\beta,\qquad \frac{M_{\rm ex}^{\theta z}}{R\sqrt{2R}A^2}=2\beta.
\]
Dividing out $\beta$, we obtain precisely $G=1$ and $K=2$ at
$R_{\rm ex}$.

For each density $m^j(U)=\partial_RM^j$ in \eqref{pr:moments} write
\[
 M_{\leftarrow}^j(R,Z)=M_{\rm ex}^j(R_{\rm ex},Z)
 -\int_R^{R_{\rm ex}}m^j(U)(\rho,Z)\,d\rho,\qquad R_\theta\le R\le R_{\rm ex}.
\]
Thus at $R_\theta$ we are left with
$M_{\leftarrow}^z(R_\theta,Z)=Z$ and
$M_{\leftarrow}^{\theta z}(R_\theta,Z)=0$.
We normalize these values as in \eqref{connection:eq59}.
Note that in integrating from the left, $z_{\rm en}\psi_{\rm en}$
contributes nothing to either moment at $R_\theta$ by
\eqref{middle:energy-cancellations}.
In Part II, \(\sqrt R\,A\asymp\sqrt{R_\theta}A_\theta\) and the Gaussian decay of \(\nu_{\rm en}\) gives \(\int_{R_{\rm en}}^{R_\theta}\nu_{\rm en}\,dR=R_{\rm en}\int_0^{1/\mu}e^t\nu_{\rm en}(t)\,dt=O(R_{\rm en})\).
At \(\delta=0\), inserting these estimates and the incoming bounds \eqref{middle:growth-exit-moments} into \eqref{pr:moments} gives
\[
 \frac{\|M^z(R_\theta,\cdot)\|_{C_Z^3}}{R_\theta A_\theta}
 +\frac{\|M^{\theta z}(R_\theta,\cdot)\|_{C_Z^3}}{R_\theta\sqrt{2R_\theta}A_\theta^2}
 \le C\frac{R_{\rm en}}{R_\theta A_\theta}
 \le \frac{C}{A_{\rm en}}e^{-1/(2\mu)}.
\]
For all sufficiently small \(\delta\ge0\), Proposition~\ref{middle:moment-defects} bounds the differences \(M^j-M_{\leftarrow}^j\) at \(R_\theta\) for \(j=\theta,z,\theta z\), normalized as in \eqref{connection:eq59}.

\begin{proposition}[The terminal axial and mixed moments]\label{middle:terminal-control}
Fix the shape \(q\) of Proposition~\ref{middle:pressure-matching}. For each \(|Z|\le1\), there is a unique control \(f(\cdot,Z)\) of minimum \(L^2(e^{y+y^{-2}}\,dy)\) norm satisfying
\begin{equation}\label{connection:eq28}
 G(\mu^{-1/2})=1,\qquad K(\mu^{-1/2})=2.
\end{equation}
The control depends smoothly on \(q\). The normalized axial shape \(\bar U_0^z\) defined in \eqref{connection:eq25} agrees to all orders with \(0\) at \(y=0\) and with \(1\) at \(y=\mu^{-1/2}\).
\end{proposition}

By \eqref{pr:moments}, \(M^{z\theta}-M_{\leftarrow}^{z\theta}\) is constant in \(R\) on \([R_\theta,R_{\rm ex}]\).
Thus it suffices to match the two values at \(R_\theta\). Before adding the axial correction, we choose
\(\widehat\epsilon_{\rm em}\) to prescribe the energy deficit at \(Z=1\) by
\begin{equation}\label{middle:pole-energy-gap}
 M_{\leftarrow}^{z\theta}(R_\theta,1)
 -\left.M^{z\theta}(R_\theta,1)\right|_{z_{\rm en}=0}
 =\frac{e^2R_\theta A_\theta^2}{\sqrt\mu}>0.
\end{equation}

\begin{proposition}[Energy matching]\label{middle:energy-matching}
For all sufficiently small \(\delta\ge0\), the pole equation \eqref{middle:pole-energy-gap} has a unique solution \(\widehat\epsilon_{\rm em}>0\).
This fixes \(\beta=\sqrt{(1+\delta\widehat\epsilon_{\rm em})/2}\). At each \(Z\) the energy equation
\begin{equation}\label{middle:energy-quadratic}
 z^2\int_{R_{\rm en}}^{R_\theta}\psi_{\rm en}^2\,dR
 +2zU_5^z(Z)\int_{R_{\rm en}}^{R_\theta}\nu_{\rm en}\psi_{\rm en}\,dR
 =M_{\leftarrow}^{z\theta}(R_\theta,Z)-\left.M^{z\theta}(R_\theta,Z)\right|_{z_{\rm en}=0}
\end{equation}
has a unique positive root \(z=z_{\rm en}(Z)\), with \(z_{\rm en}(Z)\asymp(\sqrt\mu+1-Z^2)^{1/2}\) uniformly in \(Z,\delta\).
Both choices depend smoothly on \(\delta\), and \(z_{\rm en}\) is smooth in \(Z\).
At \(R_\theta\), the correction matches \(M^{z\theta}\) with \(M_{\leftarrow}^{z\theta}\) and, by \eqref{middle:energy-cancellations}, preserves \(M^z\) and \(M^{\theta z}\).
\end{proposition}

We have now specified the velocities on all three intervals.
At $R_\theta$ we compare the moments integrated from the axis with
those integrated backward from $R_{\rm ex}$.
For $j=\theta,z,\theta z,z\theta,p$ we divide
$M^j-M_{\leftarrow}^j$, respectively, by
\begin{equation}\label{connection:eq59}
 R_\theta\sqrt{2R_\theta}A_{\theta},\quad R_\theta A_{\theta},\quad
 R_\theta\sqrt{2R_\theta}A_{\theta}^2,\quad R_\theta A_{\theta}^2,\quad A_{\theta}^2.
\end{equation}
Take \(I_0\Subset(eR_\theta,e^2R_\theta)\) so that its image under \(y=\log(R/R_\theta)\) is a fixed interval.

\begin{proposition}[Moment defects at \(R_\theta\) and their correction]\label{middle:moment-defects}
At \(R_\theta\) we have
\[
 M^p(R_\theta,Z)=M_{\leftarrow}^p(R_\theta,Z),\qquad
 M^{z\theta}(R_\theta,Z)=M_{\leftarrow}^{z\theta}(R_\theta,Z).
\]
Let \(\xi=c\mu^{16}\) with \(c>0\) sufficiently small. Choose \(\mu\) small, then \(C_*\) large and finally \(\delta\ge0\) small.
At \(R_\theta\) the vector of differences \(M^j-M_{\leftarrow}^j\) for \(j=\theta,z,\theta z\), normalized by \eqref{connection:eq59},
has \(C_Z^3\) norm less than \(\xi/2\).

On \(I_0\) we can correct all five moments. More precisely, there are five fixed smooth velocity variations \(V_1,\ldots,V_5\) with radial support compactly contained in \(I_0\).
If the prescribed increments \((\Delta M^j(Z))_j\) have \(C_Z^3\) norm at most \(\xi\) after normalization by \eqref{connection:eq59}, there is a correction
\[
 \Delta U(R,Z)=\sum_{\ell=1}^5 c_\ell(Z)V_\ell(R,Z),\qquad
 \max_{1\le\ell\le5}\|c_\ell\|_{C_Z^3}\le C\mu^8,
\]
such that
\[
 \int_{I_0}\bigl[m^j(U+\Delta U)-m^j(U)\bigr]\,dR
 =\Delta M^j(Z),\qquad j=\theta,z,\theta z,z\theta,p.
\]
\end{proposition}

\paragraph{The cone conditions.}
We use \eqref{pr:relaxed} for \(\kappa\le2\). For \(\kappa>2\) we compare \(\angle(\mathcal T,-\mathcal S)\) with the cone
half-angle \(\vartheta=\arctan\sqrt{2/(\kappa-2)}\) in Figure~\ref{fig:stress-cone}.

\begin{proposition}[Cone estimates for the three middle profiles]\label{middle:profile-cone}
Take the profiles of Section~\ref{middle:profiles} with the parameters of Section~\ref{middle:moments}, \(C_*\) sufficiently large and then \(\delta>0\) sufficiently small.
In (i) and (ii), we integrate the moments \(M^j\) from the axis. In (iii), we integrate \(M_{\leftarrow}^j\) backward
from the prescribed exterior values at \(R_{\rm ex}\). Uniformly for \(|Z|\le1\), the following estimates hold.
\begin{enumerate}[label=\textup{(\roman*)}]
\item On \(5\le R\le R_{\rm en}\), \(b=0\), \(0<a<2\), and \(\mathcal I^\theta/F>2\).
\item On \(R_{\rm en}\le R\le R_\theta\), write \(w=\mathcal I^z/\mathcal I^\theta\). Then
\begin{equation}\label{middle:descent-cone-margins}
 \frac{\mathcal I^\theta}{F}\ge c\mu R_{\rm en},\qquad
 c\le a-bw\le C,\qquad 2bw+\frac{b^2}{a}+(a-2)w^2\le2-c .
\end{equation}
Here \(0<a\le C\) and \(b^2\le C\). Once the preceding parameters are fixed, \(c,C>0\) are independent
of \(C_*\) and \(\delta\). Near \(R_\theta\), we have \(a=2+2\mu\).
\item On \(R_\theta\le R<R_{\rm ex}\), the profile \eqref{connection:eq56} satisfies
\begin{equation}\label{middle:terminal-cone-margins}
 \frac{19}{10}<a<4,\qquad |b|<\frac45,\qquad \kappa\ge2+c\mu,\qquad
 \mathcal T^\theta>0,\qquad |\mathcal T^z|\le\tfrac14\mathcal T^\theta .
\end{equation}
At \(R_{\rm ex}\) the stress vanishes to all orders and its unit direction extends smoothly to the positive angular direction.
\end{enumerate}
\end{proposition}

On \([5,R_{\rm en}]\), (i) gives relaxed admissibility by Lemma~\ref{oc:cone-test}. On \([R_{\rm en},R_\theta]\), the last
two bounds in \eqref{middle:descent-cone-margins} give the margins in that lemma. By Proposition~\ref{middle:pressure-matching}, we can take
\(R_{\rm en}\) so large that \(c\mu R_{\rm en}\) exceeds the uniform threshold there. Hence (ii) gives relaxed admissibility,
and near \(R_\theta\) we have strict admissibility since \(\kappa\ge a=2+2\mu\).

On \([R_\theta,R_{\rm ex})\), by (iii), \(\kappa=a+b^2/a<4.34\). Since \(-\mathcal S/F=(a,-b)\) and \(|\mathcal T^z|\le\mathcal T^\theta/4\),
we have \(\mathcal T\cdot(-\mathcal S)>0\). Thus, for \(\alpha=\angle(\mathcal T,-\mathcal S)\), one has
\[
 \tan\alpha\le\frac{|b|/a+1/4}{1-|b|/(4a)}
 <\frac34<\frac9{10}<\sqrt{\frac{2}{\kappa-2}}=\tan\vartheta .
\]
Thus the stress reconstructed from \(M_{\leftarrow}^j\) is strictly admissible on \([R_\theta,R_{\rm ex})\).
The proof of Proposition~\ref{middle:profile-cone}, including the estimates at the outer edge, is given in Appendix~\ref{app:profile-cone}.

\subsubsection{A strictly admissible Gevrey connection}\label{middle:analytic-connection}
So far, we have matched \(M^p\) and \(M^{z\theta}\) at \(R_\theta\).
The other three moments, which are \(M^\theta\), \(M^z\) and \(M^{\theta z}\), may still differ.
Since modifying the shear and approximating the velocities may change all five, we correct them together.

We fix the parameters of Proposition~\ref{middle:moment-defects} and the profile \eqref{connection:eq56}. The constants in the
approximation may depend on this profile and on \(\mu\).

\paragraph{A strict shear loop with the prescribed mean.}
For this profile, set \((R_1,R_2)=(R_{\mathrm{ac}},R_\theta)\) and
\(\mathcal K=[R_1,R_2]\times[-1,1]\), with moments and inertia given by
\eqref{pr:moments}--\eqref{pr:moment-inertia}. Here \(F>0\) and \(a>0\). Proposition~\ref{middle:entrance-cone} and the collar estimates at \(R_{\rm ac}\), together with Proposition~\ref{middle:profile-cone}\textup{(i)--(ii)}, give relaxed admissibility on \(\mathcal K\) and strict admissibility near its radial boundaries.
At each \((R,Z)\) we fix \(F\) and \(\mathcal I\). We seek a smooth one-periodic shear \((a_L,b_L)\) which is strictly
admissible at every phase and has mean \((a,b)\), that is,
\begin{equation}\label{connection:eq61}
 \int_0^1(a_L,b_L)\,d\varphi=(a,b).
\end{equation}
Put
\[
 t_0=-b/a,\qquad H(t)=\frac{\mathcal I^\theta+t\mathcal I^z}{F},
 \qquad J(t)=\frac{\mathcal I^z-t\mathcal I^\theta}{F}.
\]
For \(\mathcal S'=-Fa'(1,t)\) with \(a'>0\), the instability parameter is \(v=a'(1+t^2)\). A direct calculation gives
\begin{equation}\label{connection:eq62}
 \begin{aligned}
 -(\mathcal I+\mathcal S')\cdot\mathcal S'&=F^2a'[H(t)-v],\\
 2\big((\mathcal I+\mathcal S')\cdot\mathcal S'\big)^2
 -(v-2)\big((\mathcal I+\mathcal S')\cdot(\mathcal S')^\perp\big)^2
 &=F^4(a')^2\{2[H(t)-v]^2-(v-2)J(t)^2\}.
 \end{aligned}
\end{equation}
Thus we need \(v>2\), \(H(t)>v\) and \(2[H(t)-v]^2>(v-2)J(t)^2\).
By \eqref{pr:relaxed}, \(H(t_0)>\max\{2,\kappa\}\), so \(m:=\min_{\mathcal K}(H(t_0)-2)>0\).

We leave the shear unchanged where \(\kappa\ge2+\eta\). Using \(\sigma_{\rm step}\) in \eqref{pr:cutoffs}, with
\(\sigma_{\rm step}(1/2)=1/2\), we take \(0<\eta\le\min(1/2,m/8)\) and set
\begin{equation}\label{connection:eq63}
 q=\begin{cases}
  \displaystyle\sigma_{\rm step}\left(\frac{2+\eta-\kappa}{\eta}\right)
    \sqrt{\frac{2+2\eta-\kappa}{2a}},&\kappa<2+\eta,\\[4pt]
  0,&\kappa\ge2+\eta,
 \end{cases}
 \qquad v=\kappa+2aq^2.
\end{equation}
We take \(\eta\) less than half the minimum of \(\kappa-2\) on the two radial boundaries.
Then \(q\) is smooth and vanishes in a neighborhood of each boundary. Moreover,
\[
 q\le\sqrt{\frac3{2\min_{\mathcal K}a}},\qquad
 v>2+\eta/4,\qquad v\le2+2\eta\quad\text{where }q\ne0.
\]
For \(\kappa\le2\), \(v=2+2\eta\). For \(2\le\kappa\le2+\eta/2\), \(\sigma_{\rm step}\ge1/2\) gives \(v\ge2+\eta/2\).
For \(\kappa>2+\eta/2\), we use \(v\ge\kappa\).

To prescribe the mean and variance of \(t\) while keeping \(H(t)\) above \(2\), we set, for \(0\le\psi\le2\pi\),
\begin{equation}\label{connection:eq64}
 \varrho=\frac{q\mathcal I^z/F}{\sqrt{(m/4)^2+(q\mathcal I^z/F)^2}},
 \qquad t(\psi)=t_0+2q\sqrt{1-\varrho^2}
     \frac{\cos\psi-\varrho}{1-2\varrho\cos\psi+\varrho^2}.
\end{equation}
The formulas are smooth at \(q\mathcal I^z=0\). The Poisson kernel satisfies
\[
 P_\varrho(\psi)=\frac{1-\varrho^2}{1-2\varrho\cos\psi+\varrho^2}
  =1+2\sum_{n\ge1}\varrho^n\cos(n\psi),\qquad
 \langle(P_\varrho-1)^2\rangle=\frac{2\varrho^2}{1-\varrho^2},
\]
where brackets denote the mean over \([0,2\pi]\). Using
\((\mathcal I^z/F)(t-t_0)=(m/4)(P_\varrho-1)\), we obtain
\begin{equation}\label{connection:eq65}
 \langle t\rangle=t_0,\qquad \langle(t-t_0)^2\rangle=2q^2,\qquad
 H(t)\ge2+3m/4.
\end{equation}
If \(\mathcal I^z=0\), then \(t=t_0+2q\cos\psi\) and \(H(t)=H(t_0)\), so \eqref{connection:eq65} still holds.
Since \(|t-t_0|\le2q+16|\mathcal I^z|q^2/(mF)\), the bounds for \(t,J(t)\)
are independent of \(\eta\). Reduce \(\eta\) until \(2\eta\sup |J(t)|^2\le m^2/4\).

To obtain the prescribed mean in \eqref{connection:eq61}, we change the phase as follows.
\begin{equation}\label{connection:eq66}
 \varphi(\psi)=\frac a{2\pi v}\int_0^\psi(1+t(\vartheta)^2)\,d\vartheta,
 \qquad (a_L,-b_L)(\varphi)
    =\frac v{1+t(\psi(\varphi))^2}(1,t(\psi(\varphi))).
\end{equation}
By \eqref{connection:eq65}, \(a\langle1+t^2\rangle=v\). Hence \(\varphi(\psi+2\pi)=\varphi(\psi)+1\).
Using \eqref{connection:eq66}, we obtain \(\int_0^1(a_L,-b_L)\,d\varphi=a\langle(1,t)\rangle=(a,-b)\),
which proves \eqref{connection:eq61}. The instability parameter is \(v>2\). For \(q\ne0\), by the choice of \(\eta\) we have
\[
 H(t)-v\ge m/2,\qquad 2[H(t)-v]^2-(v-2)J(t)^2\ge m^2/4.
\]
Hence \eqref{connection:eq62} gives strict admissibility for \(q\ne0\); for \(q=0\) the
shear is unchanged, in particular near the radial boundaries. Compactness
gives positive margins.

\paragraph{A finite-frequency velocity correction.}
Let \(A_L,B_L\) be the periodic primitives of mean zero defined by
\[
 \partial_\varphi A_L=-\tfrac12(a_L-a),\qquad
 \partial_\varphi B_L=\tfrac12 U^\theta(b_L-b).
\]
The primitives exist by \eqref{connection:eq61}. Near either radial boundary the shear is unchanged, so both
primitives are constant in \(\varphi\) and hence zero. We extend them by zero and set
\begin{equation}\label{connection:eq67}
 U_N^\theta=U^\theta e^{A_L(R,Z,N\log(R/R_1))/N},\qquad
 U_N^z=U^z+\frac{B_L(R,Z,N\log(R/R_1))}{N}.
\end{equation}
Since \(R\partial_R[N\log(R/R_1)]=N\), differentiating \eqref{connection:eq67} gives the following identities, where
\(\partial_R A_L\) and \(\partial_R B_L\) are taken at fixed phase.
\begin{equation}\label{connection:eq68}
 a_N=a_L-\frac{2R\partial_R A_L}{N},\qquad
 b_N=e^{-A_L/N}\left(b_L+\frac{2R\partial_R B_L}{NU^\theta}\right).
\end{equation}
Since the phase is independent of \(Z\), the velocity error and \((a_N,b_N)-(a_L,b_L)\) are \(O_{C_Z^m}(N^{-1})\)
uniformly in \(R\), while \(\partial_RU_N^\theta,\partial_RU_N^z\) stay bounded in \(C_Z^m\).
The correction vanishes on \([0,R_1]\), so the five initial moments are unchanged,
i.e., \(M_N^j(R_1,Z)=M^j(R_1,Z)\) for each \(j\).
Integrating the differences of the densities in \eqref{pr:moments} from \(R_1\), we obtain
\begin{equation}\label{connection:eq69}
 \sup_{R_1\le R\le R_2}\|M_N^j(R)-M^j(R)\|_{C_Z^m}\le C_m/N,
 \qquad j=\theta,z,\theta z,z\theta,p.
\end{equation}
The velocities are unchanged near \(R_1\) and \(R_2\). By \eqref{pr:moment-inertia} and \eqref{connection:eq68}--\eqref{connection:eq69},
we can choose \(N\) so large that the stress computed from the axis is strictly admissible on \([R_1,R_2]\) and the normalized
change in the five moments at \(R_\theta\) is less than \(\xi/4\), i.e.,
\[
 \left\|\left(\frac{M_N^j(R_\theta,\cdot)-M^j(R_\theta,\cdot)}{D_j}\right)_{j=\theta,z,\theta z,z\theta,p}\right\|_{C_Z^3}
 <\frac{\xi}{4},
\]
where \(D_\theta,D_z,D_{\theta z},D_{z\theta},D_p\) are the five factors in \eqref{connection:eq59}, respectively.
By Proposition~\ref{middle:moment-defects}, the five moments at \(R_\theta\)
then differ from \eqref{connection:eq57}--\eqref{connection:eq58} by less than \(\xi/2+\xi/4=3\xi/4\) in the units of \eqref{connection:eq59}.

\paragraph{Gevrey approximation and one moment correction.}
We extend the velocities to \(R_{\rm ex}=e^{1/\sqrt\mu}R_\theta\) by \eqref{connection:eq56} and denote the resulting smooth pair
by \(U=(U^\theta,U^z)\). By \eqref{pr:moments}, each difference \(M^j-M_{\leftarrow}^j\) is constant on \([R_\theta,R_{\rm ex}]\).
We have strict admissibility with \(M^j\) on \([R_{\rm ac},R_\theta]\) and with \(M_{\leftarrow}^j\) on \([R_\theta,R_{\rm ex})\).

We first construct a pair \(B\) which agrees to all orders with the incoming profile at \(R_{\rm ac}\) and with
the exterior at \(R_{\rm ex}\). Put
\[
 y=\log(R/R_{\rm ac}),\qquad d_{\rm ex}=\log(R_{\rm ex}/R),\qquad
 W_e=e^{-c_e/d_{\rm ex}^2},\qquad c_e=\gamma/\mu.
\]
Let \(U_{\rm ex}=(U_{\rm ex}^\theta,U_{\rm ex}^z)\). By
\eqref{connection:eq44}--\eqref{connection:eq45} and \eqref{connection:eq56},
\(Q/W_e\) is smooth and positive near \(d_{\rm ex}=0\) and
\((U-U_{\rm ex})/W_e\) is smooth there. By Theorem~\ref{result:3.11}
the incoming pair has an analytic continuation \(A(y,Z)\) to
\(0\le y\le h\) for some \(h>0\). Set
\[
 \varphi(y)=y(1-e^{-h^2/y^2}),\qquad
 B=U_{\rm ex}+\frac{W_e}{W_e+e^{-1/y^2}}
               \big[A(\varphi(y),Z)-U_{\rm ex}\big].
\]
Since \(0\le\varphi(y)\le\min(y,h^2/y)\le h\) for \(y>0\), \(A(\varphi(y),Z)\) is well defined.
Both \(\varphi-y\) and \(e^{-1/y^2}\) are flat at \(0\), so \(B\) has the prescribed derivatives at \(R_{\rm ac}\).
Hence by
Lemma~\ref{ue:regularized-tail} and \eqref{gev:gaussian-derivative},
$B$ and $(B-U_{\rm ex})/W_e$ are jointly $\mathcal G^2$ on the closed
rectangle and analytic in $R$ in the open interval.

Let $V_j$, $1\le j\le5$, be the five variations in
Proposition~\ref{middle:moment-defects}. Since they are supported in
$I_0$, we can divide them by $W_e^2$. For $U-B$ we divide by $W_e$.
All six quotients are smooth on the closed rectangle and vanish to
all orders at $y=0$. Given $\varepsilon>0$, by Appendix~\ref{app:tools}
we can choose $\tau>0$ and vector polynomials $P,P_j$ in $y,Z$ so that
\begin{equation}\label{connection:eq70}
 \widetilde U=B+W_e e^{-\tau^2/y^2}P(y,Z),\qquad
 \widetilde V_j=W_e^2 e^{-\tau^2/y^2}P_j(y,Z)
\end{equation}
satisfy, with the $C^3$ norms taken in $(y,Z)$,
\begin{equation}\label{connection:eq71}
 \left\|\frac{\widetilde U-U}{W_e}\right\|_{C^3}
 +\sum_{j=1}^5\left\|\frac{\widetilde V_j-V_j}{W_e^2}\right\|_{C^3}
 <\varepsilon .
\end{equation}
We have kept an extra factor $W_e$ in $\widetilde V_j$ so that
$\widetilde V_j/W_e$ still vanishes to all orders at $R_{\rm ex}$.
All the derivatives at the two ends are preserved in \eqref{connection:eq70}.
The new pairs are jointly $\mathcal G^2$ on the closed rectangle and
analytic in $R$ in the interior.

We now choose the five functions $c_j(Z)$ in
\begin{equation}\label{connection:eq73}
 U_*=\widetilde U+\sum_{j=1}^5 c_j(Z)\widetilde V_j.
\end{equation}
so as to have the prescribed moments at $R_{\rm ex}$.
For $\widetilde U$ the five quantities still to be supplied are
\[
 M_{\rm ex}^j(R_{\rm ex},Z)-M^j(R_{\rm ac},Z)
 -\int_{R_{\rm ac}}^{R_{\rm ex}}m^j(\widetilde U)(R,Z)\,dR,
 \qquad j=\theta,z,\theta z,z\theta,p,
\]
Let $m_\varepsilon$ denote these quantities divided by the corresponding
factors in \eqref{connection:eq59} and arranged in the order of
\eqref{connection:eq60}. Substituting \eqref{connection:eq73}
in the moment integrals, we have to solve
\[
 A_\varepsilon c+Q_\varepsilon(c,c)=m_\varepsilon,\qquad
 A_\varepsilon=A_0+O_{C_Z^3}(\varepsilon),
\]
Here $A_0$ is the matrix in the proof of
Proposition~\ref{middle:moment-defects}. Indeed, the modification of
the shear did not change $U$ on $I_0$, and outside $I_0$ all $V_j$
vanish. Thus the error in $A_\varepsilon$ comes entirely from
\eqref{connection:eq71}. Taking $\varepsilon$ small, we obtain
\[
 \|m_\varepsilon\|_{C_Z^3}\le 3\xi/4+C\varepsilon<\xi,\qquad
 \|A_\varepsilon^{-1}\|_{C_Z^3}\le C\mu^{-8}.
\]
Since $\xi=c\mu^{16}$, we can apply Lemma~\ref{pr:quadratic}
with the quadratic estimate in Appendix~\ref{app:moment-defects}.
The unique small solution satisfies $\|c\|_{C_Z^3}\le C\mu^8$.

The moments at the two ends are $\mathcal G^2$ in $Z$ by
Theorem~\ref{result:3.11} and Lemma~\ref{ue:regularized-tail}.
The remaining entries of $m_\varepsilon,A_\varepsilon,Q_\varepsilon$
are integrals over a fixed interval of $\mathcal G^2$ functions
by \eqref{connection:eq70}.
The derivative of the moment map with respect to \(c\) is invertible at this small solution. As in Lemma~\ref{rp:local-correction},
the implicit function theorem gives \(c_j\in\mathcal G^2\). Thus \eqref{connection:eq73} matches the five moments without
changing the endpoint derivatives. In particular,
\[
 U_*\in \mathcal G^2,\qquad
 \frac{U_*-U_{\rm ex}}{W_e}
 =\frac{B-U_{\rm ex}}{W_e}
  +e^{-\tau^2/y^2}\bigg(P+W_e\sum_{j=1}^5c_jP_j\bigg)\in \mathcal G^2 .
\]

We next verify strict admissibility. On \([R_{\rm ac},R_\theta]\), \(V_j=0\), so \eqref{connection:eq71} gives \(\|\widetilde V_j\|_{C^3}\le C\varepsilon\).
By forward integration, the changes in the moments and stress are \(O(\varepsilon)\) and preserve the strict margins.
On \([R_\theta,R_{\rm ex}]\) we integrate backward from the common terminal values to obtain
\[
 M_*^j(R,Z)-M_\leftarrow^j(R,Z)=-\int_R^{R_{\rm ex}}
       \big[m^j(U_*)-m^j(U)\big](\varrho,Z)\,d\varrho.
\]
For \(R_\theta\le R\le\sup I_0\), let \(\Delta\) denote the change from
\((U,M_\leftarrow)\) to \((U_*,M_*)\) and put \(E_j=\|\Delta M^j(R,\cdot)\|_{C_Z^1}\).
By \eqref{connection:eq71}--\eqref{connection:eq73} and the bound on \(c\), we have
\[
 |\Delta U|+|\partial_y\Delta U|+|\partial_Z\Delta U|\lesssim A_\theta\mu^8,
 \qquad E_j\lesssim D_j\mu^8,
\]
where the \(D_j\) are given in \eqref{connection:eq59}. On this interval, as in Appendix~\ref{app:moment-defects},
\[
 R\asymp R_\theta,\qquad RF\asymp\sqrt R\,A_\theta,\qquad
 |U|+\frac{\|M_\leftarrow^z\|_{C_Z^1}}{R}\lesssim A_\theta.
\]
We separate the linear and quadratic terms in \eqref{pr:moment-inertia}--\eqref{pr:shear},
including \(\mathcal S\) in the linear part. Since \(\Delta P=\Delta M^p\), we obtain
\[
\begin{aligned}
 \frac{|\Delta\mathcal T_{\rm lin}|}{RF}
 &\lesssim \frac1{A_\theta}\left(
 |\Delta U|+\frac{|\partial_y\Delta U|}{R}
 +\frac{E_\theta}{R^{3/2}}+\frac{E_z}{R}\right)
 \lesssim\mu^8,\\
 \frac{|\Delta\mathcal T_{\rm quad}|}{RF}
 &\lesssim |\Delta U|+\frac{E_z}{R}
 +\frac1{A_\theta}\left(\frac{E_{\theta z}}{R^{3/2}}
 +\frac{E_{z\theta}}{R}+E_p\right)
 \lesssim A_\theta\mu^8.
\end{aligned}
\]
The first two terms on the right in the second estimate come from the products
of \(U\) with \(M^z\) and \(\partial_Z M^z\).
By \eqref{connection:eq40} and \eqref{connection:eq52},
\(|\mathcal T|/(RF)\ge D/(2R)\ge c\mu\). Thus the direction of \(\mathcal T\) changes by \(O(\mu^7)\).
The shears change by \(O(\mu^8)\). Since \(\kappa-2\ge c\mu\) and
\(\tan\alpha<3/4<9/10<\tan\vartheta\) by Proposition~\ref{middle:profile-cone}\textup{(iii)}, the strict cone persists.

Since the \(V_j\) vanish to the right of \(I_0\), \eqref{connection:eq71}
gives \(\|(U_*-U)/W_e\|_{C^3}\le C\varepsilon\) there. Near \(R_{\rm ex}\),
\eqref{fin:gaussian-primitive} and \(R\partial_R=-\partial_{d_{\rm ex}}\) give
\[
 \|M_*^j-M_\leftarrow^j\|_{C_Z^1}\le C\varepsilon W_e d_{\rm ex}^3,\qquad
 |R\partial_R(U_*-U)|\le C\varepsilon W_e d_{\rm ex}^{-3}.
\]
By \eqref{pr:moment-inertia} and \eqref{pr:shear} the error in the
stress is at most $C\varepsilon W_e d_{\rm ex}^{-3}$. The same factor
$W_e d_{\rm ex}^{-3}$ occurs in the lower bound \eqref{connection:eq53}.
Thus the relative error is $O(\varepsilon)$ all the way to the right
end. On the remaining compact interval we use continuity.
We choose $\varepsilon$ sufficiently small after fixing the profile,
$N$ and the strict margins in the cone conditions.

\begin{lemma}[Linear independence from the exterior data]\label{result:4.11}
Suppose that $(U^\theta,U^z)$ is smooth on
$[R_{\rm ac},R_{\rm ex}]\times[-1,1]$, analytic in $R$ for
$R_{\rm ac}<R<R_{\rm ex}$ and agrees with the mixed exterior to all
orders at $R_{\rm ex}$. On any fixed open interval compactly contained
in \((R_{\rm ac},R_{\rm ex})\), the four functions
\begin{equation}\label{connection:eq72}
 \sqrt{2R},\qquad\sqrt{2R}U^z,\qquad-U^\theta,\qquad U^\theta/R
\end{equation}
and the five vector rows in \eqref{rr:rows} each give a uniformly positive definite Gram matrix for \(|Z|\le1\),
with any fixed smooth nonnegative weight positive on an open subinterval.
\end{lemma}

\begin{proof}
Fix \(Z\). By analyticity in \(R\), a linear relation on an open subinterval holds on \((R_{\rm ac},R_{\rm ex})\).
All radial derivatives of the same combination of exterior functions then vanish at \(R_{\rm ex}\).
Since the exterior is analytic there, the relation holds for all \(R>0\). By \eqref{ue:heat-factor} and \(H_{\rm ex}(0)=1\),
the four functions in \eqref{connection:eq72} have nonzero leading coefficients at infinity, with respective powers
\(1/2,-\delta/2,-(1+\delta)/2,-(3+\delta)/2\). Since these powers are distinct, all four coefficients in the relation vanish.
Now suppose that a linear combination of the five rows in \eqref{rr:rows} vanishes.
Looking at the first component, we see that all the coefficients except possibly
that of \(\omega_z\) vanish. But \(\omega_z=(0,1)\). Hence this coefficient also vanishes.
Since \(|Z|\le1\), the least eigenvalue of either Gram matrix has a positive minimum by continuity.
\end{proof}

\begin{theorem}[Connection to the exact mixed exterior]\label{result:4.13}
Let \(P_*\) be sufficiently large. We choose \(\mu\) as in \eqref{vfour:4.20}
and the other parameters as above. At \(R_{\rm ac}\) and
\(R_{\rm ex}=e^{1/\sqrt\mu}R_\theta\), we join \(U_*\) in \eqref{connection:eq73}
to the leading inner profile and the exact mixed exterior, respectively.
Then the resulting pair \((F,U^z)\) belongs to
\(\mathcal G^2([0,R_0]\times[-1,1])\) for every \(R_0>0\)
and is analytic in \(R\) for \(R_{\rm ac}<R<R_{\rm ex}\).
Its five moments at \(R_{\mathrm{ex}}\) are \eqref{ue:right-moments}. \(F,-\mathcal S^\theta\) have positive uniform lower and upper bounds on
\([R_{\mathrm{in}},R_{\mathrm{ex}}]\times[-1,1]\).
The leading stress
satisfies \eqref{intro:stress-bounds} and \eqref{intro:uniform-cone}
with the subscript $B$ omitted. More precisely, near $R_{\rm ex}$,
putting $d_{\rm ex}=\log(R_{\rm ex}/R)$ and $W_e=e^{-c_e/d_{\rm ex}^2}$,
one has
\[
 \frac{U_*-U_{\rm ex}}{W_e}\in \mathcal G^2,\qquad
 \mathcal T=W_e d_{\rm ex}^{-3} A_e,\qquad A_e\in \mathcal G^2,\quad A_e^\theta(0,Z)>0.
\]
In particular,
\begin{equation}\label{connection:eq74}
 |\mathcal T|\ge cd_{\rm ex}^{-3}e^{-c_e/d_{\rm ex}^2},\qquad
 |(R\partial_R)^i\partial_Z^k\mathcal T|\le C_{ik}d_{\rm ex}^{-3i-3}e^{-c_e/d_{\rm ex}^2},
 \qquad c_e=\gamma/\mu.
\end{equation}
On every fixed nonempty open window in \((R_{\mathrm{ac}},R_{\mathrm{ex}})\),
the five-moment and four-angular-moment Gram matrices have inverse bounds
uniform in \(Z\) and independent of the physical scale.
\end{theorem}

\begin{proof}
By \eqref{connection:eq73}, the five moments at \(R_{\rm ex}\) agree with the prescribed values. Hence Lemma~\ref{pr:matching}
gives the exact exterior. Since the derivatives agree to all orders at both endpoints, the \(\mathcal G^2\) bounds hold
across both joins. The inner edge is unchanged. At the outer edge, integrating backward from
the common moment values, we obtain
\[
 \frac{M_*^j-M_{\rm ex}^j}{W_e d_{\rm ex}^3}\in \mathcal G^2
\]
by \eqref{fin:gaussian-smooth-quotient}. Since \(d_{\rm ex}^3\partial_{d_{\rm ex}}W_e=2c_eW_e\), subtracting the exterior identities
in \eqref{pr:moment-inertia} and \eqref{pr:shear} gives \(d_{\rm ex}^3\mathcal T/W_e\in\mathcal G^2\). By \eqref{connection:eq53} and the relative estimate above,
\(A_e^\theta(0,Z)>0\). Thus \eqref{connection:eq74} holds and the unit stress direction extends to the outer edge in \(\mathcal G^2\).
The remaining bounds follow by compactness. For the two Gram matrices we apply Lemma~\ref{result:4.11}.
\end{proof}

\subsection{The exact background}\label{assembly:section}
Starting from Theorem~\ref{result:4.13}, we insert the exact core by a streamfunction, preserving incompressibility and the axial moment. Choose two open intervals
\begin{equation}\label{assembly:eq75}
 \overline I_1\cup\overline I_p\subset(R_{ac},R_{\mathrm{ex}}),\qquad\sup I_1<\inf I_p.
\end{equation}
We correct the four physical moments on $I_1$ and reserve $I_p$ for the three pulse defects. The Gaussian
weight is bounded away from zero on both closures. We fix the inverse bounds in Lemma~\ref{result:4.11} and
the cone margins before choosing $\lambda_*$.

Fix the preparation parameters, including $\delta>0$. Throughout this subsection put
\[
 \lambda=\lambda_0\widehat\lambda,\qquad 0<\lambda_0\le\lambda_*/8,\qquad
 1/8\le\widehat\lambda\le8,\qquad |Z|\le1.
\]
We take all $\mathcal G^2$ estimates jointly in $(\widehat\lambda,R,Z)$, with one-sided derivatives at the boundary and constants independent of $\lambda_0$. We use \eqref{pr:cutoffs} to choose the cutoffs and Gram weights in $\mathcal G^2$.

\subsubsection{Core insertion and moment correction}\label{assembly:core-insertion}
Let $(u_c,p_c)$ be the exact core of Section~3.2.3 and put $\varsigma=\lambda^{2\delta}$. We regard $\lambda,R,Z$ as independent
variables. For $G=G(\lambda,R,Z)$ and $\beta=a\in\mathbb R$, the term $aG$ in \eqref{pr:chain-rules} becomes $(a+\lambda\partial_\lambda)G$. We
therefore set
\begin{equation}\label{assembly:eq76}
\begin{aligned}
 \mathcal T_aG&=\frac{1}{1-\delta Z^2}\bigg[-\frac{1}{2}(a+\lambda\partial_\lambda)G+\frac{1-\delta}{2}Z\partial_ZG+R\partial_RG\bigg],\\
 \mathcal Z_aG&=\frac{1}{1-\delta Z^2}\big[Z(a+\lambda\partial_\lambda)G+(1-Z^2)\partial_ZG-2ZR\partial_RG\big].
\end{aligned}
\end{equation}
In particular, $\partial_z(\lambda^aG)=\lambda^{a-1+\delta}\mathcal Z_aG$. Applying this identity twice, we obtain
\begin{equation}\label{assembly:eq77}
 \partial^2_z(\lambda^aG)=\lambda^{a-2+2\delta}\mathcal Z_{a-1+\delta}\mathcal Z_aG.
\end{equation}
On functions of $\varsigma$, one has $\lambda\partial_\lambda=2\delta\varsigma\partial_{\varsigma}$. We write $O_m(\varsigma)$ for a quantity bounded by $C_m\varsigma$ after at
most $m$ applications of $\lambda\partial_\lambda,R\partial_R,\partial_Z$ in any order. On a fixed closed annulus in $R>0$, we may
equivalently use $\partial_R$ in place of $R\partial_R$.

By \eqref{vfour:3.60}, the difference between each normalized core field in \eqref{ex:normalized} and its value at $\varsigma=0$,
divided by $\varsigma$, is holomorphic across $\varsigma=0$. Since $\varsigma=\lambda_0^{2\delta}\widehat\lambda^{2\delta}$, these quotients are uniformly analytic
in $(\widehat\lambda,R,Z)$ on smaller neighborhoods. We denote the leading core on $R\le4.1/\Lambda$ by $(u_{c,(0)},p_{c,(0)})$.

As in the derivation of \eqref{pr:radial}, put $r\Psi=\int_0^r su^z\,ds$ and $u^r=-\partial_z\Psi$.
Choose $R_{\mathrm{in}}<R_c<R_{ac}$ and a $\mathcal G^2$ cutoff $\chi_c(R)$ equal to one near $[0,R_{\mathrm{in}}]$ and supported in $[0,R_c)$.
Choose a $\mathcal G^2$ cutoff $\chi_h(R)$ equal to zero near the core and one on the terminal collar and exterior.
We take both cutoffs in $\mathcal G^2$ and the
transition of $\chi_h$ disjoint from $I_1\cup I_p$. Put
\begin{equation}\label{assembly:eq78}
\begin{aligned}
 \Psi_*&=\Psi_{(0)}+\chi_c(\Psi_c-\Psi_{c,(0)}),\\
 u^\theta_*&=u^\theta_{(0)}+\chi_c(u^\theta_c-u^\theta_{c,(0)}),\qquad p_*=p_{(0)}+\chi_c(p_c-p_{c,(0)})-\frac{\chi_h(R)}{2r^2},\\
 u^z_*&=(\partial_r+r^{-1})\Psi_*,\qquad u^r_*=-\partial_z\Psi_*.
\end{aligned}
\end{equation}
Since $r\Psi$ vanishes at the axis, we have
\begin{equation}\label{assembly:eq79}
 \int_0^r s(u^z_*-u^z_{(0)})\,ds=r\chi_c(\Psi_c-\Psi_{c,(0)}).
\end{equation}
In particular the left hand side is zero for $R\ge R_c$.
Differentiating the first equation in \eqref{assembly:eq78}, one has
\begin{equation}\label{assembly:eq80}
\begin{aligned}
 u^z_*-u^z_{(0)}&=\chi_c(u^z_c-u^z_{c,(0)})+(\partial_r\chi_c)(\Psi_c-\Psi_{c,(0)}),\\
 u^r_*-u^r_{(0)}&=\chi_c(u^r_c-u^r_{c,(0)})-(\partial_z\chi_c)(\Psi_c-\Psi_{c,(0)}).
\end{aligned}
\end{equation}
Thus $\Div u_*=0$. For $R\le R_{\rm in}$ we have the exact core,
and for $R\ge R_{\rm ex}$ we have \eqref{ue:physical}.
By \eqref{vfour:3.61}, the normalized velocities change by $O_m(\varsigma)$.
Since $\chi_h$ vanishes near $R=0$, the extra term $-\varsigma\chi_h/(4R)$
in the normalized pressure is also $O_m(\varsigma)$ on fixed $R$-intervals.
By Theorem~\ref{result:4.13} and \eqref{assembly:eq78}--\eqref{assembly:eq80},
the normalized fields $\lambda u_*^r$, $\lambda^{1+\delta}u_*^\theta$,
$\lambda^{1+\delta}u_*^z$ and $\lambda^{2+2\delta}p_*$
are uniformly $\mathcal G^2$ on the closed stress annulus.

Let $\mathsf T_{(0)}=\lambda^{-2-\delta}\mathcal T_{(0)}$ and put $E_*=\NS(u_*,p_*)+\mathcal D\mathsf T_{(0)}$. Using \eqref{pr:leading-residual}, the exact core equations
and \eqref{assembly:eq77}, we obtain on the fixed stress annulus
\begin{equation}\label{assembly:eq81}
 \lambda^{3+\delta}E^\theta_*=O_m(\varsigma),\qquad\lambda^{3+\delta}E^z_*=O_m(\varsigma),\qquad\lambda^{3+2\delta}E^r_*=O_m(\varsigma).
\end{equation}
By \eqref{pr:leading-residual}, the normalized leading residual is $O_m(\varsigma)$. The increments in \eqref{assembly:eq78}--\eqref{assembly:eq80} preserve this
bound since $L_\delta\ge1-\delta$. By \eqref{assembly:eq76}--\eqref{assembly:eq77} and $\lambda\partial_\lambda=\widehat\lambda\partial_{\widehat\lambda}$, the three normalized residuals
$\lambda^{3+\delta}E_*^\theta$, $\lambda^{3+\delta}E_*^z$ and $\lambda^{3+2\delta}E_*^r$
are uniformly $\mathcal G^2$ in $(\widehat\lambda,R,Z)$. We have $E_*=0$ for $R\le R_{\rm in}$ and $R\ge R_{\rm ex}$.

\paragraph{Physical moments.}
Let $(u,p)$ be smooth and axisymmetric, with $\Div u=0$, and agree with the
mixed exterior for large $r$. For fixed $(t,z)$, we define
\begin{equation}\label{assembly:eq82}
\begin{aligned}
 m_1(u,p)&=\int_0^\infty \big(ru^z-2^{\delta/2}\sqrt{1+\epsilon_{\mathrm{em}}}h_{\infty}r^{-\delta}\big)\,dr,\\
 m_2(u,p)&=\int_0^\infty \big(r^2u^\theta-2^{(1+\delta)/2}h_{\infty}r^{1-\delta}\big)\,dr,\\
 m_3(u,p)&=\int_0^\infty \NS^r(u,p)\,dr,\\
 m_4(u,p)&=\int_0^\infty \big(r^2u^\theta u^z-2^{\delta+1/2}\sqrt{1+\epsilon_{\mathrm{em}}}h^2_{\infty}r^{-2\delta}\big)\,dr,\\
 m_5(u,p)&=\lim_{b\to\infty}\bigg\{\int^b_0r\Big((u^z)^2+p+\frac{r}{2}\NS^r(u,p)\Big)\,dr+\frac{1}{2}\log b\bigg\}.
\end{aligned}
\end{equation}
Since $0<\delta<1/2$, the powers subtracted in \eqref{assembly:eq82} are integrable at $r=0$. At infinity, the
remainder in each tangential velocity is smaller than the leading term by a factor $O(r^{-2})$, and
$p=-1/(2r^2)+O(r^{-2-2\delta})$. Thus the finite parts and their derivatives of any fixed order in $(t,z)$
converge uniformly on compact sets.

Let $\mathsf T$ be a smooth stress supported in an annulus.
For $E=\NS(u,p)+\mathcal D\mathsf T$ we claim that
\begin{equation}\label{assembly:eq83}
\begin{aligned}
 \int_0^\infty E^r\,dr&=m_3,\\
 \int_0^\infty r^2E^\theta\,dr&=(\partial_t-\partial^2_z)m_2+\partial_zm_4,\\
 \int_0^\infty rE^z\,dr+\frac{1}{2}\partial_z\int_0^\infty r^2E^r\,dr&=(\partial_t-\partial^2_z)m_1+\partial_zm_5.
\end{aligned}
\end{equation}
Indeed, $\mathcal D\mathsf T$ has no radial component, which proves
the first identity. For the other two, multiplying the angular
equation by $r^2$ and the axial equation by $r$ and using $\Div u=0$,
one obtains
\begin{equation}\label{assembly:eq84}
\begin{aligned}
 r^2\NS^\theta&=\partial_t(r^2u^\theta)+\partial_r(r^2u^ru^\theta)+\partial_z(r^2u^zu^\theta)\\
 &\qquad{}-\partial_r(r^2\partial_ru^\theta-ru^\theta)-\partial^2_z(r^2u^\theta),\\
 r\NS^z&=\partial_t(ru^z)+\partial_r(ru^ru^z)+\partial_z\big(r((u^z)^2+p)\big)\\
 &\qquad{}-\partial_r(r\partial_ru^z)-\partial^2_z(ru^z).
\end{aligned}
\end{equation}
Integrating in $r$, there are no boundary terms at $r=0$ by regularity.
At infinity the radial fluxes in the two equations are $O(r^{-\delta})$
and $O(r^{-1-\delta})$, respectively. The stress gives no boundary terms either.
Since the terms subtracted in \eqref{assembly:eq82} are independent of $t,z$,
we obtain the second identity in \eqref{assembly:eq83}.
To obtain the last one, we add
$\tfrac12\partial_z\int_0^\infty r^2 E^r\,dr$ to both sides of the integrated
axial equation and use the definition of $m_5$.

For the mixed exterior the required values are
\begin{equation}\label{assembly:eq85}
 m_1=z,\qquad m_2=m_3=m_4=m_5=0.
\end{equation}
We have already obtained the first equality. Indeed, by
\eqref{assembly:eq79} the integral defining the axial primitive agrees
with that of the leading profile for $R\ge R_c$. In taking the finite
part only the term $+Z$ in \eqref{ue:right-moments} remains.
Thus by the identity preceding \eqref{pr:radial},
\[
 m_1(u_*,p_*)=\lambda^{1-\delta}Z=z .
\]
For the other four moments we put
$\varepsilon_\lambda=\varsigma(1+|\log\lambda|)$, $0<\lambda\le1$.
We shall prove that
\begin{equation}\label{assembly:eq86}
 \big(\lambda^{-2+\delta}m_2,\lambda^{2+2\delta}m_3,\lambda^{-1+2\delta}m_4,\lambda^{2\delta}m_5\big)(u_*,p_*)=O_m(\varepsilon_\lambda).
\end{equation}
We first compute these quantities for the leading profile.
By the choice of $M^\theta$ and $M^{\theta z}$ in \eqref{ue:right-moments},
the two finite parts $m_2(u_{(0)},p_{(0)})$ and $m_4(u_{(0)},p_{(0)})$ vanish.
As for $m_5$, note that
\[
 (U^z)^2+P=\partial_R M^{z\theta}+\partial_R(RP),
\]
since $R\partial_RP=(U^\theta)^2/2$. Hence
\[
 \int_0^\infty r\big((u^z_{(0)})^2+p_{(0)}\big)\,dr=\lambda^{-2\delta}\big[M^{z\theta}(\infty,Z)+\lim_{R\to\infty}RP(R,Z)\big]=0.
\]
Here we have used $\delta>0$ to conclude that both terms in the bracket vanish.
By \eqref{assembly:eq78}--\eqref{assembly:eq80}, the correction in the core
changes the above three integrals by $O_m(\varsigma)$ after the rescaling
in \eqref{assembly:eq86}. The same is true of the integrals of $E_*^r$
in $m_3$ and $m_5$ by \eqref{assembly:eq81}.

It is the term $-\chi_h/(2r^2)$ in $p_*$ which gives rise to $|\log\lambda|$
in \eqref{assembly:eq86}. Indeed, splitting the integral at
$r=\lambda\sqrt{2R_{\rm ex}}$, one has
\[
 \lim_{b\to\infty}\left\{-\frac12\int_0^b\chi_h(r^2/(2\lambda^2))\frac{dr}r+\frac12\log b\right\}
 =\frac12\log\lambda+\frac14\left[\log(2R_{\mathrm{ex}})-\int_0^{R_{\mathrm{ex}}}\frac{\chi_h(R)}R\,dR\right].
\]
Multiplying by $\lambda^{2\delta}$ and applying $\lambda\partial_\lambda$
any fixed number of times, we obtain \eqref{assembly:eq86}.

After putting $r=\lambda\sqrt{2R}$, we integrate the terms containing
the core correction and $E_*^r$ over fixed intervals in $R$.
Thus for the uniform $\mathcal G^2$ estimates in $(\widehat\lambda,Z)$
it remains only to consider
\[
 \varsigma\log\lambda
 =\lambda_0^{2\delta}\widehat\lambda^{2\delta}(\log\lambda_0+\log\widehat\lambda).
\]
For fixed $\delta>0$, $\lambda_0^{2\delta}|\log\lambda_0|$ is bounded.
Thus $\varsigma\log\lambda$
is analytic in a fixed neighborhood of $[1/8,8]$ and bounded there
independently of $\lambda_0$ for each fixed $\delta>0$.

\paragraph{Four physical moment equations.}
Put $x=R/R_\theta$, $J_i=I_i/R_\theta$ for $i=1,p$, and $A=U^\theta_{(0)}(R_\theta,0)>0$. Write
$\varphi_0(x,Z)=U^\theta_{(0)}(R_\theta x,Z)/A$ and $\psi_0(x,Z)=U^z_{(0)}(R_\theta x,Z)/A$. Choose
$\rho_1\in \mathcal G^2$ positive on $J_1$ and zero outside $J_1$, with all derivatives zero at the endpoints. Choose
$0\le\rho_p\in \mathcal G_c^2(J_p)$ positive on an open subinterval. For a normalized pair $(\varphi,\psi)$, set
\begin{equation}\label{assembly:eq87}
 r_{\varphi,\psi}=(\sqrt{x},\varphi/x,\sqrt{x}\psi,\varphi)^T.
\end{equation}
For each $i=1,p$ we use the leading pair to fix the four test
functions, the Gram matrix and its lower bound as follows.
\begin{equation}\label{assembly:eq88}
 \xi_j=\rho_i(r_{\varphi_0,\psi_0})_j,\qquad G_i(Z)=\int_{J_i}\rho_ir_{\varphi_0,\psi_0}r^T_{\varphi_0,\psi_0}\,dx,\qquad g_i=\inf_{|Z|\le1}\lambda_{\min}(G_i(Z)).
\end{equation}

\begin{lemma}[Uniform four-row inverse]\label{assembly:uniform-inverse}
For $i=1,p$, $g_i>0$. If $(\varphi,\psi)$ is sufficiently
$C^0(J_i)$-close to $(\varphi_0,\psi_0)$ uniformly in $Z$, then
\begin{equation}\label{assembly:eq89}
 B_{j\ell}=\int_{J_i}(r_{\varphi,\psi})_j\xi_{\ell}\,dx
\end{equation}
satisfies $\|B^{-1}\|\le2/g_i$. To estimate the derivatives of $B^{-1}$ of order $m$,
we need only $g_i^{-1}$ and the bounds on the rows and the test functions up to order $m$.
Here we also allow products of $\lambda\partial_\lambda$ and $\partial_Z$.
\end{lemma}

\begin{proof}
By Lemma~\ref{result:4.11}, one has $g_i>0$ after the fixed change of scale.
Since $x$ is bounded away from zero on $J_i$, it follows from
\eqref{assembly:eq87}--\eqref{assembly:eq89} that
\[
 \|B-G_i\|\le C_i\big(\|\varphi-\varphi_0\|_\infty+
                  \|\psi-\psi_0\|_\infty\big).
\]
Taking the right-hand side less than $g_i/2$, we obtain $\|B^{-1}\|\le2/g_i$
by Lemma~\ref{pr:gram}. Differentiating $B^{-1}B=I$, one has
$D(B^{-1})=-B^{-1}(DB)B^{-1}$. The estimates of higher order follow by induction.
\end{proof}

In our case $B=G_1$. Indeed, since $R_c<R_{\rm ac}$, on $I_1$ we have
$\lambda^{1+\delta}(u^\theta_*,u^z_*)/A=(\varphi_0,\psi_0)$. We take
\begin{equation}\label{assembly:eq90}
 w^\theta=\lambda^{-1-\delta}Ah(x,\lambda,Z),\qquad h=\sum^4_{j=1}b_j(\lambda,Z)\xi_j(x,Z),\qquad u_B=u_*+w^\theta e_\theta.
\end{equation}
Keeping $u_*^r,u_*^z,p_*$ fixed, we still have $m_1=z$.
To make the other four moments zero, it suffices by \eqref{assembly:eq82} to solve
\begin{equation}\label{assembly:eq91}
\begin{aligned}
 \int_0^\infty r^2w^\theta\,dr&=-m_2(u_*,p_*),\\
 \int_0^\infty \frac{2u^\theta_*w^\theta+(w^\theta)^2}{r}\,dr&=m_3(u_*,p_*),\\
 \int_0^\infty r^2u^z_*w^\theta\,dr&=-m_4(u_*,p_*),\\
 \int_0^\infty r[2u^\theta_*w^\theta+(w^\theta)^2]\,dr&=2m_5(u_*,p_*).
\end{aligned}
\end{equation}
Indeed, in $\NS^r$ only the term $-(u^\theta)^2/r$ changes.
Its increment is $-[2u_*^\theta w^\theta+(w^\theta)^2]/r$.
Integrating this increment with weights $1$ and $r^2/2$ gives the second
and fourth equations, respectively. In the normalized variables the system reads
$Bb+N(b)=d$, where for $i=1,p$,
\begin{equation}\label{assembly:eq92}
 N(b)=\bigg(0,\frac{1}{2}\int_{J_i}\frac{h^2}{x}\,dx,0,\frac{1}{2}\int_{J_i}h^2\,dx\bigg)^T.
\end{equation}
For the background correction we take $i=1$ and obtain
\begin{equation}\label{assembly:eq93}
 d=\Bigg(-\frac{\lambda^{-2+\delta}m_2}{\sqrt{2}R^{3/2}_\theta A},\frac{\lambda^{2+2\delta}m_3}{A^2},-\frac{\lambda^{-1+2\delta}m_4}{\sqrt{2}R^{3/2}_\theta A^2},\frac{\lambda^{2\delta}m_5}{R_\theta A^2}\Bigg)^T.
\end{equation}
Here $r\,dr=\lambda^2\,dR$ and $r^2\,dr=\lambda^3\sqrt{2R}\,dR$.
We have divided the last equation in \eqref{assembly:eq91} by two.

We first fix $C_Q$ and then take $\varrho$ small, using the Euclidean norm.
We require that
\begin{equation}\label{assembly:eq94}
\begin{gathered}
 L_B=\sup_{|Z|\le1}\| B(Z)^{-1}\|,\qquad|N(b)|\le C_Q|b|^2,\qquad\| D_bN(b)\|\le2C_Q|b|,\\
 4L_BC_Q\varrho\le1,\qquad|d|\le\frac{\varrho}{2L_B}.
\end{gathered}
\end{equation}
The last inequality in \eqref{assembly:eq94} holds for $\lambda_*$ sufficiently small by
\eqref{assembly:eq86}. In fact, for $|b|\le\varrho$ we have
\[
 |B^{-1}(d-N(b))|\le L_B|d|+L_BC_Q\varrho^2\le 3\varrho/4,
 \qquad \|B^{-1}D_bN(b)\|\le2L_BC_Q\varrho\le1/2 .
\]
Hence $b=B^{-1}(d-N(b))$ has a unique solution in the ball.
As in Lemma~\ref{pr:quadratic},
$|b|\le2L_B|d|$ and $\|(B+D_bN)^{-1}\|\le2L_B$.

Let $D=\lambda\partial_\lambda$ or $\partial_Z$. Writing $N(b)=Q(b,b)$
and differentiating $Bb+N(b)=d$, we obtain
\[
 (B+D_bN)Db=Dd-(DB)b-(DQ)(b,b).
\]
Here $DQ$ denotes the derivative of the coefficients of $Q$, including the
dependence on the test functions in \eqref{assembly:eq92}.
Note that the coefficient of the highest derivative of $b$ is always $B+D_bN$.
Hence we lose no derivatives. By \eqref{assembly:eq86}, taking $\lambda_*$ small
enough, we have \eqref{assembly:eq94} and, by induction, $b=O_m(\varepsilon_\lambda)$
up to $Z=\pm1$.

The small solution is analytic in $(B,Q,d)$ by the implicit function theorem.
The neighborhoods can be chosen uniformly by the bound on $(B+D_bN)^{-1}$
and compactness of the closure of the parameter range. Here $B=G_1$, the test functions and the coefficients of $Q$ are all
$\mathcal G^2$, and we have already estimated $d$. Hence $b$ is uniformly $\mathcal G^2$ in
$(\widehat\lambda,Z)$ and $h$ in $(x,\widehat\lambda,Z)$. Thus
\begin{equation}\label{assembly:eq95}
\begin{gathered}
 m_1(u_B,p_*)=z,\qquad m_j(u_B,p_*)=0\quad(2\le j\le5),\\
 \lambda^{1+\delta}(u^\theta_B-u^\theta_{(0)},u^z_B-u^z_{(0)})=O_m(\varepsilon_\lambda),\qquad\lambda(u^r_B-u^r_{(0)})=O_m(\varepsilon_\lambda).
\end{gathered}
\end{equation}
Since $\operatorname{supp}_R w^\theta\subseteq\overline I_1$, the velocity is unchanged
in the core, in the exterior and on $I_p$.

\paragraph{Linearized swirl correction on $I_p$.}
On $I_p$, we use a pure swirl $be_\theta$ to preserve the angular velocity moment and cancel the linear parts of the three double-mean defects $P,J^{\theta z},J^{z\theta}$ of Section~6.2,
where $P=\int^{\infty}_0\langle f^r\rangle_{\theta,Y}\,dr$. Linearizing at $u_B$, we obtain
\begin{equation}\label{assembly:eq96}
 \int r^2b\,dr=0,\qquad2\int \frac{u^\theta_Bb}{r}\,dr=P,\qquad\int r^2u^z_Bb\,dr=-J^{\theta z},\qquad\int ru^\theta_Bb\,dr=J^{z\theta}.
\end{equation}
Indeed, the linearized radial force is $-2u^\theta_Bb/r$, so the radial defect changes by $-P$. Writing $b$ as a
linear combination of the $\xi_\ell$ and dividing each equation by its positive scale factor, we obtain the
matrix in \eqref{assembly:eq89} with $i=p$.

\subsubsection{Pressure, stress and edge estimates}\label{assembly:pressure-stress}
It remains to determine the pressure and the stress. We keep $u_B$ fixed and put
\begin{equation}\label{assembly:eq97}
 E=\NS(u_B,p_*)+\mathcal D\mathsf T_{(0)}.
\end{equation}
We have $E=0$ for $R\le R_{\rm in}$ and $R\ge R_{\rm ex}$ since
in both regions we have exact solutions. Also $E$ is smooth and
satisfies \eqref{assembly:eq81} with $\varepsilon_\lambda$ in place
of $\varsigma$ by \eqref{assembly:eq95}. By \eqref{assembly:eq95} we have
$m_2=m_3=m_4=m_5=0$ and $m_1=z$. In particular,
$(\partial_t-\partial_z^2)z=0$.
Hence, by \eqref{assembly:eq83}, one has
$\int_0^\infty E^r\,dr=\int_0^\infty r^2E^\theta\,dr=0$ and
\begin{equation}\label{assembly:eq98}
 \int_0^\infty rE^z\,dr+\frac{1}{2}\partial_z\int_0^\infty r^2E^r\,dr=0.
\end{equation}
We first choose $q$ so that $\partial_rq=-E^r$. Then the axial component becomes $E^z+\partial_zq$. At fixed $(t,z)$,
we set $p_B=p_*+q$ and $\mathsf T_B=\mathsf T_{(0)}+\Delta\mathsf T$, where
\begin{equation}\label{assembly:eq99}
\begin{alignedat}{2}
 q&=-\int_0^r E^r\,ds&&=\int_r^\infty E^r\,ds,\\
 \Delta\mathsf T^\theta&=-\frac1{r^2}\int_0^r s^2E^\theta\,ds&&=\frac1{r^2}\int_r^\infty s^2E^\theta\,ds,\\
 \Delta\mathsf T^z&=-\frac1r\int_0^r s(E^z+\partial_zq)\,ds&&=\frac1r\int_r^\infty s(E^z+\partial_zq)\,ds.
\end{alignedat}
\end{equation}
For $q$ and $\Delta\mathsf T^\theta$ the two expressions in each line
agree by the two vanishing integrals preceding \eqref{assembly:eq98}.
For $\Delta\mathsf T^z$ we first substitute
$q(r)=\int_r^\infty E^r(s)\,ds$. Using Fubini's theorem, one has
\begin{equation}\label{assembly:eq100}
 \int_0^\infty rq\,dr=\frac{1}{2}\int_0^\infty r^2E^r\,dr.
\end{equation}
Thus \eqref{assembly:eq98} says precisely that
$\int_0^\infty r(E^z+\partial_zq)\,dr=0$. This proves the last
equality in \eqref{assembly:eq99}. Using the integrals from zero
at the inner end and those from infinity at the outer end, we see
that $q,\Delta\mathsf T$ vanish off the annulus.
Differentiating in $r$ and using \eqref{assembly:eq97}, we obtain
\begin{equation}\label{assembly:eq101}
 \nabla\cdot u_B=0,\qquad\NS(u_B,p_B)=-\mathcal D\mathsf T_B.
\end{equation}
Adding $q$ to $p_*$ changes $m_3$ by $\int_0^\infty\partial_rq\,dr=0$.
For $m_5$, integrating by parts, one has
\[
 m_5(u_B,p_B)-m_5(u_B,p_*)=\int_0^\infty (rq+r^2\partial_rq/2)\,dr=0.
\]
Hence \eqref{assembly:eq95} holds also for $(u_B,p_B)$.

Changing variables to $r=\lambda\sqrt{2R}$ in \eqref{assembly:eq99} and using \eqref{assembly:eq76} and \eqref{assembly:eq81}, one has $q=\lambda^{-2-2\delta}O_m(\varepsilon_\lambda)$
and $\partial_zq=\lambda^{-3-\delta}O_m(\varepsilon_\lambda)$. Using these bounds in \eqref{assembly:eq99} and \eqref{assembly:eq78} for $p_*-p_{(0)}$, we obtain
\begin{equation}\label{assembly:eq102}
 \lambda^{2+2\delta}(p_B-p_{(0)})=O_m(\varepsilon_\lambda),\qquad\lambda^{2+\delta}\Delta\mathsf T=O_m(\varepsilon_\lambda).
\end{equation}
Since $R_{\mathrm{in}}>0$, the kernels in \eqref{assembly:eq99} are analytic on the closed $R$ interval. By \eqref{assembly:eq76} and the Gevrey
bounds for the normalized fields in \eqref{assembly:eq97}, both left-hand sides of \eqref{assembly:eq102} are uniformly $\mathcal G^2$.

\paragraph{Relative estimates at the inner edge.}
Since $\mathcal T_{(0)}$ vanishes at $R_{\rm in}$, we need to estimate $\lambda^{2+\delta}\Delta\mathsf T$
relative to $\mathcal T_{(0)}$. Let $K$ be given by \eqref{vfour:3.64}. We take $y_0<1/(2C_*K^{100})$ sufficiently small so that
$\chi_c=1$, $\chi_h=0$ and $R<R_{\rm ac}$ for $0\le y=\log(R/R_{\rm in})\le y_0$. With $\chi_b$ as in \eqref{vfour:3.69}, put $\omega_a=1-\chi_b$.
Clearly, $\omega_a(0)=0$ and
\begin{equation}\label{assembly:eq103}
\begin{gathered}
 \omega_a'\ge0,\qquad\omega_a\asymp e^{-1/(C^2_*K^{200}y^2)},\qquad|\partial^j_y\omega_a|\le C_j\omega_a y^{-q_j},\\
 \int_0^y (\omega_a+\omega_a')(s)\,ds\le(1+y_0)\omega_a(y).
\end{gathered}
\end{equation}
Let $c_{\mathrm{in}}=(C_*^2K^{200})^{-1}$ and $W_i=e^{-c_{\mathrm{in}}/y^2}$. Then $\omega_a/W_i$ is positive and $\mathcal G^2$ up to $y=0$. One derives
from \eqref{vfour:3.77} and the estimates following it that $|\mathcal T_{(0)}|\asymp\omega_a$ and $\mathcal T_{(0)}/W_i\in\mathcal G^2$.

Let $d=u_{(0)}-u_{c,(0)}$. We claim that for
$d_n=\lambda d^r,\lambda^{1+\delta}d^\theta$ or $\lambda^{1+\delta}d^z$,
one has, for every $k\ge0$,
\begin{equation}\label{assembly:eq104}
 |\partial^k_Zd_n|\le C_k\int_0^y \omega_a(s)\,ds,\qquad|\partial_y\partial^k_Zd_n|\le C_k\omega_a,\qquad|\partial^2_y\partial^k_Zd_n|\le C_k(\omega_a+\omega_a').
\end{equation}
Indeed, for $d_n=\lambda^{1+\delta}d^\theta$ or $\lambda^{1+\delta}d^z$,
we have $d_n=y^3W_i A$ with $A\in\mathcal G^2$. Note that
\[
 \partial_y(y^3W_i)=(3y^2+2c_{\rm in})W_i,\qquad
 y^3W_i\asymp\int_0^y\omega_a(s)\,ds .
\]
Thus \eqref{assembly:eq104} follows from \eqref{assembly:eq103} and
\eqref{fin:gaussian-smooth-quotient}, since $\omega_a/W_i$ is positive
and smooth up to $y=0$. For the radial component, we use \eqref{pr:radial}
and note that the two axial moments agree at $R_{\rm in}$. Hence in taking
their difference we need only integrate the difference of the axial profiles
from $R_{\rm in}$ to $R$. Moreover, by \eqref{fin:gaussian-smooth-quotient}, one sees that
\eqref{assembly:eq104} holds also for $\lambda d^r$.

Let $h=u_c-u_{c,(0)}$. Near $R_{\rm in}$, one has
$\chi_c=1$, $\chi_h=w^\theta=0$. Thus, by \eqref{assembly:eq78},
\[
 u_B-u_c=u_{(0)}-u_{c,(0)}=d,\qquad p_*-p_c=p_{(0)}-p_{c,(0)}.
\]
Writing $u_B=u_c+d$ and $u_{(0)}=u_{c,(0)}+d$, we see that the term
$(d\cdot\nabla)d$ is the same in both equations. Hence, using
$\NS(u_c,p_c)=0$ in \eqref{assembly:eq97}, one obtains
\begin{equation}\label{assembly:eq105}
 E=\NS(u_{(0)},p_{(0)})+\mathcal D\mathsf T_{(0)}-\NS(u_{c,(0)},p_{c,(0)})+(h\cdot\nabla)d+(d\cdot\nabla)h.
\end{equation}
By \eqref{pr:leading-residual}, one can derive from the first three terms on the right
the expression
$-\partial_z^2(d^\theta,d^z)$ in the tangential equations.
For the radial equation, one first recalls that $\partial_RP=F^2$ for both leading
profiles. Thus, the pressure gradient cancels the centrifugal force
in each of the two leading equations. As for the mixed term, noting that
$\lambda^{2+\delta}h^\theta/r=O(\lambda^{2\delta})$ by \eqref{vfour:3.60},
we can write
\[
 -2h^\theta d^\theta/r
 =-2\lambda^{-3}(\lambda^{2-\delta}h^\theta/r)(\lambda^{1+\delta}d^\theta).
\]
The other terms in the radial equation are also of order $\lambda^{-3}$
and involve at most two derivatives in $y$.
Combining \eqref{vfour:3.61}, \eqref{assembly:eq76}--\eqref{assembly:eq77} and \eqref{assembly:eq104}, we obtain
\begin{equation}\label{assembly:eq106}
 \lambda^3|E^r|+\lambda^{3-\delta}(|E^\theta|+|E^z|)\le C(\omega_a+\omega_a').
\end{equation}
This also holds after any fixed composition of $\lambda\partial_\lambda$ and $\partial_Z$.

Set $P_c=\lambda^2q$. Changing variables $s=\lambda\sqrt{2\varrho}$ in \eqref{assembly:eq99} and using \eqref{assembly:eq103} and \eqref{assembly:eq106}, we obtain
\begin{equation}\label{assembly:eq107}
\begin{gathered}
 P_c=-\lambda^3\int^R_{R_{\mathrm{in}}}\,\frac{E^r(t,\lambda\sqrt{2\varrho},z)}{\sqrt{2\varrho}}\,d\varrho,\\
 |P_c|+|\lambda\partial_\lambda P_c|+|\partial_ZP_c|\le C\omega_a,\qquad|\partial_RP_c|\le C(\omega_a+\omega_a').
\end{gathered}
\end{equation}
By \eqref{assembly:eq76}, one has
\begin{equation}\label{assembly:eq108}
\begin{gathered}
 \partial_zq=\frac{\lambda^{-3+\delta}}{1-\delta Z^2}[-2ZP_c+Z\lambda\partial_\lambda P_c+(1-Z^2)\partial_ZP_c-2ZR\partial_RP_c],\\
 |\partial_zq|\le C\lambda^{-3+\delta}(\omega_a+\omega_a').
\end{gathered}
\end{equation}
Substituting \eqref{assembly:eq106} and \eqref{assembly:eq108} into \eqref{assembly:eq99} and using \eqref{assembly:eq103}, we obtain
\begin{equation}\label{assembly:eq109}
 |\lambda^{2+\delta}\Delta\mathsf T|\le C\varsigma\omega_a\le C\varsigma|\mathcal T_{(0)}|.
\end{equation}
For normalized derivatives of order at most $m$, the bound is $C_m\varsigma\omega_a y^{-q_m}$.

It remains to prove the uniform $\mathcal G^2$ bound for $\lambda^{2+\delta}\Delta\mathsf T/(\varsigma W_i)$ up to $y=0$. Since $W_i'=2c_{\rm in}y^{-3}W_i$,
two $y$ derivatives of $d_n$ leave a factor $y^{-3}W_i$ with a $\mathcal G^2$ coefficient. The same holds uniformly for
the normalized residuals in \eqref{assembly:eq106}. Applying \eqref{fin:gaussian-smooth-quotient} with $j=3$ in \eqref{assembly:eq107}, we obtain $P_c/W_i\in\mathcal G^2$
uniformly. By \eqref{assembly:eq108}, the same holds for $y^3\lambda^{3-\delta}\partial_z q/W_i$. Applying \eqref{fin:gaussian-smooth-quotient} once more in \eqref{assembly:eq99}, we
obtain the desired regularity. Finally, by \eqref{vfour:3.77} and \eqref{assembly:eq109}, $\mathcal T_B/W_i$ is uniformly $\mathcal G^2$ and bounded
away from zero for sufficiently small $\varsigma$.

\paragraph{Relative estimates at the outer edge.}
We now consider $R$ near $R_{\rm ex}$. Fix the parameters of the leading
profile, in particular $\delta>0$, and take $\lambda$ small.
Here $\chi_c=0$, $\chi_h=1$ and $w^\theta=0$. Hence by \eqref{assembly:eq78},
\begin{equation}\label{assembly:eq110}
\begin{gathered}
 u_B^\theta=\lambda^{-1-\delta}U^\theta,\quad u_B^z=\lambda^{-1-\delta}U^z,\quad u_B^r=\lambda^{-1}U^r,\quad p_*=\lambda^{-2-2\delta}P-\frac{1}{2r^2},\\
 \mathsf T_{(0)}=\lambda^{-2-\delta}\mathcal T,\qquad R=\frac{r^2}{2\lambda^2},\quad y=\log(R/R_{\mathrm{ex}}),\quad d_{\rm ex}=-y.
\end{gathered}
\end{equation}
Put $W_e=e^{-c_e/d_{\rm ex}^2}$, $c_e=\gamma/\mu$.
By Theorem~\ref{result:4.13}, both $(U^\theta-U^\theta_{\rm ex})/W_e$
and $(U^z-U^z_{\rm ex})/W_e$ are $\mathcal G^2$.
Note that $M^z=M^z_{\rm ex}$ at $R_{\rm ex}$. Hence
\[
 M^z(R,Z)-M^z_{\rm ex}(R,Z)
 =-\int_R^{R_{\rm ex}}(U^z-U^z_{\rm ex})(\rho,Z)\,d\rho .
\]
Then by \eqref{fin:gaussian-smooth-quotient}, one has
$(M^z-M^z_{\rm ex})/(W_e d_{\rm ex}^3)\in\mathcal G^2$.

Let $V=U^r-U^r_{\rm ex}$, where $U^r_{\rm ex}=-1/\sqrt{2R}$.
Subtracting \eqref{pr:radial} for the two profiles, we obtain
\begin{equation}\label{assembly:eq111}
 V=\frac{2ZR(U^z-U^z_{\mathrm{ex}})-[(1-\delta)Z+(1-Z^2)\partial_Z](M^z-M^z_{\mathrm{ex}})}{(1-\delta Z^2)\sqrt{2R}}.
\end{equation}
It follows that $V/W_e\in\mathcal G^2$ up to $d_{\rm ex}=0$.
At fixed $y,Z$, $V$ is independent of $\lambda$.
Since $\partial_r y=2/r$ at fixed $t,z$, one has
\begin{equation}\label{assembly:eq112}
 \left(\partial_r^2+\frac1r\partial_r-\frac1{r^2}\right)(\lambda^{-1}V)
 =\lambda^{-3}\left(\frac2R\partial_y^2V-\frac{V}{2R}\right).
\end{equation}
Subtracting the radial equation for the exact exterior and using $\partial_RP=(U^\theta)^2/(2R)$ to cancel the
centrifugal term, we derive from \eqref{assembly:eq76}--\eqref{assembly:eq77} and \eqref{assembly:eq112} that
\begin{equation}\label{assembly:eq113}
\begin{aligned}
 \lambda^3E^r&=\mathcal T_{-1}V+\sqrt{2/R}\{ U^r_{\mathrm{ex}}\partial_yV+(\partial_yU^r_{\mathrm{ex}})V+V\partial_yV\}+U^z\mathcal Z_{-1}V\\
 &\qquad{}-\frac{2}{R}\partial^2_yV+\frac{V}{2R}-\varsigma\mathcal Z_{-2+\delta}\mathcal Z_{-1}V.
\end{aligned}
\end{equation}
By \eqref{pr:leading-residual}, $(E^\theta,E^z)=-\partial^2_z(u^\theta_B,u^z_B)$. Since $u_{\rm ex}$ is independent of $z$, one derives from \eqref{assembly:eq77} that
\begin{equation}\label{assembly:eq114}
 \lambda^{3-\delta}\begin{pmatrix} E^\theta\\ E^z\end{pmatrix}=-\mathcal Z_{-2}\mathcal Z_{-1-\delta}\begin{pmatrix}U^\theta-U^\theta_{\mathrm{ex}}\\U^z-U^z_{\mathrm{ex}}\end{pmatrix}.
\end{equation}
Since $\partial_y W_e=-2c_ed_{\rm ex}^{-3}W_e$ and \eqref{assembly:eq113}--\eqref{assembly:eq114} involve at most two $y$ derivatives, we obtain
\begin{equation}\label{assembly:eq115}
 (\lambda^3E^r,\lambda^{3-\delta}E^\theta,\lambda^{3-\delta}E^z)=W_e d_{\rm ex}^{-6}B(d_{\rm ex},Z,\varsigma),\qquad B\in \mathcal G^2,\quad0\le\varsigma\le1.
\end{equation}
Recall that $P_c=\lambda^2q$. Integrating from $R_{\rm ex}$ in \eqref{assembly:eq99} and changing variables $s=\lambda\sqrt{2\varrho}$, we obtain
\begin{equation}\label{assembly:eq116}
 P_c=\lambda^3\int^{R_{\mathrm{ex}}}_R \frac{E^r(t,\lambda\sqrt{2\varrho},z)}{\sqrt{2\varrho}}\,d\varrho,\qquad\partial_yP_c=-\sqrt{R/2}\lambda^3E^r.
\end{equation}
Substituting \eqref{assembly:eq115} into \eqref{assembly:eq116} and applying \eqref{fin:gaussian-smooth-quotient} with $j=6$, we obtain
\begin{equation}\label{assembly:eq117}
 P_c=W_e d_{\rm ex}^{-3}B_p(d_{\rm ex},Z,\varsigma),\qquad\partial_yP_c=W_e d_{\rm ex}^{-6}\widetilde{B}_p(d_{\rm ex},Z,\varsigma),
\end{equation}
where $B_p,\widetilde B_p\in\mathcal G^2$. By \eqref{assembly:eq76}, one has
\begin{equation}\label{assembly:eq118}
 \partial_zq=\lambda^{-3+\delta}\mathcal Z_{-2}P_c,\qquad\mathcal Z_{-2}P_c=\frac{-2ZP_c+Z\lambda\partial_\lambda P_c+(1-Z^2)\partial_ZP_c-2Z\partial_yP_c}{1-\delta Z^2}.
\end{equation}
Hence $d_{\rm ex}^6\mathcal Z_{-2}P_c/W_e\in\mathcal G^2$ up to $d_{\rm ex}=0$ and $\varsigma=0$. Making the same change of variables in the
two stress integrals in \eqref{assembly:eq99}, we obtain
\begin{equation}\label{assembly:eq119}
\begin{aligned}
 \lambda^{2+\delta}\Delta\mathsf T^\theta&=\frac{\varsigma}{2R}\int^{R_{\mathrm{ex}}}_R \sqrt{2\varrho}\lambda^{3-\delta}E^\theta\,d\varrho,\\
 \lambda^{2+\delta}\Delta\mathsf T^z&=\frac{\varsigma}{\sqrt{2R}}\int^{R_{\mathrm{ex}}}_R (\lambda^{3-\delta}E^z+\mathcal Z_{-2}P_c)\,d\varrho.
\end{aligned}
\end{equation}
Applying \eqref{fin:gaussian-smooth-quotient} once more with $j=6$, we obtain
\begin{equation}\label{assembly:eq120}
 \lambda^{2+\delta}\Delta\mathsf T=\varsigma W_e d_{\rm ex}^{-3}A_1(d_{\rm ex},Z,\varsigma),\qquad A_1\in\mathcal G^2.
\end{equation}
Since $A_e^\theta(0,Z)>0$ for all $|Z|\le1$ by Theorem~\ref{result:4.13}, we have $|\lambda^{2+\delta}\Delta\mathsf T|\le C\varsigma|\mathcal T|$ near $R_{\rm ex}$. By
compactness, the same estimate holds on the rest of the collar. For sufficiently small $\varsigma$, one has
$|A_e+\varsigma A_1|\ge c>0$. Thus the unit direction of $\mathcal T_B$ extends to $R_{\rm ex}$ with uniform $\mathcal G^2$ bounds.
Differentiating \eqref{assembly:eq120}, we obtain
\begin{equation}\label{assembly:eq121}
 |\mathscr D^{\le m}(\lambda^{2+\delta}\Delta\mathsf T)|\le C_m\varsigma e^{-c_e/d_{\rm ex}^2}d_{\rm ex}^{-N_m}.
\end{equation}
By \eqref{assembly:eq117}, the same estimate holds for $\lambda^{2+2\delta}q=\varsigma P_c$. Consequently, $q$, $u_B-u_{\rm ex}$ and $\Delta\mathsf T$ vanish to
all orders at $R_{\rm ex}$ for every $0<\lambda\le\lambda_*$ and $|Z|\le1$.

\paragraph{Uniform admissibility and the choice of $\lambda_*$.}
Away from the two edges, $|\mathcal T_{(0)}|$ has a positive
lower bound. Combining \eqref{assembly:eq95}, \eqref{assembly:eq102}, \eqref{assembly:eq109} and \eqref{assembly:eq120}, we obtain
\begin{equation}\label{assembly:eq122}
 |\mathcal T_B-\mathcal T_{(0)}|\le C_{\mathrm{rel}}\varepsilon_\lambda|\mathcal T_{(0)}|,\qquad|F_B-F_{(0)}|+|\mathcal S_B-\mathcal S_{(0)}|\le C_{\mathrm{vel}}\varepsilon_\lambda.
\end{equation}
For $C_{\rm rel}\varepsilon_\lambda\le1/2$, it follows from
\eqref{assembly:eq122} that $|\mathcal T_B|\ge\tfrac12|\mathcal T_{(0)}|$.
At $R_{\rm in}$ we use \eqref{assembly:eq103} and \eqref{assembly:eq109},
and at $R_{\rm ex}$ we use \eqref{connection:eq74} and
\eqref{assembly:eq120}--\eqref{assembly:eq121}.
This proves \eqref{intro:stress-bounds} with $q_0=3$,
$c_{\rm in}=(C_*^2K^{200})^{-1}$ and $c_e=\gamma/\mu$ in \eqref{intro:edge-weight}.
In particular, $\mathcal T_B$ vanishes to all orders at both ends.

To verify \eqref{intro:uniform-cone}, recall that by Theorem~\ref{result:4.13}
each of the following quantities for the leading profile is bounded below by
some $c_0>0$ on $R_{\rm in}<R<R_{\rm ex}$.
\[
 \kappa-2,\qquad-\frac{\mathcal T}{|\mathcal T|}\cdot\frac{\mathcal S}{|\mathcal S|},\qquad1-\sqrt{\frac{\kappa-2}2}\bigg|\frac{\mathcal T\cdot\mathcal S^{\perp}}{\mathcal T\cdot\mathcal S}\bigg|.
\]
Since $F$ and $-\mathcal S^\theta$ are also bounded away from zero, these quantities are Lipschitz functions of
$(F,\mathcal S,\mathcal T/|\mathcal T|)$ in a fixed $\eta_{\rm cone}$-neighborhood of the leading data. Denote by $L_{\rm cone}$ a common Lipschitz
constant. By \eqref{assembly:eq122}, one has
\[
 \left|\frac{\mathcal T_B}{|\mathcal T_B|}-\frac{\mathcal T_{(0)}}{|\mathcal T_{(0)}|}\right|\le 4C_{\rm rel}\varepsilon_\lambda.
\]
We can now fix $\lambda_*$. Let $C_{\rm mom}$ be such that
$|d|\le C_{\rm mom}\varepsilon_\lambda$ in \eqref{assembly:eq94}.
Note that $\sup_{0<\lambda\le1}\lambda^\delta|\log\lambda|=1/(e\delta)$.
Thus $\varepsilon_\lambda\le(1+1/(e\delta))\lambda_*^\delta$ for
$0<\lambda\le\lambda_*\le1$. We require that
\begin{equation}\label{assembly:eq124}
\begin{gathered}
 \lambda_*\le1,\qquad\lambda^{2\delta}_*\le\varsigma_0/2,\\
 \bigg(1+\frac{1}{e\delta}\bigg)\lambda^{\delta}_*\le\min\bigg\{\frac{\varrho}{2L_BC_{\mathrm{mom}}},\frac{1}{2C_{\mathrm{rel}}},\frac{\min\{\eta_{\mathrm{cone}},c_0/(2L_{\mathrm{cone}})\}}{2(C_{\mathrm{vel}}\,+4C_{\mathrm{rel}})}\bigg\}.
\end{gathered}
\end{equation}
Then we have \eqref{assembly:eq94} and
$C_{\rm rel}\varepsilon_\lambda\le1/2$. Moreover, the change in each
of the three quantities above is at most
\[
 L_{\rm cone}(C_{\rm vel}+4C_{\rm rel})\varepsilon_\lambda\le c_0/2 .
\]
Hence \eqref{intro:uniform-cone} holds. Note that we have fixed $\lambda_*$
before choosing the order of differentiation. For a fixed order $m$, the above estimates involve only finitely many
derivatives of the profiles and cutoffs, the bounds in
Proposition~\ref{result:3.8} and Lemma~\ref{assembly:uniform-inverse},
and the estimates of the radial integrals.

\begin{proof}[Completion of Theorem~\ref{intro:background}]
We have proved (i) in Theorem~\ref{result:4.13}. For (ii), by
\eqref{assembly:eq78}, \eqref{assembly:eq95} and
\eqref{assembly:eq99}--\eqref{assembly:eq101}, we have obtained the
prescribed core and exterior and
\[
 \Div u_B=0,\qquad \NS(u_B,p_B)=-\mathcal D\mathsf T_B.
\]
For $\lambda_*$ as in \eqref{assembly:eq124}, we have also proved
\eqref{intro:stress-bounds}--\eqref{intro:uniform-cone}.

It remains to estimate the normalized velocity. In the core,
$\lambda\partial_\lambda=2\delta\varsigma\partial_\varsigma$.
Hence by Proposition~\ref{result:3.8}, the error in replacing the normalized
velocity by its leading term is $O_m(\varsigma)$. Besides, on the annulus, the
corresponding error is $O_m(\varepsilon_\lambda)$ by \eqref{assembly:eq95}.

For $R\ge R_{\rm ex}$ we have exactly the three profiles in
\eqref{ue:heat-factor}. Note that for $\xi=2L/R$,
\[
 R\partial_R\xi=-\xi,\qquad \partial_Z\xi=-4Z/R .
\]
Since $0\le\xi\le2/R_{\rm ex}$ and $H_{\rm ex}$ is smooth up to $\xi=0$
by Lemma~\ref{ue:regularized-tail}, applying $R\partial_R$ and $\partial_Z$
any fixed number of times to $H_{\rm ex}(2L/R)$, we obtain a uniform bound.
The profiles are independent of $\lambda$. Thus
\[
 U^\theta_{\rm ex},U^z_{\rm ex}=O_m(R^{-(1+\delta)/2}),\qquad
 U^r_{\rm ex}=O_m(R^{-1/2}).
\]
For $\lambda>0$ we have
$\det\partial(t,z)/\partial(\lambda,Z)=-2\lambda^{2-\delta}(1-\delta Z^2)\ne0$.
Hence the change of variables is locally analytic even at $Z=\pm1$,
and the fields on the annulus are locally $\mathcal G^2$ in space and time.
At $r=0$ we use \eqref{ex:normalized}. For $t=1$, $z=0$ and $r>0$,
we are in the exact exterior and the assertion follows from
Lemma~\ref{ue:regularized-tail}. The symmetric stress tensor is given by
\eqref{pr:tensor}.
\end{proof}

\subsubsection{Background estimates for the pulses}\label{assembly:band-section}
For the estimates of the pulses, we fix a band $1/2<2^k\lambda<2$ and put
\[
 \widehat R=2^{2k-1}r^2,\qquad \widehat Z=2^{(1-\delta)k}z,\qquad \widehat T=2^{2k}(1-t).
\]
In these variables we write
\begin{equation}\label{assembly:eq125}
\begin{gathered}
 \widehat{u}_B=2^{-(1+\delta)k}u_B,\qquad\widehat{F}_B=2^{-(2+\delta)k}u^\theta_B/r,\\
 \widehat S_B=2^{-(2+\delta)k}(r\partial_r(u^\theta_B/r),\partial_ru^z_B),\qquad\widehat T_B=2^{-(2+\delta)k}\mathsf T_B.
\end{gathered}
\end{equation}
We use the same factors for the leading terms. Note that
$\widehat R=(2^k\lambda)^2R$, $\widehat Z=(2^k\lambda)^{1-\delta}Z$
and $\widehat T=(2^k\lambda)^2L$. Hence on the fixed stress annulus
the derivatives in $\widehat T,\widehat R,\widehat Z$ are linear
combinations of $\lambda\partial_\lambda,R\partial_R,\partial_Z$
with coefficients bounded independently of $k$, since
$1/2<2^k\lambda<2$ and $L_\delta\ge1-\delta$. Since $\varepsilon_\lambda\le C(1+k)2^{-2\delta k}$, one derives from \eqref{assembly:eq95}, \eqref{assembly:eq102}, \eqref{assembly:eq109} and \eqref{assembly:eq120}--\eqref{assembly:eq122} that
\begin{equation}\label{assembly:eq126}
\begin{gathered}
 (\widehat{F}_B,\widehat{S}_B,\widehat{T}_B)=(\widehat{F}_{(0)},\widehat{S}_{(0)},\widehat{T}_{(0)})+O_{C^m}((1+k)2^{-2\delta k}),\\
 |\widehat{T}_B-\widehat{T}_{(0)}|\le C(1+k)2^{-2\delta k}|\widehat{T}_{(0)}|,\\
 \widehat{u}^r_B=O_{C^m}(2^{-\delta k}).
\end{gathered}
\end{equation}
For the last bound we used $u_B^r=\lambda^{-1}U_B^r$. Applying the inner and outer edge estimates following
\eqref{assembly:eq109} and in \eqref{assembly:eq121}, respectively, we further obtain
\[
 2^{-2(1+\delta)k}(\mathsf T_B-\mathsf T_{(0)})=O_{C^m}\big((1+k)2^{-3\delta k}\omega d_{\rm edge}^{-q_m}\big).
\]
Dividing by the square of the tangential velocity scale gives the additional factor $2^{-\delta k}$. For large
$k$, the rescaled fields satisfy \eqref{intro:uniform-cone} with a fixed margin.

\begin{proposition}[Uniform estimates for the background]\label{assembly:band-data}
Decreasing $\lambda_*$ in \eqref{assembly:eq124} if necessary, we have the following properties for $0<\lambda\le\lambda_*$.
\begin{enumerate}[label=\textup{(B\arabic*).},leftmargin=3.3em]
\item We have $\Div u_B=0$ and $\NS(u_B,p_B)=-\mathcal D\mathsf T_B$. Thus $E_B=0$. The axis data are given by
\eqref{intro:axis-data}, and for $R\ge R_{\rm ex}$ the fields agree with \eqref{ue:physical}. Away from $(1,0)$ the Cartesian fields are
locally $\mathcal G^2$ up to $t=1$. At the axis, $u_B^r/r,u_B^\theta/r,u_B^z,p_B$ are locally $\mathcal G^2$ in $(t,r^2,z)$.
\item On every bounded interval in $R$, the functions
\[
 U_B^r,\quad U_B^\theta,\quad U_B^z,\quad \lambda^{2+2\delta}p_B
\]
and all their fixed-order derivatives obtained by applying $\lambda\partial_\lambda,\sqrt{2R}\partial_R,\partial_Z$ are uniformly
bounded.
\item The stress is supported in $[R_{\rm in},R_{\rm ex}]$ in $R$, vanishes to all orders at both ends and satisfies
\eqref{intro:edge-weight}--\eqref{intro:stress-bounds}.
\item Both $F_B$ and $-\mathcal S_B^\theta$ have uniform positive upper and lower bounds on the closed annulus. On
its interior, \eqref{intro:uniform-cone} holds with a fixed $c_{\rm cone}>0$.
\item The tangential velocities on $I_p$ are unchanged. More precisely,
with $x=R/R_\theta$ one has
\[
 \frac{\lambda^{1+\delta}}{A}(u_B^\theta,u_B^z)=(\varphi_0(x,Z),\psi_0(x,Z)).
\]
The Gram matrix $G_p(Z)$ in \eqref{assembly:eq88} is uniformly positive definite for $|Z|\le1$.
\item \textit{Uniform Gevrey estimates.}
Put $\lambda=\lambda_0\widehat\lambda$, $0<\lambda_0\le\lambda_*/8$.
For
\[
 (\widehat\lambda,R,Z)\in [1/8,8]\times[R_{\mathrm{in}}/4,4R_{\mathrm{ex}}]\times[-1,1],
\]
let $G$ denote any one of the functions
\[
 U_B^r,\quad U_B^\theta,\quad U_B^z,\quad \lambda^{2+2\delta}p_B,\quad
 F_B,\quad\mathcal S_B,\quad\mathcal T_B .
\]
Then, with $C$ independent of $\lambda_0$ and $n$, one has
\[
 \|\partial_{\widehat\lambda}^{\,i}\partial_R^j\partial_Z^k G\|_\infty
 \le C^{n+1}(n!)^2,\qquad i+j+k=n.
\]
We have the same bounds for the fixed Gram data, the inverse matrices
and the normalized compensators on $I_1$ and $I_p$.

More precisely, let $y_i=\log(R/R_{\rm in})$ and
$d_{\rm ex}=\log(R_{\rm ex}/R)$. Near $R_{\rm in}$ and $R_{\rm ex}$,
respectively, one has
\begin{equation}\label{gev:edge-factors}
 \mathcal T_B=e^{-c_{\mathrm{in}}/y_i^2}A_{B,i},\qquad
 \mathcal T_B=e^{-c_e/d_{\rm ex}^2}d_{\rm ex}^{-3}A_{B,e},
\end{equation}
where $A_{B,i},A_{B,e}$ are uniformly $\mathcal G^2$ and
$|A_{B,i}|,|A_{B,e}|\ge c>0$. In particular,
\[
 \frac{d_{\rm ex}^3\mathcal T_B}{\omega},\qquad
 \frac{\mathcal T_B}{|\mathcal T_B|},\qquad
 \left|\frac{d_{\rm ex}^3\mathcal T_B}{\omega}\right|^{\pm1/2}
\]
extend to the closed annulus with uniform $\mathcal G^2$ bounds.
\end{enumerate}
\end{proposition}

\begin{proof}
We need only prove (B2), (B5) and (B6) in view of
Theorem~\ref{intro:background} and its proof.

For (B2), note that $\sqrt{2R}\partial_R=\partial_s$ if $s=\sqrt{2R}$.
By \eqref{ex:normalized}, near the axis the two components $U_B^r,U_B^\theta$
are $s$ times analytic functions of $s^2$, while $U_B^z$ and
$\lambda^{2+2\delta}p_B$ are analytic in $s^2$. Away from the axis we use
\eqref{assembly:eq95}, \eqref{assembly:eq102} and \eqref{ue:physical}.

On $I_p$ we have $\chi_c=w^\theta=0$. Hence by \eqref{assembly:eq78} and \eqref{assembly:eq90}, on $I_p$, one has
\[
 \lambda^{1+\delta}(u_B^\theta,u_B^z)=(U^\theta,U^z).
\]
In view of Lemma~\ref{assembly:uniform-inverse}, this proves (B5).

For (B6), it remains to consider $R<R_{\rm in}$ and $R>R_{\rm ex}$,
since we have proved the estimates on $[R_{\rm in},R_{\rm ex}]$
after \eqref{assembly:eq102}. In the core, we use Proposition~\ref{result:3.8}
with $\varsigma=\lambda_0^{2\delta}\widehat\lambda^{2\delta}$.
Note that $1/8\le\widehat\lambda\le8$. Hence we can take a fixed complex
neighborhood of this interval on which $\widehat\lambda^{2\delta}$ is
analytic and bounded. Taking $\lambda_*$ small, we can obtain the desired
estimates uniformly in $\lambda_0$.

In the exterior we only need to estimate $H_{\rm ex}(2L/R)$ by
\eqref{ue:heat-factor}. Since $2L/R$ is analytic for $R>0$, the assertion
follows from the bound on $H_{\rm ex}^{(n)}$ in the proof of
Lemma~\ref{ue:regularized-tail}. Since the derivatives from the two sides agree at both $R_{\rm in}$
and $R_{\rm ex}$, we have the same bounds on the whole interval.

By \eqref{assembly:eq88} the entries of $G_1,G_p$ are $\mathcal G^2$
in $Z$. By Lemma~\ref{assembly:uniform-inverse}, both determinants
are bounded below by the same positive constant. Thus by Cramer's
rule the entries of the two inverses are also $\mathcal G^2$, and
so are the normalized compensators.

It remains to estimate the quotient by $\omega$ near the two ends.
By the estimates following \eqref{assembly:eq109} and by
\eqref{assembly:eq120}, we have \eqref{gev:edge-factors}. Thus by
\eqref{intro:edge-weight},
\[
 \frac{d_{\rm ex}^3\mathcal T_B}{\omega}=
 \begin{cases}
 d_{\rm ex}^3 e^{c_e/d_{\rm ex}^2}A_{B,i}, & R\text{ near }R_{\rm in},\\[2mm]
 e^{c_{\rm in}/y_i^2}A_{B,e}, & R\text{ near }R_{\rm ex}.
 \end{cases}
\]
Note that the exponential factor in the first line is analytic at
$R_{\rm in}$ and that in the second line is analytic at $R_{\rm ex}$.
Thus the quotient is uniformly $\mathcal G^2$ and its length is bounded
below by a positive constant near both ends. On the remaining closed
interval the same conclusion follows from \eqref{assembly:eq122} and
\eqref{assembly:eq124} and the estimates on the annulus.
Dividing the quotient by its length, we obtain
$\mathcal T_B/|\mathcal T_B|$. Taking the square root of the length
and its reciprocal proves the last assertion in (B6).
\end{proof}

\section{Geometry and primary pulses}\label{s5:sec:5}
By \textup{(B1)}, \(\NS(u_B,p_B)=-\mathcal D\mathsf T_B\). Since the radial flux of a pulse \(w\) of zero angular mean contributes \(\mathcal D\langle w^r(w^\theta,w^z)\rangle_{\theta Y}\) to the mean tangential force, we use two pulse families to match this flux to \(\mathsf T_B\).

On each band \(\lambda\asymp 2^{-k}\), we use the scales
\[
 \varepsilon_k=2^{-\delta k},\quad U_k=2^{(1+\delta)k},\quad F_k=2^{(3+\delta)k},
 \qquad \tau_{\rm max}(k)\asymp\varepsilon_k^{-\nu}\quad (0<\nu<1/4).
\]
Here \(\varepsilon_k\) is small. The scales for \(u_B^{\rm tan}\) and \(\mathcal D\mathsf T_B\) are \(U_k\) and \(F_k\), and those for \(p_B\) and \(\mathsf T_B\) are \(U_k^2\) and \(U_k^2\varepsilon_k\).
Write \(\tau_{\rm max}=\tau_{\rm max}(k)\) as in \eqref{s5:eq:18}. By \eqref{s5:eq:56} the Gaussian envelope is centered at \(\tau_{\rm max}/2\) and has width comparable to \(\sqrt{\tau_{\rm max}}\).

We first separate the pulses on auxiliary covers. Let $W_0^{\rm pre}$ be their sum before we take the curl. We shall choose the
amplitudes so as to have, for $0<\lambda\le2^{-k_0}$,
\[
 \langle (W_0^{\rm pre})^r(W_0^{\rm pre})^{\theta,z}\rangle_{\theta Y}
 =\chi_{\rm ref}^2\mathsf T_B .
\]
See \eqref{s5:eq:68}. Thus except near the two ends we recover precisely
$\mathsf T_B$. We estimate in Corollary~\ref{s5:result:16} the error we make
in taking the curl.

\subsection{Coordinates, covers and coefficient domains}\label{s5:sec:5.1}
Let $\delta_0=10^{-5}$ and $k\ge k_0$, where $k_0$ is sufficiently large.
We leave the choice of $\ell$ and then of $\nu$ to
\eqref{gev:parameters} in Section~\ref{sec:finite-construction}.

For the time being we fix the order $m$ of differentiation. We write
$P_m(\tau_{\rm max})$ for $C_m(1+\tau_{\rm max})^{C_m}$, allowing $C_m$
to change from one inequality to another. The exponent is independent of
$\nu$. We write out separately the powers of $\varepsilon_k^{-\delta_0}$.
In Section~\ref{sec:unified} we shall also estimate the dependence on $m$.

\subsubsection{Similarity and band coordinates}\label{s5:sec:5.1.1}
For functions of \((R,Z,\lambda)\) we have \(\partial_j=(\partial_j\lambda)\partial_\lambda+(\partial_jR)\partial_R+(\partial_jZ)\partial_Z\), where the coefficients are given in \eqref{pr:derivatives}.

We use \((\widehat R,\widehat Z,\widehat T)\) from Section~\ref{assembly:band-section} and set
\begin{equation}\label{s5:eq:1}
 \widehat\lambda=2^k\lambda,\qquad \mathcal B_k=\{1/2<\widehat\lambda<2\}.
\end{equation}
Denote the closed band \(1/2\le\widehat\lambda\le2\) by \(\overline{\mathcal B}_k\). In these coordinates,
\begin{subequations}
\begin{equation}
\widehat R=\widehat\lambda^2 R,\qquad \widehat Z=\widehat\lambda^{1-\delta}Z,\qquad \widehat T=\widehat\lambda^2(1-Z^2).
\label{s5:eq:2a}
\end{equation}
We use the enlarged annular chart
\begin{equation}\label{s5:eq:2b}
  \frac18\le \widehat\lambda=2^k\lambda\le8,\qquad
  R_{\rm in}/4\le R\le4R_{\rm ex},\qquad |Z|\le11/10.
\end{equation}
\end{subequations}
On \eqref{s5:eq:2b} the absolute Jacobian of \((Z,\widehat\lambda)\mapsto(\widehat Z,\widehat T)\) is \(2\widehat\lambda^{2-\delta}(1-\delta Z^2)\), and \(\partial_R\widehat R=\widehat\lambda^2\). Since both are uniformly bounded above and away from zero in \(k\), the map \eqref{s5:eq:2a} and its inverse have uniform analytic bounds. For fixed \(k\) we obtain
\begin{equation}
2^{-k}\partial_r=\sqrt{2\widehat R}\,\partial_{\widehat R},\quad 2^{-(1-\delta)k}\partial_z=\partial_{\widehat Z},\quad 2^{-2k}\partial_t=-\partial_{\widehat T},\quad 2^{-k}r^{-1}\partial_\theta=(2\widehat R)^{-1/2}\partial_\theta.\label{s5:eq:3}
\end{equation}
In the coordinates \((\widehat R,\widehat Z,\widehat T)\) put \(\widehat u_B=2^{-(1+\delta)k}u_B\), \(\widehat F_B=\widehat u_B^\theta/\sqrt{2\widehat R}\) and \(\widehat T_B=2^{-(2+\delta)k}\mathsf T_B\). Write \(\widehat S_B=(2\widehat R\partial_{\widehat R}\widehat F_B,\sqrt{2\widehat R}\partial_{\widehat R}\widehat u_B^z)\). Using \eqref{intro:physical-shear} and \eqref{assembly:eq126}, we obtain
\begin{equation}
(\widehat F_B,\widehat S_B,\widehat T_B)=\widehat\lambda^{-2-\delta}(F_B,\mathcal S_B,\mathcal T_B),\quad \|\widehat u_B^{\theta,z}\|_{C^m}\le C_m,\quad \|\widehat u_B^r\|_{C^m}\le C_m\varepsilon_k.\label{s5:eq:4}
\end{equation}
We take the \(C^m\) norms in \(x=(\widehat R,\widehat Z,\widehat T)\) on the part of \eqref{s5:eq:2b} where \(|Z|\le1\).

Taking \(\lambda_0=2^{-k}\) in Proposition~\ref{assembly:band-data}~\textup{(B6)} and using \(\varepsilon_k^{-1}\widehat u_B^r=\widehat\lambda^{-1}U_B^r\), we find that
\[
 \widehat u_B^{\theta,z},\quad \varepsilon_k^{-1}\widehat u_B^r,\quad
 \lambda^{2+2\delta}p_B,\quad
 \widehat F_B,\quad \widehat S_B,\quad \widehat T_B
\]
are uniformly \(\mathcal G^2\) in \((\widehat\lambda,R,Z)\) on
\([1/8,8]\times[R_{\rm in}/4,4R_{\rm ex}]\times[-1,1]\).
By \eqref{s5:eq:2a} these bounds also hold in \((\widehat R,\widehat Z,\widehat T)\).
With \(d_{\rm ex}=\log(R_{\rm ex}/R)\) and \(\omega\) as in \eqref{intro:edge-weight}, put
\begin{equation}\label{gev:band-quotient}
 D=\frac{d_{\rm ex}^3\widehat T_B}{\omega}
  =\widehat\lambda^{-2-\delta}\frac{d_{\rm ex}^3\mathcal T_B}{\omega}.
\end{equation}
By \eqref{gev:edge-factors}, \(\widehat T_B/\omega\) is regular at \(R_{\rm in}\) but contains the factor \(d_{\rm ex}^{-3}\) at \(R_{\rm ex}\).
Taking $\lambda_0=2^{-k}$ in \textup{(B6)}, we see that $D$ is uniformly
$\mathcal G^2$ on the closed stress annulus and $|D|\ge c>0$ there.
Hence $|D|^{\pm1/2}$ and $D/|D|$ are also uniformly $\mathcal G^2$.

\subsubsection{Auxiliary covers and directional inverses}\label{s5:sec:5.1.2}
We want the frequency in $t$ to grow faster than the frequency in $r$.
For this purpose we use the following covering matrix on
$\mathbb T^2=\mathbb R^2/\mathbb Z^2$ and its two eigenvectors.
\begin{equation}
 E=\begin{pmatrix}3&1\\1&5\end{pmatrix},\qquad
 \begin{aligned}
 \Lambda_r&=4-\sqrt2,& v_r&=(1,1-\sqrt2)^{\mathsf T},\\
 \Lambda_t&=4+\sqrt2,& v_t&=(\sqrt2-1,1)^{\mathsf T}.
 \end{aligned}
\label{s5:eq:5}
\end{equation}
Indeed $Ev_r=\Lambda_rv_r$, $Ev_t=\Lambda_tv_t$ and
$\Lambda_t>\Lambda_r>1$. Note also that $v_r\cdot v_t=0$ and
$\det E=14$. Throughout we take the Haar measure of the torus to be one.
Put
\begin{equation}
\begin{gathered}
 Y=tv_t+r^{d_0}v_r\pmod{\mathbb Z^2},\qquad Y_i=E^iY,\\
 \rho_0=\frac{\log\Lambda_r}{\log\Lambda_t}>\frac12,\qquad
 d_0=(2+\delta-\nu\delta)\rho_0-\delta\delta_0>0 .
\end{gathered}\label{s5:eq:6}
\end{equation}
Before reduction modulo $\mathbb Z^2$ we have
$Y_i=\Lambda_t^itv_t+\Lambda_r^ir^{d_0}v_r$. Thus for a function
of $(t,r,\theta,z,Y_i)$ the derivatives in $t,r$ after substitution
are given by the following operators before substitution.
\begin{equation}
D_t^{(i)}=\partial_t+\Lambda_t^i v_t\cdot\nabla_{Y_i},\qquad D_r^{(i)}=\partial_r+d_0r^{d_0-1}\Lambda_r^i v_r\cdot\nabla_{Y_i}.
\label{s5:eq:7}
\end{equation}
Since the variable coefficient depends only on \(r\), these operators commute with each other on \(r>0\) and with \(\partial_z\) and \(\partial_\theta\).

In the fast time \(\tau\), called the pulse \emph{clock}, we choose \(i(k)\) so that a fixed interval along \(v_t\) has length comparable to \(\varepsilon_k^{-\nu}\). Set
\begin{equation}
i(k)=\left\lfloor\log_{\Lambda_t}2^{(2+\delta-\nu\delta)k}\right\rfloor,\qquad
 A_k=2^{(2+\delta)k}\Lambda_t^{-i(k)},\qquad M_k=2^{-kd_0}\Lambda_r^{i(k)}.
\label{s5:eq:8}
\end{equation}
For large \(k\), \(i(k)\ge1\), and one has
\begin{equation}
\begin{gathered}
 \varepsilon_k^{-\nu}\le A_k<\Lambda_t\varepsilon_k^{-\nu},\qquad
 M_k=\varepsilon_k^{-\delta_0}(A_k\varepsilon_k^{\nu})^{-\rho_0}
 \asymp\varepsilon_k^{-\delta_0},\\
 \Lambda_t^{-i(k)}F_k/U_k=A_k\varepsilon_k .
\end{gathered}
\label{s5:eq:9}
\end{equation}
In band coordinates,
\begin{equation}
\begin{aligned}
D_t^{(i)}&=-2^{2k}\partial_{\widehat T}+\Lambda_t^i v_t\cdot\nabla_{Y_i},\\
D_r^{(i)}&=2^k\sqrt{2\widehat R}\,\partial_{\widehat R}
 +2^{(1-d_0)k}\Lambda_r^i d_0(2\widehat R)^{(d_0-1)/2}v_r\cdot\nabla_{Y_i}.
\end{aligned}\label{s5:eq:10}
\end{equation}
Thus on the native cover \(i=i(k)\), the coefficient of \(v_r\cdot\nabla_{Y_i}\) in \(2^{-k}D_r^{(i)}\) is at most \(CM_k\).

Inverting either directional derivative costs one Sobolev derivative.

\begin{lemma}[\textbf{Directional divisor}]\label{s5:result:1}
For \(v\in\{v_r,v_t\}\) and \(n\in\mathbb Z^2\setminus\{0\}\), we have
\[
 |v\cdot n|\ge\frac{1}{(1+2\sqrt2)(1+|n|)}.
\]
\end{lemma}
\begin{proposition}[\textbf{Zero-mean inverse}]\label{s5:result:2}
Let \(f\) be smooth with zero \(Y\)-mean. The unique function of zero \(Y\)-mean whose derivative along \(v\) equals \(f\) is
\begin{equation}
\bigl[(v\cdot\nabla_Y)^{-1}f\bigr](Y)=\sum_{n\ne0}\frac{\widehat f(n)}{2\pi i\,v\cdot n}\,e^{2\pi i n\cdot Y},\qquad Y\in\mathbb T^2.\label{s5:eq:11}
\end{equation}
Moreover, one has
\[
\|(v\cdot\nabla_Y)^{-1}f\|_{H^m(\mathbb T^2)}\le C_m\|f\|_{H^{m+1}(\mathbb T^2)}\quad\text{and}\quad
\|(v\cdot\nabla_Y)^{-1}f\|_{C^m(\mathbb T^2)}\le C_m\|f\|_{C^{m+3}(\mathbb T^2)}.
\]
\end{proposition}
For positive integers \(k_1\le k_2\) let \(f\) be a smooth function of \(Y_{k_2}\) on the level-\(k_2\) torus. With \(E\) as in \eqref{s5:eq:5}, its pullback to level \(k_1\) is \(f(E^{k_2-k_1}Y_{k_1})\). Since \(n\mapsto(E^{k_2-k_1})^{\mathsf T}n\) is injective,
\begin{equation}
\int_{\mathbb T^2} f(E^{k_2-k_1}Y_{k_1})\,dY_{k_1}=\int_{\mathbb T^2} f(Y_{k_2})\,dY_{k_2},\qquad
\bigl\|f(E^{k_2-k_1}Y_{k_1})\bigr\|_{H^m}\le C_m\|E\|^{m(k_2-k_1)}\|f\|_{H^m}.\label{s5:eq:12}
\end{equation}
\begin{lemma}[Cover compatibility]\label{s5:result:3}
Let \(\lambda_s\) be the eigenvalue of \(E\) associated with \(v_s\). For smooth \(f\) of zero \(Y\)-mean we have
\begin{equation}
\lambda_s^{-k_1}(v_s\cdot\nabla_{Y_{k_1}})^{-1}\!\bigl[f(E^{k_2-k_1}Y_{k_1})\bigr]
=\lambda_s^{-k_2}\bigl[(v_s\cdot\nabla_{Y_{k_2}})^{-1}f\bigr](E^{k_2-k_1}Y_{k_1}),\quad s\in\{r,t\}.\label{s5:eq:13}
\end{equation}
Compatible pullbacks commute with products, physical derivatives and both angular and auxiliary averages.
\end{lemma}
\begin{proof}[Proof of Lemma~\ref{s5:result:1}, Proposition~\ref{s5:result:2}, and Lemma~\ref{s5:result:3}]
Multiplying \(v\cdot n\) by its algebraic conjugate, we obtain either \((n_1+n_2)^2-2n_2^2\) or \((n_2-n_1)^2-2n_1^2\). Both are nonzero integers. The conjugate has absolute value at most \((2+\sqrt2)|n|\), which gives the stated lower bound. Hence \eqref{s5:eq:11} converges for smooth \(f\) and defines the unique zero-mean inverse. We obtain the \(H^m\) bound by Parseval's identity and the \(C^m\) bound by \(H^{m+2}(\mathbb T^2)\hookrightarrow C^m\).

Differentiating \(f(E^{k_2-k_1}Y_{k_1})\) along \(v_s\) introduces the factor \(\lambda_s^{k_2-k_1}\). Hence the two sides of \eqref{s5:eq:13} agree by uniqueness.
For the physical derivatives we use \eqref{s5:eq:7} and for the averages
with respect to the Haar measure we use \eqref{s5:eq:12}.
\end{proof}

\subsubsection{Partitions, pulse labels and pulse clocks}\label{s5:sec:5.1.3}
We shall need the normalized angular velocity $\widehat F_B$ and shear $\widehat S_B$ to vary little on each
box. We can achieve this by taking the boxes small. If two pulses overlap
in $(t,r,z)$, we shall separate their supports in the auxiliary variables.

Let $1/2<s_*<1$ and take a nonnegative function $\eta_0\in\mathcal G^2$
with $\supp\eta_0=[-s_*,s_*]$ and $\eta_0>0$ on $[-1/2,1/2]$. Put
\[
 \chi(s)=\frac{\eta_0(s)}
 {\big(\sum_{n\in\mathbb Z}\eta_0^2(s-n)\big)^{1/2}} .
\]
Note that the denominator is positive and has period one. Hence
$\sum_{n\in\mathbb Z}\chi^2(s-n)=1$. Set
\begin{equation}\label{gev:scales}
 h_k=\varepsilon_k^{2\nu}\asymp A_k^{-2},\qquad
 D_\lambda=\lambda^{\nu\delta/2}\asymp A_k^{-1/2}
 \quad\text{on }\overline{\mathcal B}_k .
\end{equation}
We partition each band at scale \(h_k\) and cut off near each radial edge at scale \(D_\lambda\).
For \(\alpha\in\mathbb Z^3\), set
\begin{equation}
\begin{gathered}
 \zeta_k(\lambda)=\chi(k+\log_2\lambda),\qquad
 \zeta_{k,\alpha}(X)=\prod_{\ell=1}^{3}\chi(X_\ell/h_k-\alpha_\ell),\\
 X=(\sqrt{2\widehat R},\widehat Z,\widehat T).
\end{gathered}\label{s5:eq:14}
\end{equation}
For \(0<\lambda\le2^{-k_0}\) the squares form partitions of unity. The support of \(\zeta_{k,\alpha}\), called the \emph{slow box}, lies in the following \emph{outer box}.
\[
 \supp\zeta_{k,\alpha}=\{X:|X/h_k-\alpha|_\infty\le s_*\},\qquad
 Q_{k,\alpha}=\{X:|X/h_k-\alpha|_\infty<1\}.
\]
By Section~\ref{assembly:band-section} and \eqref{s5:eq:14}, \(X=(2^kr,2^{(1-\delta)k}z,2^{2k}(1-t))\). We use the same symbols for the corresponding boxes in \((t,r,z)\).
A point lies in at most two open bands and in at most eight outer boxes per band.
In each of the three coordinates of $X$ we have a distance
$(1-s_*)h_k$ from the face of the smaller box to the corresponding
face of the larger one. Differentiating \eqref{s5:eq:14} we have
\[
 |\partial_X^\beta\zeta_{k,\alpha}|
 \le C^{1+|\beta|}(|\beta|!)^2 h_k^{-|\beta|}.
\]
On a fixed compact set there are at most $Ch_k^{-3}$ such boxes.
Returning to $t,r,z$ we obtain for the three lengths, respectively,
\begin{equation}
 O(2^{-2k}h_k),\qquad O(2^{-k}h_k),\qquad
 O(2^{-(1-\delta)k}h_k).\label{s5:eq:15}
\end{equation}
For each $Q_{k,\alpha}$ meeting
$\mathcal B_k\cap\{|Z|\le1,\ R_{\rm in}\le R\le R_{\rm ex}\}$
we fix a point in the intersection. We omit the other boxes.

Let $x=(\widehat R,\widehat Z,\widehat T)$. To compare the shear
at two points of the intersection we need a second derivative of
$\widehat u_B^{\theta,z}$. Indeed by \eqref{s5:eq:4}, using $\widehat R\ge c>0$ in
$\widehat F_B=\widehat u_B^\theta/\sqrt{2\widehat R}$ and in the
formula for the shear, we obtain
\[
\|\widehat F_B\|_{C^1_x}+\|\widehat S_B\|_{C^1_x}+\left\|\frac1{\sqrt{2\widehat R}}\right\|_{C^1_x}\le C.
\]
Let $x_0$ be the point just chosen and $x$ any other point of
the intersection. We have $|x-x_0|\le Ch_k$. In applying the
mean value theorem we join the corresponding points in
$(\widehat\lambda,R,Z)$, where the domain is a rectangle.
By \eqref{s5:eq:2a} both the length of the segment and the
variation of each of the three functions on it are at most $Ch_k$.
We shall need $\tau_{\rm max}h_k\le C/\tau_{\rm max}$ in
\eqref{s5:eq:47}, which explains our choice $h_k\asymp\tau_{\rm max}^{-2}$.

To this box in $\mathcal B_k$ we assign the two labels
$(k,\alpha,+)$ and $(k,\alpha,-)$. We call $\mathcal B_k$ the
native band of either label.
In Section~\ref{sec:unified} we use larger \(\mathcal G^2\) cutoffs equal to one near the supports of \(\zeta_k\) and \(\zeta_{k,\alpha}\). Their supports lie compactly in \(1/2<\widehat\lambda<2\) and \(Q_{k,\alpha}\), respectively.

Let \(\Gamma\) be the set of pulse labels. In the graph on \(\Gamma\), join distinct labels \(\gamma=(k,\alpha,s)\) and \(\gamma'=(k',\alpha',s')\), with \(s,s'\in\{+,-\}\), if
\[
  (\mathcal B_k\cap Q_{k,\alpha})\cap(\mathcal B_{k'}\cap Q_{k',\alpha'})\ne\varnothing
  \quad\text{in }(t,r,z).
\]
In particular, the two labels in each box are neighbors.

\begin{lemma}[Bounded degree]\label{s5:result:4}
Each label has uniformly bounded degree. For neighboring labels,
\[|k-k'|\le2,\qquad |i(k)-i(k')|\le2.\]
\end{lemma}
\begin{proof}
At a common point of the closed bands, \(\lambda\) satisfies
\[\frac12\le2^k\lambda\le2,\qquad \frac12\le2^{k'}\lambda\le2.\]
Thus \(|k-k'|\le2\).

Fix \(\gamma=(k,\alpha,s)\) and a neighbor \(\gamma'=(k',\alpha',s')\). At a common point their band coordinates \(X,X'\) satisfy
\begin{equation}
X'=\operatorname{diag}(2^{k'-k},2^{(1-\delta)(k'-k)},2^{2(k'-k)})X.\label{s5:eq:16}
\end{equation}
Both the diagonal factors in \eqref{s5:eq:16} and the ratio \(h_k/h_{k'}\) are uniformly bounded. Where the two outer boxes meet,
\[|X/h_k-\alpha|_\infty<1,\qquad |X'/h_{k'}-\alpha'|_\infty<1.\]
Combining these inequalities with \eqref{s5:eq:16}, we obtain
\[
\left|\alpha'-\frac{h_k}{h_{k'}}\operatorname{diag}(2^{k'-k},2^{(1-\delta)(k'-k)},2^{2(k'-k)})\alpha\right|_\infty\le C.
\]
Here \(C\) is uniform in the band and grid indices. For each of at most five values of \(k'\), the possible \(\alpha'\in\mathbb Z^3\) lie in a cube of side \(2C\). Two labels per box therefore give a uniform degree bound for \(\gamma\).

Finally,
\[
 0<\frac{(2+\delta-\nu\delta)\log2}{\log\Lambda_t}<1 .
\]
By \eqref{s5:eq:8}, \(i(k+1)-i(k)\in\{0,1\}\). For example, if $k'>k$ we have
\[
 0\le i(k')-i(k)=\sum_{j=k}^{k'-1}(i(j+1)-i(j))\le k'-k .
\]
Thus $|i(k)-i(k')|\le|k-k'|$. If the bands are enlarged by fixed
factors, at a common point we still have $2^{-k}\asymp\lambda\asymp2^{-k'}$,
whence $|k-k'|+|i(k)-i(k')|=O(1)$.
\end{proof}

\begin{proposition}[Separation of pulses]\label{s5:result:5}
We can choose a coloring $c\colon\Gamma\to\{1,\ldots,Q\}$ so that
adjacent labels have different colors. Moreover, we can choose $O_1,\ldots,O_Q\in\mathbb T^2$ and
$r_0\asymp1$ so that on each of the rectangles
\[\mathcal R_\gamma=\{O_{c(\gamma)}+l_rv_r+l_tv_t:|l_r|,|l_t|<r_0\}\]
the coordinates $(l_r,l_t)$ are uniquely determined. For adjacent labels \(\gamma\) and \(\gamma'\) the inverse images on the base torus satisfy
\begin{equation}
E^{-i(k)}\mathcal R_\gamma\cap E^{-i(k')}\mathcal R_{\gamma'}=\varnothing.\label{s5:eq:17}
\end{equation}
\end{proposition}
\begin{proof}
By Lemma~\ref{s5:result:4} we may take \(Q\) larger than every vertex degree and color the labels successively, avoiding the colors of earlier neighbors.

Let \(d_*\) bound \(|i(k)-i(k')|\) for adjacent labels \(\gamma\) and \(\gamma'\). Choose \(O_1,\ldots,O_Q\) successively so that
\[O_j\notin E^d\{O_\ell\},\qquad O_j\notin E^{-d}\{O_\ell\},\]
for \(1\le\ell<j\le Q\) and \(0\le d\le d_*\). Each step excludes only finitely many points of \(\mathbb T^2\).

The distances from \(O_j\) to \(E^d\{O_\ell\}\) and from \(O_j\) to \(E^{-d}\{O_\ell\}\) have a common positive lower bound. We now take $r_0$ so small that the coordinates on each rectangle are
one-to-one and $C(1+\Lambda_t^{d_*})r_0$ is less than this lower bound.
Since the colors of two adjacent labels are different, we obtain
\eqref{s5:eq:17}.
\end{proof}

For $\gamma=(k,\alpha,\pm)$ we define the clock on $\mathcal R_\gamma$
and extend it to the initial section $l_t=-r_0$, where it starts at zero. Thus
\begin{equation}
\tau_\gamma=A_k(l_t+r_0),\quad \frac{\tau_\gamma}{\tau_{\rm max}(k)}=\frac{l_t+r_0}{2r_0},\qquad \tau_{\rm max}(k)=2r_0 A_k\asymp \varepsilon_k^{-\nu}.\label{s5:eq:18}
\end{equation}
Put $i=i(k)$ and $O_\gamma=O_{c(\gamma)}$. On the base torus the inverse
images of the point with coordinates $(l_r,l_t)$ are
\[
E^{-i}(O_\gamma+n)+\Lambda_r^{-i}l_rv_r+\Lambda_t^{-i}l_tv_t,\qquad n\in\mathbb Z^2/E^i\mathbb Z^2,
\]
where we take one representative of each residue class and \(E^{-i}\) denotes the inverse matrix on \(\mathbb R^2\).
For physical evaluation we choose \(n\in\mathbb Z^2\) so that
\(E^i(tv_t+r^{d_0}v_r)=O_\gamma+n+l_rv_r+l_tv_t\) in \(\mathbb R^2\).
Taking the scalar products with $v_t,v_r$, respectively, we obtain
\[
 l_t=\Lambda_t^it-\frac{v_t\cdot(O_\gamma+n)}{|v_t|^2},
 \qquad
 l_r=\Lambda_r^ir^{d_0}-\frac{v_r\cdot(O_\gamma+n)}{|v_r|^2}.
\]
Thus on each lift $l_t$ is independent of $r$ and $l_r$ is independent
of $t$. Since $A_k\Lambda_t^i=2^{(2+\delta)k}$, we obtain from \eqref{s5:eq:18}
\begin{equation}
D_t\tau_\gamma=2^{(2+\delta)k},\quad D_r\tau_\gamma=\partial_z\tau_\gamma=0,\quad D_tl_r=\partial_zl_r=0.\label{s5:eq:19}
\end{equation}
We take two nonnegative functions
\[\chi_{\rm aux}\in \mathcal G_c^2((-r_0/3,r_0/3)),\qquad \chi_\tau\in \mathcal G_c^2((1/6,5/6))\]
where $\chi_{\rm aux}$ is not identically zero and $\chi_\tau=1$
on $[3/10,7/10]$. For the label \(\gamma=(k,\alpha,\pm)\) define \(\chi_\gamma\) by
\begin{equation}
\chi_\gamma=\zeta_k\zeta_{k,\alpha}\,\chi_{\rm aux}(l_r)\chi_\tau(\tau_\gamma/\tau_{\rm max}).\label{s5:eq:20}
\end{equation}
The larger transverse and clock cutoffs are fixed \(\mathcal G^2\) functions of \(l_r\) and \(\tau_\gamma/\tau_{\rm max}\), respectively, supported inside the native rectangle.

Since \(v_r\) and \(v_t\) are orthogonal, one has
\[J_E=|\det[v_r,v_t]|=|v_r||v_t|=4-2\sqrt2.\]
By \eqref{s5:eq:18}, we obtain
\begin{equation}
dY_i=J_E\,dl_r\,dl_t=\frac{J_E}{A_k}\,dl_r\,d\tau=\frac{2r_0J_E}{\tau_{\rm max}}\,dl_r\,d\tau.\label{s5:eq:21}
\end{equation}
Thus for any matrix-valued \(H(\tau)\) independent of \(l_r\),
\begin{equation}
\begin{aligned}
&\int_{\mathbb T^2}\chi_{\rm aux}(l_r)^2\chi_\tau(\tau_\gamma/\tau_{\rm max})^2H(\tau_\gamma)\,dY_i\\
&\quad=\frac{2r_0J_E}{\tau_{\rm max}}\left(\int\chi_{\rm aux}(l_r)^2\,dl_r\right)\int_0^{\tau_{\rm max}}\chi_\tau(\tau/\tau_{\rm max})^2H(\tau)\,d\tau.
\end{aligned}\label{s5:eq:22}
\end{equation}
Haar invariance gives \eqref{s5:eq:22} on every lower cover as well.

By \eqref{s5:eq:19} the physical duration is \(2^{-(2+\delta)k}\tau_{\rm max}\). During this time the displacements along the background flow in the slow
variables and in $l_r$ are bounded, respectively, by
\[
 O(\varepsilon_k \tau_{\rm max})=o(h_k),\qquad
 O(\varepsilon_k \tau_{\rm max} M_k)=o(1).
\]
Indeed, by \eqref{s5:eq:4} and \eqref{s5:eq:10}, on dividing the first
bound by $h_k$ we have $O(\varepsilon_k^{1-3\nu})$, and in the second
we have $O(\varepsilon_k^{1-\nu-\delta_0})$. Here $3\nu<1$ and
$\nu+\delta_0<1$.

\subsubsection{Common covers and radial cutoffs}\label{s5:sec:5.1.4}
In working on $\overline{\mathcal B}_k$ we have to include also the labels
$(j,\alpha,\pm)$ for which the band of index $j$ meets
$\overline{\mathcal B}_k$. The corresponding rectangles were chosen at
level $i(j)$. We pull them all back to $Y_{c_k}$, where $c_k=i(k-2)$.
We use this same cover in taking the radial integrals.

\begin{lemma}[Common covers]\label{s5:result:9}
For all such $j$, $0\le i(j)-c_k\le C$. On $Y_{c_k}$ one has
\[
 2^{-kd_0}\Lambda_r^{c_k}\asymp\varepsilon_k^{-\delta_0},\qquad
 2^{2k}\Lambda_t^{-c_k}\asymp\varepsilon_k \tau_{\rm max} .
\]
For $\overline{\mathcal B}_k\cap\overline{\mathcal B}_{k'}\ne\emptyset$
we can replace $c_k$ and $c_{k'}$ in these estimates by
$\min(c_k,c_{k'})$.
\end{lemma}
\begin{proof}
By Lemma~\ref{s5:result:4}, $|j-k|\le2$. Thus
\[
 c_k=i(k-2)\le i(j)\le i(k+2)\le c_k+4 .
\]
In particular $0\le i(k)-c_k\le2$. In the two expressions in
\eqref{s5:eq:9} this change of index introduces the factors
$\Lambda_r^{c_k-i(k)}$ and $\Lambda_t^{i(k)-c_k}$, respectively.
Both are bounded above and away from zero. This proves the estimates
by \eqref{s5:eq:18}. For the last assertion it suffices to note that
$|c_k-c_{k'}|\le |k-k'|\le2$.
\end{proof}

In passing down one level each rectangle has $14$ inverse images since
$\det E=14$. Hence on $Y_{c_k}$ we have $14^{i(j)-c_k}\le14^4$ copies
of the rectangle of index $j$. We start the clock on each copy at the
inverse image of the same initial section and use the same clock.
By Lemma~\ref{s5:result:3} we may pass to a common lower cover before
multiplying or taking averages.

We denote by $\eta\in\mathbb R/(2\pi\mathbb Z)$ the carrier angle before
substitution. The coefficient variables are
\((\widehat\lambda,R,Z,Y_{c_k},\eta)\), omitting inactive variables. For the first three we use closed intervals and take one-sided derivatives at the endpoints. We write \(D_\#\)
for differentiation on the native rectangle or its lift at fixed \(\eta\). This excludes the factors arising from evaluation in \eqref{s5:eq:10}.

Using \(d_{\rm edge}\) in \eqref{intro:edge-weight} and \(D_\lambda\) in \eqref{gev:scales}, we choose three radial cutoffs in physical variables as follows.
\begin{equation}\label{gev:radial-cutoffs}
\begin{array}{c|cc}
 &\text{equal to zero for}&\text{equal to one for}\\ \hline
 \chi_{\rm ref}& d_{\rm edge}\le D_\lambda/4 & d_{\rm edge}\ge D_\lambda/2\\
 \chi_r & d_{\rm edge}\le 2D_\lambda/3 & d_{\rm edge}\ge 5D_\lambda/6\\
 \chi_{\rm in} & d_{\rm edge}\le D_\lambda & d_{\rm edge}\ge 2D_\lambda .
\end{array}
\end{equation}
For each cutoff we multiply two translates and dilates of the step in \eqref{pr:cutoffs}, one for each logarithmic distance divided by \(D_\lambda\). Thus all bands use the same cutoff at a given physical point. On a normalized band, derivatives of order \(m\) are bounded by \(C^{m+1}(m!)^2D_\lambda^{-m}\).
The first cutoff acts on the reference potential, \(\chi_r\) on the unknowns and \(\chi_{\rm in}\) on the reference source. Thus \(\chi_{\rm ref}=1\) near \(\supp\chi_r\) and \(\chi_r=1\) near \(\supp\chi_{\rm in}\).

\subsection{Explicit phases, Gaussian pulses and positive covariance matching}\label{s5:sec:5.2}
We choose the phases using the strict instability and cone conditions. The Gaussian propagator bound then allows us to match \(\widehat T_B\) with two positive amplitudes, which we multiply by \(\chi_{\rm ref}\) before taking the curl.

\subsubsection{The background data used in this section}\label{s5:sec:5.2.1}
We return to the band $k$ on which the pulse is defined. In the notation
of \eqref{s5:eq:1}--\eqref{s5:eq:4}, put
\[
 x=(\widehat R,\widehat Z,\widehat T),\qquad
 \widehat r=\sqrt{2\widehat R},\qquad \varepsilon=\varepsilon_k,\qquad U=U_k .
\]
We take for $N$ the least integer greater than or equal to
$\varepsilon^{-1/2}$. Thus, recalling also the normalization of the stress,
we have
\begin{equation}
 N=N_k=\lceil\varepsilon^{-1/2}\rceil,\quad
 1\le\varepsilon N^2\le4,\qquad
 \widehat T_B=\frac{\mathsf T_B}{U^2\varepsilon}.
 \label{s5:eq:34}
\end{equation}
By Proposition~\ref{assembly:band-data} (B2)--(B4) and \eqref{s5:eq:4}, we have on the closed stress annulus
\begin{equation}
c\le\widehat F_B\le C,\qquad c\le-\widehat S_B^\theta\le C,\qquad |\widehat S_B|\le C,\qquad \kappa_B:=-\frac{|\widehat S_B|^2}{\widehat F_B\widehat S_B^\theta}\ge2+c.\label{s5:eq:35}
\end{equation}
In the interior, \eqref{intro:uniform-cone} gives
\begin{equation}
-\widehat T_B\cdot\frac{\widehat S_B}{|\widehat S_B|}\ge c_{\mathrm{cone}}|\widehat T_B|,\qquad \sqrt{\frac{\kappa_B-2}{2}}\left|\frac{\widehat T_B\cdot\widehat S_B^\perp}{\widehat T_B\cdot\widehat S_B}\right|\le1-c_{\mathrm{cone}},\qquad \widehat S_B^\perp=(-\widehat S_B^z,\widehat S_B^\theta).\label{s5:eq:36}
\end{equation}
Here \(c_{\rm cone}>0\) is independent of \(k\). The stress extends smoothly by zero at \(R=R_{\rm in}\) and \(R=R_{\rm ex}\). With the weights in \eqref{intro:edge-weight} we have, for each \(m\),
\begin{equation}
 C_0|\widehat T_B|\ge\omega,\qquad
 |D_x^{\le m}\widehat T_B|\le C_m\omega d_{\rm edge}^{-q_m}.
 \label{s5:eq:37}
\end{equation}
Here \(\partial_{\widehat R}=\widehat\lambda^{-2}\partial_R\) at fixed \((\widehat Z,\widehat T)\), by \eqref{s5:eq:2a}--\eqref{s5:eq:3}.

For a native label \(\gamma=(k,\alpha,\pm)\), recall from \eqref{s5:eq:18}--\eqref{s5:eq:19} that the clock \(\tau_\gamma\) depends only on physical time after evaluation. Thus, for \(f=f(x,\theta,\tau_\gamma)\), one has
\begin{equation}
 (D_t+u_B\cdot\nabla)f
  =(\partial_t+u_B\cdot\nabla)_{\tau}f
       +2^{(2+\delta)k}\partial_\tau f,\qquad
 0\le\tau_\gamma\le \tau_{\rm max}\asymp \varepsilon^{-\nu} .
 \label{s5:eq:38}
\end{equation}
Here the subscript $\tau$ means that we keep $\tau$ fixed in
differentiating. In taking $\partial_\tau$ we fix the slow variables
and the angle.

We use the subscript $0$ for the value at the point chosen after
\eqref{s5:eq:15}. Thus on the part of $Q_{k,\alpha}$ in the band
with $R_{\rm in}\le R\le R_{\rm ex}$ and $|Z|\le1$ we have
\begin{equation}
|\widehat F_B-\widehat F_{B,0}|+|\widehat S_B-\widehat S_{B,0}|\le Ch_k.\label{s5:eq:39}
\end{equation}
In applying \eqref{s5:eq:36} we shall freeze the shear at the chosen
point and keep the value of $\widehat T_B$ at $x$.

\subsubsection{Two scalar phases and their slowly varying gradients}\label{s5:sec:5.2.2}
In this box denote the values of $\widehat S_B,\widehat F_B$
at the chosen point by $S_0,F_0$, respectively. Put
\[
 s_0=S_0/|S_0|,\qquad s_0^\perp=(-s_0^z,s_0^\theta),\qquad
 \kappa_0=-\frac{|S_0|^2}{F_0S_0^\theta}.
\]
By \eqref{s5:eq:35}, $\kappa_0\asymp1$ and $\kappa_0-2\ge c$.
In \eqref{s5:eq:36} we replace $\widehat S_B,\widehat F_B$ by $S_0,F_0$,
keeping $\widehat T_B$ at the point under consideration. Indeed, on
multiplying the second inequality by the absolute value of its denominator,
we see from \eqref{s5:eq:39} that in both inequalities the error is at most
$Ch_k|\widehat T_B|$. Hence for $k$ sufficiently large,
\begin{equation}
-\widehat T_B\cdot s_0\ge\tfrac12c_{\mathrm{cone}}|\widehat T_B|,\qquad \sqrt{\frac{\kappa_0-2}{2}}\left|\frac{\widehat T_B\cdot s_0^\perp}{\widehat T_B\cdot s_0}\right|\le1-\tfrac12c_{\mathrm{cone}}.\label{s5:eq:40}
\end{equation}
Note that here we need no positive lower bound on $|\widehat T_B|$.
Thus the estimates are uniform as we approach either end of the open annulus.

Choose \(M>0\) common to all labels so that
\begin{equation}
1-\tfrac14c_{\mathrm{cone}}<\frac{M}{\sqrt{1+M^2}}<1.\label{s5:eq:41}
\end{equation}
We shall use this choice of $M$ in proving that both coefficients in
\eqref{s5:eq:65} are positive.
Since \(2F_0s_0^\theta+|S_0|=|S_0|(1-2/\kappa_0)>0\), we may set
\begin{equation}
\begin{aligned}
 \Lambda_0^2&=-2F_0s_0^\theta(2F_0s_0^\theta+|S_0|)>0,& \Lambda_0&\asymp1,\\
 B_p^2&=\frac{\Lambda_0}{\varepsilon N^2(1+M^2)^{3/2}},& B_p&\asymp1.
\end{aligned}\label{s5:eq:42}
\end{equation}
Before rounding the angular frequency, we take
\begin{equation}
\left(\frac{\widetilde p_{\theta,\pm}}{\widehat r_0},p_{z,\pm}\right)=B_p\left(s_0^\perp\mp\frac{MS_0}{\tau_{\rm max}|S_0|^2}\right).\label{s5:eq:43}
\end{equation}
Choose \(Np_{\theta,\pm}\in\mathbb Z\setminus\{0\}\) so that \(|p_{\theta,\pm}-\widetilde p_{\theta,\pm}|\le N^{-1}\) and set \(p_{r,\pm}=\pm B_pM/2\). Define
\begin{equation}
\phi_\pm=p_{\theta,\pm}\theta+2^{\delta k}p_{z,\pm}\widehat Z
 +p_{r,\pm}\widehat r-\tau_\pm(p_{\theta,\pm}\widehat F_B+p_{z,\pm}\widehat u_B^z).\label{s5:eq:44}
\end{equation}
This choice makes \(e^{iN\phi_\pm}\) periodic with period \(2\pi\) in \(\theta\). By \eqref{s5:eq:19} we have \(D_r\tau_\pm=\partial_z\tau_\pm=0\). Differentiating \eqref{s5:eq:44} in the orthonormal cylindrical frame gives
\begin{equation}
\begin{aligned}
 n_\pm:=2^{-k}\nabla\phi_\pm
 &=\left(p_{r,\pm},\frac{p_{\theta,\pm}}{\widehat r},p_{z,\pm}\right)
 -\tau_\pm\left[\left(\frac{p_{\theta,\pm}}{\widehat r},p_{z,\pm}\right)
                   \cdot\widehat S_B\right]e_r\\
 &\quad-\varepsilon\tau_\pm
   (p_{\theta,\pm}\partial_{\widehat Z}\widehat F_B
   +p_{z,\pm}\partial_{\widehat Z}\widehat u_B^z)e_z .
\end{aligned}\label{s5:eq:45}
\end{equation}
In applying $D_t+u_B\cdot\nabla$ to \eqref{s5:eq:44}, the term in
which we differentiate $\tau_\pm$ cancels the angular and axial transport
of the first two terms by \eqref{s5:eq:38}. There remains
\begin{equation}
\begin{aligned}
\mathfrak d_\pm&:=2^{-(2+\delta)k}(D_t+u_B\cdot\nabla)\phi_\pm\\
 &=-\varepsilon\tau_\pm\bigl[
 p_{\theta,\pm}(-\partial_{\widehat T}+\widehat u_B^z\partial_{\widehat Z})\widehat F_B\\
 &\hspace{5em}{}+p_{z,\pm}(-\partial_{\widehat T}+\widehat u_B^z\partial_{\widehat Z})\widehat u_B^z\bigr]
 +\widehat u_B^r n_\pm^r.
\end{aligned}\label{s5:eq:46}
\end{equation}
Since $\widehat u_B^r=O(\varepsilon)$, it follows from \eqref{s5:eq:4}
that $|\mathfrak d_\pm|\le C\varepsilon(1+\tau_\pm)$. Differentiating the
same identity, one has
$|D_\#^{\le m}\mathfrak d_\pm|\le P_m(\tau_{\rm max})\varepsilon$. We retain this error in the force in \eqref{joint:residual}.

\begin{lemma}[Wavevector and principal coefficient bounds]\label{s5:result:11}
Put \(s_\pm(\tau)=\pm M(1/2+\tau/\tau_{\rm max})\). Throughout the outer box and \(0\le\tau\le \tau_{\rm max}\), one has
\begin{equation}
|n_\pm-B_p(s_\pm,s_0^\perp)|+|\partial_\tau n_\pm|\le C/\tau_{\rm max},\qquad c\le|n_\pm^{\theta,z}|\le|n_\pm|\le C.\label{s5:eq:47}
\end{equation}
For each fixed \(m\), derivatives through that order of \(n_\pm\), \(n_\pm/|n_\pm|^2\) and the principal coefficients below are bounded by \(P_m(\tau_{\rm max})\).
\end{lemma}
\begin{proof}
The term in \eqref{s5:eq:45} which we have to estimate more carefully is
the one multiplied by $\tau_\pm$ in the radial component. Indeed, taking the scalar product of \eqref{s5:eq:43} with $S_0$,
we lose the term containing $s_0^\perp$. Hence by \eqref{s5:eq:39}
and $|p_{\theta,\pm}-\widetilde p_{\theta,\pm}|\le N^{-1}$,
\[
 \left(\frac{p_{\theta,\pm}}{\widehat r},p_{z,\pm}\right)
 \cdot\widehat S_B
 =\mp\frac{B_pM}{\tau_{\rm max}}+O(h_k+N^{-1}).
\]
Recall that $p_{r,\pm}=\pm B_pM/2$. Thus by \eqref{s5:eq:45},
\[
 n_\pm^r-p_{r,\pm}=\pm B_pM\frac{\tau_\pm}{\tau_{\rm max}}
                   +O(\tau_\pm(h_k+N^{-1})).
\]
Adding the first term to $p_{r,\pm}$ gives precisely $B_ps_\pm$.
For the other two components, \eqref{s5:eq:43} already gives an error
of order $\tau_{\rm max}^{-1}$ relative to $B_ps_0^\perp$. In addition,
\[
 \frac{p_{\theta,\pm}}{\widehat r}
 -\frac{\widetilde p_{\theta,\pm}}{\widehat r_0}=O(h_k+N^{-1}),
 \qquad n_\pm^z-p_{z,\pm}=O(\varepsilon\tau_\pm).
\]
Now
\[
 \tau_{\rm max}^2(h_k+N^{-1}+\varepsilon)
 \le C(1+\varepsilon^{1/2-2\nu})\le C
\]
by \eqref{gev:scales}, \eqref{s5:eq:18} and $\nu<1/4$. Hence
$|n_\pm-B_p(s_\pm,s_0^\perp)|\le C/\tau_{\rm max}$ and in
particular $|n_\pm^{\theta,z}|\ge B_p/2\ge c$. The dependence
on $\tau_\pm$ in \eqref{s5:eq:45} is affine, with coefficients
$\pm B_pM/\tau_{\rm max}+O(h_k+N^{-1})$, $0$ and $O(\varepsilon)$,
respectively. Thus $|\partial_\tau n_\pm|\le C/\tau_{\rm max}$. This proves
\eqref{s5:eq:47}.

To take any fixed number of derivatives in \eqref{s5:eq:45} we use
\eqref{s5:eq:4} and note that the clock is affine on each lift with
first derivatives at most $C\tau_{\rm max}$ by Lemma~\ref{s5:result:9}.
Hence the bounds for $n_\pm$. By the lower bound just proved we have
the same type of estimates for $|n_\pm|^{-2}$ and for the coefficients
used below.
\end{proof}

\subsubsection{The exact constrained principal equation}\label{s5:sec:5.2.3}
For the moment we drop the subscript $\pm$. Put
\begin{equation}
K_B=\begin{pmatrix}
 0 & -2\widehat F_B & 0\\
 2\widehat F_B+\widehat S_B^\theta & 0 & 0\\
 \widehat S_B^z & 0 & 0
\end{pmatrix},\qquad d=\varepsilon N^2|n|^2.\label{s5:eq:48}
\end{equation}
For a velocity $Uh\cos(N\phi)$ and a pressure
$U^2\operatorname{Re}(\pi e^{iN\phi})$ we divide the equation by
\[
 UD_t\tau=U^2 2^k=2^{(3+2\delta)k}=F_k/\varepsilon .
\]
We obtain the $(1,2)$, $(2,1)$ and $(3,1)$ entries of $K_B$ by dividing
$-2u_B^\theta/r$, $\partial_r u_B^\theta+u_B^\theta/r$ and
$\partial_r u_B^z$ by $D_t\tau$, respectively. The two differentiations of the phase
in the viscous term give $dh$ and the one in the pressure term gives
$iNn\pi$. Leaving the remaining terms to \eqref{joint:residual}, we have
\begin{equation}
\partial_\tau h+K_Bh+dh+iNn\pi=0,\qquad n\cdot h=0.\label{s5:eq:49}
\end{equation}
To eliminate $\pi$, take the scalar product with $n$ and use
$n\cdot\partial_\tau h=-(\partial_\tau n)\cdot h$. Thus $iN|n|^2\pi=(\partial_\tau n)\cdot h-n\cdot K_Bh$.
Substituting back in \eqref{s5:eq:49} we obtain
\begin{equation}
\begin{aligned}
\pi&=\frac{i\bigl(n\cdot K_Bh-(\partial_\tau n)\cdot h\bigr)}{N|n|^2},\\
\partial_\tau h&=(A-dI)h,\qquad A=-K_B+\frac{n(n^\top K_B-\partial_\tau n^\top)}{|n|^2}.
\end{aligned}\label{s5:eq:50}
\end{equation}
Conversely, for $h(0)\in n(0)^\perp$, multiplying the second
equation in \eqref{s5:eq:50} by $n^\top$ and using
$n^\top A=-(\partial_\tau n)^\top$, we obtain
\[
 n(\tau)\cdot h(\tau)=e^{-\int_0^\tau d(s)\,ds}n(0)\cdot h(0)=0 .
\]
We take real initial data. Then $h$ is real by the second equation
and $\pi$ is purely imaginary by the first. Note also that
$h\cdot K_Bh=h^r(\widehat S_B^\theta h^\theta+\widehat S_B^zh^z)$.
Hence on multiplying \eqref{s5:eq:49} by $h$ we obtain
\begin{equation}
\tfrac12\partial_\tau |h|^2=-h^r\widehat S_B\cdot(h^\theta,h^z)-d|h|^2.\label{s5:eq:51}
\end{equation}

Let $n_t$ denote the pair $(n^\theta,n^z)$ and write
$n_t^\perp=(-n^z,n^\theta)$. Since
$|n_t|$ is bounded below by \eqref{s5:eq:47}, we can take the following
orthonormal basis of $n^\perp$,
\begin{equation}
e_x=\left(0,\frac{n_t^\perp}{|n_t|}\right),\qquad
 e_y=\frac{(|n_t|^2,-n^r n_t)}{|n|\,|n_t|},\qquad Q=[e_x\mid e_y].\label{s5:eq:52}
\end{equation}
Writing $h=QX$, $X=(\bar x,\bar y)^\top$ and restoring the signs, we obtain
\begin{equation}
\partial_\tau X_\pm=(B_\pm+E_\pm-d_\pm I)X_\pm,\qquad
 B_\pm=\frac{1}{\sqrt{1+s_\pm^2}}\begin{pmatrix}0&a_0\\ b_0&0\end{pmatrix},\label{s5:eq:53}
\end{equation}
where
\[
a_0=2F_0s_0^\theta+|S_0|>0,\quad b_0=-2F_0s_0^\theta>0,\quad \Lambda_0=\sqrt{a_0b_0},\quad r_*=\sqrt{\frac{b_0}{a_0}}=\sqrt{\frac2{\kappa_0-2}}.
\]
Here and in the following estimate $d_\pm$ are the two values of $d$
in \eqref{s5:eq:48}. We claim that
\begin{equation}
\begin{gathered}|E_\pm|+|d_\pm-d_{\rm ref}|\le C/\tau_{\rm max},\qquad
 d_{\rm ref}(\tau)=\frac{\Lambda_0(1+s_\pm(\tau)^2)}{(1+M^2)^{3/2}},\\
 |D_\#^{\le m}E_\pm|+|D_\#^{\le m}d_\pm|\le P_m(\tau_{\rm max}).
\end{gathered}\label{s5:eq:54}
\end{equation}
Indeed, multiply \eqref{s5:eq:50} by $Q^\top$. Since \(Q^\top n=0\), the matrix acting on \(X\) before damping is \(-Q^\top K_BQ+(\partial_\tau Q)^\top Q\). For the reference values \(F_0,S_0\) and the frame
\[e_x=(0,-s_0),\qquad e_y=\frac{(1,-s_\pm s_0^\perp)}{\sqrt{1+s_\pm^2}},\]
the first term is \(B_\pm\). By \eqref{s5:eq:39} and Lemma~\ref{s5:result:11}, replacing the frame and coefficients by their reference values and including the clock derivative of the frame costs \(O(\tau_{\rm max}^{-1})\). Also, \eqref{s5:eq:47} gives \(|n_\pm|^2=B_p^2(1+s_\pm^2)+O(\tau_{\rm max}^{-1})\). Since $d_\pm=\varepsilon N^2|n_\pm|^2$,
\eqref{s5:eq:42} and \eqref{s5:eq:34} give
\[
 d_\pm=\frac{\Lambda_0(1+s_\pm^2)}{(1+M^2)^{3/2}}
       +O(\tau_{\rm max}^{-1}) .
\]
This is the first estimate for $d_\pm$ in \eqref{s5:eq:54}.
For the derivatives we apply Lemma~\ref{s5:result:11} to the
expressions for the frame in \eqref{s5:eq:52} and for $d$ in
\eqref{s5:eq:48}.

\subsubsection{A Gaussian envelope and its propagator bound}\label{s5:sec:5.2.4}
Since $a_0b_0=\Lambda_0^2$, the larger eigenvalue of
$B_\pm-d_{\rm ref}I$ is $\Lambda_0/\sqrt{1+s_\pm^2}-d_{\rm ref}$.
It has the same value for both pulses since $s_-=-s_+$. We normalize $G$ to be one at $\tau=\tau_{\rm max}/2$ and take
\begin{equation}
a_{\rm ref}(\tau)=\Lambda_0\left[
 \frac{1}{\sqrt{1+s_+(\tau)^2}}-
 \frac{1+s_+(\tau)^2}{(1+M^2)^{3/2}}\right],\quad
 G(\tau)=\exp\!\left(\int_{\tau_{\rm max}/2}^{\tau}a_{\rm ref}(u)\,du\right).\label{s5:eq:55}
\end{equation}
\begin{proposition}[Gaussian envelope and uniform principal propagator]\label{s5:result:12}
Uniformly in the choice of the label we have, for some $0<c\le C$,
\begin{equation}
e^{-C(\tau-\tau_{\rm max}/2)^2/\tau_{\rm max}}\le G(\tau)\le e^{-c(\tau-\tau_{\rm max}/2)^2/\tau_{\rm max}}\le1.\label{s5:eq:56}
\end{equation}
For $h(s)\in n(s)^\perp$ write $h(\tau)=\mathcal U_1(\tau,s)h(s)$,
where $h$ solves \eqref{s5:eq:49}. Thus $\mathcal U_1(\tau,s)$ maps
$n(s)^\perp$ into $n(\tau)^\perp$. For \(0\le s\le\tau\le \tau_{\rm max}\) we have
\begin{equation}
\|\mathcal U_1(\tau,s)\|\le C\frac{G(\tau)}{G(s)},\qquad d(\tau)\ge d_*>0.\label{s5:eq:57}
\end{equation}
The bounds are uniform in the native label. For each \(m\) the positive-order coefficient derivatives of \(\log G\) through this order are bounded by \(C_m \tau_{\rm max}\).
\end{proposition}
\begin{proof}
To prove \eqref{s5:eq:56}, we first note that at \(\tau=\tau_{\rm max}/2\) one has \(s_+=M\) and \(a_{\rm ref}=0\). Since $\partial_\tau s_+=M/\tau_{\rm max}$, one has
\[
\partial_\tau a_{\rm ref}(\tau)=-\frac{\Lambda_0Ms_+(\tau)}{\tau_{\rm max}}\left[(1+s_+(\tau)^2)^{-3/2}+2(1+M^2)^{-3/2}\right].
\]
In particular, by $M/2\le s_+\le3M/2$,
$c\le-\tau_{\rm max}\partial_\tau^2\log G\le C$. Recall that $a_{\rm ref}(\tau_{\rm max}/2)=0$. Thus for
$\tau\ge\tau_{\rm max}/2$, one has
\[
 c\frac{\tau-\tau_{\rm max}/2}{\tau_{\rm max}}
 \le -a_{\rm ref}(\tau)\le
 C\frac{\tau-\tau_{\rm max}/2}{\tau_{\rm max}} .
\]
Integrating once more we obtain \eqref{s5:eq:56}. For
$\tau\le\tau_{\rm max}/2$ we integrate from $\tau$ to $\tau_{\rm max}/2$.
Note also that $(\log G)/\tau_{\rm max}$ is a uniformly analytic
function of $\tau/\tau_{\rm max}$. The latter is affine on each lift
with bounded first derivatives by Lemma~\ref{s5:result:9}.

For the propagator estimate we use the uniformly invertible constant matrix \(D=\operatorname{diag}(r_*,1)\). By \eqref{s5:eq:53},
\[DB_\pm D^{-1}=\frac{\Lambda_0}{\sqrt{1+s_\pm^2}}\begin{pmatrix}0&1\\1&0\end{pmatrix}.\]
The larger eigenvalue is \(a_{\rm ref}+d_{\rm ref}\). Taking the real part of the inner product of the equation for \(DX\) with \(DX\) and using \eqref{s5:eq:54}, we obtain
\[\tfrac12\partial_\tau|DX|^2\le(a_{\rm ref}(\tau)+C/\tau_{\rm max})|DX|^2.\]
Since \(0\le\tau-s\le \tau_{\rm max}\), integration gives
\[|DX(\tau)|\le e^C\frac{G(\tau)}{G(s)}|DX(s)|.\]
Returning to the original frame proves the first bound in \eqref{s5:eq:57}. The positive lower bound for \(d\) follows from \eqref{s5:eq:34}, \eqref{s5:eq:47} and \eqref{s5:eq:48}.
\end{proof}

\subsubsection{Real primary amplitudes and their flux directions}\label{s5:sec:5.2.5}
We want $h^r$ to stay positive and comparable to $G$. In view of the
second vector in \eqref{s5:eq:52}, we take as initial data for
\eqref{s5:eq:53}
\begin{equation}
 \bar x_\pm(0)=\frac{\sqrt{1+s_\pm(0)^2}}{r_*}\,G(0),\qquad
 \bar y_\pm(0)=\frac{|n_\pm(0)|}{|n_\pm^{\theta,z}(0)|}\,G(0).
 \label{s5:eq:58}
\end{equation}
Indeed $h_\pm^r(0)=G(0)$ by \eqref{s5:eq:52}, and by \eqref{s5:eq:47}
we have $\bar y_\pm(0)/\bar x_\pm(0)=r_*+O(\tau_{\rm max}^{-1})$. We then solve \eqref{s5:eq:53}, set \(h_\pm=Q_\pm X_\pm\) and recover \(\pi_\pm\) from \eqref{s5:eq:50}.

\begin{proposition}[\textbf{Primary amplitudes}]\label{s5:result:13}
The real velocity amplitudes \(h_\pm\) satisfy
\begin{equation}
 \begin{aligned}
 cG(\tau)&\le h_\pm^r(\tau)\le |h_\pm(\tau)|\le CG(\tau),\\
 \frac{h_\pm^{\theta,z}}{h_\pm^r}
   &=-s_\pm(\tau)s_0^\perp
     -\sqrt{\frac{(\kappa_0-2)(1+s_\pm(\tau)^2)}2}\,s_0+O(\tau_{\rm max}^{-1}).
 \end{aligned}
 \label{s5:eq:59}
\end{equation}
The amplitudes do not depend on \(l_r\). On the native cover and every common cover in Lemma~\ref{s5:result:9} we have, for fixed \(m,j\),
\begin{equation}
 |D_x^{\le m}\partial_\tau^j h_\pm|\le P_{m,j}(\tau_{\rm max})G,\qquad
 |D_x^{\le m}\partial_\tau^j\pi_\pm|\le N^{-1}P_{m,j}(\tau_{\rm max})G.
 \label{s5:eq:60}
\end{equation}
\end{proposition}
\begin{proof}
As long as $\bar x>0$, put $\rho=\bar y/\bar x-r_*$. For each sign
the two components in \eqref{s5:eq:53} have the same damping $d_\pm$,
which cancels in the equation for $\rho$.
Since $b_0=a_0r_*^2$, we have, for $|\rho|\le r_*/2$,
\[
 \partial_\tau\rho+
 \frac{a_0(2r_*+\rho)}{\sqrt{1+s_\pm^2}}\,\rho
 =O(\tau_{\rm max}^{-1}) .
\]
The coefficient of $\rho$ is bounded below by a positive constant.
Hence by \eqref{s5:eq:58},
\[
 |\rho(\tau)|\le |\rho(0)|e^{-c\tau}
       +\frac{C(1-e^{-c\tau})}{c\tau_{\rm max}}
 \le\frac{C'}{\tau_{\rm max}}<\frac{r_*}{2}
\]
for $\tau_{\rm max}$ sufficiently large. Thus we can continue this
estimate up to the first possible zero of $\bar x$.
Dividing the first equation in \eqref{s5:eq:53} by $\bar x$, we get
\[
\begin{aligned}
 \frac{\partial_\tau\bar x}{\bar x}-a_{\rm ref}
 &=\frac{a_0}{\sqrt{1+s_\pm^2}}\left(\frac{\bar y}{\bar x}-r_*\right)
    +d_{\rm ref}-d_\pm
    +(E_\pm)_{11}+(E_\pm)_{12}(r_*+\rho)\\
 &=O(\tau_{\rm max}^{-1})
\end{aligned}
\]
by \eqref{s5:eq:54} and $a_0r_*=\Lambda_0$.
Hence $\bar x(\tau)/G(\tau)=(\bar x(0)/G(0))e^{O(\tau/\tau_{\rm max})}
\asymp1$ by \eqref{s5:eq:55} and \eqref{s5:eq:58}. This excludes
a first zero of $\bar x$. Now $\bar y\asymp G$ and by
\eqref{s5:eq:52},
\[
 h^r=\bar y\frac{|n_t|}{|n|},\qquad
 \frac{h^{\theta,z}}{h^r}
 =\frac{|n|}{(r_*+\rho)|n_t|}\frac{n_t^\perp}{|n_t|}
    -\frac{n^r}{|n_t|}\frac{n_t}{|n_t|}.
\]
Since $|n_t|\ge c$ and $r_*+\rho\ge r_*/2$, by \eqref{s5:eq:47}
and the bound for $\rho$ we may replace $n$ by $B_p(s_\pm,s_0^\perp)$
and $\rho$ by zero in the last expression with an error of order
$\tau_{\rm max}^{-1}$. Using $(s_0^\perp)^\perp=-s_0$, we obtain
\eqref{s5:eq:59}.

To prove \eqref{s5:eq:60}, we differentiate \eqref{s5:eq:53} with respect to the slow variables \(x\) at fixed \(\tau\).
For \(|\mu|=m\ge1\) we obtain
\[
 \partial_\tau D_x^\mu X_\pm
 =(B_\pm+E_\pm-d_\pm I)D_x^\mu X_\pm+S_{\mu,\pm}.
\]
Since \(B_\pm\) is independent of \(x\), by \eqref{s5:eq:54} and induction on \(m\) we have
\[
 |S_{\mu,\pm}(s)|
 =\left|\sum_{0<\beta\le\mu}\binom{\mu}{\beta}
 D_x^\beta(E_\pm-d_\pm I)(s)\,D_x^{\mu-\beta}X_\pm(s)\right|
 \le P_m(\tau_{\rm max})G(s).
\]
Differentiating \eqref{s5:eq:58} and using the derivative bounds for \(\log G\), we obtain
\(|D_x^\mu X_\pm(0)|\le P_m(\tau_{\rm max})G(0)\).
Let \(\mathcal V_\pm(\tau,s)=Q_\pm(\tau)^\top\mathcal U_{1,\pm}(\tau,s)Q_\pm(s)\)
be the propagator of \eqref{s5:eq:53}. Duhamel's formula gives
\[
 D_x^\mu X_\pm(\tau)
 =\mathcal V_\pm(\tau,0)D_x^\mu X_\pm(0)
 +\int_0^\tau\mathcal V_\pm(\tau,s)S_{\mu,\pm}(s)\,ds.
\]
Hence by \eqref{s5:eq:57},
\[
\begin{aligned}
 |D_x^\mu X_\pm(\tau)|
 &\le CP_m(\tau_{\rm max})\left(
 \frac{G(\tau)}{G(0)}G(0)+\int_0^\tau\frac{G(\tau)}{G(s)}G(s)\,ds\right)\\
 &=CP_m(\tau_{\rm max})(1+\tau)G(\tau).
\end{aligned}
\]
Since \(h_\pm=Q_\pm X_\pm\) and \(\tau\le\tau_{\rm max}\), this gives the desired bounds for the slow derivatives of \(h_\pm\).
We then obtain the clock derivatives from \eqref{s5:eq:53} and the factor \(N^{-1}\) for the pressure from \eqref{s5:eq:50}. The data and coefficients are independent of \(l_r\). For the estimates on the common covers, we apply Lemma~\ref{s5:result:9}.
\end{proof}

\paragraph{Time cutoff.}\label{s5:time-cutoff}
Take $\psi(\tau)=\chi_\tau(\tau/\tau_{\rm max})$, so that $\psi=1$
for $3/10\le\tau/\tau_{\rm max}\le7/10$ and $\supp\psi$ lies in
$1/6<\tau/\tau_{\rm max}<5/6$. Replacing $(h,\pi)$ by
$(\psi h,\psi\pi)$ in \eqref{s5:eq:49} gives
\begin{equation}
 \partial_\tau(\psi h)+K_B(\psi h)+d\,\psi h+iNn\,\psi\pi
       =(\partial_\tau\psi)h .
 \label{s5:eq:61}
\end{equation}
On \(\supp(\partial_\tau\psi)\) we have \(|\tau-\tau_{\rm max}/2|\ge \tau_{\rm max}/5\).
Using \eqref{s5:eq:56} and \eqref{s5:eq:60}, we bound each fixed joint derivative of the right-hand side of \eqref{s5:eq:61} by \(P_m(\tau_{\rm max})e^{-c\tau_{\rm max}}\). Evaluating the coefficients and carrier costs at most \(2^{C_m k}\) at each fixed order by \eqref{s5:eq:3}, \eqref{s5:eq:10} and \eqref{s5:eq:44}. Since \(\tau_{\rm max}\asymp2^{\nu\delta k}\), the resulting bound is \(C_m e^{-c'\tau_{\rm max}}\).
The cutoff fields extend smoothly by zero at both ends.

\subsubsection{The two averaged columns and their positive inverse}\label{s5:sec:5.2.6}
For the time being we leave out the factor $\zeta_k\zeta_{k,\alpha}$
which we shall put back in summing over the boxes. On the rectangle
belonging to $\gamma=(k,\alpha,\pm)$ put
\[
b_\gamma=\chi_{\rm aux}(l_r)\chi_\tau(\tau_\gamma/\tau_{\rm max})h_\gamma\cos(N\phi_\gamma),\quad H_\gamma=\langle b_\gamma^r b_\gamma^{\theta,z}\rangle_{\theta Y},\quad H_{k,\alpha}=[H_+\mid H_-].
\]
Here we first average in $\theta$ and then in $Y$ with respect to the
normalized Haar measure. If the boxes overlap, the corresponding
rectangles are disjoint on the common cover by Proposition~\ref{s5:result:5}.
Hence in taking the mean of the product we need only pair each
label with itself.

\begin{lemma}[\textbf{Integrated covariance columns}]\label{s5:result:14}
We can write the two columns in the following form with
$c/\sqrt{\tau_{\rm max}}\le J_\pm\le C/\sqrt{\tau_{\rm max}}$,
\begin{equation}
 H_\pm=J_\pm\bigl(-A_cs_0\mp M s_0^\perp+e_\pm\bigr),\qquad
 A_c=\sqrt{\frac{(\kappa_0-2)(1+M^2)}2},\qquad |e_\pm|\le C\tau_{\rm max}^{-1/2}.
 \label{s5:eq:62}
\end{equation}
On the outer box the matrix \(H_{k,\alpha}\) is invertible and
\begin{equation}
\begin{gathered}
 |\det H_{k,\alpha}|\ge c\tau_{\rm max}^{-1},\qquad \|H_{k,\alpha}^{-1}\|\le C\sqrt{\tau_{\rm max}},\\
 |D_x^{\le m}H_{k,\alpha}|+|D_x^{\le m}H_{k,\alpha}^{-1}|\le P_m(\tau_{\rm max}).
\end{gathered}\label{s5:eq:63}
\end{equation}
\end{lemma}
\begin{proof}
Since \(Np_{\theta,\gamma}\in\mathbb Z\setminus\{0\}\), we have \(\langle\cos^2(N\phi_\gamma)\rangle_\theta=1/2\). Thus \eqref{s5:eq:22} gives
\begin{equation}
 \begin{pmatrix}H_\gamma\\ J_\gamma\end{pmatrix}
 =\frac{r_0|\det(v_r,v_t)|}{\tau_{\rm max}}
 \left(\int\chi_{\rm aux}(l_r)^2\,dl_r\right)
 \int_0^{\tau_{\rm max}}\chi_\tau(\tau/\tau_{\rm max})^2 h_\gamma^r
 \begin{pmatrix} h_\gamma^{\theta,z}\\ h_\gamma^r\end{pmatrix}\,d\tau .
 \label{s5:eq:64}
\end{equation}
These averages are invariant under pullback. Using \(h_\gamma^r\asymp G\) and \(\chi_\tau=1\) near the midpoint, we obtain from \eqref{s5:eq:56}
\[
\begin{gathered}
\int_0^{\tau_{\rm max}}\chi_\tau(\tau/\tau_{\rm max})^2(h_\gamma^r)^2\,d\tau\asymp\sqrt{\tau_{\rm max}},\\
\int_0^{\tau_{\rm max}}\frac{|\tau-\tau_{\rm max}/2|}{\tau_{\rm max}}\chi_\tau(\tau/\tau_{\rm max})^2(h_\gamma^r)^2\,d\tau=O(1).
\end{gathered}
\]
By \eqref{s5:eq:64} we divide the first integral by $\tau_{\rm max}$
and multiply by a fixed positive constant to obtain $J_\gamma$.
Thus $J_\gamma\asymp\tau_{\rm max}^{-1/2}$. To compute
$H_\gamma/J_\gamma$ we average $h_\gamma^{\theta,z}/h_\gamma^r$
with weight $\chi_\tau^2(h_\gamma^r)^2$. At the middle of the
interval $s_\pm=\pm M$, and
$|s_\pm(\tau)\mp M|=M|\tau-\tau_{\rm max}/2|/\tau_{\rm max}$.
Hence by \eqref{s5:eq:59},
\[
 \left|\frac{h_\pm^{\theta,z}}{h_\pm^r}+A_cs_0\pm Ms_0^\perp\right|
 \le C\frac{|\tau-\tau_{\rm max}/2|}{\tau_{\rm max}}
       +\frac C{\tau_{\rm max}} .
\]
To average $|\tau-\tau_{\rm max}/2|/\tau_{\rm max}$ we divide
the second integral above by the first. The quotient is
$O(\tau_{\rm max}^{-1/2})$, proving \eqref{s5:eq:62}.
Writing the two columns in the basis $s_0,s_0^\perp$, one has
\[
[s_0\mid s_0^\perp]^{\mathsf T}H_{k,\alpha}\operatorname{diag}(J_+^{-1},J_-^{-1})=\begin{pmatrix}-A_c&-A_c\\-M&M\end{pmatrix}+O(\tau_{\rm max}^{-1/2}).
\]
The leading determinant \(-2A_cM\) stays away from zero by \eqref{s5:eq:35} and \eqref{s5:eq:41}. For large \(k\), \eqref{s5:eq:62} therefore gives the bounds in \eqref{s5:eq:63}. Using \eqref{s5:eq:60} to differentiate \eqref{s5:eq:64}, we bound the derivatives of \(H_{k,\alpha}\) by \(P_m(\tau_{\rm max})\). We then differentiate \(H_{k,\alpha}H_{k,\alpha}^{-1}=I\) to obtain the same bounds for the inverse.
\end{proof}

\begin{proposition}[\textbf{Positive primary matching}]\label{s5:result:15}
On each outer box of a sufficiently high band, both entries in
\begin{equation}
 \begin{pmatrix}g_+^2\\g_-^2\end{pmatrix}=H_{k,\alpha}^{-1}\widehat T_B
 \label{s5:eq:65}
\end{equation}
are strictly positive in the open stress annulus. In particular,
\begin{equation}\label{gev:columns}
 J_\pm\asymp \tau_{\rm max}^{-1/2},\qquad
 \|H_{k,\alpha}^{-1}\|\le C\sqrt{\tau_{\rm max}},\qquad
 g_\pm^2\asymp\sqrt{\tau_{\rm max}}\,|\widehat T_B| .
\end{equation}
For every fixed \(m\) one has
\begin{equation}
 \begin{aligned}
  g_\gamma^2&\ge c\sqrt{\tau_{\rm max}}\,\omega,\\
 |D_x^{\le m}g_\gamma^2|&\le P_m(\tau_{\rm max})\omega d_{\rm edge}^{-q'_m},\qquad
 |D_x^{\le m}g_\gamma|\le P_m(\tau_{\rm max})\sqrt{\omega}\,d_{\rm edge}^{-q'_m}.
 \end{aligned}
 \label{s5:eq:66}
\end{equation}
Taking the positive square roots gives functions independent of $Y$
and of the carrier angle. We can extend both smoothly by zero at the
two radial ends.
\end{proposition}
\begin{proof}
Write $\widehat T_B=T_ns_0+T_\perp s_0^\perp$. To see that both coefficients in \eqref{s5:eq:65} are positive, we
first solve
\[
 c_+^0(-A_cs_0-Ms_0^\perp)+c_-^0(-A_cs_0+Ms_0^\perp)=\widehat T_B .
\]
These are the columns in \eqref{s5:eq:62} after division by $J_\pm$
and omission of $e_\pm$. We have
\[
c_+^0+c_-^0=-\frac{T_n}{A_c},\quad
 c_+^0-c_-^0=-\frac{T_\perp}{M},\qquad
 c_\pm^0=\frac12\left(-\frac{T_n}{A_c}\mp\frac{T_\perp}{M}\right).
\]
In particular
\[
 \min(c_+^0,c_-^0)=\frac{-T_n}{2A_c}
 \left(1-\frac{A_c|T_\perp|}{M(-T_n)}\right).
\]
By \eqref{s5:eq:40} and \eqref{s5:eq:41} we have
\[T_n\le-c|\widehat T_B|,\qquad \frac{A_c|T_\perp|}{M(-T_n)}\le1-c'\]
with fixed $c,c'>0$. Hence $c'(-T_n)/(2A_c)\le c_\pm^0
\le C|\widehat T_B|$.
Putting back $e_\pm$, we obtain by \eqref{s5:eq:62}--\eqref{s5:eq:63}
\[
 J_\pm g_\pm^2=c_\pm^0+O(\tau_{\rm max}^{-1/2}|\widehat T_B|).
\]
Since $J_\pm\asymp\tau_{\rm max}^{-1/2}$, this proves \eqref{gev:columns}.
By \eqref{s5:eq:37} we have also the lower bound in \eqref{s5:eq:66}.
Differentiating $(g_+^2,g_-^2)^\top=H_{k,\alpha}^{-1}\widehat T_B$
and using \eqref{s5:eq:63} and \eqref{s5:eq:37}, we get the second inequality.

Put $v=g_\gamma^2$. For $|\mu|>0$, the terms in $\partial_x^\mu\sqrt v$
are constant multiples of
\[
 v^{1/2-j}\prod_{i=1}^j\partial_x^{\mu_i}v,\qquad
 |\mu_i|\ge1,\qquad \sum_{i=1}^j\mu_i=\mu .
\]
By the first two inequalities in \eqref{s5:eq:66}, the weight in
this product is $\omega^{1/2-j}\omega^j=\sqrt\omega$, up to powers
of $\tau_{\rm max}$ and $d_{\rm edge}^{-1}$. This proves the last
inequality in \eqref{s5:eq:66}. Since $\sqrt\omega$ tends to zero
faster than any power of $d_{\rm edge}$, we can extend $g_\gamma$
smoothly by zero at both ends.
\end{proof}
Inserting \(\chi_{\rm ref}\) from \eqref{gev:radial-cutoffs}, we define the reference wave before taking the curl by
\begin{equation}
  \begin{gathered}
 w_\gamma^{\rm pre}=U_k\varepsilon_k^{1/2}\zeta_k\zeta_{k,\alpha}
      \chi_{\rm ref}g_\gamma
      \chi_{\rm aux}\chi_\tau h_\gamma\cos(N_k\phi_\gamma),\\
 W_0^{\rm pre}=\sum_\gamma w_\gamma^{\rm pre}.
  \end{gathered}
 \label{s5:eq:67}
\end{equation}
The sum is locally finite for \(\lambda>0\). By \eqref{s5:eq:17}, \(w_\gamma^{\rm pre}\otimes w_{\gamma'}^{\rm pre}=0\) for distinct labels. For a fixed $k,\alpha$ we sum first over the two signs.
By \eqref{s5:eq:65} the sum of the two columns with coefficients
$g_+^2,g_-^2$ is $\widehat T_{B,k}$. Now
$U_k^2\varepsilon_k\widehat T_{B,k}=\mathsf T_B$ by \eqref{s5:eq:34}.
Thus for $0<\lambda\le2^{-k_0}$ we can use \eqref{s5:eq:14} to obtain
\begin{equation}
 \begin{aligned}
 \mathcal C(W_0^{\rm pre})
 &=\langle(W_0^{\rm pre})^r(W_0^{\rm pre})^{\theta,z}\rangle_{\theta Y}\\
 &=\chi_{\rm ref}^2\sum_{k,\alpha}\zeta_k^2\zeta_{k,\alpha}^2
  U_k^2\varepsilon_k\,\widehat T_{B,k}
 =\chi_{\rm ref}^2\mathsf T_B .
 \end{aligned}
 \label{s5:eq:68}
\end{equation}
The remaining background force \(f_{\rm edge}\) satisfies \(f_{\rm edge}^r=0\) and
\begin{equation}\label{gev:missing}
 f_{\rm edge}^j=-r^{-q_j}\partial_r\big[r^{q_j}(1-\chi_{\rm ref}^2)\mathsf T_B^j\big],
 \qquad j=\theta,z,\qquad (q_\theta,q_z)=(2,1).
\end{equation}
Multiplying by $r^{q_j}$ and integrating in $r$, we get
$\int_0^\infty r^{q_j}f_{\rm edge}^j\,dr=0$ since the expression in
brackets vanishes at both ends of the stress annulus.
Subtracting \(f_{\rm edge}\) leaves the radial force, velocity and pressure unchanged and hence preserves the three defects in \eqref{joint:defects}.
By \eqref{gev:radial-cutoffs}, \(f_{\rm edge}\) is supported in \(d_{\rm edge}\le D_\lambda/2\) on the stress annulus.
For every fixed \(m\), \eqref{gev:edge-factors} and \eqref{gev:scales} give
\[
 \frac{|D_x^{\le m}f_{\rm edge}^j|}{F_k}
 \le P_m(\tau_{\rm max})e^{-c\tau_{\rm max}},
 \qquad j=\theta,z,\quad x=(\widehat R,\widehat Z,\widehat T).
\]
We keep \(f_{\rm edge}\) separate in the final force. After we subtract \(f_{\rm edge}\), the background and reference waves below leave zero force for \(d_{\rm edge}<D_\lambda/4\).

\begin{figure}[H]
\centering
\begin{tikzpicture}[font=\small,x=1cm,y=1cm,>=stealth]
 \begin{scope}
  \draw[->] (-2.65,0)--(2.85,0) node[right] {$\tau$};
  \draw[->] (-2.58,-.03)--(-2.58,2.15);
  \fill[black!9] plot[domain=-.76:.76,samples=35] (\x,{1.62*exp(-1.3*\x*\x)})
     --(.76,0)--(-.76,0)--cycle;
  \draw[thick] plot[domain=-2.47:2.47,samples=65] (\x,{1.62*exp(-1.3*\x*\x)});
  \draw[dashed,black!55] (0,0)--(0,1.62);
  \node[below] at (-2.52,0) {$0$};
  \node[below] at (0,0) {$\tau_{\rm max}/2$};
  \node[below] at (2.52,0) {$\tau_{\rm max}$};
  \draw[<->] (-.76,.58)--(.76,.58);
  \node[font=\footnotesize,fill=black!9,inner sep=.8pt] at (0,.29) {$O(\sqrt{\tau_{\rm max}})$};
  \node at (0,2.12) {Clock concentration};
 \end{scope}
 \begin{scope}[shift={(6.9,.84)},x=1.58cm,y=.89cm]
  \fill[black!8] (0,0)--(-1,-1)--(-1,1)--cycle;
  \draw[->,black!45] (-1.58,0)--(.50,0) node[right] {$s_0$};
  \draw[->,black!45] (0,-1.22)--(0,1.35) node[above] {$s_0^\perp$};
  \draw[thick,->] (0,0)--(-1,1);
  \draw[thick,->] (0,0)--(-1,-1);
  \draw[dashed,black!65] (-1,-1)--(-1,1);
  \draw[->,very thick] (0,0)--(-1,.29);
  \node[left] at (-1,1) {$H_-$};
  \node[left] at (-1,-1) {$H_+$};
  \node[left] at (-1,.29) {$\widehat T_B$};
 \end{scope}
\end{tikzpicture}
\caption{Gaussian concentration in the pulse clock (left) and the two leading flux directions (right).
In units \(A_c,M\) along \(s_0,s_0^\perp\), the columns \(H_+,H_-\) point to leading order
 along \((-1,-1)\) and \((-1,1)\), respectively. 
Since the direction of $\widehat T_B$ lies strictly between the two
directions, both coefficients remain positive when we vary the directions
by $O(\tau_{\rm max}^{-1/2})$.}
\label{fig:pulse-covariance}
\end{figure}
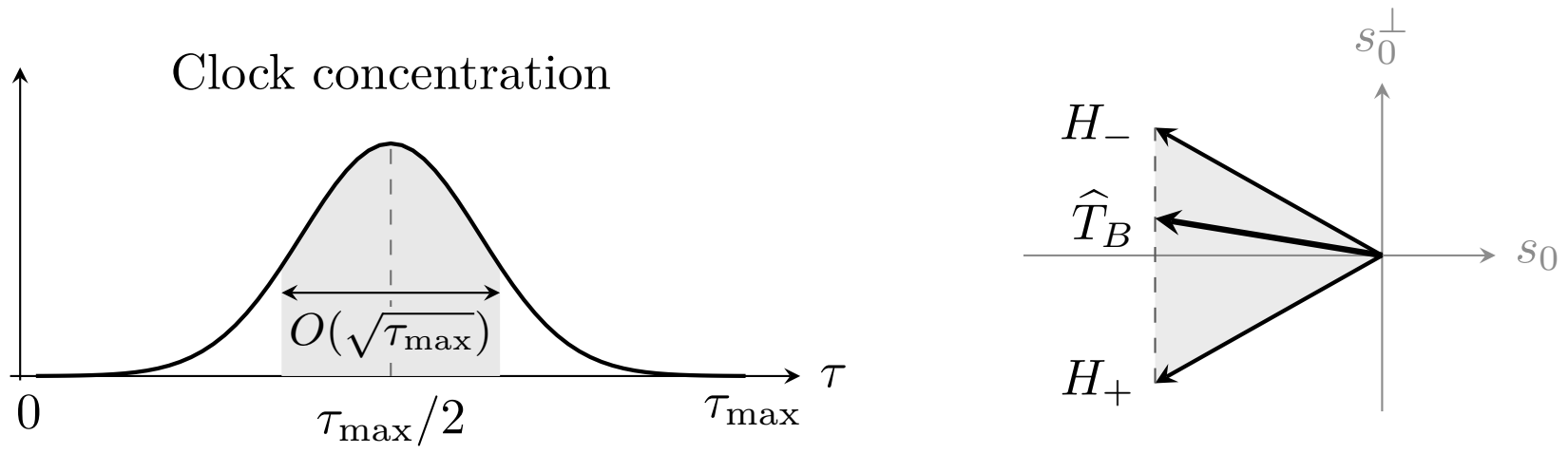

Figure~\ref{fig:pulse-covariance} shows the normalized columns and the target direction.

\subsubsection{Exact curls and the coefficient bounds used later}\label{s5:sec:5.2.7}
We write the coefficient of $U\cos(N\phi_\gamma)$ in the reference wave
in \eqref{s5:eq:67} as
\[
 a_\gamma=\varepsilon^{1/2}\zeta_k\zeta_{k,\alpha}
 \chi_{\rm ref}g_\gamma\chi_{\rm aux}\chi_\tau h_\gamma .
\]
To keep this term and have zero divergence, we put
\begin{equation}
 A_\gamma=-\frac{U}{2^k N}\,
       \frac{n_\gamma\times a_\gamma}{|n_\gamma|^2}\sin(N\phi_\gamma),
 \qquad w_\gamma=\curl A_\gamma .
 \label{s5:eq:69}
\end{equation}
In taking the curl we use \eqref{s5:eq:7} to account for the dependence
of $Y_i$ on the physical variables. Let us first differentiate $\sin(N\phi_\gamma)$.
Since $2^{-k}\nabla\phi_\gamma=n_\gamma$ and $n_\gamma\cdot a_\gamma=0$,
the coefficient of $U\cos(N\phi_\gamma)$ is
\[
 -\frac{n_\gamma\times(n_\gamma\times a_\gamma)}{|n_\gamma|^2}
 =a_\gamma .
\]
For the other term write $C=2^{-k}\curl_{\rm coef}$. Here we keep
the carrier angle fixed and differentiate also the cylindrical
unit vectors. Thus
\begin{equation}
w_\gamma=U\big(a_\gamma\cos(N\phi_\gamma)+b_\gamma^{\rm corr}\sin(N\phi_\gamma)\big),\quad b_\gamma^{\rm corr}=-N^{-1}C\!\left(\frac{n_\gamma\times a_\gamma}{|n_\gamma|^2}\right).\label{s5:eq:70}
\end{equation}
Since \(A_\gamma\) extends smoothly by zero, \(w_\gamma\) is divergence-free and vanishes outside the support of \(A_\gamma\). We include all derivatives of \(\chi_{\rm ref}\) arising in \eqref{s5:eq:70} in \(b_\gamma^{\rm corr}\).

We take the pressure \(p_\gamma=U^2\operatorname{Re}
(\varpi_\gamma e^{iN\phi_\gamma})\), where
\[
\varpi_\gamma=\varepsilon^{1/2}\zeta_k\zeta_{k,\alpha}
 \chi_{\rm ref}g_\gamma\chi_{\rm aux}\chi_\tau\pi_\gamma .
\]
By \eqref{s5:eq:49} the principal pressure term cancels the normal component of the velocity equation. Of the scalar factors multiplying \(h_\gamma\), only \(\chi_\tau\) depends on \(\tau_\gamma\). Hence \eqref{s5:eq:61} gives the remaining principal cutoff term.

\begin{corollary}[\textbf{Size and covariance of an exact pulse}]\label{s5:result:16}
For every fixed coefficient order \(m\), one has
\begin{equation}
 \begin{aligned}
 |D_\#^{\le m}a_\gamma|
    &\le P_m(\tau_{\rm max})\varepsilon^{1/2}\sqrt\omega\,G_\gamma,\\
  |D_\#^{\le m}\varpi_\gamma|
    &\le P_m(\tau_{\rm max})\varepsilon\sqrt\omega\,G_\gamma,\\
 |D_\#^{\le m} b_\gamma^{\rm corr}|
    &\le P_m(\tau_{\rm max})\varepsilon^{1-\delta_0}\sqrt\omega\,G_\gamma .
 \end{aligned}
 \label{s5:eq:71}
\end{equation}
For $d_{\rm edge}\ge D_\lambda/4$ we may first divide by
$\sqrt\omega\,G_\gamma$ and then take the derivatives in these estimates.
Taking the angular mean of the cylindrical components at fixed
$t,r,z$ and $Y$, we have
\begin{equation}
 \langle w_\gamma\otimes w_\gamma\rangle_\theta=
   \frac{U^2}{2}\big(a_\gamma\otimes a_\gamma+
      b_\gamma^{\rm corr}\otimes b_\gamma^{\rm corr}\big).
 \label{s5:eq:72}
\end{equation}
Put $W_0=\sum_\gamma w_\gamma$. On $\mathcal B_k$ with
$0<\lambda\le2^{-k_0}$, for $x=(\widehat R,\widehat Z,\widehat T)$
and each fixed $m$ we have
\[
 \left|D_x^{\le m}\left(\langle W_0^rW_0^{\theta,z}\rangle_{\theta Y}
        -\chi_{\rm ref}^2\mathsf T_B\right)\right|
 \le U_k^2P_m(\tau_{\rm max}(k))\varepsilon_k^{2-2\delta_0}\omega .
\]
\end{corollary}
\begin{proof}
The cylindrical components of $a_\gamma$ and $b_\gamma^{\rm corr}$
in \eqref{s5:eq:70} are independent of $\theta$. Since
$Np_{\theta,\gamma}$ is a nonzero integer,
\[
 \langle\cos^2(N\phi_\gamma)\rangle_\theta
 =\langle\sin^2(N\phi_\gamma)\rangle_\theta=\tfrac12,\qquad
 \langle\cos(N\phi_\gamma)\sin(N\phi_\gamma)\rangle_\theta=0.
\]
This proves \eqref{s5:eq:72}.

For $\gamma=(k_\gamma,\alpha,\pm)$ put $U_\gamma=U_{k_\gamma}$.
By \eqref{s5:eq:17} the products of waves with distinct labels vanish
on the common cover. Taking the $r\theta$ and $rz$ entries in
\eqref{s5:eq:72} and averaging in $Y$, we get
\[
 \langle W_0^rW_0^{\theta,z}\rangle_{\theta Y}
 =\chi_{\rm ref}^2\mathsf T_B+
 \tfrac12\sum_\gamma U_\gamma^2
   \langle (b_\gamma^{\rm corr})^r(b_\gamma^{\rm corr})^{\theta,z}\rangle_Y .
\]
Here the sum of the terms containing $a_\gamma\otimes a_\gamma$
is precisely $\chi_{\rm ref}^2\mathsf T_B$ by \eqref{s5:eq:68}.

On the support of $\chi_{\rm ref}$, we have
$d_{\rm edge}^{-1}\le4D_\lambda^{-1}\le C\sqrt{\tau_{\rm max}}$.
Thus we can absorb the powers of $d_{\rm edge}^{-1}$ in \eqref{s5:eq:66}
into $P_m(\tau_{\rm max})$. Together with \eqref{s5:eq:60} and the
cutoff estimates this gives the bound for $a_\gamma$ in \eqref{s5:eq:71}.
For $\varpi_\gamma$ we have the additional factor
$N^{-1}\le\varepsilon^{1/2}$ by \eqref{s5:eq:60} and \eqref{s5:eq:34}.
For $b_\gamma^{\rm corr}$ the factor in addition to $\sqrt\varepsilon$
is at most
\[
 N^{-1}P_m(\tau_{\rm max})\varepsilon^{-\delta_0}
 \le P_m(\tau_{\rm max})\varepsilon^{1/2-\delta_0}
\]
by \eqref{s5:eq:70}, \eqref{s5:eq:10} and Lemma~\ref{s5:result:9}.
If we take out $\sqrt\omega\,G_\gamma$ before differentiating,
we use also \eqref{intro:edge-weight} and \eqref{s5:eq:55} for
the positive order derivatives of the logarithms. These cost at
most another $P_m(\tau_{\rm max})$.

We can differentiate under the $Y$-average in the last sum.
On $\mathcal B_k$ only labels with $|k_\gamma-k|\le2$ occur, so
the scales on the two bands are comparable and the change of slow
coordinates has uniformly bounded derivatives. By \eqref{s5:eq:71}
and $G_\gamma\le1$, each of the two factors contributes at most
$P_m(\tau_{\rm max}(k))\varepsilon_k^{1-\delta_0}\sqrt\omega$.
The bounded overlap of the boxes proves the last assertion.
\end{proof}

\section{Unified pulse correction}\label{sec:unified}

\subsection{Fixed data and the joint unknowns}

By Proposition~\ref{assembly:band-data} we have
\[
 \NS(u_B,p_B)=-\mathcal D\mathsf T_B,\qquad E_B=0.
\]
In Section~5 we have chosen the two families of pulses to match the stress in the mean. We now have to correct the force produced by these pulses and at the same time satisfy the moment conditions. To this end we keep the phases, cutoffs, covers, clocks and initial sections of Section~5 fixed. Recall that the stress is supported in \([R_{\rm in},R_{\rm ex}]\), the instability and cone conditions hold and the four-row Gram matrix on \(I_p\) has a uniformly bounded inverse.

We fix a band \(\overline{\mathcal B}_k\). Here and in Section~7 we take \(k\ge k_0+1\) sufficiently large so that the sums of squares in \eqref{s5:eq:14} are equal to one on this band. For simplicity we write
\[
 \varepsilon=2^{-\delta k},\qquad U=2^{(1+\delta)k},\qquad
 F=2^{(3+\delta)k},\qquad N\asymp\varepsilon^{-1/2},\qquad \delta_0=10^{-5}.
\]
We use \(\tau_{\rm max}(k)\asymp\varepsilon^{-\nu}\), \(h_k=\varepsilon^{2\nu}\) and \(D_\lambda=\lambda^{\nu\delta/2}\) as in Section~\ref{s5:sec:5}. Note that we have to include also the pulses from the neighboring bands. More precisely, we take every label whose broad support meets \(\overline{\mathcal B}_k\), without changing its clock or initial section. We work on \(Y_c\), where \(c=c_k=i(k-2)\), or decrease \(c\) by a bounded number of levels. In either case \(M=2^{-kd_0}\Lambda_r^c\asymp\varepsilon^{-\delta_0}\).
By \eqref{s5:eq:17}, products of fields with distinct labels vanish on this cover.

\paragraph{Dimension lifting and physical evaluation.}
In Sections~6 and 7 we first regard \(Y_c\in\mathbb T^2\) as independent of \(t,r,\theta,z\).
At level \(c\) the two operators in \eqref{s5:eq:7} are
\[
 D_t=\partial_t+\Lambda_t^c v_t\cdot\nabla_{Y_c},\qquad
 D_r=\partial_r+d_0r^{d_0-1}\Lambda_r^c v_r\cdot\nabla_{Y_c}.
\]
Replacing \(\partial_t,\partial_r\) by \(D_t,D_r\) in the Navier--Stokes equations with force \(g\), we obtain
\[
 \NS(u,p)=D_tu+(u\cdot\nabla)u+\nabla p-\Delta u=g,\qquad
 \Div u=\frac1rD_r(ru^r)+\frac1r\partial_\theta u^\theta+\partial_z u^z=0,
\]
where
\[
 \nabla=e_rD_r+e_\theta\frac1r\partial_\theta+e_z\partial_z,\qquad
 \Delta=D_r^2+\frac1rD_r+\frac1{r^2}\partial_\theta^2+\partial_z^2.
\]
Here \(\partial_\theta\) acts also on the unit vectors, since \(\partial_\theta e_r=e_\theta\) and \(\partial_\theta e_\theta=-e_r\).

For the waveform with label \(\gamma\), we first put \(\eta=N_\gamma\phi_\gamma(t,r,\theta,z,Y_c)\). For the function \(h\) so obtained we distinguish the following two operations.
\[
\begin{aligned}
 \langle h\rangle_Y(t,r,\theta,z)&=\int_{\mathbb T^2}h(t,r,\theta,z,Y_c)\,dY_c,\\
 h_{\rm phys}(t,r,\theta,z)&=h\bigl(t,r,\theta,z,E^c(tv_t+r^{d_0}v_r)\bmod\mathbb Z^2\bigr).
\end{aligned}
\]
Differentiating the second identity, one has \(\partial_t h_{\rm phys}=(D_t h)_{\rm phys}\) and \(\partial_r h_{\rm phys}=(D_r h)_{\rm phys}\). Since the value substituted for \(Y_c\) is independent of \(\theta,z\), the other two derivatives commute with this substitution. Hence
\[
 \partial_t u_{\rm phys}+(u_{\rm phys}\cdot\nabla)u_{\rm phys}
 +\nabla p_{\rm phys}-\Delta u_{\rm phys}=g_{\rm phys},\qquad
 \Div u_{\rm phys}=0.
\]

We first specify the unknowns. For the nonzero angular modes we take the force itself. The same is true of the part of the tangential angular mean with zero mean in \(Y_c\). For the double mean we cannot prescribe the two tangential components arbitrarily, in view of \eqref{joint:integrals} below. We shall use instead two radial potentials and the three quantities \(P,J^{\theta z},J^{z\theta}\) in \eqref{joint:defects}. We divide the components by the following factors.
\begin{center}
\begin{tabular}{ll}
\toprule
Component & Normalizing factor\\
\midrule
Nonzero carrier on label \(\gamma\) & \(F\varepsilon^{-3/10-\delta_0}\sqrt{\omega}G_\gamma\)\\
Tangential auxiliary fluctuation & \(F\varepsilon^{-\delta_0}\omega\)\\
Tangential double mean & \(F\varepsilon^{1/5-\delta_0}\omega\)\\
\((P,J^{\theta z},J^{z\theta})\) & \(U^2\varepsilon^{1-\delta_0}(1,2^{-3k},2^{-2k})\)\\
\end{tabular}
\end{center}
In passing from the tangential double mean to its potentials we integrate against \(r^2\,dr\) and \(r\,dr\), respectively. Hence we multiply the third factor in the table by \(2^{-3k}\) for the angular potential and by \(2^{-2k}\) for the axial one. There is no row for the angular mean of the radial force.
We shall take care of it by adding to the pressure one
function of compact support in $r$.

Let $\mathcal C_k$ denote multiplication by the factors
just given for the different components and $\mathcal R_k$
the corresponding division on
\[
 1/2\le\widehat\lambda\le2,\quad R_{\rm in}\le R\le R_{\rm ex},\quad |Z|\le1
\]
For example, if a label $\gamma$ of band $k'$ occurs on
this band, we have on the support of its source
\[
 (\mathcal R_k z)_{o,\gamma}
 =\frac{z_{o,\gamma}}
 {F_{k'}\varepsilon_{k'}^{-3/10-\delta_0}\sqrt\omega\,G_\gamma},
 \qquad k'=k_\gamma ,
\]
whether or not $k'=k$. In each division we take zero off
the support. For $P,J^{\theta z},J^{z\theta}$ we have
already integrated in $r$. Thus we omit the restriction on
$R$ and make no radial cutoff in these three functions of $t,z$. We take one-sided derivatives at the boundary
in $\widehat\lambda,Z$.

\paragraph{Coefficient norms.}
In \eqref{joint:translated} below the translation depends on \(s^{d_0}-r^{d_0}\). It will be convenient to use
\[
 u=(2^k r)^{d_0},\qquad y=(\widehat\lambda,u,Z,Y_c).
\]
On the annulus \(u=\widehat\lambda^{d_0}(2R)^{d_0/2}\) and the inverse change of variables are uniformly analytic. For \(v=\sum_m v_m(y)e^{im\eta}\) we put
\begin{equation}\label{gev:norm}
\begin{gathered}
 [v]_n=\sum_m\max_{|\alpha|+j=n}\big\||m|^j\partial_y^\alpha v_m\big\|_\infty,\\
 |v|_q=\sum_{n=0}^q[v]_n,\qquad
 \|v\|_\rho=\sum_{n\ge0}\frac{\rho^n}{(n!)^2}[v]_n.
\end{gathered}
\end{equation}
For a function of \(y\) alone we take \(m=j=0\). We omit the variables which do not occur and take the maximum over components and labels. In taking the finite Fourier sums we replace $u$ by $R$ in
\eqref{gev:norm}.

Put $\tau_{\rm max}=\tau_{\rm max}(k)$. Since
$\lambda\asymp2^{-k}$ on the band, we have
\[
 h_k^{-1}\asymp\tau_{\rm max}^2,\qquad
 D_\lambda^{-1}\asymp\tau_{\rm max}^{1/2},\qquad
 \tau_{\rm max}(k')\asymp\tau_{\rm max}\quad (|k'-k|\le2).
\]
We shall include fixed powers of $h_k^{-1}$ and $D_\lambda^{-1}$
in $P(\tau_{\rm max})$. As in Section~5, $P(t)=C(1+t)^C$ need
not be the same at each occurrence. The exponent is independent
of $\nu$ and also of $n$ in \eqref{gev:norm}. We write out
separately the powers of $\varepsilon^{-\delta_0}$.

Take $C_1$ sufficiently large and put
\[
 0<\rho'<\rho\le\varepsilon^{C_1\nu},\qquad
 \Lambda=1+\frac{\rho}{(\rho-\rho')^2}.
\] We have
\[
 \|vw\|_\rho\le\|v\|_\rho\|w\|_\rho,\qquad
 \|\partial v\|_{\rho'}\le C\Lambda\|v\|_\rho
\]
for scalar functions $v,w$ and any one derivative $\partial$ in
\eqref{gev:norm}. Indeed, in the first inequality, the terms with
$i$ derivatives on $v$ and $j$ on $w$ give at most
\[
 \sum_{i,j\ge0}\frac{\rho^{i+j}}{((i+j)!)^2}
 \binom{i+j}i[v]_i[w]_j
 =\sum_{i,j\ge0}\binom{i+j}i^{-1}
 \frac{\rho^i[v]_i}{(i!)^2}\frac{\rho^j[w]_j}{(j!)^2}.
\]
Here in the Fourier coefficient of order $m$ we have put $m=m_1+m_2$
and summed in $m_1,m_2$ independently. For the second inequality
we have $[\partial v]_n\le[v]_{n+1}$ and
\[
 \frac{(\rho')^n}{(n!)^2}\frac{((n+1)!)^2}{\rho^{n+1}}
 \le\frac{C}{\rho(1-\rho'/\rho)^2}.
\]
For $j$ derivatives we take the radii $\rho-i(\rho-\rho')/j$,
$0\le i\le j$, and lose at most $Cj^2\Lambda$ each time. Here $j$ is fixed.
We can differentiate before taking the directional inverse. By \eqref{s5:eq:11} and \(H^2(\mathbb T^2)\subset L^\infty\), we lose three derivatives in taking this inverse.

\paragraph{The Gaussian weights.}
We denote by \(\|v\|_\rho^+\) the sum in \eqref{gev:norm} with the term \(n=0\) omitted.
For \(d_{\rm edge}\ge D_\lambda/4\), the derivatives of order \(n\ge1\) of \(\log\omega\) are bounded by \(C^{n+1}n!D_\lambda^{-2-n}\). Note that \(D_\lambda^{-3}\asymp\varepsilon^{-3\nu/2}\). Also, in the clock of each label, \(\log G=\tau_{\rm max}g(\tau/\tau_{\rm max})\), where \(g\) is uniformly analytic and \(\tau/\tau_{\rm max}\) is affine on each lift. Summing for \(n\ge1\), one obtains
\begin{equation}\label{gev:log}
 \|\log\omega\|_\rho^+\le C\rho\varepsilon^{-3\nu/2},\qquad
 \|\log G\|_\rho^+\le C\rho \tau_{\rm max} .
\end{equation}
For example, a cutoff on an interval of length $h_k$ gives in the
norm a sum bounded by $C\sum_{n\ge0}(C\rho/h_k)^n$. Here $\rho/h_k\le\varepsilon^{(C_1-2)\nu}$.
The same calculation applies to the other cutoffs. For
$\widehat T_B/\omega$ and $\omega/|\widehat T_B|$ we use
\eqref{gev:band-quotient}, taking $4/D_\lambda$ for
$d_{\rm edge}^{-1}$ on $d_{\rm edge}\ge D_\lambda/4$.

Let us give the estimate for division, also for matrices.
Put $V=v^{-1}$, where $v$ is independent of $\eta$ and
$\sup_y\|V(y)\|\le1/b$ in the operator norm. Differentiating
$vV=I$ we have for $|\alpha|=n>0$
\[
 \partial_y^\alpha V=-V\sum_{0<\beta\le\alpha}
 \binom\alpha\beta(\partial_y^\beta v)\partial_y^{\alpha-\beta}V .
\]
Write $S_p$ for the sum of orders $1$ through $p$ for $V$.
As in the product estimate above, since at least one
derivative falls on $v$,
\[
 b S_p\le\|v\|_\rho^+(b^{-1}+S_p).
\]
Thus for $\|v\|_\rho^+<b$, on letting $p$ tend to infinity,
\[
 \|v^{-1}\|_\rho^+\le
 \frac{\|v\|_\rho^+}{b(b-\|v\|_\rho^+)}
 =\frac1b\sum_{j\ge1}\left(\frac{\|v\|_\rho^+}b\right)^j .
\]
For a scalar $v$ we need only $|v|\ge b$. Similarly for $v\ge b$, by
$\frac1{j!}\big|\partial_v^j\sqrt v\big|
=\big|\binom{1/2}j\big|v^{1/2-j}$, we have
\[
 \|\sqrt v\|_\rho^+\le\sqrt b\sum_{j\ge1}
 \left|\binom{1/2}j\right|
 \left(\frac{\|v\|_\rho^+}{b}\right)^j .
\]
By \eqref{gev:edge-factors}, for the regular factors and the
powers left after division, the sum starting at $n=1$ is
at most $\rho P(\tau_{\rm max})$. Taking $C_1$ large gives
convergence in both cases. In particular we have never had
to estimate $1/\omega$ or $1/G$ separately.

If we need a fixed number of derivatives of the data, we
take $C_1$ large enough to have the estimates just proved
at $2\varepsilon^{C_1\nu}$. At $\varepsilon^{C_1\nu}$ we
then lose at most $C\varepsilon^{-C_1\nu}$ per derivative.
With the number of derivatives fixed, this fixes also the
powers in $P(\tau_{\rm max})$.

\subsection{Mean fields and compatible moments}

Before substituting for \(Y_c\), we put \(\langle\cdot\rangle=\langle\langle\cdot\rangle_\theta\rangle_Y\). We integrate in \(r\) from \(0\) to \(\infty\) unless the limits are indicated.

\subsubsection{Compatible force coordinates}

We assume that $u-u_B$ and $p-p_B$ have compact support in the open annulus.
In order to get rid of the time derivatives in the two moment equations
we impose on the velocity increments the two conditions
\begin{equation}\label{joint:velocity-moments}
 \int r^2\langle u^\theta-u_B^\theta\rangle\,dr=0,\qquad
 \int r\langle u^z-u_B^z\rangle\,dr=0.
\end{equation}
For $f=\langle\NS(u,p)\rangle$ let
\begin{equation}\label{joint:defects}
\begin{aligned}
 P&=\int f^r\,dr,\\
 J^{\theta z}&=\int r^2\langle u^\theta u^z-u_B^\theta u_B^z\rangle\,dr,\\
 J^{z\theta}&=\int r\left[\langle(u^z)^2-(u_B^z)^2+p-p_B\rangle
                   +\tfrac12 r f^r\right]dr.
\end{aligned}
\end{equation}
Recall that $\NS^r(u_B,p_B)=0$. Also, on multiplying the other two
background equations by $r^2,r$, respectively, the stress terms are
radial derivatives of compactly supported functions. Hence they integrate
to zero. Subtracting these equations before integrating, we have no
boundary terms. Now as in \eqref{assembly:eq84}, the only terms with
$\partial_t$ or $\partial_z^2$ give $\partial_t-\partial_z^2$ applied
to the integrals in \eqref{joint:velocity-moments}. Thus
\begin{equation}\label{joint:integrals}
 \int r^2 f^\theta\,dr=\partial_z J^{\theta z},\qquad
 \int r f^z\,dr=\partial_z\left[J^{z\theta}-\frac12\int r^2 f^r\,dr\right].
\end{equation}
Note that in the second equality we have subtracted just the term
involving $f^r$ in the definition of $J^{z\theta}$. Terms of zero double
mean do not occur in either equality.

We shall take $\rho_rP$ for the angular mean of the radial force, where
$\int\rho_r\,dr=1$. We take \(\rho_r,b^\theta,b^z\) by rescaling three fixed \(\mathcal G^2\) functions of \(r/\lambda\) supported in the interior of the annulus, with \(\int r^2b^\theta\,dr=\int rb^z\,dr=1\). Then \(\tfrac12\int r^2\rho_r\,dr=c_\rho\lambda^2\), where \(c_\rho\) is independent of \(\lambda\). In view of \eqref{joint:integrals} we put
\begin{equation}\label{joint:canonical}
\begin{gathered}
 C^\theta=\partial_z J^{\theta z},\qquad
 C^z=\partial_z\bigl(J^{z\theta}-c_\rho\lambda^2P\bigr),\\
 f^a=r^{-q_a}\partial_r g^a+b^aC^a,\qquad a\in\{\theta,z\},\quad (q_\theta,q_z)=(2,1).
\end{gathered}
\end{equation}
In the second identity we differentiate also \(\lambda^2\) in \(z\). Conversely, given \(f^a\) satisfying \eqref{joint:integrals}, we have \(\int r^{q_a}f^a\,dr=C^a\). Since \(\int r^{q_a}b^a\,dr=1\), we obtain
\begin{equation}\label{joint:potential}
g^a(r)=\int_0^r s^{q_a}\bigl(f^a(s)-b^a(s)C^a\bigr)\,ds
       =-\int_r^\infty s^{q_a}\bigl(f^a(s)-b^a(s)C^a\bigr)\,ds.
\end{equation}
At fixed \((t,z)\), the \emph{radial hull} of a collection of sets is the smallest closed interval containing their projections onto the \(r\)-axis.
The two formulas in \eqref{joint:potential} show that \(g^a\) is supported in the radial hull of \(\supp f^a\) and \(\supp b^a\).
Thus we may prescribe \(g^\theta,g^z\) together with the nonzero carrier modes, the tangential angular mean of zero \(Y\)-mean and the three defects. In recovering \(f^a\) by \eqref{joint:canonical} we lose one normalized derivative. Conversely we can calculate $C^a$ by integration against $r^{q_a}$
and then use \eqref{joint:potential}. In this direction there is no
differentiation. In particular, after cutting off or smoothing the
unknowns we still have \eqref{joint:integrals} on using \eqref{joint:canonical}.

\subsubsection{Compact radial primitives}
Put $s_0=r/\lambda$, $w(s_0)=\omega(s_0^2/2)$. In differentiating $w$ we need only compare
\[
 \frac{\log(R/R_{\rm in})}{\log(R_{\rm ex}/R)}
 \quad\hbox{with}\quad
 \left(\frac{c_{\rm in}}{c_e}\right)^{1/3}.
\]
Indeed by \eqref{intro:edge-weight}, $w'>0$ if the first is
smaller and $w'<0$ if it is larger. Since the quotient increases
from zero to infinity, $w$ takes its maximum at just one point.
Take a fixed closed interval $K$ inside the annulus
in $s_0$ containing this point and the supports of the moment profiles
and compensators. We also write $K$ for the corresponding interval in $r$.
Thus $w$ is increasing to the left of $K$ and decreasing to its right.

Take $\chi_m\in\mathcal G^2$ nondecreasing, equal to zero on the left
of $K$ and one on the right. Extending $g$ by zero, put for $\alpha\in\mathbb R$,
\begin{equation}\label{joint:ordinary}
 m_\alpha(g)=\int s^\alpha g(s)\,ds,\qquad
 Q_\alpha g(s_0)=\frac{1}{s_0^\alpha}\left[\int_0^{s_0} s^\alpha g(s)\,ds-\chi_m(s_0)m_\alpha(g)\right].
\end{equation}
In fact, on differentiating $s_0^\alpha Q_\alpha g$ we have
\[
 (\partial_{s_0}+\alpha/s_0)Q_\alpha g
 =g-s_0^{-\alpha}\chi_m'm_\alpha(g).
\]
If the integrand depends also on $Y=Y_{i_0}$, $i_0=c$, the derivative
to be inverted is $D_r=\partial_r+\Lambda_r^{i_0}d_0r^{d_0-1}v_r\cdot\nabla_Y$.
Note that $D_r(Y-\Lambda_r^{i_0}r^{d_0}v_r)=0$ in local coordinates.
Thus in place of the two integrals in \eqref{joint:ordinary} we use
\begin{equation}\label{joint:translated}
\begin{aligned}
 (\mathcal J H)(r,Y)&=\int H\bigl(s,Y+\Lambda_r^{i_0}(s^{d_0}-r^{d_0})v_r\bigr)\,ds,\\
 (I_0 H)(r,Y)&=\int_0^r H\bigl(s,Y+\Lambda_r^{i_0}(s^{d_0}-r^{d_0})v_r\bigr)\,ds
                   -\chi_m(r)(\mathcal J H)(r,Y).
\end{aligned}
\end{equation}
Here \(\chi_m(r)\) stands for the cutoff at \(r/\lambda\). Applying \(D_r\), the integral with fixed limits gives zero. In the other integral only the upper limit contributes. Hence
\begin{equation}\label{joint:primitive-error}
 D_r(I_0H)=H+\mathcal RH,\qquad \mathcal RH=-\chi_m'\mathcal J H.
\end{equation}

\begin{lemma}[Weighted compact primitives]\label{joint:weighted}
The support of either primitive is contained in the radial hull of \(K\) and the support of the function being integrated. If the latter support lies in \(d_{\rm edge}\ge D_\lambda/4\), then for \(p>0\) one has
\begin{equation}\label{joint:weighted-estimates}
 \|w^{-p}Q_\alpha(w^p g)\|_\rho\le C\|g\|_\rho,\qquad
 \|\omega^{-p}I_0(\omega^p H)\|_\rho\le C2^{-k}\|H\|_\rho.
\end{equation}
Here the norms include derivatives in the variables held fixed in the integration. If
\(\int\langle H\rangle_Y dr=0\), then \(\langle\mathcal RH\rangle_Y=0\)
and, for every \(j\ge1\) and \(m\ge0\),
\begin{equation}\label{joint:trace}
 [\mathcal RH]_m\le C^{m+j+1}M^{-j}\rho^{-m-2j-3}
                         ((m+2j+3)!)^2\|H\|_\rho .
\end{equation}
Here \(H\) has compact support in the open annulus. Both maps commute with pullback to lower covers.
\end{lemma}

\begin{proof}
To the left of \(K\), \(\chi_m=0\) and we integrate from zero. To its right, \(\chi_m=1\) and we have minus the integral to infinity. This proves the assertion on the supports.

In estimating \(I_0H\) we have to avoid a factor \(M\) each time we differentiate in \(u\). For this purpose we put in \eqref{joint:translated}
\[
 \xi=(2^ks)^{d_0}-u,\qquad
 ds=2^{-k}a(u+\xi)\,d\xi,\qquad
 a(u)=\frac1{d_0}u^{1/d_0-1}.
\]
Now $s<r$ if and only if $\xi<0$, and
$\Lambda_r^{i_0}(s^{d_0}-r^{d_0})=M\xi$. Thus, suppressing
$\widehat\lambda,Z$, we have
\[
 I_0H(u,Y)=2^{-k}\int_{\mathbb R}
 \bigl(\mathbf 1_{\xi<0}-\chi_m(r)\bigr)a(u+\xi)
 H(u+\xi,Y+M\xi v_r)\,d\xi.
\]
Here we extend $aH$ by zero in the first variable outside the
scaled annulus. In particular the limits in this integral are
fixed. For each $\xi$ we have
\[
 \partial_u^n\bigl[H(u+\xi,Y+M\xi v_r)\bigr]
 =(\partial_u^n H)(u+\xi,Y+M\xi v_r).
\]
since $M\xi v_r$ is independent of $u$.

On replacing $H$ by $\omega^pH$ and dividing by $\omega^p$
we have in the integral the additional factor $W_\xi$, where
\[
 s_\xi=\frac{(u+\xi)^{1/d_0}}{\widehat\lambda},\qquad
 W_\xi=\left(\frac{w(s_\xi)}{w(s_0)}\right)^p.
\]
To the left of $K$ we integrate only for $\xi<0$, hence
$s_\xi\le s_0$. To the right we have $\xi\ge0$ and $s_\xi\ge s_0$.
In both cases $w(s_\xi)\le w(s_0)$. On \(K\) we have \(\inf_K w>0\). Hence \(W_\xi\le C\) in either case. Since \(\lambda\) is fixed, the radial hull of \(K\) and the support of the input lies in \(d_{\rm edge}\ge D_\lambda/4\). Applying \eqref{gev:log} on the support of the integrand, one has
\[
 \|W_\xi\|_\rho
 \le \|W_\xi\|_\infty\exp\bigl(\|\log W_\xi\|_\rho^+\bigr)
 \le C\exp\bigl(2p\|\log\omega\|_\rho^+\bigr)\le C.
\]
Since \(u\) and \(u+\xi\) are bounded on this support, we obtain
\[
 \|\omega^{-p}I_0(\omega^pH)\|_\rho
 \le C2^{-k}\int_{|\xi|\le C}\|H\|_\rho\,d\xi
 \le C2^{-k}\|H\|_\rho.
\]
For \(Q_\alpha\) we put \(\xi=(\widehat\lambda s)^{d_0}-u\) in \eqref{joint:ordinary}. There is no translation in \(Y\) and in place of \(2^{-k}a(u+\xi)\) we have
\[
 \frac{a(u+\xi)}{\widehat\lambda}
 \left(\frac{u+\xi}{u}\right)^{\alpha/d_0}.
\]
The norm of this factor is uniformly bounded on the interval of integration. This proves \eqref{joint:weighted-estimates}.

To prove \eqref{joint:trace}, we first take the mean in \(Y\). By translation invariance of the Haar measure, one has
\[
 \langle\mathcal RH\rangle_Y
 =-\chi_m'(r)\int\langle H(s,\cdot)\rangle_Y\,ds=0.
\]
Put \(b=2^{-k}\chi_m'(r)\) and \(B=aH\). Then
\[
 \|b\|_\rho\le C,\qquad \|B\|_\rho\le C\|H\|_\rho.
\]
Let \(\Pi_\ell\) denote the projection onto the \(\ell\)-th Fourier mode in \(Y\). For \(\ell\ne0\), integrating by parts \(j\) times in \(\xi\), one obtains
\[
\begin{aligned}
 \Pi_\ell\mathcal RH
 &=-b\int_{\mathbb R}e^{2\pi iM\xi\ell\cdot v_r}
       (\Pi_\ell B)(u+\xi,Y)\,d\xi\\
 &=\frac{(-1)^{j+1}b}{(2\pi iM\ell\cdot v_r)^j}
   \int_{\mathbb R}e^{2\pi iM\xi\ell\cdot v_r}
       (\Pi_\ell\partial_u^jB)(u+\xi,Y)\,d\xi.
\end{aligned}
\]
There are no boundary terms since \(H\) is compactly supported in the open annulus.
By Lemma~\ref{s5:result:1},
\[
 \frac1{|2\pi M\ell\cdot v_r|^j}
 \le\left(\frac CM\right)^j(1+|\ell|)^j.
\]
To sum in \(\ell\) we need three more powers of \((1+|\ell|)^{-1}\). We choose \(i\) with \(|\ell_i|\ge|\ell|/\sqrt2\). Differentiating \(j+3\) times in \(Y_i\), one has
\[
 [\Pi_\ell\partial_u^jB]_h
 \le\left(\frac C{1+|\ell|}\right)^{j+3}[B]_{h+2j+3}.
\]
Put $n=m+j+(j+3)$. If $i$ of the $m$ derivatives fall on $b$, we
need $m-i+j$ derivatives of $B$ before estimating its Fourier coefficient
and $j+3$ more in $Y$. Hence by \eqref{gev:norm},
\[
\begin{aligned}
 [\Pi_\ell\mathcal RH]_m
 &\le \frac{C^{j+1}M^{-j}}{(1+|\ell|)^3}
 \sum_{i=0}^m\binom mi[b]_i[B]_{n-i}\\
 &\le\frac{C^{m+j+1}M^{-j}}{(1+|\ell|)^3}
 \rho^{-n}(n!)^2\|H\|_\rho.
\end{aligned}
\]
For $j'$ a positive integer there are at most $Cj'$ lattice
points with $j'\le|\ell|<j'+1$. Hence on summing the last estimate
we have only a factor $C\sum_{j'\ge1}(j')^{-2}$. This gives
\eqref{joint:trace}.

Let $d\ge c$ and $Y_d=E^{d-c}Y_c$. The translation at level $c$
in \eqref{joint:translated} is by $M_c\xi v_r$, where
$M_c=2^{-kd_0}\Lambda_r^c$. Thus for the pullback of $H$ we have
\[
 H(u+\xi,E^{d-c}(Y_c+M_c\xi v_r))
 =H(u+\xi,Y_d+M_d\xi v_r),
 \qquad M_d=\Lambda_r^{d-c}M_c .
\] The right hand side is exactly what
we obtain on integrating first at level $d$. For the ordinary
primitive there is no translation to consider.
\end{proof}

\paragraph{Fixed source and reconstruction cutoffs.}
Note first that the two radial cutoffs in \eqref{gev:radial-cutoffs}
agree on overlapping bands since we have used $D_\lambda$ on both.
For large $k$ we have $\chi_r=1$ near $K$. In $\log R$ we still
have a distance of order $D_\lambda$ from $\supp\chi_{\rm in}$
to the region where $\chi_r$ varies.

For $\gamma=(k,\alpha,\pm)$ take $\chi_{\ell,\gamma}$ to be the
product of three cutoffs equal to one near the supports of
$\zeta_k,\zeta_{k,\alpha}$ and $\chi_{\rm aux}$, respectively.
We take their supports compactly contained in the band
$1/2<2^k\lambda<2$, the outer box and the transverse interval,
respectively. By the choice of $s_*$ we can leave a distance
comparable to $h_k$ in the second case. In the last case we have
a fixed distance in $l_r$ since $\supp\chi_{\rm aux}\subset
(-r_0/3,r_0/3)$.
Recall that $\psi_\gamma=\chi_\tau(\tau_\gamma/\tau_{\rm max}(k))$
in \eqref{s5:eq:61} is supported in
$\tau_{\rm max}(k)/6<\tau_\gamma<5\tau_{\rm max}(k)/6$. We use it for
the solution. For the source we take $\chi_{{\rm src},\gamma}$ equal
to one near this whole closed interval and supported in
$0<\tau_\gamma<\tau_{\rm max}(k)$. All the cutoffs are obtained by
rescaling fixed $\mathcal G^2$ functions.

For \(z=(z_o,z_a,z^\theta,z^z,D)\), with \(z_o=(z_{o,\gamma})_\gamma\) and \(D=(P,J^{\theta z},J^{z\theta})\), set
\[
\begin{aligned}
 X_r z&=\bigl(\chi_r z_o,\chi_r z_a,\chi_r z^\theta,\chi_r z^z,D\bigr),\\
 X_\ell z&=\bigl((\chi_{\ell,\gamma}z_{o,\gamma})_\gamma,z_a,z^\theta,z^z,D\bigr),\\
 X_t z&=\bigl((\chi_{\mathrm{src},\gamma}z_{o,\gamma})_\gamma,z_a,z^\theta,z^z,D\bigr).
\end{aligned}
\]
Put \(X=X_rX_\ell X_t\). When \(X_t\) has already been applied to the forcing, we apply only \(X_rX_\ell\). Then we extend each carrier by zero outside its lifted rectangle. For the reference source we take \(\chi_{\rm in}\). The part cut off in \(r\) lies in \(d_{\rm edge}\le2D_\lambda\). Where \(\psi_\gamma\) is off its plateau we have \(|\tau_\gamma-\tau_{\rm max}(k)/2|\ge\tau_{\rm max}(k)/5\). We keep both errors in the force identity.

\subsubsection{One constrained axisymmetric field}

Recall that on $I_p$ we have
\[
 (u_B^\theta,u_B^z)=\lambda^{-1-\delta}A(\varphi_0(x,Z),\psi_0(x,Z)),
 \qquad x=R/R_\theta,\quad A=U_{(0)}^\theta(R_\theta,0)>0 .
\]
We take $i=p$ in \eqref{assembly:eq88}. Put $J_p=I_p/R_\theta$. For $1\le j\le4$ the integral of $r_{\varphi_0,\psi_0}\xi_j$
over $J_p$ is just the $j$-th column of $G_p$. Thus if we put
\begin{equation}\label{joint:duals}
 \zeta_\ell=\sum_{j=1}^4(G_p^{-1})_{j,\ell+1}\xi_j,\quad 1\le\ell\le3,\qquad
 \int_{J_p}r_{\varphi_0,\psi_0}\zeta_\ell\,dx=e_{\ell+1}\in\mathbb R^4.
\end{equation}
the second equality follows on multiplying $G_p$ by column
$\ell+1$ of its inverse. We start with column $2$ since by
\eqref{joint:velocity-moments} we need
$\int_{J_p}\sqrt x\,\zeta_\ell\,dx=0$. All three functions
are real and belong to $\mathcal G_c^2(J_p)$. For a parameter
derivative $D$ we use $G_pD(G_p^{-1})=-(DG_p)G_p^{-1}$.
Repeating the differentiation we need only the lower bound for
$G_p$ and the corresponding derivatives of the profiles.

Let $\langle h^\theta\rangle_Y=\langle h^z\rangle_Y=0$.
On applying $(v_t\cdot\nabla_Y)^{-1}$ we take the solutions
$\alpha,\beta$ of mean zero as below. In the angular component we have still to choose the mean
in $Y$. For this purpose we use the three functions
$\zeta_\ell$ above, leaving their coefficients $c_\ell$
to be found together with the source. Put
\begin{equation}\label{joint:axisymmetric}
\begin{gathered}
 (\alpha,\beta)=-\Lambda_t^{-i_0}(v_t\cdot\nabla_Y)^{-1}(h^\theta,h^z),
 \qquad \Psi=r^{-1}I_0(r\beta),\\
 h_c=\sum_{\ell=1}^3 c_\ell\zeta_\ell,\qquad b_c=\lambda^{-1-\delta}Ah_c,\\
 v=-\partial_z\Psi\,e_r+(\alpha+b_c)e_\theta+(D_r+r^{-1})\Psi\,e_z.
\end{gathered}
\end{equation}
Indeed $rv^z=D_r(r\Psi)$ and $rv^r=-\partial_z(r\Psi)$.
Thus
\[
 D_r(rv^r)+\partial_z(rv^z)
 =(\partial_zD_r-D_r\partial_z)(r\Psi)=0 .
\]
Since $\langle\beta\rangle_Y=0$, each translate of $r\beta$
in \eqref{joint:translated} has mean zero in $Y$. Integrating in $r$ we get $\langle r\Psi\rangle_Y=0$.
Also $\alpha$ has mean zero by \eqref{joint:axisymmetric}. Thus
$\langle v^z\rangle_Y=0$ and
\[
 \int r^2\langle v^\theta\rangle_Y\,dr
 =\lambda^{2-\delta}\sqrt2 R_\theta^{3/2}A
   \sum_{\ell=1}^3c_\ell\int_{J_p}\sqrt x\,\zeta_\ell\,dx=0
\]
by \eqref{joint:duals}. This proves
\eqref{joint:velocity-moments} whatever the $c_\ell$ are, in particular
if we replace them by their Fourier truncations.

Applying $L_t=\Lambda_t^{i_0}v_t\cdot\nabla_Y$ and using
\eqref{joint:primitive-error} gives
\begin{equation}\label{joint:mean-inverse}
 L_tv^\theta=-h^\theta,\qquad L_tv^z-E_a=-h^z,\qquad
 E_a=\frac{\chi_m'}{r}\mathcal J(rh^z).
\end{equation}
Since $\chi_m'$ is supported in $K$, so is $E_a$. On taking
the mean in $\mathcal J(rh^z)$ we integrate
$r\langle h^z\rangle_Y=0$. Hence $\langle E_a\rangle_Y=0$.
Applying \eqref{joint:primitive-error} to $r\beta$ itself gives
\[
 v^z=\frac1r D_r I_0(r\beta)
     =\beta-\frac{\chi_m'}r\mathcal J(r\beta).
\]
Let us estimate $v$ in the units of Section~6.1. We assume here that
$\operatorname{supp}_R h\subset\{d_{\rm edge}\ge D_\lambda/4\}$,
as in Lemma~\ref{joint:weighted}. Writing
$h=F\varepsilon^{-\delta_0}\omega\widehat h$ and
$c=\varepsilon^{1-\delta_0}\widehat c$, we have
\begin{equation}\label{joint:axisymmetric-bound}
 \left\|\frac{v^{\theta,z}}{U\varepsilon^{1-\delta_0}\omega}\right\|_{\rho'}
 +\left\|\frac{v^r}{U\varepsilon^{2-\delta_0}\omega}\right\|_{\rho'}
 \le P(\tau_{\rm max})\big(\Lambda^4\|\widehat h\|_\rho+\|\widehat c\|_\rho\big).
\end{equation}
In fact in passing from $h/F$ to $(\alpha,\beta)/U$ we have
by Lemma~\ref{s5:result:9} the factor
\[
 \frac{F}{U\Lambda_t^{i_0}}=2^{2k}\Lambda_t^{-i_0}
 \le C\varepsilon\tau_{\rm max}.
\]
This gives the factor $\varepsilon$ for $\alpha,\beta$. We use three
derivatives for $(v_t\cdot\nabla_Y)^{-1}$. For $b_c$ the factor
$\varepsilon^{1-\delta_0}$ is already in $c$. In $v^z$ we use the
formula preceding \eqref{joint:axisymmetric-bound}. In particular
there is no $D_r$ left to apply to the translated function.
For $v^r=-r^{-1}\partial_z I_0(r\beta)$ we use one more derivative.
Since $r\asymp2^{-k}$, by \eqref{joint:weighted-estimates} the extra
factor is $2^{-k}2^{(1-\delta)k}=\varepsilon$. By Lemma~\ref{joint:weighted} the support of $I_0(r\beta)$
in $r$ is contained in the radial hull of $K$ and $\supp h$.
Since $\supp b_c\subset K$ and $\alpha$ vanishes off the radial support of $h$,
the same holds for $v$.

\subsubsection{Exact quadratic defects and one pressure projection}
Let us calculate the change in the three integrals in
\eqref{joint:defects} on replacing $u_B$ by
\[
 u=u_B+b_ce_\theta+v'+w,\qquad
 v'=v-b_ce_\theta,\qquad w=\sum_\gamma w_\gamma .
\]
Since $\langle w_\gamma\rangle_\theta=0$ for every $\gamma$,
in multiplying out we need only keep the terms with two
or no factors $w$. In the latter we can do the same for
$v'$ on taking the mean in $Y$. Thus
\[
 \langle u^iu^j\rangle=(u_B+b_ce_\theta)^i(u_B+b_ce_\theta)^j+C^{ij},\qquad
 C^{ij}=\langle w^iw^j\rangle+\langle (v')^i(v')^j\rangle_Y .
\]
In $f^r$ we have from $C$
\[
 \frac1r\partial_r(rC^{rr})-\frac1rC^{\theta\theta}
       +\partial_z C^{zr}.
\]
Note that the first two terms give a difference in $P$
and a sum in $J^{z\theta}$. Indeed by compact support
\[
 \int\frac{\partial_r(rC^{rr})-C^{\theta\theta}}r\,dr
 =\int\frac{C^{rr}-C^{\theta\theta}}r\,dr,\qquad
 \frac12\int r\big[\partial_r(rC^{rr})-C^{\theta\theta}\big]\,dr
 =-\frac12\int r(C^{rr}+C^{\theta\theta})\,dr .
\] Adding also the terms with $C^{\theta z}$
and $C^{zz}$ in the last two integrals of \eqref{joint:defects},
we obtain
\begin{equation}\label{joint:covariance-moments}
\begin{aligned}
 \mathcal M_P(C)&=\int\frac{1}{r}\bigl(C^{rr}-C^{\theta\theta}\bigr)\,dr+\partial_z\int C^{zr}\,dr,\\
 \mathcal M_{\theta z}(C)&=\int r^2 C^{\theta z}\,dr,\\
 \mathcal M_{z\theta}(C)&=\int r\bigl[C^{zz}-\tfrac12(C^{rr}+C^{\theta\theta})\bigr]\,dr
                         +\tfrac12\partial_z\int r^2 C^{zr}\,dr.
\end{aligned}
\end{equation}
On replacing $u_B^\theta$ by $u_B^\theta+b_c$, the change in
$f^r$ is $-b_c(2u_B^\theta+b_c)/r$. We integrate this expression
against $dr$ and $r^2\,dr/2$, respectively. In the product
$u_B^\theta u_B^z$ we have to add $b_cu_B^z$. Hence
\begin{equation}\label{joint:actual-defects}
\begin{aligned}
 P&=\mathcal M_P(C)-\int(2u_B^\theta b_c+b_c^2)/r\,dr,\\
 J^{\theta z}&=\mathcal M_{\theta z}(C)+\int r^2u_B^zb_c\,dr,\\
 J^{z\theta}&=\mathcal M_{z\theta}(C)-\tfrac12\int r(2u_B^\theta b_c+b_c^2)\,dr.
\end{aligned}
\end{equation}
Here we can add to the pressure any $q$ of compact support in the
open annulus. Indeed the two integrands added in $P,J^{z\theta}$
are $\partial_r\langle q\rangle$ and $\partial_r(r^2\langle q\rangle/2)$.

In order to have $-c$ for the terms of degree one in $b_c$ we put
\begin{equation}\label{joint:signed}
 \mathbf m(P,J^{\theta z},J^{z\theta})
 =\left(\frac{\lambda^{2+2\delta}P}{A^2},
        -\frac{\lambda^{-1+2\delta}J^{\theta z}}{\sqrt2 R_\theta^{3/2}A^2},
         \frac{\lambda^{2\delta}J^{z\theta}}{R_\theta A^2}\right)^T.
\end{equation}
Using duality and the identities \(dr/r=dx/(2x)\), \(r^2dr=\lambda^3\sqrt2 R_\theta^{3/2}\sqrt x\,dx\) and \(rdr=\lambda^2 R_\theta dx\) in \eqref{joint:actual-defects}, we obtain
\begin{equation}\label{joint:moment-inverse}
 \mathbf m(P,J^{\theta z},J^{z\theta})
 =\mathbf m(\mathcal M_P,\mathcal M_{\theta z},\mathcal M_{z\theta})-c
 -\frac12\left(\int_{J_p}\frac{h_c^2}{x}\,dx,\,0,\,\int_{J_p}h_c^2\,dx\right)^T.
\end{equation}
Thus to invert the linear part we need only change the sign. We keep both the covariance terms and the terms quadratic in \(h_c\).

Let \(p_{\rm lab}\) be the sum of \(p_B\) and the pressures of all the labels. In the radial equation we first average in \(\theta\) only. Put
\begin{equation}\label{joint:pressure}
\begin{aligned}
 H&=\langle\NS(u,p_{\mathrm{lab}})^r\rangle_\theta,& P&=\int\langle H\rangle_Y\,dr,\\
 q&=I_0(-H+\rho_rP),& D_rq&=-H+\rho_rP+R_H,\\
 R_H&=-\chi_m'\mathcal J(-H+\rho_rP).
\end{aligned}
\end{equation}
Since $\int\rho_r\,dr=1$, we have
$\int\langle-H+\rho_rP\rangle_Y\,dr=-P+P=0$. Thus $q$ has compact
support and $\langle R_H\rangle_Y=0$. On adding $q$ to $p_{\rm lab}$
and setting aside $R_He_r$, we are left with $\rho_rP$ in the radial
angular mean, as required in \eqref{joint:canonical}. None of the three
defects changes.

Here we have to use the value of $P$ calculated from $H$. Indeed, even
for the linear terms we have
\[
 q_1=I_0(-H_1+\rho_rP_1),\qquad P_1=\int\langle H_1\rangle_Y\,dr.
\]
and $P_1$ contains $-P_{\rm input}$ from the mean field. In $H$ we
include, besides the centrifugal terms, the time derivative, transport
and viscosity of $v^r$. The two velocity moments vanish identically,
whereas after projection the three defects need not vanish.

We shall keep $E_ae_z$, $R_He_r$ and the clock errors of
each label in the identity for the force. Note that in passing
from $H$ to $P$ and then to $q$ in \eqref{joint:pressure}
we use only linear operations. Since the velocity is affine
in the unknowns, $H,P,q$ and the three moments of the
covariance have degree at most two. Thus we can include
\eqref{joint:moment-inverse} in the same quadratic system
as the equations for the force.

\subsection{The joint waveforms}
Fix $\gamma$ and write $k=k_\gamma$, $U=U_k$,
$\varepsilon=\varepsilon_k$, $N=N_k$ and
$\tau_{\rm max}=\tau_{\rm max}(k)$. We keep the phase,
the clock, the cutoffs and the homogeneous solution of
Section~5. In \eqref{s5:eq:49} we had only the first harmonic.
Replacing $N$ by $mN$ gives $m^2d$ in place of $d$, where
\[
 n=2^{-k}\nabla\phi,\qquad d=\varepsilon N^2|n|^2\ge d_*>0 .
\]
Thus for $|m|>1$ we have in addition $(m^2-1)d$ times
the identity on the left hand side. We shall use this
term to estimate two derivatives in $\eta$, keeping $\eta$
independent until we put $\eta=N\phi$. For $m=1$ we have
by \eqref{s5:eq:57}
\[
 |\mathcal U_1(\tau,s)h|\le C\frac{G(\tau)}{G(s)}|h|,
 \qquad n(s)\cdot h=0 .
\]
We write $Q_{\rm fr}=Q$ for the orthonormal frame of $n^\perp$ in \eqref{s5:eq:52}.
In \eqref{gev:norm} take the outer box and on each lift
$0\le\tau\le\tau_{\rm max}$.

\begin{lemma}[The constrained inverse for every carrier harmonic]\label{joint:inverse}
Suppose $\langle f\rangle_\eta=0$ and $f$ is real and
vanishes near $\tau=0$. We can solve uniquely
\begin{equation}\label{joint:forced}
\begin{gathered}
 \partial_\tau h+K_B h-d\partial_\eta^2 h+Nn\partial_\eta\pi=-f,\\
 n\cdot h=0,\qquad h|_{\tau=0}=0,\qquad \langle\pi\rangle_\eta=0.
\end{gathered}
\end{equation}
We have, for $\rho$ as in Section~6.1,
\begin{equation}\label{joint:forced-bound}
 \left\|\frac{(h,\partial_\tau h,\partial_\eta^2 h)}G\right\|_\rho
 +N\left\|\frac{(\pi,\partial_\eta\pi)}G\right\|_\rho
 \le C\tau_{\rm max}\left\|\frac fG\right\|_\rho .
\end{equation}
Here $C$ is independent of the number of terms we take
in the Fourier series in $\eta$. On the retained strips
\eqref{joint:forced-bound} holds also for
$(h,\pi,f)/\sqrt\omega$.

If we fix the slow and transverse variables and have
$f=0$ for $0\le\tau\le\tau_{\rm max}$, then $h=\pi=0$
on the same interval. For the pullback of $f$ to a lower
cover we obtain the pullbacks of $h,\pi$, provided we use
on each lift the same clock and initial section.
\end{lemma}

\begin{proof}
We have $\pi_0=0$ by assumption and $h_0=0$ since
$\dot h_0=-K_Bh_0$, $h_0(0)=0$. Let $m\ne0$. As in
\eqref{s5:eq:52} write
\[
 h_m=GQ_{\rm fr}z_m,\qquad g_m=G^{-1}Q_{\rm fr}^tf_m .
\]
Of the three equations for $h_m$ take first the two
obtained by multiplying by $G^{-1}Q_{\rm fr}^t$.
Since $Q_{\rm fr}^tn=0$, $Q_{\rm fr}^tQ_{\rm fr}=I$
and $\dot G=a_{\rm ref}G$, we have
\[
 \dot z_m=\mathcal L_m z_m-g_m,\qquad z_m(0)=0,\qquad
 \mathcal L_m=-Q_{\rm fr}^t(K_BQ_{\rm fr}+\dot Q_{\rm fr})
              -(m^2d+a_{\rm ref})I .
\]
The third equation, obtained by multiplying by $n^t$,
gives $\pi_m$. Since $n\cdot h_m=0$ by our choice of frame,
we have
\[
 imN|n|^2\pi_m=\dot n\cdot h_m-n\cdot K_Bh_m-n\cdot f_m .
\]
This determines $\pi_m$. Substituting back we have, with
$\Pi_n=I-nn^t/|n|^2$ and $A$ as in \eqref{s5:eq:50},
\begin{equation}\label{joint:fourier}
 \dot h_m=(A-m^2dI)h_m-\Pi_n f_m,\qquad
 \pi_m=\frac{i\bigl(n\cdot K_Bh_m-\dot n\cdot h_m+n\cdot f_m\bigr)}{mN|n|^2}.
\end{equation}

Write $z_m(\tau)=\widetilde{\mathcal U}_m(\tau,s)z_m(s)$
when $g_m=0$. In differentiating the equation for $z_m$
we can interchange $\partial_y^\alpha$ and $\partial_\tau$.
Indeed on a lift we have by \eqref{s5:eq:18}, with $i=i(k)$,
\[
 \partial_\tau=A_k^{-1}\partial_{l_t}
 =A_k^{-1}\Lambda_t^{c-i}v_t\cdot\nabla_{Y_c}.
\]
Note that \(\mathcal L_m-\mathcal L_1=-(m^2-1)dI\). Hence by \eqref{s5:eq:57} one has
\[
 \widetilde{\mathcal U}_m(\tau,s)
 =e^{-(m^2-1)\int_s^\tau d(v)\,dv}\widetilde{\mathcal U}_1(\tau,s),
 \qquad \|\widetilde{\mathcal U}_m(\tau,s)\|\le Ce^{-(m^2-1)d_*(\tau-s)}.
\]
Integrating the last bound in \(s\) from \(0\) to \(\tau\), we obtain \(C/m^2\) for \(|m|\ge2\) and \(C\tau_{\rm max}\) for \(|m|=1\).
Since \(\tau\) is affine, by \eqref{s5:eq:45} and (B6) of Proposition~\ref{assembly:band-data} we have \(\|n\|_\rho^++\|\partial_\tau n\|_\rho^+\le C\rho(1+\tau_{\rm max})\). By \eqref{s5:eq:47} we have $|n|\ge|n^{\theta,z}|\ge c$.
Thus applying the last estimate in \eqref{s5:eq:52} and in
its derivative in $\tau$, we obtain
\[
 \|\mathcal L_1\|_\rho^++\|d\|_\rho^+
 \le C\rho(1+\tau_{\rm max})^C .
\]
Let us take $\partial_y^\alpha$ of the equation for $z_m$.
In $\partial_y^\alpha(\mathcal L_m z_m)$ we have just one
term with $|\alpha|$ derivatives on $z_m$. Taking this term
to the left, put
\[
 f_{\alpha m}=-\partial_y^\alpha g_m+
 \sum_{0<\beta\le\alpha}\binom\alpha\beta
 \big(\partial_y^\beta\mathcal L_1
 -(m^2-1)\partial_y^\beta d\,I\big)
 \partial_y^{\alpha-\beta}z_m .
\]
This is the right hand side of the equation for
$\partial_y^\alpha z_m$ with $\mathcal L_m\partial_y^\alpha z_m$
on the left. We have zero initial values at every order since
$f=0$ near the initial section. Thus
\[
 \|\partial_y^\alpha z_m\|_\infty
 \le C\|f_{\alpha m}\|_\infty
 \begin{cases}
 \tau_{\rm max},& |m|=1,\\
 m^{-2},& |m|\ge2 .
 \end{cases}
\]
For $|m|=1$ the term with $\partial_y^\beta d$ in the sum is
zero. For $|m|\ge2$ we multiply the inequality by $m^2$. We
have now the same factor $m^2$ on $z_m$ on both sides, with
at least one less $y$ derivative on the right.

Write $\|v\|_{\rho,p}$ for the sum in \eqref{gev:norm} through order $p$.
Put $z=\sum_{m\ne0}z_me^{im\eta}$ and
\[
 A_p=\sum_{n=0}^p\frac{\rho^n}{(n!)^2}[\partial_\eta^2z]_n,
 \qquad A_{-1}=0 .
\]
Note that on multiplying by $|m|^j$ we have in the sum for
$f_{\alpha m}$, if $|\alpha|+j\le p$,
\[
 |\alpha-\beta|+j\le p-1,\qquad
 |m|^j(1+|m^2-1|)=|m|^{j+2}.
\]
Thus for the terms containing $z_m$ we need only $A_{p-1}$.
Taking the maxima and summing as in \eqref{gev:norm}, we have
\[
 A_p\le C\tau_{\rm max}\|f/G\|_\rho+
 C\tau_{\rm max}(\|\mathcal L_1\|_\rho^++\|d\|_\rho^+)A_{p-1}.
\]
Since $\rho\le\varepsilon^{C_1\nu}$ we can take $C_1$ so large
that the coefficient of $A_{p-1}$ is at most $1/2$. Starting
with $p=0$ we get $A_p\le2C\tau_{\rm max}\|f/G\|_\rho$ for
every $p$. Hence, since $h_0=0$,
\[
 \|h/G\|_\rho\le\|\partial_\eta^2h/G\|_\rho
 =\|Q_{\rm fr}\partial_\eta^2z\|_\rho
 \le C\tau_{\rm max}\|f/G\|_\rho .
\]

For the other terms in \eqref{joint:forced-bound}, we use
\eqref{joint:fourier}. In the first equation, the term with the
largest power of $m$ is $-m^2dh_m$. In the second, we can cancel
$mN$ before taking the norm. Thus the same bound holds for
$(\partial_\tau h,N\partial_\eta\pi,N\pi)/G$. We have proved
this for finite Fourier sums with no dependence on the number
of terms, so we can sum over all the harmonics.

By fixing the slow and transverse variables, we can fix $\omega$ throughout
the integration. Thus we can divide $f,h,\pi$ by $\sqrt\omega$
on the retained strips. If $f$ vanishes on the whole clock
interval, then the solution with zero initial value vanishes there.
Finally $\overline{f_m}=f_{-m}$. On conjugating the two equations
in \eqref{joint:fourier}, we obtain those for $-m$.
Similarly on pulling back
we recover the equation and initial condition on each lift.
Both assertions follow by uniqueness.
\end{proof}

Let us estimate also $z=Q_{\rm fr}^t h/G$ for the homogeneous
solution of Section~5. In taking only slow derivatives, instead
of the integral containing $g_m$ we have
$\widetilde{\mathcal U}_1(\tau,0)\partial_y^\alpha z(0)$.
After division by $G(0)$ in \eqref{s5:eq:58} the initial values
are $\sqrt{1+s_\pm(0)^2}/r_*$ and $|n_\pm(0)|/|n_\pm^{\theta,z}(0)|$.
Thus this term has bounded norm by \eqref{s5:eq:57}.

For a derivative in $Y_c$ we use the bounded change of coordinates
on each lift and
\[
 \partial_{l_r}z=0,\qquad \partial_{l_t}z=A_k\mathcal L_1 z .
\]
If one of the $n$ derivatives is in $Y_c$, we are left with
at most $C A_k[\mathcal L_1 z]_{n-1}$. Comparing with the term
of order $n-1$ in \eqref{gev:norm}, we have
\[
 A_k\frac{\rho^n}{(n!)^2}
 \frac{((n-1)!)^2}{\rho^{n-1}}
 =\frac{A_k\rho}{n^2}\le C\rho\tau_{\rm max}.
\]
Summing up to $p$ gives at most
$C\rho\tau_{\rm max}\|z\|_{\rho,p}$, which we absorb. If we
omit $n=0$, we have for the initial term the additional factor
$\rho$ up to a power of $1+\tau_{\rm max}$. Hence
$\|z\|_\rho^+\le C\rho(1+\tau_{\rm max})^C$.

In \eqref{s5:eq:64} we have
$h^rh^{\theta,z}=G^2(Q_{\rm fr}z)^r(Q_{\rm fr}z)^{\theta,z}$.
For fixed $k,\alpha$ we do not differentiate $G$ in taking the
slow derivatives. Putting $t=(\tau-\tau_{\rm max}/2)/\sqrt{\tau_{\rm max}}$
we have by \eqref{s5:eq:56}
\[
 \int G^2\,dl_t\le\frac{\sqrt{\tau_{\rm max}}}{A_k}
                    \int_{\mathbb R}e^{-2ct^2}\,dt
              \le C\tau_{\rm max}^{-1/2}.
\]
In taking a slow derivative of the product in
\eqref{s5:eq:64} we differentiate either $(Q_{\rm fr}z)^r$
or $(Q_{\rm fr}z)^{\theta,z}$. Hence, omitting the term of
order zero in \eqref{gev:norm}, one has
\[
 \|H_\pm\|_\rho^+
 \le C\tau_{\rm max}^{-1/2}
       \|Q_{\rm fr}z\|_\rho\|Q_{\rm fr}z\|_\rho^+ .
\]
Including also the term of order zero, we obtain
\[
 \sqrt{\tau_{\rm max}}\|H_{k,\alpha}\|_\rho\le C,\qquad
 \sqrt{\tau_{\rm max}}\|H_{k,\alpha}\|_\rho^+
       \le C\rho(1+\tau_{\rm max})^C .
\]
Put $\widetilde H=\sqrt{\tau_{\rm max}}H_{k,\alpha}$. By \eqref{gev:columns}
we have $|\widetilde H^{-1}|_0\le C$. Since $\|\widetilde H\|_\rho^+=o(1)$, we have
also $\|\widetilde H^{-1}\|_\rho\le C$ by Section~6.1. Now by
\eqref{s5:eq:65},
\[
 \frac1\omega\binom{g_+^2}{g_-^2}
 =\sqrt{\tau_{\rm max}}\,(\sqrt{\tau_{\rm max}}H_{k,\alpha})^{-1}
      \frac{\widehat T_B}{\omega}.
\]
Note that each entry on the left is comparable to
$\sqrt{\tau_{\rm max}}\,|\widehat T_B|/\omega$. Thus on
$d_{\rm edge}\ge D_\lambda/4$ we can apply the estimates of
Section~6.1 for the square root and its reciprocal. For
$g_\pm/\sqrt\omega$ and $\sqrt\omega/g_\pm$ we need at most
fixed powers of $\tau_{\rm max}$ and $D_\lambda^{-1}$. Note that we have not included $\chi_{\rm ref}$
in $g_\gamma$. Thus no division by $\chi_{\rm ref}$ is needed.

\paragraph{The homogeneous and forced parts of a waveform.}
Recall that in \eqref{joint:forced} the force is measured in
units of $F_\gamma/\varepsilon_\gamma$. Thus to have
$-z_{o,\gamma}$ we multiply the factor in the first row of the table in
Section~6.1 by $\varepsilon_\gamma/F_\gamma$. Writing
$\widehat z_{o,\gamma}$ for the normalized source, we get
\[
 f_\gamma=\varepsilon_\gamma^{7/10-\delta_0}
              \sqrt\omega G_\gamma\widehat z_{o,\gamma}
          =(\varepsilon_\gamma/F_\gamma)z_{o,\gamma}.
\]
The cutoff in the source makes all the clock derivatives at the initial
section zero. We denote the resulting pair by $(h_{F,\gamma},\pi_{F,\gamma})$
and the real pressure of mean zero for $h_\gamma\cos\eta$ by $\pi_{H,\gamma}$. Writing \(\zeta_\gamma\) for the product of the band and slow-box factors, we put, with \(\alpha_\gamma\) to be determined,
\begin{align}
 h_{\mathrm{tot},\gamma}
 &=\sqrt{\varepsilon_\gamma}\,\zeta_\gamma\alpha_\gamma\chi_{\mathrm{aux}}h_\gamma\cos\eta
  +h_{F,\gamma},\label{joint:wave}\\
 \pi_{\mathrm{tot},\gamma}
 &=\sqrt{\varepsilon_\gamma}\,\zeta_\gamma\alpha_\gamma\chi_{\mathrm{aux}}\pi_{H,\gamma}
  +\pi_{F,\gamma},\qquad a_\gamma=\psi_\gamma h_{\mathrm{tot},\gamma}.
 \label{joint:wave-pressure}
\end{align}
The factors outside \(h_\gamma\) are independent of its clock. The
prescribed slow and transverse source cutoffs are included in \(z_{o,\gamma}\).

The physical potential, velocity and labelled pressure are
\begin{equation}\label{joint:physical}
 \mathscr A_\gamma=-\frac{U_\gamma}{2^kN_\gamma}
 \left[\frac{n_\gamma\times\partial_\eta^{-1}a_\gamma}{|n_\gamma|^2}\right]_{\eta=N_\gamma\phi_\gamma},
 \quad w_\gamma=\nabla\times\mathscr A_\gamma,\quad
 p_\gamma=U_\gamma^2[\psi_\gamma\pi_{\mathrm{tot},\gamma}]_{\eta=N_\gamma\phi_\gamma}.
\end{equation}
In \(\mathcal C=2^{-k}\curl_{\rm coef}\) we keep \(\eta\) fixed and include both the derivatives in the auxiliary variables and those of the cylindrical frame. Differentiating the potential, we obtain
\begin{equation}\label{joint:curl}
 w_\gamma=U_\gamma[a_\gamma+b_\gamma]_{\eta=N_\gamma\phi_\gamma},\qquad
 b_\gamma=-N_\gamma^{-1}\mathcal C
 \left(\frac{n_\gamma\times\partial_\eta^{-1}a_\gamma}{|n_\gamma|^2}\right).
\end{equation}
Indeed, when we differentiate the phase we obtain \(-n\times(n\times a)/|n|^2=a\), since \(n\cdot a=0\). The other terms constitute \(b_\gamma\). By construction \(w_\gamma\) is divergence free, has zero angular mean and vanishes off the support of \(\mathscr A_\gamma\). In the principal equation we have differentiated \(\psi_\gamma\) and multiplied the prescribed force by \(\psi_\gamma\). On adding back the prescribed force, the two terms left over are
\[
 E_{\mathrm{clock},\gamma}=\frac{F_\gamma}{\varepsilon_\gamma}
 [\psi_\gamma'h_{\mathrm{tot},\gamma}+(1-\psi_\gamma)f_\gamma]_{\eta=N_\gamma\phi_\gamma}.
\]
Here the prime denotes differentiation in $\tau_\gamma$. Wherever
either term is nonzero, $|\tau_\gamma-\tau_{\rm max}(k)/2|\ge
\tau_{\rm max}(k)/5$. Thus $G_\gamma\le e^{-c\tau_{\rm max}(k)}$
there by \eqref{s5:eq:56}.

Let $Uc,Ud$ be two divergence free waves of the same label with zero
mean in $\eta$. The only term in their product below in which we might
lose a factor $N$ contains $Nn\cdot c$. Integrating the divergence
equation for $Uc$ in $\eta$, we obtain
\begin{equation}\label{joint:advection}
 Nn\cdot c=-\Div_{\mathrm{coef}}\partial_\eta^{-1}c,\qquad
 (Uc\cdot\nabla)(Ud)=U^22^k[c\cdot\nabla_{\mathrm{coef}}d
 -(\Div_{\mathrm{coef}}\partial_\eta^{-1}c)\partial_\eta d]_{\eta=N\phi}.
\end{equation}
Indeed, for $m\ne0$, the divergence equation gives
\[
 imNn\cdot c_m=-\Div_{\rm coef}c_m .
\]
For $m=0$, we have $c_0=0$. Thus, in the first equality of
\eqref{joint:advection}, we take the primitive of mean zero.
Since $1/|m|\le1$ for $m\ne0$, we have
$\|\partial_\eta^{-1}c\|_\rho\le\|c\|_\rho$ and only need
one coefficient derivative of $c$. In $\Div_{\rm coef}$ and
$\nabla_{\rm coef}$, we also differentiate $e_r,e_\theta$
and divide by $2^k$.

\paragraph{The full linear residual.}
For simplicity, we omit $\gamma$ and put
\[
 c=a+b,\qquad \varpi=\psi\pi_{\rm tot},\qquad
 \widehat r=2^kr,\qquad \widehat u_B=u_B/U,\qquad
 \mathcal D_r=2^{-k}D_r .
\]
When a derivative falls on the phase in the transport term
we use $\mathfrak d=2^{-(2+\delta)k}(D_t+u_B\cdot\nabla)\phi$
as in \eqref{s5:eq:46}. In the following operators we keep
$\eta$ fixed, taking in $D_t,D_r$ also the derivatives in $Y_c$.
\[
\begin{aligned}
 \mathcal T&=-\varepsilon\partial_{\widehat T}+\widehat u_B^r\mathcal D_r
                   +\varepsilon\widehat u_B^z\partial_{\widehat Z},\\
 \mathcal R c&=\varepsilon c^z\partial_{\widehat Z}\widehat u_B
       +(c^r\mathcal D_r\widehat u_B^r,\widehat r^{-1}\widehat u_B^r c^\theta,0),\\
 \mathcal G\varpi&=(\mathcal D_r\varpi,0,\varepsilon\partial_{\widehat Z}\varpi),\\
 \mathcal D^2 c&=(\mathcal D_r^2+\widehat r^{-1}\mathcal D_r+
           \varepsilon^2\partial_{\widehat Z}^2)c-\widehat r^{-2}(c^r,c^\theta,0),\\
 \mathcal V_n c&=2(n^r\mathcal D_r+\varepsilon n^z\partial_{\widehat Z})c
     +(\mathcal D_r n^r+\widehat r^{-1}n^r+\varepsilon\partial_{\widehat Z}n^z)c
     +2\widehat r^{-1}n^\theta(-c^\theta,c^r,0),\\
 \mathcal P&=\partial_\tau+K_B-d\partial_\eta^2.
\end{aligned}
\]
Set \(L_B(w,p)=D_tw+(u_B\cdot\nabla)w+(w\cdot\nabla)u_B-\Delta w+\nabla p\) and \(f_{\mathrm{pr}}=f/\varepsilon\). Then
\begin{equation}\label{joint:residual}
\begin{aligned}
 F^{-1}\{L_B(w,p)+F[f_{\mathrm{pr}}]_{\eta=N\phi}-E_{\mathrm{clock}}\}
 &=\varepsilon^{-1}\big[\mathcal P b+\mathcal T c+N\mathfrak d\,\partial_\eta c
                            +\mathcal R c+\mathcal G\varpi\\
 &\qquad-\varepsilon\mathcal D^2 c-\varepsilon N\mathcal V_n\partial_\eta c\big]_{\eta=N\phi}.
\end{aligned}
\end{equation}
To verify \eqref{joint:residual}, note first that by \eqref{joint:forced} and \eqref{joint:wave}--\eqref{joint:wave-pressure},
\[
 \mathcal P a+Nn\partial_\eta\varpi=-\psi f+\psi'h_{\rm tot}.
\]
Adding $f$ to the right hand side gives $\psi'h_{\rm tot}+(1-\psi)f$. This is $(\varepsilon/F)E_{\rm clock}$ on putting $\eta=N\phi$.
Thus in $\mathcal P(a+b)+Nn\partial_\eta\varpi+f$ we have only
$\mathcal P b$ left after subtracting the clock term.
For the transport term we use, at fixed $\eta$,
\[
 D_t=2^{(2+\delta)k}\partial_\tau-2^{2k}\partial_{\widehat T},
 \qquad 2^{-k}\partial_z=\varepsilon\partial_{\widehat Z}.
\]
On putting $\eta=N\phi$ we have to add
$N\mathfrak d\,\partial_\eta c$ in the transport term.
For the Laplacian we have
\[
 2^{-2k}\Delta[c]_{\eta=N\phi}
 =\big[\mathcal D^2c+N\mathcal V_n\partial_\eta c
          +N^2|n|^2\partial_\eta^2c\big]_{\eta=N\phi}.
\]
For example, differentiating once in $\theta$ on the frame
and once on $c$ gives
$2Nn^\theta\widehat r^{-1}\partial_\eta(-c^\theta,c^r,0)$.
Multiplying by $-\varepsilon$ we have already included the
last term in $\mathcal P c$. Of the transport and pressure
terms we have still $\mathcal T c+\mathcal R c+\mathcal G\varpi$
at fixed $\eta$, having included $K_Bc$ in $\mathcal P c$.
This proves \eqref{joint:residual} since $2^kU^2=F/\varepsilon$.

\paragraph{The reference residual.}
Let $z=0$, i.e., $\alpha_\gamma=\chi_{\rm ref}g_\gamma$
in \eqref{joint:amplitudes}. Write, before adding $q$,
\[
 \NS(u_B+W_0,p_{\rm lab})
 =f_0+f_{\rm edge}+\sum_\gamma E_{{\rm clock},\gamma},
\]
where $f_{\rm edge}$ is given by \eqref{gev:missing}.
For $d_{\rm edge}<D_\lambda/4$ the waves vanish and
$f_{\rm edge}=\NS(u_B,p_B)$. Thus in estimating $f_0$
we take $d_{\rm edge}\ge D_\lambda/4$ and write
$v=O_\rho(b)$ if $\|v/b\|_\rho\le P(\tau_{\rm max})$.

By \eqref{s5:eq:10} we count for $\mathcal D_r$ one
derivative in $y$ and at most $C\varepsilon^{-\delta_0}$
for its coefficients in \eqref{gev:norm}. Let us take for example $N\mathfrak d\,\partial_\eta c$
in \eqref{joint:residual}. By \eqref{s5:eq:46},
$\|\mathfrak d\|_\rho\le C\varepsilon(1+\tau_{\rm max})$.
Thus after division by $\sqrt\omega G$, apart from
$P(\tau_{\rm max})$, we have
\[
 \varepsilon^{-1}N\varepsilon\sqrt\varepsilon\le C .
\]
Here $\sqrt\varepsilon$ comes from the reference amplitude.
If a derivative falls on $\sqrt\omega G$ we use
\eqref{gev:log}. Thus on dividing by $F\sqrt\omega G$ we
have for the seven terms in their order in
\eqref{joint:residual}, apart from $P(\tau_{\rm max})$,
\[
 \varepsilon^{-\delta_0},\quad \varepsilon^{1/2-\delta_0},\quad 1,\quad
 \varepsilon^{1/2},\quad \varepsilon^{-\delta_0},\quad
 \varepsilon^{1/2-2\delta_0},\quad \varepsilon^{-\delta_0}.
\]
By \eqref{joint:advection} the quadratic term is
$FO_\rho(\varepsilon^{-\delta_0}\omega G^2)$.
In taking the angular mean let
$Q^{ij}=\langle W_0^iW_0^j\rangle_\theta$, including both
terms in \eqref{s5:eq:70}. Since $\langle W_0\rangle_\theta=0$,
the terms linear in $W_0$ drop out. Writing the quadratic
term in divergence form, we get
\[
\begin{aligned}
 \langle f_0^r\rangle_\theta
 &=(D_r+r^{-1})Q^{rr}+\partial_zQ^{zr}-Q^{\theta\theta}/r,\\
 \langle f_0^j\rangle_\theta
 &=-(\partial_r+q_j/r)(\chi_{\rm ref}^2\mathsf T_B^j)
     +(D_r+q_j/r)Q^{rj}+\partial_zQ^{zj},\qquad j=\theta,z.
\end{aligned}
\]
Put $\rho_{\max}=\varepsilon^{C_1\nu}$ and $s=3\rho_{\max}/2$.
Using the bounds for $h_\gamma/G_\gamma$ and $g_\gamma/\sqrt\omega$
at $2\rho_{\max}$ as in Section~6.1, we get by \eqref{joint:curl} and
\eqref{gev:log}
\[
 \left\|\frac{b_\gamma^{\rm corr}}{\sqrt\omega G_\gamma}\right\|_s
 \le P(\tau_{\rm max})\sqrt{\varepsilon_\gamma}\,
 N_\gamma^{-1}\varepsilon_\gamma^{-\delta_0}
 \le P(\tau_{\rm max})\varepsilon_\gamma^{1-\delta_0}.
\]
We use this estimate twice for the product of the two curl corrections,
with $\|G_\gamma\|_s\le C$ by \eqref{gev:log}, and decrease the radius
from $s$ to $\rho_{\max}$ when taking the radial derivative.
By \eqref{s5:eq:68} and \eqref{s5:eq:72} we have
\[
 \langle Q^{rj}\rangle_Y=\chi_{\rm ref}^2\mathsf T_B^j
                         +U^2 O_\rho(\varepsilon^{2-2\delta_0}\omega).
\]
Since the amplitude including \(\chi_{\rm ref}\) is real, the terms with one curl have zero angular mean even when we differentiate \(\chi_{\rm ref}\). In taking the mean in $Y$ we can replace $D_r$ by $\partial_r$.
Thus the quantity to which we apply $\partial_r+q_j/r$ is just
$\langle Q^{rj}\rangle_Y-\chi_{\rm ref}^2\mathsf T_B^j$. Now
\[
 2^k U^2\varepsilon^{2-2\delta_0}=F\varepsilon^{1-2\delta_0},
 \qquad 2^{(1-\delta)k}U^2\varepsilon=F\varepsilon .
\]
Hence the radial term is $FO_\rho(\varepsilon^{1-2\delta_0}\omega)$
and $\partial_z\langle Q^{zj}\rangle_Y=FO_\rho(\varepsilon\omega)$.
Collecting the estimates, we have
\begin{equation}\label{joint:reference}
\begin{gathered}
 (f_0)_o=FO_\rho(\varepsilon^{-\delta_0}\sqrt\omega G),\qquad
 (\langle f_0^{\theta,z}\rangle_\theta)_a=FO_\rho(\varepsilon^{-\delta_0}\omega),\qquad
 \langle f_0^r\rangle_\theta=FO_\rho(\varepsilon^{-\delta_0}\omega),\\
 \langle f_0^{\theta,z}\rangle_{\theta,Y}=FO_\rho(\varepsilon^{1-2\delta_0}\omega),\qquad
 (U^{-2}P_0,U^{-2}2^{3k}J_0^{\theta z},U^{-2}2^{2k}J_0^{z\theta})
 =O_\rho(\varepsilon^{1-\delta_0}).
\end{gathered}
\end{equation}
For example, in estimating \(P_0/U^2\) we integrate the radial force over an interval of length \(O(2^{-k})\) and use \(2^{-k}F/U^2=\varepsilon\). In \(J_0^{\theta z},J_0^{z\theta}\) the measures \(r^2\,dr,r\,dr\) account for \(2^{-3k},2^{-2k}\), respectively. Let us estimate also the pressure $q$ in \eqref{joint:pressure}
for the reference waves. Here $P=P_0$. Since $\rho_r$ is
supported in $K$ and of order $2^k$, we have for $\rho_rP_0$
the same bound as for $H$. Hence by \eqref{joint:weighted-estimates},
\[
 q=I_0(-H+\rho_rP_0)
   =2^{-k}F O_\rho(\varepsilon^{-\delta_0}\omega)
   =U^2 O_\rho(\varepsilon^{1-\delta_0}\omega).
\]
In taking $\partial_z$ we use one more derivative of the
reference data. Thus, apart from $P(\tau_{\rm max})$, we
have the factor $2^{(1-\delta)k}$ and
\[
 \partial_z q=2^{(1-\delta)k}U^2
 O_\rho(\varepsilon^{1-\delta_0}\omega)
 =F O_\rho(\varepsilon^{1-\delta_0}\omega).
\]
This suffices for the tangential double mean in
\eqref{joint:reference}. Since $q$ is compactly supported in $r$, its contributions
to $P_0,J_0^{z\theta}$ are the integrals of $\partial_r q$
and $\partial_r(r^2q/2)$, respectively. In $J_0^{\theta z}$
there is no pressure. Comparing now \eqref{joint:reference}
with the table in Section~6.1, we have the same powers in
the second and fourth rows. In the other two we divide
$\varepsilon^{-\delta_0}$ by $\varepsilon^{-3/10-\delta_0}$
and $\varepsilon^{1-2\delta_0}$ by $\varepsilon^{1/5-\delta_0}$,
respectively. Thus in the order of the table the bounds are
\[
 P(\tau_{\rm max})(\varepsilon^{3/10},1,\varepsilon^{4/5-\delta_0},1).
\]

\noindent\textbf{The complete covariance.}\quad
Let us calculate $\langle w^iw^j\rangle_{\theta,Y}$ also
for $z\ne0$. In place of the two coefficients of
$\cos\eta,\sin\eta$ in \eqref{s5:eq:70} we have now,
on taking the curl,
\[
 w_\gamma/U_\gamma=\sum_{m\ge1}
 (A_{\gamma m}\cos m\eta+B_{\gamma m}\sin m\eta).
\]
As $\theta$ varies from $0$ to $2\pi$, $\eta$ goes through
$|Np_\theta|$ full periods. By \eqref{s5:eq:17} we need only
multiply terms with the same label. Integrating first in $\theta$
we therefore get
\begin{equation}\label{joint:full-covariance}
 \langle w^iw^j\rangle_{\theta,Y}
 =\sum_\gamma\frac{U_\gamma^2}{2}\left\langle
 \sum_{m\ge1}(A_{\gamma m}^iA_{\gamma m}^j+B_{\gamma m}^iB_{\gamma m}^j)
 \right\rangle_Y.
\end{equation}
Note that even for $m$ larger than the cutoff frequency the
square of $\cos m\eta$ has mean $1/2$. We must thus take the
mean before truncating. Since $A_{\gamma m},B_{\gamma m}$ are
affine in the unknowns also after taking the curl, this mean
is at most quadratic.

\paragraph{Variation of the two amplitudes.}
For a fixed box recall that $H_{k,\alpha}=[H_+\mid H_-]$ and
\[
 (g_+^2,g_-^2)^T=H_{k,\alpha}^{-1}\widehat T_B,\qquad
 g_\pm^2\asymp\sqrt{\tau_{\rm max}}\,|\widehat T_B|,\qquad
 \|H_{k,\alpha}^{-1}\|\le C\sqrt{\tau_{\rm max}}.
\]
In $H_+g_+^2+H_-g_-^2$ replace $g_\pm$ by $g_\pm+\dot a_\pm$.
Equating the terms of degree one in $\dot a_\pm$ to a given
increment of the flux, we have to invert the matrix
\begin{equation}\label{joint:flux-inverse}
 J_{\mathrm{amp}}=2H_{k,\alpha}\operatorname{diag}(g_+,g_-),\qquad
 J_{\mathrm{amp}}^{-1}=\frac12\operatorname{diag}\!\left(\frac1{g_+},\frac1{g_-}\right)H_{k,\alpha}^{-1}.
\end{equation}
If we divide the amplitude increments by \(g_\pm\) and the flux increment by \(|\widehat T_B|\), the matrix apart from the factor \(2\) is
\[
 |\widehat T_B|^{-1}H_{k,\alpha}\operatorname{diag}(g_+^2,g_-^2).
\]
Both this matrix and its inverse are uniformly bounded at order zero. For the norm in \eqref{gev:norm} we have the bound \(P(\tau_{\rm max})\) on the retained strip by the estimates following Lemma~\ref{joint:inverse}.

There is a contribution to the linear change of flux even if we keep the homogeneous amplitudes fixed. To compute it, denote by \(W_0^{\rm pre}\) and \(w_F^{\rm pre}[z_o]\) the reference and forced waves before the curl correction. Both contain \(U_\gamma\psi_\gamma\) on each label and the former contains also \(\chi_{\rm ref}\). We have to count the two cross terms
\begin{equation}\label{joint:slow}
 K_0[z_o]=\left\langle
 (W_0^{\mathrm{pre}})^r(w_F^{\mathrm{pre}})^{\theta,z}
 +(w_F^{\mathrm{pre}})^r(W_0^{\mathrm{pre}})^{\theta,z}
 \right\rangle_{\theta,Y}.
\end{equation}
In fact only the coefficient of $\cos\eta$ in $w_F^{\rm pre}$ enters
this formula, since on each label $W_0^{\rm pre}$ is a multiple of
$\cos\eta$. By \eqref{joint:forced-bound} we have a factor
$\sqrt\omega G$ from each wave. Taking the averages and summing, we get
\[
 \left\|\frac{K_0[z_o]}{U^2\varepsilon^{6/5-\delta_0}\omega}\right\|_\rho
 \le P(\tau_{\rm max})\|\mathcal R_k z_o\|_\rho .
\]
The number of labels is $O(h_k^{-3})$ and is included in
$P(\tau_{\rm max})$ here and below. The slow radius is fixed in this
calculation, which commutes with pullback to a lower cover.

For $z^\theta,z^z$ the radial flux we need in \eqref{joint:canonical}
is $T_d$ below. Since $K_0[z_o]$ has already been supplied, we use
\eqref{joint:flux-inverse} for the difference. More precisely, put
\begin{equation}\label{joint:amplitudes}
 \begin{gathered}
 T_d=-\left(\frac{z^\theta}{r^2},\frac{z^z}{r}\right),\qquad \mathsf T=T_d-K_0[z_o],\\
 \alpha_{k,\alpha,\pm}=\chi_{\rm ref}g_{k,\alpha,\pm}
 +\frac{[H_{k,\alpha}^{-1}\{\mathsf T/(U_k^2\varepsilon_k)\}]_\pm}
        {2g_{k,\alpha,\pm}} .
 \end{gathered}
\end{equation}
We use these amplitudes in \eqref{joint:wave-pressure}. We divide only
on $\supp\mathsf T$, where $d_{\rm edge}\ge2D_\lambda/3$ and
$\chi_{\rm ref}=1$, and put the increment equal to zero elsewhere.
On summing with the squared partitions the linear change of flux is
$\mathsf T+K_0[z_o]=T_d$. Taking $q=2,1$ respectively in
\[
 (\partial_r+q/r)(-r^{-q}z)=-r^{-q}\partial_r z,
\]
we get precisely the negatives of the terms with $\partial_r z^\theta$
and $\partial_r z^z$ in \eqref{joint:canonical}. The nonzero modes,
the auxiliary fluctuation and the three defects are cancelled to
principal order by \eqref{joint:forced}, \eqref{joint:mean-inverse}
and \eqref{joint:moment-inverse}, respectively.

Thus only $K_0[z_o]$ has to be subtracted from $T_d$ in
\eqref{joint:amplitudes}. To estimate the amplitudes put $\widehat z=\mathcal R_k z$.
Since $r\asymp2^{-k}$, we have for $T_d/(U^2\omega)$ the same
factor $\varepsilon^{6/5-\delta_0}$ as for $K_0[z_o]/(U^2\omega)$.
It is here that we use the potentials without differentiating them.
In \eqref{joint:amplitudes} we divide the difference by
$\varepsilon$ and use the bounds for $H_{k,\alpha}^{-1}$ and
$\omega/g_\gamma^2$. Hence
\[
 \left\|\frac{\alpha_\gamma-\chi_{\rm ref}g_\gamma}{g_\gamma}\right\|_\rho
 \le P(\tau_{\rm max})\varepsilon^{1/5-\delta_0}\|\widehat z\|_\rho .
\]
For $|\cdot|_0$ on both sides we need only the estimate at order
zero in the clock integral for $K_0[z_o]$.

\paragraph{The correcting wave.}
For the part of \(a,\varpi,b\) linear in the source, including the
homogeneous amplitude variation, we obtain
\[
\begin{aligned}
 \left\|\frac{(a,\partial_\tau a,\partial_\eta^2 a)}{\sqrt\omega G}\right\|_\rho
 &\le P(\tau_{\rm max})\varepsilon^{7/10-\delta_0}\|\widehat z\|_\rho,\\
 \left\|\frac{(\varpi,\partial_\eta\varpi)}{\sqrt\omega G}\right\|_\rho
 &\le P(\tau_{\rm max})\varepsilon^{6/5-\delta_0}\|\widehat z\|_\rho,\\
 \left\|\frac{(b,\partial_\tau b,\partial_\eta^2 b)}{\sqrt\omega G}\right\|_{\rho'}
 &\le P(\tau_{\rm max})\varepsilon^{6/5-2\delta_0}\Lambda\|\widehat z\|_\rho.
\end{aligned}
\]
The first two inequalities follow from \eqref{joint:forced-bound} and \eqref{joint:amplitudes}. Applying one coefficient curl as in \eqref{joint:curl} gives the third. Dividing by \(F\sqrt\omega G\), we can therefore bound the seven terms in \eqref{joint:residual}, in the same order, in the norm at \(\rho'\) by \(P(\tau_{\rm max})\Lambda^3\|\widehat z\|_\rho\) times
\begin{equation}\label{joint:seven}
 \left(\varepsilon^{1/5-2\delta_0},\varepsilon^{7/10-3\delta_0},
 \varepsilon^{1/5-\delta_0},\varepsilon^{7/10-\delta_0},
 \varepsilon^{1/5-2\delta_0},\varepsilon^{7/10-4\delta_0},
 \varepsilon^{1/5-3\delta_0}\right).
\end{equation}
For example, the third term contains \(\varepsilon^{-1}N\mathfrak d\).
Here $N=O(\varepsilon^{-1/2})$ and $\mathfrak d=O_\rho(\varepsilon)$.
Thus the power of $\varepsilon$ for this term is
\[
 -1-\tfrac12+1+\tfrac7{10}-\delta_0=\tfrac15-\delta_0.
\]
For $\mathcal P b$ we divide the estimate of
$(b,\partial_\tau b,\partial_\eta^2 b)$ by $\varepsilon$.
In $\mathcal T$ this division is cancelled even in the radial
term since $\widehat u_B^r=O_\rho(\varepsilon)$. The same is
true of the coefficients of $\mathcal R$. For $\mathcal G\varpi$
we take one more derivative of $\varpi$. Each normalized radial
derivative costs at most $C\varepsilon^{-\delta_0}$ besides the
differentiation in $y$. The largest number of differentiations
is three, two in $\mathcal D^2 b$ and one in forming $b$.
Thus the smallest power in \eqref{joint:seven}, on division by
the carrier factor in Section~6.1, becomes
\[
 (1/5-3\delta_0)+(3/10+\delta_0)=1/2-2\delta_0 .
\]

Recall that in \eqref{s5:eq:72} we used
$\langle\cos\eta\sin\eta\rangle_\eta=0$. Let us see what happens
if the forced wave has a sine term.

If the first harmonic of the forced wave is $\alpha\cos\eta+\beta\sin\eta$,
then $\partial_\eta^{-1}(\beta\sin\eta)=-\beta\cos\eta$. Thus its curl
correction may give a nonzero mean against the reference cosine.
Likewise the sine term may give a nonzero mean against the reference
curl correction. Together these terms are
\[
 U^2O_{\rho'}(\varepsilon^{17/10-2\delta_0}\omega
                        \Lambda\|\widehat z\|_\rho),
\]
which on division by the mean stress scale gives a gain of
$\varepsilon^{1/2-\delta_0}$. With two curl corrections the gain is
$\varepsilon^{1-2\delta_0}$. For the variation of the homogeneous
amplitude we still have a cosine, so that the terms with just one curl
correction vanish and we have the latter gain. We keep all the nonzero
terms in \eqref{joint:full-covariance}, including the quadratic ones.

\subsection{One quadratic source map}

\subsubsection{The simultaneous reconstruction}

Write $\mathscr D z$ for the force and defects corresponding
to $z=(z_o,z_a,z^\theta,z^z,D)$. Let us first take
$h=z_a$ in \eqref{joint:axisymmetric}. To determine $c$ recall
that the linear term in \eqref{joint:moment-inverse} is $-c$.
Thus for a change $-D$ to first order we take $c=\mathbf m(D)$,
with $\mathbf m$ as in \eqref{joint:signed}. We use $z_o$ twice,
first in \eqref{joint:forced} and then, together with the two
potentials $z^\theta,z^z$, in \eqref{joint:amplitudes}.

Write $Vz$ for the sum of this angular mean, the forced wave
and the change in the homogeneous wave. All three are linear in
$z$. Thus we put
\[
 u(z)=u_B+W_0+Vz.
\]
For every $z$ we have $\Div u(z)=0$ and \eqref{joint:velocity-moments}
before evaluating at $Y_c$. Let $p_{\rm lab}(z)$ be $p_B$ plus
the sum of the pressures of the labels. We use $u(z),p_{\rm lab}(z)$
in the first line of \eqref{joint:pressure} to find $H,P$ and
then use these values in $I_0$ to find $q(z)$. Put
\[
 p(z)=p_{\rm lab}(z)+q(z).
\]
Thus we correct the pressure just once. Since $q(z)$ has compact support,
the defects are unchanged.

We subtract from the force $E_ae_z,R_He_r$ in \eqref{joint:mean-inverse}
and \eqref{joint:pressure}, the clock errors and \eqref{gev:missing}.
The first two terms have zero double mean. In \eqref{gev:missing} there
is no radial component and the weighted integrals are zero since
$(1-\chi_{\rm ref}^2)\mathsf T_B$ vanishes at both ends. Hence we have
$\rho_rP(z)$ for the radial angular mean and \eqref{joint:integrals}
with the actual defects.

Recall that $\mathscr D z=(g,D)$ with
\[
 g=\sum_\gamma [z_{o,\gamma}]_{\eta=N_\gamma\phi_\gamma}+\rho_rPe_r
   +\sum_{j=\theta,z}\bigl(z_a^j+r^{-q_j}\partial_rz^j+b^j C^j(D)\bigr)e_j .
\]
Here $Y_c$ is still independent of the physical variables and we keep
the nonzero angular modes on their respective labels.
We can therefore apply $\mathscr D^{-1}$. Since $u(z)$ is affine and
$p(z)$ is at most quadratic, writing the linear term as $-z+Ez$ gives
\begin{equation}\label{joint:identity}
 \big(\NS(u(z),p(z)),D_{\mathrm{actual}}(z)\big)
 =\mathscr D\{f_{\mathrm{raw}}-z+Ez+B(z,z)\}+T_0+T_1z+T_2(z,z).
\end{equation}
At $z=0$ the right hand side is $\mathscr D f_{\rm raw}+T_0$.
Thus to find $f_{\rm raw}$ we subtract $T_0$ before applying
$\mathscr D^{-1}$. None of the tails has a defect component.
For $B$ and $T_2$ we take the symmetric bilinear forms,
i.e., for a quadratic term $P$ we take
\[
 \tfrac12\big(P(z+z')-P(z)-P(z')\big).
\]

We cut off $f_{\rm raw}$ in $r$ as follows. Put
\[
 f_D=(f_{\rm raw})_D,\qquad
 (f_o,f_a,f^\theta,f^z)
 =\chi_{\rm in}\big((f_{\rm raw})_o,(f_{\rm raw})_a,
 f_{\rm raw}^\theta,f_{\rm raw}^z\big).
\]
Here the last two entries are the potentials. Off the
interval of the compensators we can use either the first
or the second integral in \eqref{joint:potential}, starting
at the nearer end. Thus $f_{\rm raw}-f$ and its derivatives
vanish off $D_\lambda/4\le d_{\rm edge}\le2D_\lambda$.
Since
\[
 \mathscr D f_{\rm raw}+T_0
 =\mathscr D f+\big(T_0+\mathscr D(f_{\rm raw}-f)\big),
\]
we use $T_0$ from now on for the expression in parentheses.
Write $\mathcal F(z)$ for the left hand side of
\eqref{joint:identity} and put
$\mathcal T(z)=T_0+T_1z+T_2(z,z)$.
Then
\begin{equation}\label{eq:free-coordinate}
 \mathcal F(z)=\mathscr D\bigl(\mathcal H(z)-z\bigr)+\mathcal T(z),\qquad
 \mathcal H(z)=f+Ez+B(z,z).
\end{equation}

\subsubsection{The principal inverse and the gain estimates}\label{gev:map-section}

Suppose that \(\|\mathcal R_k z\|_\rho\le1\). Combining \eqref{joint:axisymmetric-bound} with the estimates for the correcting wave in Section~6.3, one obtains for the terms in \(Vz\)
\begin{equation}\label{joint:unit}
 \begin{aligned}
 \frac{v_{\mathrm{wave}}}U
   &=O_{\rho'}(\varepsilon^{7/10-\delta_0}\sqrt\omega G\Lambda),\\
 \frac{v_{\mathrm{ax}}^{\theta,z}}U
   &=O_{\rho'}(\varepsilon^{1-\delta_0}\omega\Lambda^4),\qquad
 \frac{v_{\mathrm{ax}}^r}U=O_{\rho'}(\varepsilon^{2-\delta_0}\omega\Lambda^4).
 \end{aligned}
\end{equation}
In the tangential double mean there is just one linear term for which we have gained no power of \(\varepsilon\), namely the radial flux \(K_0\) of the reference and forced waves before taking the curl. We have subtracted this term in \eqref{joint:amplitudes}. Thus with the above choice of amplitudes and moment corrections the principal part in the source coordinates is \(-z\). We include the remaining terms in \(Ez+B(z,z)\).

For a normalized source \(v\) on \(\overline{\mathcal B}_k\) we put
\[
 H_k(v)=\mathcal R_k\mathcal H(\mathcal C_k(Xv))
       =f_k+E_kv+B_k(v,v).
\]
Note that in integrating in \(r\) we keep \(t,z\), hence \(\widehat\lambda,Z\), fixed. In integrating in the clock variable we keep all the slow variables fixed. Thus it suffices to give the data on the closed band, including all labels whose broad supports meet it.

\begin{lemma}[Joint gain]\label{gev:map}\label{joint:gain}
There exist constants \(C_0,C_1\) and an integer \(Q\) with the following property. Put \(\gamma_0=1/20\) and \(\kappa=C_0\nu\). For \(\nu>0\) sufficiently small and \(0<\rho'<\rho\le\varepsilon^{C_1\nu}\), let
\[
 \Lambda=1+\rho^{-1}(1-\rho'/\rho)^{-2}.
\]
Then for \(k\) sufficiently large one has
\begin{equation}\label{gev:map-bound}
 \begin{aligned}
 \|f_k\|_\rho&\le C\varepsilon^{-\kappa},\\
 \|E_kv\|_{\rho'}&\le C\varepsilon^{\gamma_0-\kappa}
                        \Lambda^Q\|v\|_\rho,\\
 \|B_k(v,w)\|_{\rho'}&\le C\varepsilon^{\gamma_0-\kappa}
                        \Lambda^{2Q}\|v\|_\rho\|w\|_\rho .
 \end{aligned}
\end{equation}
In the last two inequalities we may also take \(|\cdot|_0\) on the left and replace \(\Lambda^Q\|v\|_\rho,\Lambda^Q\|w\|_\rho\) by \(|v|_Q,|w|_Q\), respectively. If the radial, label and source-clock supports are already as prescribed, we need not apply \(X\) again.
\end{lemma}

\begin{proof}
We first estimate \(f_k\). By \eqref{joint:reference} and the estimates immediately after it, one has
\[
\begin{aligned}
 \|(f_k)_o\|_\rho
 &\le P(\tau_{\rm max})\varepsilon^{3/10},\\
 \|(f_k)^{\theta,z}\|_\rho
 &\le P(\tau_{\rm max})\varepsilon^{4/5-\delta_0},\\
 \|(f_k)_a\|_\rho+\|(f_k)_D\|_\rho
 &\le P(\tau_{\rm max}).
\end{aligned}
\]
For the potentials we use \eqref{joint:potential}. In applying
Lemma~\ref{joint:weighted} the factors $2^{-3k}$ and $2^{-2k}$ cancel
those in the normalization in Section~6.1. We have used here also the
estimate for $\chi_{\rm in}$.

Let $\|v\|_\rho\le1$, $z=\mathcal C_k(Xv)$ and $S=2^kU^2=F/\varepsilon$.
Subtracting the velocity $v_{\rm ax}$ in \eqref{joint:axisymmetric}
from $Vz$ leaves just the correcting wave $W$. Thus
\[
 Vz=W+v_{\rm ax}.
\]
We estimate each label before putting $\eta=N\phi$, writing out first
the powers of $\varepsilon$ and suppressing $P(\tau_{\rm max})$ and
the fixed powers of $\Lambda$. By Section~6.3 and \eqref{joint:unit}, we have
\[
\begin{aligned}
 \left\|\frac{W_0}{U\sqrt\omega G}\right\|_{\rho'}
 &\lesssim\varepsilon^{1/2},&
 \left\|\frac{W}{U\sqrt\omega G}\right\|_{\rho'}
 &\lesssim\varepsilon^{7/10-\delta_0},\\
 \left\|\frac{v_{\rm ax}^{\theta,z}}{U\omega}\right\|_{\rho'}
 &\lesssim\varepsilon^{1-\delta_0},&
 \left\|\frac{v_{\rm ax}^r}{U\omega}\right\|_{\rho'}
 &\lesssim\varepsilon^{2-\delta_0}.
\end{aligned}
\]

We first consider the terms containing two waves. Using \eqref{joint:advection}, one obtains
\[
\begin{aligned}
 &\left\|\frac{(W_0\cdot\nabla)W+(W\cdot\nabla)W_0}
 {S\omega G^2}\right\|_{\rho'}\\
 &\qquad\lesssim
 \varepsilon^{-\delta_0}\varepsilon^{1/2}
 \varepsilon^{7/10-\delta_0}
 =\varepsilon^{6/5-2\delta_0},\\[2mm]
 &\left\|\frac{(W\cdot\nabla)W}{S\omega G^2}\right\|_{\rho'}
 \lesssim\varepsilon^{-\delta_0}
 \bigl(\varepsilon^{7/10-\delta_0}\bigr)^2
 =\varepsilon^{7/5-3\delta_0}.
\end{aligned}
\]
The factor \(\varepsilon^{-\delta_0}\) is due to one normalized radial derivative. In estimating the three defects we do not lose this factor, since we have integrated by parts in \eqref{joint:covariance-moments}. Thus
\[
\begin{aligned}
 \|(E_kv)_D\|_{\rho'}
 &\lesssim
 \frac{\varepsilon^{1/2}\varepsilon^{7/10-\delta_0}}
      {\varepsilon^{1-\delta_0}}
 =\varepsilon^{1/5},\\
 \|(B_k(v,v))_D\|_{\rho'}
 &\lesssim
 \frac{\varepsilon^{7/5-2\delta_0}+\varepsilon^{2-2\delta_0}}
      {\varepsilon^{1-\delta_0}}
 \lesssim\varepsilon^{2/5-\delta_0}.
\end{aligned}
\]
Indeed, the part linear in the mean swirl is \(-D\) by \eqref{joint:moment-inverse}. For the product of the reference and correcting waves, after normalization we are left with the exponent \(1/2+7/10-\delta_0-(1-\delta_0)=1/5\). The second term in the numerator of the last fraction comes from \(v_{\rm ax}\) taken twice.

To estimate the double mean we first average in \(Y\). Note that
\[
 \langle D_r\Phi\rangle_Y=\partial_r\langle\Phi\rangle_Y.
\]
By \eqref{joint:amplitudes}, before the curl correction the part of the radial flux linear in the correcting wave is \(T_d\). Since
\((\partial_r+q_j/r)T_d^j=-r^{-q_j}\partial_r z^j\) for \(j=\theta,z\),
this cancels the radial derivative in \eqref{joint:canonical}.
By the estimate following \eqref{joint:seven},
\[
\begin{aligned}
 &\left\|
 \frac{\langle W_0^rW^{\theta,z}+W^rW_0^{\theta,z}\rangle-T_d}{U^2\omega}
 \right\|_{\rho'}\\
 &\qquad\lesssim
 \varepsilon^{1/2}\varepsilon^{7/10-\delta_0}
 \varepsilon^{1/2-\delta_0}
 =\varepsilon^{17/10-2\delta_0}.
\end{aligned}
\]
For the product of two correcting waves we have
\[
 \left\|\frac{\langle W^rW^{\theta,z}\rangle}{U^2\omega}\right\|_{\rho'}
 \lesssim\bigl(\varepsilon^{7/10-\delta_0}\bigr)^2
 =\varepsilon^{7/5-2\delta_0}.
\]
Since \(2^{-k}\partial_z=\varepsilon\partial_{\widehat Z}\), in differentiating the axial fluxes we gain one more factor \(\varepsilon\).

For the products of the axisymmetric field \(v_{\rm ax}\) with a wave we use \(N\lesssim\varepsilon^{-1/2}\) and obtain
\[
\begin{aligned}
 &\left\|\frac{(v_{\rm ax}\cdot\nabla)W_0+(W_0\cdot\nabla)v_{\rm ax}}
 {S\sqrt\omega G}\right\|_{\rho'}\\
 &\qquad\lesssim\varepsilon^{-1/2}
 \varepsilon^{1-\delta_0}\varepsilon^{1/2}
 =\varepsilon^{1-\delta_0},\\[2mm]
 &\left\|\frac{(v_{\rm ax}\cdot\nabla)W+(W\cdot\nabla)v_{\rm ax}}
 {S\sqrt\omega G}\right\|_{\rho'}\\
 &\qquad\lesssim\varepsilon^{-1/2}
 \varepsilon^{1-\delta_0}\varepsilon^{7/10-\delta_0}
 =\varepsilon^{6/5-2\delta_0}.
\end{aligned}
\]
In each product we have one wave of zero angular mean and
$v_{\rm ax}$ independent of $\theta$. Thus both products have
zero angular mean. The divisor for the nonzero modes in units of
$S$ is $\varepsilon^{7/10-\delta_0}\sqrt\omega G$.
Including \eqref{joint:seven} and the products of two waves
we have on division
\[
\begin{aligned}
 \|(E_kv)_o\|_{\rho'}
 &\lesssim
 \frac{\varepsilon^{6/5-3\delta_0}+\varepsilon^{1-\delta_0}}
      {\varepsilon^{7/10-\delta_0}}
 \lesssim\varepsilon^{3/10},\\
 \|(B_k(v,v))_o\|_{\rho'}
 &\lesssim
 \frac{\varepsilon^{7/5-3\delta_0}+\varepsilon^{6/5-2\delta_0}}
      {\varepsilon^{7/10-\delta_0}}
 \lesssim\varepsilon^{1/2-\delta_0}.
\end{aligned}
\]

In the tangential equations for $v_{\rm ax}$ put
\[
\begin{aligned}
 R_1&=L_B(v_{\rm ax},0)^{\theta,z}+z_a-(0,E_a),\\
 R_2&=((v_{\rm ax}\cdot\nabla)v_{\rm ax})^{\theta,z}.
\end{aligned}
\]
By \eqref{joint:mean-inverse} the auxiliary time derivative in \(R_1\) is \(-z_a+(0,E_a)\). Hence it cancels the last two terms in \(R_1\). Using \eqref{joint:unit} and \(\widehat u_B^r=O_\rho(\varepsilon)\), one has
\[
\begin{aligned}
 \left\|\frac{R_1}{S\omega}\right\|_{\rho'}
 &\lesssim
 \varepsilon^{1-\delta_0}
 \bigl(\varepsilon+\varepsilon^{1-2\delta_0}
                    +\varepsilon^{1-\delta_0}\bigr)
 \lesssim\varepsilon^{2-3\delta_0},\\
 \left\|\frac{R_2}{S\omega}\right\|_{\rho'}
 &\lesssim
 \varepsilon^{2-\delta_0}\varepsilon^{1-\delta_0}
 \varepsilon^{-\delta_0}
 +\varepsilon(\varepsilon^{1-\delta_0})^2
 \lesssim\varepsilon^{3-3\delta_0}.
\end{aligned}
\]
The three terms in the first bound are due, respectively, to the slow time derivative, the viscosity and the two terms obtained by linearizing the convection.

Let \(H_i,P_i,q_i\) denote the terms of degree \(i\) in \eqref{joint:pressure}, \(i=1,2\). Taking into account also the centrifugal terms, we obtain
\[
\begin{aligned}
 \left\|\frac{H_1-\rho_rP_1}{S\omega}\right\|_{\rho'}
 &\lesssim\varepsilon^{6/5-2\delta_0}+\varepsilon^{1-\delta_0}
 \lesssim\varepsilon^{1-\delta_0},\\
 \left\|\frac{H_2-\rho_rP_2}{S\omega}\right\|_{\rho'}
 &\lesssim\varepsilon^{7/5-3\delta_0}+\varepsilon^{2-2\delta_0}
 \lesssim\varepsilon^{7/5-3\delta_0}.
\end{aligned}
\]
Since \(q_i=I_0(-H_i+\rho_rP_i)\), Lemma~\ref{joint:weighted} gives
\[
 \left\|\frac{\partial_zq_1}{S\omega}\right\|_{\rho'}
 \lesssim\varepsilon^{2-\delta_0},\qquad
 \left\|\frac{\partial_zq_2}{S\omega}\right\|_{\rho'}
 \lesssim\varepsilon^{12/5-3\delta_0},
\]
where we have used the preceding estimates at an intermediate radius. For \(j=\theta,z\), the normalization of \(b^j\) cancels the factor coming from the measure \(r^{q_j}\,dr\) in the moment integral. Since \(2^{-k}\partial_z=\varepsilon\partial_{\widehat Z}\), the term of degree \(i\) in \(b^jC^j\) in \eqref{joint:canonical} has the same bound as \(\partial_zq_i\).

Dividing each component by the corresponding factor in Section~6.1, we obtain the following lower bounds for the exponent of \(\varepsilon\).
\[
\renewcommand{\arraystretch}{1.4}
\begin{array}{c|cccc}
 &o&a&(\theta,z)&D\\ \hline
 E_k
 &\frac3{10}
 &\frac15-\delta_0
 &\frac12-\delta_0
 &\frac15\\
 B_k
 &\frac12-\delta_0
 &\frac25-2\delta_0
 &\frac15-\delta_0
 &\frac25-\delta_0
\end{array}
\]

For example, to verify the entry \(1/5-\delta_0\) in the first row and second column, one has
\[
\begin{aligned}
 \|(E_kv)_a\|_{\rho'}
 &\le
 \left\|\frac{
 \bigl[(W_0\cdot\nabla)W+(W\cdot\nabla)W_0\bigr]^{\theta,z}_a}
 {S\varepsilon^{1-\delta_0}\omega}\right\|_{\rho'}\\
 &\quad+
 \left\|\frac{(R_1)_a+(0,\partial_z(q_1)_a)}
 {S\varepsilon^{1-\delta_0}\omega}\right\|_{\rho'}\\
 &\lesssim
 \frac{\varepsilon^{6/5-2\delta_0}
       +\varepsilon^{2-3\delta_0}+\varepsilon^{2-\delta_0}}
      {\varepsilon^{1-\delta_0}}
 \lesssim\varepsilon^{1/5-\delta_0},
\end{aligned}
\]
where \(\Phi_a=\langle\Phi\rangle_\theta-\langle\Phi\rangle_{\theta,Y}\).
In the same way,
\[
 \|(B_k(v,v))_a\|_{\rho'}
 \lesssim
 \frac{\varepsilon^{7/5-3\delta_0}
       +\varepsilon^{3-3\delta_0}+\varepsilon^{12/5-3\delta_0}}
      {\varepsilon^{1-\delta_0}}
 \lesssim\varepsilon^{2/5-2\delta_0}.
\]
For the two radial potentials we integrate as in \eqref{joint:potential} and apply Lemma~\ref{joint:weighted}. Since \(F=\varepsilon S\), the normalizing factor for the double mean is \(S\varepsilon^{6/5-\delta_0}\omega\). Thus
\[
\begin{aligned}
 \|(E_kv)^{\theta,z}\|_{\rho'}
 &\lesssim
 \frac{\varepsilon^{17/10-2\delta_0}+\varepsilon^{2-3\delta_0}}
      {\varepsilon^{6/5-\delta_0}}
 \lesssim\varepsilon^{1/2-\delta_0},\\
 \|(B_k(v,v))^{\theta,z}\|_{\rho'}
 &\lesssim
 \frac{\varepsilon^{7/5-2\delta_0}+\varepsilon^{12/5-3\delta_0}}
      {\varepsilon^{6/5-\delta_0}}
 \lesssim\varepsilon^{1/5-\delta_0}.
\end{aligned}
\]
Comparing the powers just obtained, we have in every case at least
$1/5-\delta_0>1/20=\gamma_0$. We have $1/5-\delta_0$ in the estimate of
$(E_kv)_a$ and also in that of the two potentials in $B_k(v,v)$.

We have suppressed the loss of derivatives in the above
estimates. In counting them we allow three for each application
of the directional inverse and include the derivatives in
$\mathscr D$. Let $Q$ exceed the largest number on any one
argument. We can then pass from $\rho$ to $\rho'$ in $Q$ equal
steps, using $C_Q\Lambda$ at each step as in Section~6.1.

For $\|v\|_\rho=\|w\|_\rho=1$ apply the estimate of the
quadratic term to $(v+w)/2$ and $(v-w)/2$. Both have norm at
most one and the difference of the two quadratic terms is
$B_k(v,w)$. Putting back $P(\tau_{\rm max})$ and using
homogeneity we get
\[
\begin{aligned}
 \|E_kv\|_{\rho'}
 &\le P(\tau_{\rm max})\varepsilon^{1/5-\delta_0}
             \Lambda^Q\|v\|_\rho,\\
 \|B_k(v,w)\|_{\rho'}
 &\le P(\tau_{\rm max})\varepsilon^{1/5-\delta_0}
             \Lambda^{2Q}\|v\|_\rho\|w\|_\rho.
\end{aligned}
\]
At order zero we need only $|v|_Q,|w|_Q$ in place of
$\Lambda^Q\|v\|_\rho,\Lambda^Q\|w\|_\rho$. In the clock
integral one might have to count two more derivatives in
$\eta$ on account of the term $m^2d$. But by the proof of
Lemma~\ref{joint:inverse} we have
\[
 (1+m^2)\int_0^\tau
 \|\widetilde{\mathcal U}_m(\tau,s)\|\,ds
 \le C\tau_{\rm max},\qquad m\ne0.
\]
Let us differentiate the equation for $z_m$ with respect to
$y$, taking $|\alpha|=i$. The term $\mathcal L_m\partial_y^\alpha z_m$,
$|\alpha|=i$, is included in the left hand side. If even one
derivative falls on $\mathcal L_m$, we need a bound for
$(1+m^2)\partial_y^\beta z_m$ with $|\beta|<i$ only. Thus by the
last inequality we can proceed successively from $i=0$ to $i=Q$.
The factors $|m|^j$ commute with the integration. Summing in $m$
as in \eqref{gev:norm}, we obtain
\[
\begin{aligned}
 |E_kv|_0&\le P(\tau_{\rm max})
       \varepsilon^{1/5-\delta_0}|v|_Q,\\
 |B_k(v,w)|_0&\le P(\tau_{\rm max})
       \varepsilon^{1/5-\delta_0}|v|_Q|w|_Q.
\end{aligned}
\]
Where the supports already have the required restrictions we
can omit $X$ throughout the proof. Since $\tau_{\rm max}\asymp
\varepsilon^{-\nu}$, a single $C_0$ suffices to bound all the
polynomials occurring above by $C\varepsilon^{-C_0\nu}$. Here we
include the derivatives of the cutoffs and the number of labels.
This proves \eqref{gev:map-bound}.
\end{proof}

\section{Finite construction and finite-time blowup}\label{sec:finite-construction}

In Section~6 we have reduced the problem to estimating
$\mathscr D(\mathcal H(z)-z)$ and $\mathcal T(z)$ in
\eqref{eq:free-coordinate}. Let us first see how accurately we
can satisfy $\mathcal H(z)=z$ with only finitely many unknowns
on each band. We shall need the estimate also for the difference
of two such solutions where the bands overlap. We return to
$\mathcal T(z)=T_0+T_1z+T_2(z,z)$ in Section~\ref{gev:tails}.

\subsection{The finite equation on a band}\label{gev:finite-section}

Write $v=\mathcal R_k z$ on $\overline{\mathcal B}_k$, where
$z=(z_o,z_a,z^\theta,z^z,D)$. As in Section~6 we take $c=c_k$
and include in $z_o$ every label whose outer support meets
$\overline{\mathcal B}_k$. The variables in the different
components of $v$ are as follows.
\[
 \begin{array}{c|l}
 v_{o,\gamma}&\widehat\lambda,R,Z,Y_c,\eta\\
 v_a&\widehat\lambda,R,Z,Y_c\\
 v^\theta,v^z&\widehat\lambda,R,Z\\
 v_D&\widehat\lambda,Z
 \end{array}
\]
Here $Y_c$ accounts for two variables. The three intervals are
$[1/2,2]$, $[R_{\rm in},R_{\rm ex}]$ and $[-1,1]$.

Take a real even function $\vartheta\in C_c^\infty((-2,2))$
equal to one on $[-1,1]$. In $\eta$ we use the sum
\begin{equation}\label{eq:finite-fourier}
 S_L h(v)=\sum_{\substack{n\in\mathbb Z\\ |n|<2L}}\vartheta(n/L)\widehat h(n)e^{inv}.
\end{equation}
and in either variable of $Y_c$ the same sum with $e^{2\pi inv}$
in place of $e^{inv}$. For an interval $[a,b]$ apply
\eqref{eq:finite-fourier} to $h(\tfrac{a+b}2+\tfrac{b-a}2\cos v)$.
The result is even in $v$. Replacing $\cos nv$ by the Chebyshev
polynomial of degree $|n|$ at $x=(2s-a-b)/(b-a)$ we get a
polynomial in $s$ on $[a,b]$.

Let $P_L$ denote the product of these operations in each line
of the table. It takes real functions into real functions.
Also the means in $\eta$ and in $Y_c$ commute with $P_L$.
In particular we still have zero mean in $\eta$ in the first
line and zero mean in $Y_c$ in the second.

Let us estimate $|P_Lv|_0$. In $\eta$ we have simply to
multiply the $n$-th coefficient by $\vartheta(n/L)$ before
summing the absolute values in \eqref{gev:norm}. For each of
the other variables we need the integral of the absolute
value of the kernel in \eqref{eq:finite-fourier}. Put
\[
 K_L(t)=\sum_n a_ne^{int},\qquad a_n=\vartheta(n/L).
\]
We have $|K_L|\le CL$. On the other hand,
\[
 |1-e^{it}|^2|K_L(t)|
 \le\sum_n|a_n-2a_{n-1}+a_{n-2}|\le CL\cdot L^{-2}.
\]
Thus on $[-\pi,\pi]$ we have
$|K_L(t)|\le CL/(1+L|t|)^2$. Integrating and using this
estimate successively in at most five variables we get
$|P_Lv|_0\le C|v|_0$, independently of $L$.
Let $p=P_Lv$. In estimating $[p]_1$ we can first fix
the Fourier index $n$ in $\eta$. The corresponding
coefficient is a polynomial of degree at most $2L$ in
each of $\widehat\lambda,R,Z$ and a trigonometric polynomial
of degree at most $2L$ in either variable of $Y_c$. Thus by
Markov's and Bernstein's inequalities we have respectively
the factors $CL^2$ and $CL$. Since also $|n|\le2L$, summing
in $n$ gives $[p]_1\le CL^2|p|_0$. The degrees do not increase
on differentiation. Hence by induction,
\begin{equation}\label{gev:markov}
 |p|_m\le C(CL^2)^m|p|_0
\end{equation}
where we use $R$ in place of $u$ in \eqref{gev:norm}.

Recall that in Section~6.4 we put
\[
 H_k(v)=\mathcal R_k\mathcal H(\mathcal C_k(Xv)).
\]
Thus we multiply by the factors of Section~6.1 in applying
$\mathcal C_k$ and divide by them in applying $\mathcal R_k$.
We take the finite sum after this division. More precisely,
we seek $g_k$ satisfying
\begin{equation}\label{gev:finite}
 L_k=\lceil\varepsilon_k^{-\ell}\rceil,\qquad
 g_k\in\operatorname{range}P_{L_k},\qquad g_k=P_{L_k}H_k(g_k).
\end{equation}
To count the unknowns we use only the frequency bounds. There
are at most $C(1+L_k)^6$ real coefficients on each lift,
a bounded number of lifts for each label and $O(h_k^{-3})$
labels. Thus we have at most $Ch_k^{-3}(1+L_k)^6$ unknowns
whether or not $P_{L_k}^2=P_{L_k}$.

\paragraph{Choice of the parameters.}
In Lemma~\ref{gev:map} we may increase $Q$ by one for a
space derivative of the velocity and increase $C_0$ to allow
for the powers of $\tau_{\rm max}$ in estimating the velocity.
We now fix $Q,C_0,C_1$. Take $8\ell<\delta_0$,
$16Q\ell<\gamma_0$, $\ell>0$, and put $b=\ell/4$. Then
$4Q\ell+2Qb<\gamma_0$. Since none of the three constants
depends on $\ell,\nu$ we can take $\nu>0$ so small that
\begin{equation}\label{gev:parameters}
 \begin{gathered}
 C_1\nu<b,\qquad b+2\nu<\ell,\qquad 4\ell+4\nu<\delta_0,\\
 \kappa=C_0\nu,\qquad 4Q\ell+2Q(b+2\nu)+4\kappa<\gamma_0.
 \end{gathered}
\end{equation}
On fixing $k$, write $\varepsilon=\varepsilon_k$, $L=L_k$.
We shall use also
\[
 \rho=\varepsilon^b,\qquad
 J=J_k=\lfloor\varepsilon^{-\nu}\rfloor .
\]

\begin{proposition}\label{prop:finite-root}
For $C_2$ large and $k$ sufficiently large depending on $C_2$,
\eqref{gev:finite} has one and only one solution in
$|g_k|_0\le C_2\varepsilon^{-\kappa}$.
\end{proposition}

\begin{proof}
Let us see how small we have to take $\varepsilon$ after
fixing $C_2$. For $v,w$ in this ball and in the range of
$P_L$ we have by symmetry
\[
 H_k(v)-H_k(w)=E_k(v-w)+B_k(v+w,v-w).
\]
By \eqref{gev:markov} we can take $CL^{2Q}|v-w|_0$ for
$|v-w|_Q$ and $CC_2L^{2Q}\varepsilon^{-\kappa}$ for
$|v+w|_Q$. Here we can use either $R$ or
$u=\widehat\lambda^{d_0}(2R)^{d_0/2}$ since the derivatives
through order $Q$ in passing from one to the other are bounded.
Hence by the last assertion of Lemma~\ref{gev:map},
\[
\begin{aligned}
 |P_LH_k(v)-P_LH_k(w)|_0
 &\le C\varepsilon^{\gamma_0-\kappa}
    (1+|v+w|_Q)|v-w|_Q\\
 &\le C(1+C_2)\varepsilon^{\gamma_0-2\kappa-4Q\ell}|v-w|_0 .
\end{aligned}
\]
The exponent is positive by \eqref{gev:parameters}.
We first take $C_2$ so large that
\[
 |P_LH_k(0)|_0=|P_Lf_k|_0\le\tfrac12 C_2\varepsilon^{-\kappa}.
\]
Indeed $|P_L f_k|_0\le C\varepsilon^{-\kappa}$.
Now take $k$ so large that
$C(1+C_2)\varepsilon^{\gamma_0-2\kappa-4Q\ell}<1/2$.
Starting with zero we get from the last two estimates
\[
 |(P_LH_k)^i(0)|_0
 \le |P_L f_k|_0\sum_{j=0}^{i-1}2^{-j}
 \le C_2\varepsilon^{-\kappa}.
\]
Thus the iterates converge to a solution in this ball and
the same contraction estimate gives uniqueness.
\end{proof}

\subsection{Comparison of the finite roots}\label{gev:comparison-section}

Let us now omit $P_L$ in the above iteration. On writing
the result in the original variables we have
\begin{equation}\label{gev:sequence}
 z^{(0)}=0,\qquad z^{(i+1)}=\mathcal H(Xz^{(i)}),\quad i\ge0.
\end{equation}
In particular neither $L_k$ nor $L_j$ occurs in
\eqref{gev:sequence} on the intersection of
$\overline{\mathcal B}_k$ and $\overline{\mathcal B}_j$.
On either band we can also iterate after normalization.
For example, putting $v_i=\mathcal R_kz^{(i)}$ we have
on $\overline{\mathcal B}_k$
\[
 v_0=0,\qquad v_{i+1}=H_k(v_i).
\]
Indeed in taking a primitive in $r$ we keep $t,z$ and hence
$\widehat\lambda,Z$ fixed. In \eqref{joint:forced} even $R$
is fixed. Thus in neither integration do we go outside the band.
The same argument applies to $\overline{\mathcal B}_j$.
It remains to compare the two choices of cover.

For $c\le d$ substitute $Y_d=E^{d-c}Y_c$. By \eqref{s5:eq:7},
\eqref{s5:eq:12} and \eqref{s5:eq:13} we can make this
substitution before or after taking the physical derivatives,
the averages and the directional inverses.
Also the translation in \eqref{joint:translated} becomes
$E^{d-c}\Lambda_r^c(s^{d_0}-r^{d_0})v_r
=\Lambda_r^d(s^{d_0}-r^{d_0})v_r$. For the clock of a label
$\gamma$ we have at level $c$
\[
 \partial_{\tau_\gamma}^{(c)}
  =2^{-(2+\delta)k_\gamma}\Lambda_t^c v_t\cdot\nabla_{Y_c}.
\]
On each lift we take the clock in \eqref{s5:eq:18} all the
way back to $l_t=-r_0$. Thus for $c\le d\le i(k_\gamma)$,
\[
 \tau_\gamma^{(c)}(Y_c)=\tau_\gamma^{(d)}(E^{d-c}Y_c),\qquad
 \{\tau_\gamma^{(c)}=0\}=(E^{d-c})^{-1}\{\tau_\gamma^{(d)}=0\}.
\]
In differentiating a function of $E^{d-c}Y_c$ in the direction
$v_t$ we get the additional factor $\Lambda_t^{d-c}$.
Thus the coefficient $\Lambda_t^c$ becomes $\Lambda_t^d$.
Since we have also the same initial section, by uniqueness in
\eqref{joint:forced} we obtain $h_{F,\gamma},\pi_{F,\gamma}$
at level $c$ by substituting $E^{d-c}Y_c$ at level $d$.
Taking $c=c_k\le c_j=d$ we have therefore by induction in
\eqref{gev:sequence}
\[
 (\mathcal C_k\mathcal R_k z^{(i)})(Y_c)
 =(\mathcal C_j\mathcal R_j z^{(i)})(E^{d-c}Y_c)
 \quad\text{on }\overline{\mathcal B}_k\cap\overline{\mathcal B}_j.
\]
At the ends we take one-sided derivatives.

Let us verify by induction that $Xz^{(i)}=z^{(i)}$.
For $f=\mathcal H(0)$ the first four components vanish for
$d_{\rm edge}<D_\lambda$ by the factor $\chi_{\rm in}$ in Section~6.4.
Thus for the radial support it remains to consider
$Ez^{(i)}+B(z^{(i)},z^{(i)})$.
Consider first the restriction $d_{\rm edge}\ge D_\lambda$
on the radial support. Put $s_0=r/\lambda$ and take
$\sigma=0$ if $s_0$ is to the left of $K$, $\sigma=+\infty$
if it is to the right. In \eqref{joint:potential} we can then omit $b^a$ since
$\supp b^a\subset K$. With the same choice of the end of
integration in \eqref{joint:ordinary} and \eqref{joint:translated}
we have
\[
\begin{aligned}
 g^a(r)&=\int_\sigma^r s^{q_a}f^a(s)\,ds,\qquad a\in\{\theta,z\},\\
 s_0^\alpha Q_\alpha g(s_0)&=\int_\sigma^{s_0}s^\alpha g(s)\,ds,\\
 (I_0H)(r,Y_c)&=\int_\sigma^r H\bigl(s,Y_c+\Lambda_r^c(s^{d_0}-r^{d_0})v_r\bigr)\,ds.
\end{aligned}
\]
If $d_{\rm edge}<D_\lambda$ at the upper limit, the three
integrands vanish all the way to $\sigma$. Indeed $\lambda$ is
fixed and the segment to that end stays in $d_{\rm edge}<D_\lambda$ within the annulus. The functions used for
the moment corrections have support in $K$. This proves the
assertion for $X_r$, which leaves the three defects unchanged.

Consider next $X_\ell$ and $X_t$. We need only look at
$z_{o,\gamma}^{(i+1)}$. For $\gamma=(k,\alpha,\pm)$ we have
in \eqref{joint:wave} the term
\[
 \sqrt{\varepsilon_\gamma}\,\zeta_k\zeta_{k,\alpha}\alpha_\gamma
 \chi_{\rm aux}(l_r)h_\gamma\cos\eta .
\]
Both here and in the corresponding pressure we have the three
factors $\zeta_k,\zeta_{k,\alpha},\chi_{\rm aux}(l_r)$. For
the solution with zero initial value the same restriction on
the support follows from the induction hypothesis and
Lemma~\ref{joint:inverse}. It holds also after differentiation.
In a product giving a nonzero angular mode of label
$\gamma$, at least one factor is a wave of this label. If the
other factor is also a wave, its label must be $\gamma$ by
\eqref{s5:eq:17}.

Note that $h_{F,\gamma}$ need not vanish near
$\tau=\tau_{\rm max}$. It is $\psi h_{F,\gamma}$ that occurs
in the velocity. After subtracting
$\psi'h_{\rm tot}+(1-\psi)f_\gamma$ we have in
\eqref{joint:curl} and \eqref{joint:residual} only terms
supported in $\supp\psi$, where $\chi_{{\rm src},\gamma}=1$.
Thus $Xz^{(i+1)}=z^{(i+1)}$. This proves the assertion for
all $i$ since $z^{(0)}=0$. Note that we have proved $Xz^{(i)}=z^{(i)}$ before applying
$P_L$. Even if $Xv=v$, we need not have $XP_Lv=P_Lv$.
Thus we use $Xg_k$ in forming $H_k(g_k)$ in \eqref{gev:finite}.

\begin{proposition}\label{gev:comparison-prop}
Let $i$ be any integer in $[J_k/2,2J_k]$. For the solution $g_k$ in
Proposition~\ref{prop:finite-root} we have
\begin{equation}\label{gev:comparison}
 |g_k-\mathcal R_k z^{(i)}|_m
 \le C^{m+1}(m!)^2 L_k^{2m}e^{-ckJ_k},
 \qquad m\ge0,\quad \frac{J_k}{2}\le i\le 2J_k.
\end{equation}
Here we use the rectangular coordinates \((\widehat\lambda,R,Z,Y_c,\eta)\).
\end{proposition}

\begin{proof}
Divide $[\rho/2,\rho]$ into $4J+4$ equal intervals. On passing
from the right end of any one of them to the left we have
$\Lambda\le C\rho^{-1}J^2$ in \eqref{gev:map-bound}. In the
coordinates of \eqref{gev:norm}, for two arguments of norm at
most $C_3\varepsilon^{-\kappa}$ at the larger radius, we can
thus bound the Lipschitz constant into the smaller radius by
\[
 C\varepsilon^{\gamma_0-\kappa}
 (1+C_3\varepsilon^{-\kappa})(\rho^{-1}J^2)^{2Q}
 \le\varepsilon^{c_1}
\]
for some $c_1>0$ by \eqref{gev:parameters}. Take $C_3$ so
large that $\|v_1\|_\rho=\|f_k\|_\rho\le C_3\varepsilon^{-\kappa}/2$.
Applying the last estimate first to $v_i,0$ and then to
$v_i,v_{i-1}$ we obtain
\begin{equation}\label{gev:successive}
 \|v_i\|_{\rho/2}\le C_3\varepsilon^{-\kappa},\qquad
 \|v_{i+1}-v_i\|_{\rho/2}\le e^{-ckJ},\qquad \frac{J}{2}\le i\le2J.
\end{equation}
Indeed for $i\ge J/2$ we have
$C_3\varepsilon^{-\kappa}\varepsilon^{c_1i}\le e^{-ckJ}$.

\paragraph{Spectral approximation.}
In \eqref{gev:successive} let us return from $u$ to $R$ and put
\begin{equation*}\tag{\theequation a}\label{gev:cosine}
 \widehat\lambda=\frac54+\frac34\cos\xi_1,\qquad
 R=\frac{R_{\rm in}+R_{\rm ex}}2+\frac{R_{\rm ex}-R_{\rm in}}2\cos\xi_2,\qquad
 Z=\cos\xi_3.
\end{equation*}
At $\xi_j=0,\pi$ all the odd derivatives in $\xi_j$ vanish.
Indeed in \eqref{gev:cosine} we approach the same endpoint
from either side of $0$ or $\pi$, with the same value of
$\cos\xi_j$. Thus the one-sided derivatives in the interval
variables suffice for differentiating on the whole circle.

Consider a Fourier coefficient for which the largest index
in absolute value is $p>L$. In the variable with index $\pm p$
we shall need the derivative of order $J$. For $n\ge1$, if
$l$ derivatives fall on $v_i$, the $l$ orders in the change of
variables are positive and add up to $n$. There are
$\binom{n-1}{l-1}$ such choices. By analyticity and
\eqref{gev:successive} the derivative divided by $n!$ is
therefore bounded by
\[
 C^n\sum_{l=0}^n\frac{[v_i]_l}{l!}
 \le C\varepsilon^{-\kappa}(C/\rho)^n n! .
\]
Hence, integrating by parts $J$ times, we have for the
coefficient itself at most
$C\varepsilon^{-\kappa}(C/(\rho p))^J(J!)^2$.

By evenness in each $\xi_j$, we first combine the frequencies
$\pm n$ into $\cos(n\xi_j)=T_n(\cos\xi_j)$.
On returning to the original variables we have a factor at
most $(Cp^2)^m$ for $m$ derivatives, as in \eqref{gev:markov}.
With one index fixed at $\pm p$ there are at most $(2p+1)^5$
choices of the others. For $m\le J/4$ we can sum the absolute values in all
the variables, including $\eta$. Indeed for $k$ large,
\[
 \sum_{p>L}p^{5+2m-J}\le
 \int_L^\infty t^{5+2m-J}\,dt
 =\frac{L^{6+2m-J}}{J-2m-6}\le L^{6+2m-J}.
\]
Thus by $J!\le J^J$,
\[
 |(I-P_L)v_i|_m\le
 C\varepsilon^{-\kappa} L^6 (CL^2)^m
 \left(\frac{C J^2}{\rho L}\right)^J .
\]
By \eqref{gev:parameters} we have
$CJ^2/(\rho L)\le C\varepsilon^{\ell-b-2\nu}\le e^{-ck}$
for $k$ large. This gives $e^{-ckJ}$ for the last factor.

For $m>J/4$ we estimate the two terms separately. By
\eqref{gev:successive} and \eqref{gev:markov},
\[
 \frac{|v_i|_m+|P_Lv_i|_m}{(C'L^2)^m(m!)^2}
 \le C\varepsilon^{-\kappa}\left\{
 \left(\frac{C}{\rho L^2}\right)^m+\frac{C^m}{(m!)^2}
 \right\}.
\]
For the first we use $2\ell>b$ and for the second
$\log J\asymp k$. Both are at most $e^{-c'kJ}$. Thus, decreasing
$c$, we have for every $m$
\[
 |(I-P_L)v_i|_m\le C^{m+1}(m!)^2L^{2m}e^{-ckJ}.
\]

Put $p_i=P_Lv_i$. Taking $C_2>C_3\sup_L\|P_L\|_{0\to0}$
we have $|p_i|_0\le C_2\varepsilon^{-\kappa}$. Substitution in
\eqref{gev:finite} gives
\[
 p_i-P_L H_k(p_i)=P_L\bigl[(v_i-v_{i+1})+\bigl(H_k(v_i)-H_k(p_i)\bigr)\bigr].
\]
We need the last estimate of $(I-P_L)v_i$ here only for $m=Q$.
Using also \eqref{gev:markov}, we have
\[
 |v_i|_Q+|p_i|_Q\le 2|p_i|_Q+|(I-P_L)v_i|_Q\le C\varepsilon^{-\kappa}L^{2Q}.
\]
Hence by the estimates in Lemma~\ref{gev:map} with $|\cdot|_0$
on the left,
\[
\begin{aligned}
 |H_k(v_i)-H_k(p_i)|_0
 &\le C\varepsilon^{\gamma_0-\kappa}(1+|v_i|_Q+|p_i|_Q)|(I-P_L)v_i|_Q\\
 &\le C\varepsilon^{\gamma_0-2\kappa}L^{4Q}e^{-ckJ}\le e^{-ckJ}
\end{aligned}
\]
by \eqref{gev:parameters}. Since the Lipschitz constant on the
ball is at most $1/2$, we obtain by \eqref{gev:successive}
\[
 |g_k-p_i|_0\le 2|p_i-P_L H_k(p_i)|_0\le e^{-ckJ}
\]
with a smaller $c$. Both $g_k$ and $p_i$ are in the range of
$P_L$. Thus $|g_k-p_i|_m\le C^{m+1}L^{2m}e^{-ckJ}$ by
\eqref{gev:markov}. Adding the bound for $|p_i-v_i|_m$ gives
\eqref{gev:comparison}.
\end{proof}

\subsection{One physical field and its residual}\label{gev:synthesis}

For $\lambda$ so small that we have $g_j$ for every $j$ with
$\zeta_j\ne0$, put
\begin{equation}\label{eq:central-synthesis}
 z_*=\sum_j\zeta_j^2\mathcal C_j(Xg_j).
\end{equation}
For $\lambda>0$ the sum is locally finite. We first add the
sources in \eqref{eq:central-synthesis} and then use Section~6.4
just once to obtain $u_\infty,p_\infty$. Thus $\Div u_\infty=0$
and \eqref{joint:velocity-moments} holds. We have the exact core
and the exact exterior off the stress annulus. In calculating the
pressure we use the whole velocity and in \eqref{eq:free-coordinate}
we keep all three defects.

In \eqref{joint:canonical} we have to differentiate also
$\zeta_j^2$ in $z$. In fact, writing
$C^\theta(D)=\partial_zJ^{\theta z}$ and
$C^z(D)=\partial_z(J^{z\theta}-c_\rho\lambda^2P)$, we have
\begin{equation}\label{eq:partition-decoder}
  \begin{aligned}
    C^\theta(\zeta_j^2D)&=\zeta_j^2C^\theta(D)+(\partial_z\zeta_j^2)J^{\theta z},\\
    C^z(\zeta_j^2D)&=\zeta_j^2C^z(D)+(\partial_z\zeta_j^2)(J^{z\theta}-c_\rho\lambda^2P).
  \end{aligned}
\end{equation}
There is no such term for $\partial_r$ since $\partial_r\lambda=0$.
Since $\sum_j\partial_z\zeta_j^2=0$, we can subtract
the same $J^{\theta z}$ in the first line of
\eqref{eq:partition-decoder} and the same
$J^{z\theta}-c_\rho\lambda^2P$ in the second, in the terms
containing $\partial_z\zeta_j^2$. For this purpose we want
one and the same $i$ in \eqref{gev:comparison}.

On $\mathcal B_k$ put $i=J_k$. For $\zeta_j\ne0$ we have
$|j-k|\le2$, hence $J_j/J_k=2^{\nu\delta(j-k)}(1+o(1))$.
Thus $J_j/2\le i\le2J_j$ for large $k$. On the lowest of
the corresponding covers subtract $z^{(i)}$ from both sides
of \eqref{eq:central-synthesis}. Using $Xz^{(i)}=z^{(i)}$
and $\sum_j\zeta_j^2=1$, we get
\begin{equation}\label{gev:sum}
 e=\sum_j\zeta_j^2\mathcal C_j
       \big(X(g_j-\mathcal R_j z^{(i)})\big).
\end{equation}
We shall use the normalization of Section~6.1 for band $k$.
On applying $\mathcal R_k\mathcal C_j$ the weights $\omega$
and $G_\gamma$ cancel, since for $G_\gamma$ we always use the
index of the label. The other factors have bounded ratios since $|j-k|\le2$.
Let $r_*=c_0L_k^{-2}$. We shall prove, omitting $\mathcal R_k$
on the left,
\[
 \|e\|_{r_*}\le e^{-ckJ},\qquad
 \|z_*\|_{r_*}\le C\varepsilon^{-\kappa}.
\]
Indeed, multiplying \eqref{gev:comparison} on band $j$ by
$r_*^m/(m!)^2$, we have to sum
\[
 C e^{-cjJ_j}\sum_{m\ge0}
 \left(Cc_0\frac{L_j^2}{L_k^2}\right)^m .
\]
Here we have allowed in $C$ also for the analytic change of the
slow variables and for the bounded number of changes of level
in Lemma~\ref{s5:result:9}. Since $L_j\asymp L_k$, we can
take the ratio less than $1/2$ for all these $j$. Also
$r_*\ll\rho$, so that the norms of $X,\zeta_j^2$ are bounded
by Section~6.1. Thus by \eqref{gev:sum},
$\|e\|_{r_*}\le C\sum_{|j-k|\le2}e^{-cjJ_j}
\le e^{-c'kJ}$. Adding to it the bound for
$\mathcal R_kz^{(i)}$ in \eqref{gev:successive} gives the
second inequality.

Returning to the original units and substituting
$z_*=z^{(i)}+e$ in $\mathcal H$, we have exactly, since
$Xz^{(i)}=z^{(i)}$,
\begin{equation}\label{gev:quadratic}
 \mathcal H(z_*)-z_*
 =\bigl(z^{(i+1)}-z^{(i)}\bigr)+(E-I)e
           +2B(z^{(i)},e)+B(e,e).
\end{equation}
Note that in $B(e,e)$ we have also products of differences
from two distinct bands. All the arguments have the supports
required in Lemma~\ref{gev:map}. Put $h=\mathcal H(z_*)-z_*$
and $\widehat e=\mathcal R_k e$. Taking $r_*,r_*/2$ for
$\rho,\rho'$ we have $\Lambda=1+4/r_*\le CL_k^2$. Thus by
\eqref{gev:map-bound} and \eqref{gev:quadratic},
\[
\begin{aligned}
 \|\mathcal R_k h\|_{r_*/2}
 &\le \|v_{i+1}-v_i\|_{r_*}+\|\widehat e\|_{r_*}\\
 &\quad+C\varepsilon^{\gamma_0-\kappa}
 \bigl[L_k^{2Q}+L_k^{4Q}(\|v_i\|_{r_*}+\|\widehat e\|_{r_*})\bigr]\|\widehat e\|_{r_*}\\
 &\le C(1+\varepsilon^{\gamma_0-2\kappa}L_k^{4Q})e^{-ckJ}
 \le Ce^{-ckJ}.
\end{aligned}
\]
Here we used \eqref{gev:successive} and
$\varepsilon^{\gamma_0-2\kappa}L_k^{4Q}=o(1)$ by
\eqref{gev:parameters}.

In particular we can subtract the contribution of $z^{(i)}$
in the terms with $\partial_z\zeta_j^2$ in
\eqref{eq:partition-decoder}, since $\sum_j\partial_z\zeta_j^2=0$.
We are left with just the differences in \eqref{gev:sum}.
In applying $\mathscr D$ we take at most one derivative by
\eqref{joint:canonical}. From $r_*/2$ to $r_*/4$ this gives a
factor at most $C/r_*\le CL_k^2$. Putting back the factors of
Section~6.1 we have, before substitution for $Y_c,\eta$,
\[
\begin{aligned}
 \|\mathscr D h\|_{r_*/4}
 &\le CF_k\varepsilon^{-3/10-\delta_0}L_k^2\|\mathcal R_k h\|_{r_*/2}\\
 &\le C\varepsilon^{-(3+\delta)/\delta-3/10-\delta_0-2\ell}e^{-ckJ}
 \le e^{-c'kJ}
\end{aligned}
\]
for some $0<c'<c$. We shall still write $r_*$ when we
decrease $c_0$ by a fixed factor.

\subsection{The two traces and the cutoff errors}\label{gev:tails}

\begin{proposition}\label{gev:band}
Put $f_\infty=\NS(u_\infty,p_\infty)$. On $\mathcal B_k$,
before putting $\eta=N\phi$ and substituting for $Y_c$, we have
for each coefficient
\begin{equation}\label{gev:coeff}
 \|D_{\rm coef}^m f_\infty\|_\infty
 \le C\varepsilon^{-C}(CL_k^2)^m(m!)^2
                     \exp(-c\varepsilon^{-\nu}),\qquad m\ge0.
\end{equation}
Here we differentiate also in $Y_c,\eta$ whenever they occur.
We take the same finite systems and the same roots for all $m$.
On the stress annulus we have
\begin{equation}\label{gev:velocity}
 |u_\infty|\le CU,\qquad |\nabla u_\infty|\le C2^k U \tau_{\rm max}(k)^{1/4}.
\end{equation}
For \(\lambda>0\) the fields and their potentials are locally \(\mathcal G^2\).
\end{proposition}

\begin{proof}
We have estimated $\mathscr D(\mathcal H(z_*)-z_*)$ in
Section~\ref{gev:synthesis}. Thus by \eqref{eq:free-coordinate}
it remains to prove \eqref{gev:coeff} for the force in
\[
 \mathcal T(z_*)=\mathscr D(f_{\rm raw}-f)
 +\Bigl(E_ae_z+R_He_r+f_{\rm edge}+\sum_\gamma E_{{\rm clock},\gamma},0\Bigr).
\]
We still keep $Y_c$ and $\eta$ independent. Recall that
\[
 r_*\asymp L^{-2},\qquad D_\lambda^{-2}\asymp\tau_{\rm max}\asymp J\asymp\varepsilon^{-\nu}.
\]

\paragraph{The traces.}
Let us write both terms by means of $\mathcal R$ in
\eqref{joint:primitive-error}. By \eqref{joint:mean-inverse}
and \eqref{joint:pressure} we have
\[
 E_a=-r^{-1}\mathcal R A_1,\qquad R_H=\mathcal R A_2,\qquad
 A_1=r(z_*)_a^z,\quad A_2=-H+\rho_rP.
\]
For $A_1$ we have $\langle A_1\rangle_Y=0$ for each $r$.
For $A_2$ we need only the integral in $r$. It is here that we
use $P$ calculated from $H$ in \eqref{joint:pressure}. In fact
\[
 \int\langle A_2\rangle_Y\,dr=-\int\langle H\rangle_Y\,dr+P\int\rho_r\,dr=-P+P=0.
\]
Thus \eqref{joint:trace} applies to both $A_1$ and $A_2$.
Take $s$ a sufficiently small fixed multiple of $r_*$. For $A_1$
we put back the factors of Section~6.1 in the estimate
$\|\mathcal R_k z_*\|_{r_*}\le C\varepsilon^{-\kappa}$.
For $A_2$ we use \eqref{joint:reference} at $z=0$ and the
estimates of $H_i-\rho_rP_i$, $i=1,2$, in the proof of
Lemma~\ref{gev:map} for the terms of degree one and two.
We get $\|A_1\|_s+\|A_2\|_s\le C\varepsilon^{-C}$.

For either $A=A_1$ or $A=A_2$ put $j=J$ in \eqref{joint:trace}.
We obtain
\[
\begin{aligned}
 [\mathcal RA]_m
 &\le C^{m+J+1}\varepsilon^{-C}M^{-J}s^{-m-2J-3}((m+2J+3)!)^2\\
 &\le C\varepsilon^{-C}(C/s)^m(m!)^2s^{-3}
          \left(\frac{CJ^4}{Ms^2}\right)^J .
\end{aligned}
\]
In fact $(m+2J+3)!\le2^{m+2J+3}m!(2J+3)!$ and
$((2J+3)!)^2\le(CJ^4)^J$. Note that the factor raised to
the $J$-th power is independent of $m$. By \eqref{gev:parameters},
\[
 \frac{CJ^4}{Ms^2}\le C\varepsilon^{\delta_0-4\ell-4\nu}\le e^{-ck}.
\]
Fix $\sigma/s$ sufficiently small. Multiplying the estimate
of $[\mathcal RA]_m$ by $\sigma^m/(m!)^2$ and adding in $m$,
we have
\[
 \|E_a\|_\sigma+\|R_H\|_\sigma
 \le C2^ks^{-3}\varepsilon^{-C}e^{-ckJ}
 \le C\varepsilon^{-C}e^{-ckJ},
\]
where the factor $2^k$ comes from
$\|1/r\|_\sigma\le C2^k$ on $K$.

\paragraph{The two cutoffs.}
Write $g_{\rm raw}^\theta,g_{\rm raw}^z$ for the potentials
of $f_{\rm raw}$. In forming $f$ we did not change the three
defects. Thus in the tangential double mean of
$\mathscr D(f_{\rm raw}-f)$ we have only, for $a=\theta,z$,
\[
 r^{-q_a}\partial_r\big[(1-\chi_{\rm in})g_{\rm raw}^a\big]
 =(1-\chi_{\rm in})r^{-q_a}\partial_rg_{\rm raw}^a
 -r^{-q_a}(\partial_r\chi_{\rm in})g_{\rm raw}^a .
\]
Taking in \eqref{joint:potential} the integral from the
nearer end we see by \eqref{gev:radial-cutoffs} that both
terms vanish off $S=\{D_\lambda/4\le d_{\rm edge}\le2D_\lambda\}$.
The same holds for the parts cut off in the carrier and the
auxiliary fluctuation. Denote by $\|\cdot\|_{s;S}$ the norm
in \eqref{gev:norm} with the suprema taken on $S$. For
$p=1/2,1$ we get by \eqref{intro:edge-weight} and \eqref{gev:log}
\[
\begin{aligned}
 \|\omega^p\|_{s;S}
 &\le \sup_S\omega^p\,\exp\bigl(p\|\log\omega\|_{s;S}^+\bigr)\\
 &\le \exp\bigl(-c\varepsilon^{-\nu}+Cs\varepsilon^{-3\nu/2}\bigr)
 \le e^{-c'\varepsilon^{-\nu}},
\end{aligned}
\]
since \(s\ll\varepsilon^{\nu/2}\).
We have $\sqrt\omega G$ in the carrier and $\omega$ in the
auxiliary fluctuation by \eqref{joint:reference}. In taking the
two primitives in \eqref{joint:potential} we keep the factor
$\omega$ by \eqref{joint:weighted-estimates}. Using also the
cutoff estimates following \eqref{gev:radial-cutoffs} we get
\[
 \|\mathscr D(f_{\rm raw}-f)\|_\sigma\le C\varepsilon^{-C}e^{-c\varepsilon^{-\nu}}.
\]

For $f_{\rm edge}$ in \eqref{gev:missing} we have to go up
to both ends. In \eqref{gev:gaussian-derivative} take
$x=y_i$, $j=0$ at the inner end and $x=d_{\rm ex}$, $j=3$ at
the outer end, as in \eqref{gev:edge-factors}. In either case
\[
 \big|\partial_x^m(x^{-j}e^{-c/x^2})\big|
 \le C^{m+1}(m!)^{3/2}e^{-c'/x^2}.
\]
On the support of $f_{\rm edge}$ we have
$d_{\rm edge}\le D_\lambda/2$. Thus the exponential in the
last estimate is at most $e^{-c''\varepsilon^{-\nu}}$, since
$D_\lambda^{-2}\asymp\varepsilon^{-\nu}$. In passing to \eqref{gev:norm} we divide $(m!)^{3/2}$ by
$(m!)^2$. Thus
\[
 \|f_{\rm edge}\|_\sigma\le
 C\varepsilon^{-C}e^{-c''\varepsilon^{-\nu}}
 \sum_{m\ge0}\frac{(C\sigma)^m}{\sqrt{m!}}
 \le C\varepsilon^{-C}e^{-c''\varepsilon^{-\nu}} .
\]

For the clock of $\gamma$ put
$I=\{|\tau-\tau_{\rm max}/2|\ge\tau_{\rm max}/5\}$, taking
$\tau_{\rm max},F,\varepsilon$ with the index of $\gamma$.
In fact off $I$ we have
$3/10<\tau/\tau_{\rm max}<7/10$. Hence $\psi'=1-\psi=0$
there. On $I$ we have by \eqref{s5:eq:56}
$\log G\le-c\tau_{\rm max}/25$, whereas the sum of positive
orders for $\log G$ is at most $Cs\tau_{\rm max}$ on the
whole interval. Take $s$ so small that $Cs\le c/50$. Then by
\eqref{gev:log} we have
\[
 \|G\|_{s;I}\le
 \exp\big(\sup_I\log G+\|\log G\|_{s;I}^+\big)
 \le e^{-c\tau_{\rm max}/50}.
\]
Recall that $f_\gamma/(\sqrt\omega G)=
\varepsilon^{7/10-\delta_0}\widehat z_{o,\gamma}$. Hence we
can estimate $h_{F,\gamma}/(\sqrt\omega G)$ by
\eqref{joint:forced-bound}. In the first term of
\eqref{joint:wave} the two quotients to be estimated are
$h_\gamma/G$ and $\alpha_\gamma/\sqrt\omega$. Using the
estimates following Lemma~\ref{joint:inverse} and
\eqref{joint:amplitudes}, respectively, we obtain on the
retained strips
\[
 \left\|\frac{h_{\rm tot}}{\sqrt\omega G}\right\|_s+
 \left\|\frac{f_\gamma}{\sqrt\omega G}\right\|_s\le C\varepsilon^{-C}.
\]
We need the smallness of $G$ only on $I$. Indeed, on multiplying the two quotients by $\sqrt\omega G$
and then by $\psi'$ and $1-\psi$, respectively, we obtain
\[
 \left\|\frac F\varepsilon\bigl(\psi'h_{\rm tot}+(1-\psi)f_\gamma\bigr)\right\|_\sigma
 \le C\varepsilon^{-C}\|G\|_{s;I}\le C\varepsilon^{-C}e^{-c'\tau_{\rm max}}.
\]
Here we have included $F/\varepsilon$ in $C\varepsilon^{-C}$.
We can do the same for the number of labels since
$h_k^{-3}=\varepsilon_k^{-6\nu}$. Adding the estimate at the end of
Section~\ref{gev:synthesis} and taking the term of order $m$
in \eqref{gev:norm}, we get, since $\sigma^{-1}\lesssim L^2$,
\[
\begin{aligned}
 \|D_{\rm coef}^m f_\infty\|_\infty
 &\le C\varepsilon^{-C}(CL^2)^m(m!)^2
      \bigl(e^{-ckJ}+e^{-c\varepsilon^{-\nu}}+e^{-c\tau_{\rm max}}\bigr)\\
 &\le C\varepsilon^{-C}(CL^2)^m(m!)^2e^{-c'\varepsilon^{-\nu}}.
\end{aligned}
\]
This proves \eqref{gev:coeff}.

\paragraph{Velocity bounds.}
We have $u_\infty=u_B+W_0+Vz_*$. Let us first estimate $W_0$.
By \eqref{s5:eq:59} and \eqref{gev:columns},
$|a_\gamma|\lesssim\sqrt\varepsilon\,\tau_{\rm max}^{1/4}$
in \eqref{s5:eq:70}. When the derivative falls on the sine or
cosine we have $2^{-k_\gamma}\nabla(N_\gamma\phi_\gamma)
=N_\gamma n_\gamma$, where $N_\gamma\asymp N$. When it falls on
a coefficient we use \eqref{s5:eq:10} and \eqref{s5:eq:71}.
Thus
\[
\begin{aligned}
 \frac{|W_0|}{U}
 &\lesssim\sqrt\varepsilon\,\tau_{\rm max}^{1/4}
              +\varepsilon^{1-\delta_0-\kappa},\\
 \frac{|\nabla W_0|}{2^kU}
 &\lesssim N\bigl(\sqrt\varepsilon\,\tau_{\rm max}^{1/4}
              +\varepsilon^{1-\delta_0-\kappa}\bigr)
              +\varepsilon^{1/2-\delta_0-\kappa}
 \lesssim\tau_{\rm max}^{1/4}.
\end{aligned}
\]
Here we used the bounded overlap of the boxes and \(P(\tau_{\rm max})\lesssim\varepsilon^{-\kappa}\).

For $Vz_*$ take $\rho=r_*$, $\rho'=r_*/2$ in
\eqref{joint:unit}. Then $\Lambda\lesssim L^2$. By linearity
in $z_*$ and \eqref{gev:log} we have
\[
\begin{aligned}
 \frac{\|Vz_*\|_{r_*/2}}U
 &\lesssim P(\tau_{\rm max})\bigl(\varepsilon^{7/10-\delta_0}\Lambda
              +\varepsilon^{1-\delta_0}\Lambda^4\bigr)\|\mathcal R_k z_*\|_{r_*}\\
 &\lesssim\varepsilon^{-2\kappa}
 \bigl(\varepsilon^{7/10-\delta_0}L^2+\varepsilon^{1-\delta_0}L^8\bigr).
\end{aligned}
\]
So far we have not substituted for $Y_c,\eta$. By
\eqref{gev:norm} one more coefficient derivative gives at most
$C/r_*\le CL^2$. On making the substitution we get, since
$M\lesssim N$,
\[
\begin{aligned}
 \frac{|Vz_*|}U+\frac{|\nabla Vz_*|}{2^kUN}
 &\lesssim L^2\frac{\|Vz_*\|_{r_*/2}}U\\
 &\lesssim\varepsilon^{-2\kappa}
 \bigl(\varepsilon^{7/10-\delta_0}L^4+\varepsilon^{1-\delta_0}L^{10}\bigr)
 =o(\sqrt\varepsilon)
\end{aligned}
\]
by \eqref{gev:parameters}. On the support of the amplitude increment, the estimate following \eqref{joint:amplitudes} also gives
\[
 \left|\frac{\alpha_\gamma-\chi_{\rm ref}g_\gamma}{g_\gamma}\right|
 \lesssim\varepsilon^{1/5-\delta_0-2\kappa}=o(1).
\]
As \(N\sqrt\varepsilon\asymp1\), we obtain \eqref{gev:velocity} from these estimates and (B2) of Proposition~\ref{assembly:band-data}.

Finally, if $\lambda>0$, in a neighborhood of the point
we have only finitely many bands. For each we have a positive
radius in \eqref{gev:norm}. Thus by the formulas of Section~6
and (B1) of Proposition~\ref{assembly:band-data} the fields and
their potentials are locally $\mathcal G^2$.
\end{proof}

\subsection{Gevrey regularity of the force and finite-time blowup}\label{gev:section}

\begin{proof}[Proof of Theorem~\ref{intro:blowup}]
Take a neighborhood of $(1,0)$ so small that we have already
constructed the solutions on all the bands meeting it. Let us
first estimate $f_\infty$ in this neighborhood up to $t=1$.

\paragraph{Physical derivatives.}
In \eqref{gev:coeff} we have still to put
\[
 Y_c=\Lambda_t^c t v_t+\Lambda_r^c r^{d_0}v_r\pmod{\mathbb Z^2},
 \qquad \eta=N_\gamma\phi_\gamma.
\]
Write $a\circ\Phi_\gamma$ for the value of a coefficient
$a$ in \eqref{gev:coeff} after the above substitution, i.e.,
on each lift we put
\[
 \Phi_\gamma(t,x)=(\widehat\lambda,R,Z,Y_c,N_\gamma\phi_\gamma).
\]
For the angular mean we need only the first four arguments.
To differentiate $r^{d_0}$ at $x$ put $x'=(x_1,x_2)$ and
write
\[
 |x'+h|^{d_0}=r^{d_0}
 \left(1+2\frac{x'\cdot h}{r^2}+\frac{|h|^2}{r^2}\right)^{d_0/2}.
\]
The coefficient of degree $m$ in $h$ is bounded by
$C^m r^{d_0-m}$. Hence for $m\ge1$, since
$r\asymp2^{-k}$,
\[
 |\nabla_x^m Y_c|\le C^m m!\,2^{km}2^{-kd_0}\Lambda_r^c,
 \qquad \partial_tY_c=\Lambda_t^c v_t.
\]
On taking the scalar product with $v_t$, the term with $v_r$
vanishes. This is why for the clock we have simply, by
\eqref{s5:eq:19},
\[
 \partial_t\tau_\gamma=2^{(2+\delta)k_\gamma},\qquad
 \nabla_x\tau_\gamma=0.
\]
In particular, in differentiating
$\tau_\gamma(p_{\theta,\gamma}\widehat F_B+
p_{z,\gamma}\widehat u_B^z)$ in \eqref{s5:eq:44}, at most one
derivative can fall on $\tau_\gamma$. For $\widehat F_B$ and
$\widehat u_B^z$ we use Section~\ref{s5:sec:5.1.1} and the
uniform analyticity of the inverse of \eqref{s5:eq:2a}.
Recall that $2^k=\varepsilon^{-1/\delta}$. By
Lemma~\ref{s5:result:9}, we have
$2^{-kd_0}\Lambda_r^c\asymp\varepsilon^{-\delta_0}$ and
$\Lambda_t^c\asymp 2^{2k}/(\varepsilon\tau_{\rm max})$.
Also, since $|k_\gamma-k|\le2$, one has
$N_\gamma\le C\varepsilon^{-1/2}$ and
$\tau_{\rm max}(k_\gamma)\le C\varepsilon^{-\nu}$.
Hence for some $B_0$ independent of $k,\gamma,m$, there holds
\[
 \frac{\|D_{t,x}^m\Phi_\gamma\|_\infty}{m!}
 \le (C\varepsilon^{-B_0})^m m!,\qquad m\ge1.
\]
Differentiate $a\circ\Phi_\gamma$ $n$ times, $n\ge1$, and
let $q$ be the order of the derivative of $a$. One sees that
each of its $q$ arguments is a derivative of $\Phi_\gamma$,
say of order $n_i$, with $n_i\ge1$ and $n_1+\cdots+n_q=n$. Dividing by $n!$ and using \eqref{gev:coeff}
we obtain
\[
\begin{aligned}
 \frac{\|D_{t,x}^n(a\circ\Phi_\gamma)\|_\infty}{n!}
 &\le C^n\sum_{q=1}^n\frac{\|D_{\rm coef}^q a\|_\infty}{q!}
 \sum_{\substack{n_1+\cdots+n_q=n\\ n_i\ge1}}
 \prod_{i=1}^q\frac{\|D_{t,x}^{n_i}\Phi_\gamma\|_\infty}{n_i!}\\
 &\le C^{n+1}\varepsilon^{-A-B_0n}e^{-c\varepsilon^{-\nu}}
 \sum_{q=1}^n L_k^{2q}
 \sum_{\substack{n_1+\cdots+n_q=n\\ n_i\ge1}}
 q!\prod_{i=1}^q n_i!\\
 &\le C^{n+1}\varepsilon^{-A-(B_0+2\ell)n}n!\,e^{-c\varepsilon^{-\nu}}.
\end{aligned}
\]
Indeed $q!\prod_i n_i!\le n!$ and the number of terms in
the two sums together is
$\sum_{q=1}^n\binom{n-1}{q-1}=2^{n-1}$. We used also
$L_k\le2\varepsilon^{-\ell}$. At order zero there is no
change in the bound of \eqref{gev:coeff}.

For the Cartesian components, we have in addition the
derivatives of $x_1/r,x_2/r$. As above, for $m$ derivatives,
we get at most $C^{m+1}m!r^{-m}$. We can then replace
$r^{-1}$ by $C2^k$ since $f_\infty$ vanishes off the stress
annulus. Also, we can extend by zero on each lift since the
cutoffs vanish near its boundary. Hence, on adding over the
$O(h_k^{-3})$ labels, we have, for $n=j+|\alpha|$,
\begin{equation}\label{gev:physical}
 \|\partial_t^j\partial_x^\alpha f_\infty\|_{L^\infty(\mathcal B_k)}
 \le C\varepsilon^{-A}(C\varepsilon^{-B})^n(n!)^2
 \exp(-c\varepsilon^{-\nu}).
\end{equation}
Here $A,B>0$ are independent of $k$ and $n$.

Put $v=\varepsilon^{-\nu}$. To get rid of the factor
$\varepsilon^{-Bn}$ in \eqref{gev:physical}, take the term
of order $n$ in the exponential series. We have
\[
 \frac1{n!}\left(\frac{c\nu v}{2B}\right)^n
 \le e^{c\nu v/(2B)},\qquad
 \varepsilon^{-Bn}=v^{Bn/\nu}
 \le C^n(n!)^{B/\nu}e^{cv/2}.
\]
Since $v^{A/\nu}e^{-cv/4}$ is bounded, we obtain for
$s=2+B/\nu$ and all $n\ge0$
\[
 \|\partial_t^j\partial_x^\alpha f_\infty\|_{L^\infty(\mathcal B_k)}
 \le C^{n+1}(n!)^s e^{-c'\varepsilon^{-\nu}}.
\]
For \eqref{intro:parabolic} note that on $Q_\rho$,
for $\rho$ small, $\lambda\le1$ and hence
\[
 \lambda^2=1-t+\lambda^{2\delta}z^2\le2\rho^2 .
\]
Thus on $\mathcal B_k\cap Q_\rho$ we have
\[
 e^{-c'\varepsilon_k^{-\nu}}
 \le \exp\{-c'(2\lambda)^{-\nu\delta}\}
 \le \exp\{-c''\rho^{-\nu\delta}\}
\]
since $2^{-k}\le2\lambda$. Taking $2j+|\alpha|\le m$
in the preceding estimate of the derivatives we obtain
for any $N>0$
\[
 \max_{2j+|\alpha|\le m}\rho^{2j+|\alpha|}
 \|\partial_t^j\partial_x^\alpha f_\infty\|_{L^\infty(Q_\rho)}
 \le C_m e^{-c'\rho^{-\nu\delta}}\le C_{m,N}\rho^N.
\]
At $(1,0)$ put $f_\infty=0$ and assign the value zero also
to all the derivatives. To see that
these are indeed the derivatives, take $m=2j+|\alpha|$ in
the last estimate. The difference quotient of
$\partial_t^j\partial_x^\alpha f_\infty$ at $(1,0)$ is
$O(\rho^{N-m-1})$ for a space increment of length $\rho/2$
and $O(\rho^{N-m-2})$ for a time increment $-\rho^2/4$.
Take $N>m+2$. This proves the assertion by induction and gives
the $\mathcal G^s$ bound also at $t=1$. For the dependence
of the constants and the radius in \eqref{intro:parabolic}
on only finitely many derivatives of the data see
Appendix~\ref{app:tools}.

\paragraph{Energy and dissipation.}
We need an estimate of $\nabla u_\infty$ in addition to that
of $u_\infty$. For $R_{\rm in}\le R\le R_{\rm ex}$ we can
replace $2^k$ by $1/\lambda$ up to a constant and
$\tau_{\rm max}(k)$ by $\lambda^{-\nu\delta}$ by
\eqref{s5:eq:18}. Thus by \eqref{gev:velocity},
\[
\begin{aligned}
 |u_\infty|&\lesssim U_k\asymp\lambda^{-1-\delta},\\
 |\nabla u_\infty|&\lesssim 2^kU_k\tau_{\rm max}(k)^{1/4}
 \asymp\lambda^{-2-\delta-\nu\delta/4}.
\end{aligned}
\]
For $R\le R_{\rm in}$ we have only the background velocity.
In this case \eqref{pr:derivatives} and \textup{(B1), (B2)}
of Proposition~\ref{assembly:band-data} give
\[
 |u_B|+\lambda|\nabla u_B|\lesssim\lambda^{-1-\delta}.
\]
Indeed for the terms $u_B^r/r,u_B^\theta/r$ we integrate the
radial derivatives from $0$ to $r$ before dividing by $r$, since
both numerators vanish on the axis.

In the exterior put $\xi=4(1-t)/r^2$. Since
$r\partial_r\xi=-2\xi$, we have by \eqref{ue:physical}
\[
 r\partial_r u_{\rm ex}^\theta
 =h_\infty(r^2/2)^{-(1+\delta)/2}
 \big[-(1+\delta)H_{\rm ex}(\xi)-2\xi H'_{\rm ex}(\xi)\big].
\]
On applying $-\xi\partial_\xi$ to the integrand in
\eqref{ue:heat-factor} we have the additional factor
$\frac{1+\delta}{2}\frac{\xi v}{1+\xi v}$. Hence
\[
 0\le-\xi H'_{\rm ex}(\xi)\le \frac{1+\delta}{2}H_{\rm ex}(\xi)
 \le\frac{1+\delta}{2}.
\]
The same estimate of the radial derivative holds up to a
constant for $u_{\rm ex}^z$ since it is a constant multiple of
$u_{\rm ex}^\theta$. For $u_{\rm ex}^r=-1/r$ both $|u_{\rm ex}^r|$ and
$r|\partial_ru_{\rm ex}^r|$ are $1/r$. Including also
the derivatives of $e_r,e_\theta$, we have
\[
 |u_{\rm ex}|+r|\nabla u_{\rm ex}|\le Cr^{-1-\delta}.
\]
Now $r/\lambda=\sqrt{2R}$. Thus up to $R_{\rm ex}$ we have
$r+\lambda\asymp\lambda$ and from $R_{\rm ex}$ on,
$r+\lambda\asymp r$. Combining the three estimates we obtain
near $(1,0)$
\begin{equation}\label{eq:global-velocity-estimate}
 |u_\infty|\le C(r+\lambda)^{-1-\delta},\qquad
 |\nabla u_\infty|\le C(r+\lambda)^{-2-\delta-\nu\delta/4}.
\end{equation}

To integrate these inequalities put, for $a>0$ small,
\[
 A_a=\{(t,x):t<1,\ a/2<r+\lambda\le a\},\qquad
 A_a(t)=\{x:(t,x)\in A_a\}.
\]
We have by \eqref{pr:coordinates}, on $A_a$,
\[
 r\le a,\qquad |z|=\lambda^{1-\delta}|Z|\le a^{1-\delta},
 \qquad 1-t=\lambda^2(1-Z^2)\le a^2.
\]
In particular $|A_a(t)|\le2\pi a^{3-\delta}$ and
$|A_a|\le2\pi a^{5-\delta}$. Using now the other inequality
$r+\lambda>a/2$ in \eqref{eq:global-velocity-estimate}, we get
\[
\begin{aligned}
 \sup_t\int_{A_a(t)}|u_\infty|^2\,dx
 &\lesssim a^{3-\delta}a^{-2-2\delta}=a^{1-3\delta},\\
 \iint_{A_a}|\nabla u_\infty|^2\,dx\,dt
 &\lesssim a^{5-\delta}a^{-4-2\delta-\nu\delta/2}
 =a^{1-3\delta-\nu\delta/2}.
\end{aligned}
\]
For $Q_\rho$ take $a=3\rho\,2^{-i}$, $i=0,1,\ldots$,
since $r+\lambda\le(1+\sqrt2)\rho$ there.
Since the smaller of the two exponents is
$1-3\delta-\nu\delta/2>0$, summing gives
\begin{equation}\label{eq:local-energy-dissipation}
  \sup_{1-\rho^2<t<1}\int_{B_\rho}|u_\infty(t,x)|^2\,dx
     +\int_{Q_\rho}|\nabla u_\infty|^2\,dx\,dt
     \le C\rho^{1-3\delta-\nu\delta/2}.
\end{equation}

\paragraph{Localization.}
For the background velocity put
\[
 r\Psi_B(t,r,z)=\int_0^r \sigma u_B^z(t,\sigma,z)\,d\sigma.
\]
Integrating $\Div u_B=0$ from the axis we have
$\partial_z(r\Psi_B)=-ru_B^r$. We shall cut off $\Psi_B e_\theta$.
Let us check that it is $\mathcal G^2$ up to $t=1$ except at
$(1,0)$. For $\lambda$ bounded away from zero we can use
\textup{(B1)} of Proposition~\ref{assembly:band-data}, writing
at the axis
\[
 \Psi_B e_\theta=(-x_2,x_1,0)\int_0^1 \sigma u_B^z(t,\sigma r,z)\,d\sigma.
\]

There remains the case $t=1$, $z=0$, $r>0$. If we integrate
from the axis at $z=0$ we have to use $u_B^z$ near $(1,0)$.
Fix instead $z_1\ne0$ so small that for $(t,r,z)$ near the
given point the whole segment from $z_1$ to $z$ at fixed $t,r$
is in the exterior. For $t<1$ we have on this segment
$\partial_{z'}(r\Psi_B)=-ru_B^r=1$ by \eqref{ue:physical}.
Thus
\[
 r\Psi_B(t,r,z)=z-z_1+\int_0^r \sigma u_B^z(t,\sigma,z_1)\,d\sigma.
\]
In the last integral $\lambda(t,z_1)\ge
|z_1|^{1/(1-\delta)}$. Thus we can use \textup{(B1)} under the integral sign all
the way up to $t=1$. This proves the assertion for
$\Psi_B e_\theta$ also when $z=0$, $r>0$.

Let us write out the potentials for $u_\infty$. Taking $z_*$
in \eqref{joint:axisymmetric} and \eqref{joint:physical} and
putting back the values of $Y_c,\eta$, we have
\[
\begin{gathered}
 u_\infty=\curl A_\infty+b_\infty e_\theta,\qquad
 \partial_\theta b_\infty=0,\\
 A_\infty=(\Psi_B+\Psi)e_\theta+\sum_\gamma\mathscr A_\gamma,\qquad
 b_\infty=u_B^\theta+\alpha+b_c.
\end{gathered}
\]
In the exterior neighborhood just considered we have simply
$A_\infty=\Psi_B e_\theta$, $b_\infty=u_B^\theta$ and
$p_\infty=p_B$. At any point with $\lambda>0$ only finitely
many bands meet a sufficiently small neighborhood of the point.
Hence by Proposition~\ref{gev:band} and \textup{(B1)} of
Proposition~\ref{assembly:band-data} we have
$A_\infty,b_\infty e_\theta,p_\infty$ locally in
$\mathcal G^2$ up to $t=1$ except at $(1,0)$.

Take $\chi\in\mathcal G^2$ in $(t,r^2,z)$ equal to one near
$(1,0)$ and compactly supported in the neighborhood fixed at the
beginning of the proof. We take $\chi=0$ for $t\le t_0$ with
$0<t_0<1$. Put
\[
\begin{aligned}
 u&=\curl(\chi A_\infty)+\chi b_\infty e_\theta
   =\chi u_\infty+\nabla\chi\times A_\infty,\\
 p&=\chi p_\infty,\qquad f=\NS(u,p).
\end{aligned}
\]
Since $\chi$ and $b_\infty$ are independent of $\theta$, we
have $\Div u=r^{-1}\partial_\theta(\chi b_\infty)=0$. Both $u$
and $p$ have support in a fixed compact set in space and vanish
for $t\le t_0$. Where $\chi$ is identically one we have
$f=f_\infty$. Thus \eqref{intro:parabolic} holds for $f$ near
$(1,0)$. Elsewhere $f$ is locally $\mathcal G^2$ up to $t=1$.
Hence $f\in\mathcal G^s$ on $\mathbb R^3\times[0,1]$ and by
Lemma~\ref{gev:extension} we can extend it to a function in
$\mathcal G_c^s$ on $\mathbb R^3\times(0,\infty)$.

For $t$ sufficiently close to $1$ we have $\chi=1$ near the
origin. Since all the waves vanish in the core we get by
\eqref{intro:axis-data}
\[
 \|u(t)\|_\infty\ge |u^z(t,0,0)|=u_B^z(t,0,0)
 =j_0(1-t)^{-(1+\delta)/2}.
\]

By \eqref{eq:local-energy-dissipation} and smoothness off
$(1,0)$ the energy and dissipation are finite. Taking the scalar product of the equation with $u$ and
integrating for $0\le s\le t<1$, we have
\[
 \frac12\|u(t)\|_2^2+\int_0^t\|\nabla u(s)\|_2^2\,ds
 =\frac12\|u(0)\|_2^2+\int_0^t\int_{\mathbb R^3}f\cdot u\,dx\,ds.
\]
Let us see that we can put $t=1$ also in the first term.
For $\rho$ small and $1-\rho^2<t,t'<1$ we have $u=u_\infty$
in $B_\rho$ at both times. Outside $B_\rho$ we have smooth
convergence on the fixed compact support. Hence by
\eqref{eq:local-energy-dissipation},
\[
 \limsup_{t,t'\uparrow1}\|u(t)-u(t')\|_2^2
 \le 4\limsup_{t\uparrow1}\int_{B_\rho}|u(t,x)|^2\,dx
 \le C\rho^{1-3\delta-\nu\delta/2}.
\]
Since $1-3\delta-\nu\delta/2>0$, on letting $\rho$ tend to
zero we obtain the strong limit $u(1)$ in $L^2$. In the two
integrals we can pass to the limit by the integrability of
$|\nabla u|^2$ and $f\cdot u$. Thus we have the equality
also at $t=1$.

\paragraph{The initial data.}
In this construction we have taken $u(0)=0$. Let us take $1-\rho^2$ for the
initial time and put
\[
\begin{aligned}
 u_\rho(\sigma,y)&=\rho u(1-\rho^2+\rho^2\sigma,\rho y),\\
 p_\rho(\sigma,y)&=\rho^2p(1-\rho^2+\rho^2\sigma,\rho y),\\
 f_\rho(\sigma,y)&=\rho^3f(1-\rho^2+\rho^2\sigma,\rho y).
\end{aligned}
\]
Taking $\rho$ sufficiently small we have at the origin
\[
 u_\rho^z(\sigma,0)=j_0\rho^{-\delta}(1-\sigma)^{-(1+\delta)/2},
 \qquad 0\le\sigma<1.
\]
In particular $u_\rho(0,\cdot)$ is nonzero, smooth and
compactly supported. We still have the lower bound in
\eqref{intro:energy}, the energy identity and the same Gevrey
order for the force. In the $L^2$ norm in space the factor
for the force is $\rho^{3/2}$. In taking the $L^{4/3}$ norm
in time we have the factor $\rho^{-3/2}$. Thus
\[
\begin{aligned}
 \|f_\rho\|_{L^{4/3}(0,1;L^2)}
   &=\|f\|_{L^{4/3}(1-\rho^2,1;L^2)}
    \le\rho^{3/2}\sup_{0<t<1}\|f(t)\|_2,\\
 \|f_\rho\|_\infty&\le\rho^3\|f\|_\infty.
\end{aligned}
\]
Hence given $\varepsilon>0$ we can take $\rho$ so small that
\[
 \|f_\rho\|_{L^{4/3}(0,1;L^2)}^2+\|f_\rho\|_\infty
 \le C\rho^3<\varepsilon.
\]
This proves Theorem~\ref{intro:blowup}.
\end{proof}

\paragraph{AI assistance.}
This work builds on our understanding and exposition~\cite{ref64,ref65}
of OpenAI's construction~\cite{ref73}.
The authors proposed the exact inner core, the mixed exterior, the intermediate
connection between them, and the unified pulse construction studied here.
AI tools assisted us with technical details and with polishing the article.

\paragraph{Acknowledgement.}
ZL was supported in part by NSFC (No.~12431007), NSFC Excellent Research
Group Project (No.~62588101), NSFC (No.~12494544) and New Cornerstone
Science Foundation through the XPLORER PRIZE. XR was supported in part by
NSFC (No.~12601444) and the National Key R\&D Program of China
(No.~2023YFA1010700).

\appendix
\refstepcounter{section}
\section*{Appendix \thesection. Auxiliary lemmas and estimates}
\addcontentsline{toc}{section}{Appendix \thesection. Auxiliary lemmas and estimates}
\label{app:tools}

\begin{lemma}[Gram inverse on a fixed window]\label{pr:gram}
Let \(n=4\) or \(5\). Suppose that \(\omega_1,\ldots,\omega_n\) are linearly independent real analytic functions of one variable, all scalar or all with two components. Let \(I\) be a bounded open interval with closure in their interval of analyticity. We take \(\rho\) smooth, positive in \(I\) and zero off \(\overline I\).
The matrix $G_{ij}=\int_I\rho \omega_i\cdot \omega_j\,dx$ is positive definite.
Given \(d\in\mathbb R^n\), there is precisely one function of the form \(\rho\sum_j c_j\omega_j\) whose moments against the \(\omega_i\) are \(d_i\). In fact \(c=G^{-1}d\).
We now keep \(\rho\omega_j\) fixed and replace only the first factor \(\omega_i\) in the integral by a row \(\widetilde\omega_i(\cdot,Z,\lambda)\) depending smoothly on \(Z,\lambda\). Put \(B_{ij}(Z,\lambda)=\int_I\widetilde\omega_i\cdot(\rho\omega_j)\,dx\).
If $\sup_{Z,\lambda}\|G^{-1}(B-G)\|\le1/2$, then $B^{-1}$ is smooth
and $\sup_{Z,\lambda}\|B^{-1}\|\le2\|G^{-1}\|$. Let $D_1,\ldots,D_m$ be any of the two operators $\partial_Z$ and
$\lambda\partial_\lambda$. For a uniform bound on $D_1\cdots D_m(B^{-1})$ it suffices
to have uniform bounds on $I$ for the $\widetilde\omega_i$ and
their derivatives of orders at most $m$ with respect to these
two operators.
\end{lemma}
\begin{proof}
If $c^tGc=0$, then
\[
 \int_I\rho\,|c_1\omega_1+\cdots+c_n\omega_n|^2\,dx=0 .
\]
Thus $c_1\omega_1+\cdots+c_n\omega_n=0$ first on $I$ and then
by analyticity on the interval of definition. Hence $c=0$.
The equations for the prescribed moments are just $Gc=d$.

For the other matrix put $E=G^{-1}(B-G)$. Since $\|E\|\le1/2$,
\[
 B^{-1}=\sum_{k=0}^\infty(-E)^kG^{-1},\qquad
 \|B^{-1}\|\le2\|G^{-1}\|.
\]
In taking $\partial_Z$ or $\lambda\partial_\lambda$ in $B_{ij}$
we differentiate only $\widetilde\omega_i$ under the integral.
For example,
\[
 \partial_Z B_{ij}
 =\int_I\rho\,\partial_Z\widetilde\omega_i\cdot\omega_j\,dx .
\]
Apply $D_1\cdots D_m$ to $BB^{-1}=I$. Apart from
$B D_1\cdots D_m(B^{-1})$ we have at most $m-1$ derivatives
on $B^{-1}$. Thus the bound just obtained for $B^{-1}$ gives
the assertion by induction on $m$.
\end{proof}

\begin{lemma}[Small quadratic correction]\label{pr:quadratic}
Let $A$ be a bounded invertible linear operator on a Banach
space $X$ and $Q$ a bilinear map of $X\times X$ into $X$.
Put $B=\|A^{-1}\|$ and suppose
$\|Q(h,k)\|\le C\|h\|\|k\|$. If $d\in X$ and
$8B^2C\|d\|\le1$, the equation
\[
 Ah+Q(h,h)=-d
\]
has one and only one solution in $\|h\|\le2B\|d\|$.
For $A,Q,d$ depending smoothly on parameters, we have also
smooth dependence of this solution, provided the bounds are
uniform in the parameters.
\end{lemma}
\begin{proof}
Take $h_0=0$, $Ah_{j+1}=-d-Q(h_j,h_j)$. As long as
$\|h_j\|\le2B\|d\|$ we have
\[
 \|h_{j+1}\|\le B\|d\|+\tfrac14\|h_j\|
 \le\tfrac32 B\|d\| .
\]
Thus the bound holds for all $j$. Subtracting, we get for $j\ge1$
\[
 \|h_{j+1}-h_j\|\le BC(\|h_j\|+\|h_{j-1}\|)\|h_j-h_{j-1}\|
 \le\tfrac12\|h_j-h_{j-1}\|.
\]
Hence $h_j$ has a limit $h$ satisfying the equation. Taking
two solutions in place of $h_j,h_{j-1}$ in the same calculation
we obtain uniqueness. Also
\[
 \|A^{-1}(Q(h,\cdot)+Q(\cdot,h))\|\le4B^2C\|d\|\le\tfrac12 .
\]
Thus the derivative in $h$ is invertible. Since the convergence
is locally uniform in the parameters, the last assertion follows
by the implicit function theorem.
\end{proof}

\paragraph{The Gevrey bound in \eqref{fin:gaussian-smooth-quotient}.}
Let $a\in\mathcal G^2$. Put $\phi_\tau(d)=d/\sqrt{1+\tau d^2}$.
In taking $n$ derivatives in $d$ we shall use the factor $t$ in
\[
 \phi_\tau(d+t)-\phi_\tau(d)
 =t\int_0^1\frac{du}{(1+\tau(d+ut)^2)^{3/2}} .
\]
In fact for $|t|\le(2+2\sqrt\tau)^{-1}$ the real part of
$1+\tau(d+ut)^2$ is at least $3/4$. Thus by Cauchy's inequality
the coefficients of $t^k$ in the integral and in
$(1+\tau(d+t)^2)^{(j-3)/2}$ are bounded respectively by
\[
 C^{k+1}(1+\sqrt\tau)^k,\qquad
 C^{k+1}(1+\tau)^C(1+\sqrt\tau)^k .
\]
Let $D^m$ denote $m$ differentiations in the parameters. In the
Taylor formula for $D^ma$ at $\phi_\tau(d)$ we have
\[
 \frac{|\partial_1^\ell D^ma(\phi_\tau(d),\lambda,Z)|}{\ell!}
 \le C^{1+m+\ell}(m!)^2\ell!
\]
by $(m+\ell)!\le2^{m+\ell}m!\ell!$. Having taken out $t^\ell$
above, to get $t^n$ we have only to take degrees
$k_0,\ldots,k_\ell\ge0$ of sum $n-\ell$ from the power
$(1+\tau(d+t)^2)^{(j-3)/2}$ and the $\ell$ integrals.
There are $\binom n\ell$ such choices. Thus apart from
$C^{1+m}(m!)^2$ the sum for this $\ell$ is bounded by
\[
 C^{n+1}\ell!\,(1+\tau)^C(1+\sqrt\tau)^{n-\ell}e^{-c\tau}.
\]
To integrate in $\tau$ use Cauchy--Schwarz and
$\int_0^\infty \tau^p e^{-c\tau}\,d\tau=p!/c^{p+1}$ with
$p=n-\ell$. For each $\ell$ we get at most
$C^{n+1}\ell!\sqrt{(n-\ell)!}$. For $0<\ell<n$ we have $\ell!(n-\ell)!\le(n-1)!$.
Thus, counting also the two end terms, we get at most
$3C^{n+1}n!$. This is for the coefficient of $t^n$.
For the derivative we have one more $n!$, giving the
bound $C^{1+m+n}(m!n!)^2$ uniformly up to $d=0$.

\begin{proof}[Proof of \eqref{connection:eq71}]
Take $\tau=1$ in \eqref{connection:eq70}. Let $V$ stand
for $(U-B)/W_e$ or $V_j/W_e^2$, $1\le j\le5$. If $V$
vanished in a neighborhood of zero we could simply take
for $p$ a Bernstein polynomial of $e^{1/y^2}V$ in $y,Z$.

To reduce to this case write $V=y^4V_0$ by flatness.
Take $\chi$ smooth, zero on $[0,1]$ and one on $[2,\infty)$.
Putting $g(t)=t^4(1-\chi(t))$ we have
\[
 V-\chi(y/a)V=a^4g(y/a)V_0 .
\]
In $C^3$ we lose at most $a^{-3}$, leaving a factor $a$.
For fixed $a>0$ take now for $p$ a Bernstein polynomial
of $e^{1/y^2}\chi(y/a)V$ on the closed rectangle. Then
\[
 \|V-e^{-1/y^2}p\|_{C^3}
 \le Ca+C\|e^{1/y^2}\chi(y/a)V-p\|_{C^3}.
\]
Taking first $a$ small and then the degrees large we can
make the sum for the six quotients less than $\varepsilon$.
\end{proof}

\paragraph{Extension at the terminal time.}
For $C^\infty$ extension from a half space see \cite{ref77}. We shall
need an extension for which the exponent $s$ does not increase.

\begin{lemma}\label{gev:extension}
Let $s>1$ and $f\in\mathcal G^s([0,1]\times\mathbb R^3)$. If $f$
vanishes off $[t_0,1]\times K$, $t_0>0$, $K$ compact, we can extend
$f$ to $(0,\infty)\times\mathbb R^3$ so that $f\in\mathcal G_c^s$.
\end{lemma}

\begin{proof}
Write $F_j(x)=\partial_t^jf(1,x)$. By $(m+j)!\le2^{m+j}m!j!$ we have
\[
 \|D_x^mF_j\|_\infty\le A^{1+j+m}(j!m!)^s .
\]
For $h\ge0$ put
\[
 f(1+h,x)=\sum_{j\ge0} F_j(x)\frac{h^j}{j!}\chi_j(h).
\]
For the term with $F_j$ we start the successive averages
with radius $R_*/(j+1)^s$. Put
\[
 w_{j,l}=R_*(j+l)^{-s},\quad l\ge1,\qquad
 W_j=\sum_{l\ge1}w_{j,l}
 \le R_*\left((j+1)^{-s}+\frac{(j+1)^{1-s}}{s-1}\right).
\]
Here we have used $s>1$. We fix $R_*>0$ below. Starting with
$u_0=\mathbf1_{[-2W_j,2W_j]}$, put
\[
 u_l(h)=\frac1{2w_{j,l}}\int_{h-w_{j,l}}^{h+w_{j,l}}u_{l-1}(t)\,dt,
 \qquad l\ge1 .
\]
At either end we shorten the interval on which $u_{l-1}=1$
by at most $w_{j,l}$ and enlarge its support by at most
$w_{j,l}$. Thus for every $l$ we have $u_l=1$ on $[-W_j,W_j]$
and $\supp u_l\subset[-3W_j,3W_j]$. Since $u_1$ is continuous,
for $l\ge2$ differentiation in $h$ gives
\[
 2w_{j,l}u_l'(h)=u_{l-1}(h+w_{j,l})-u_{l-1}(h-w_{j,l}).
\] Since we can take the averages in any
order, for $l>n$ we have
\[
 \|u_l^{(n)}\|_\infty\le
 \frac1{w_{j,1}\cdots w_{j,n}}
 =R_*^{-n}\left(\frac{(j+n)!}{j!}\right)^s .
\]
Using this with $n+1$ in place of $n$ we get for $l>n+1$
\[
 \|u_{l+1}^{(n)}-u_l^{(n)}\|_\infty
 \le w_{j,l+1}\|u_l^{(n+1)}\|_\infty .
\]
The sum in $l$ is finite. Hence $\chi_j=\lim_l u_l$ is smooth
and has the same derivative bounds.

In $\partial_h^nD_x^m$ of the $j$-th term let $l$ derivatives
fall on $h^j$. Put $p=j-l$. We have to estimate
\[
 \binom nl D_x^m F_j(x)\frac{h^p}{p!}\chi_j^{(n-l)}(h).
\]
Here $(j!)^s$ cancels and $j+n-l=p+n$. Using
$|h|\le3W_j$ gives
\[
 A^{1+j+m}(m!)^s \binom{n}{l} R_*^{l-n}
   \big(C_s R_*(j+1)^{1-s}\big)^p \frac{((p+n)!)^s}{p!}.
\]
We use $(p+n)!\le2^{p+n}p!n!$. The factor $(p!)^{s-1}$ left
after division by $p!$ is cancelled in the estimate by
$(j+1)^{(1-s)p}$. Since $p+l=j$, summing in $l$ gives at most
\[
 C^{1+m+n}(m!n!)^sR_*^{-n}(C_s'AR_*)^j .
\]
Choose $R_*$ with $C_s'AR_*<1/2$. We may therefore take all
these derivatives under the summation sign. At $h=0$ we have
$\partial_h^n(h^j\chi_j(h)/j!)=\delta_{nj}$. Thus the derivatives
from the two sides agree to all orders. Finally $W_j\le W_0$,
so the support is contained in $[t_0,1+3W_0]\times K$.
\end{proof}

\paragraph{Constants in the local force estimate.}\label{app:force-constants}
Let $m,N$ in \eqref{intro:parabolic} be given. We show that in
choosing $C_{m,N},\rho_{m,N}$ we need only a finite number of
derivatives of the normalized background velocity and of $D$ in
\eqref{gev:band-quotient}. Here we fix the geometry, the parameters
in \eqref{gev:parameters}, the cutoffs and a neighborhood on which
the last cutoff is one. We keep also the lower bounds in the cone
and Gram conditions and that for $|D|$.

Put $\rho=\varepsilon^b$. Let us stop the summation in
\eqref{gev:norm} at $p$ and denote the sum by $\|v\|_{\rho,p}$.
In place of decreasing $\rho$ we can now increase $p$. Indeed
\[
 \|\partial v\|_{\rho,p}
 \le\sum_{i=0}^p\frac{(i+1)^2}{\rho}
       \frac{\rho^{i+1}[v]_{i+1}}{((i+1)!)^2}
 \le\frac{(p+1)^2}{\rho}\|v\|_{\rho,p+1}.
\]
In a product we need derivatives only through order $p$ on
each factor. The same is true of the integrand in taking a
primitive. Recall also that we proved \eqref{joint:forced-bound}
for the sum through $p$ before letting $p$ tend to infinity.
Thus in the proof of Lemma~\ref{gev:map} we need the last
inequality at most $Q$ times on $v$ and as many times on $w$.
For $v$ this gives at most $(p+Q)^{2Q}\rho^{-Q}$ if we take
the sum through $p+Q$. Hence in place of \eqref{gev:map-bound}
we have
\[
 \begin{aligned}
 \|E_kv\|_{\rho,p}&\le C_p\varepsilon^{\gamma_0-\kappa}
     \rho^{-Q}\|v\|_{\rho,p+Q},\\
 \|B_k(v,w)\|_{\rho,p}&\le C_p\varepsilon^{\gamma_0-\kappa}
     \rho^{-2Q}\|v\|_{\rho,p+Q}\|w\|_{\rho,p+Q}.
 \end{aligned}
\]
For the cutoffs and the logarithms we can start at
$\varepsilon^{C_1\nu}$ since $b>C_1\nu$. For example, if we have to differentiate a coefficient $l$ times,
the factor for the term of order $i\le p$ is at most
\[
 \left(\frac{(i+l)!}{i!}\right)^2\varepsilon^{-lC_1\nu}
 \le (p+l)^{2l}\varepsilon^{-lC_1\nu}.
\]
Here we use the estimate through order $p+l$ for the coefficient
itself. Thus in increasing $p$ we may have to increase the constant
and the first band index, but the exponent of $\varepsilon$ is
unchanged.

Let $P\ge0$, $J_0\ge1$ be integers. We want $P$ derivatives of
$\mathcal R_kz^{(J_0+1)}$ in \eqref{gev:sequence}. Counting back
$Q$ derivatives at a time, put
\[
 v_i=\mathcal R_kz^{(i)},\qquad
 p_i=P+(J_0+1-i)Q,\quad 0\le i\le J_0+1 .
\]
Put $\Delta_i=v_{i+1}-v_i$. Since $v_0=0$, $\Delta_0=v_1=f_k$.
Subtracting the equations for $v_{i+1}$ and $v_i$, we have
by symmetry
\[
 \Delta_i=E_k\Delta_{i-1}+B_k(v_i+v_{i-1},\Delta_{i-1}),\qquad i\ge1 .
\]
Note that $p_{i+1}+Q=p_i$. Thus as long as
$\|v_i\|_{\rho,p_i}+\|v_{i-1}\|_{\rho,p_i}\le C\varepsilon^{-\kappa}$,
we have
\[
 \|\Delta_i\|_{\rho,p_{i+1}}\le
 C_{P,J_0}\varepsilon^{\gamma_0-2\kappa}\rho^{-2Q}
 \|\Delta_{i-1}\|_{\rho,p_i}.
\]
Here $\varepsilon^{\gamma_0-2\kappa}\rho^{-2Q}=\varepsilon^c$
with $c=\gamma_0-2\kappa-2Qb>\kappa$ by \eqref{gev:parameters}.
In adding $\Delta_0,\ldots,\Delta_i$ to obtain $v_{i+1}$ we need only
$p_{i+1}$ derivatives of each, and $p_{i+1}\le p_{j+1}$ for
$j\le i$. Hence by induction, taking just $P$ derivatives in
the end, we obtain for $0\le i\le J_0$
\[
 \|v_i\|_{\rho,P}\le C_{P,J_0}\varepsilon^{-\kappa},\qquad
 \|v_{i+1}-v_i\|_{\rho,P}
 \le C_{P,J_0}\varepsilon^{-\kappa+ci}.
\]
Note that the term with $i=0$ is estimated separately in
Proposition~\ref{prop:finite-root}. In fact
\[
 \begin{aligned}
 |P_Lv_{J_0}|_0
 &\le |P_Lf_k|_0+C\sum_{i=1}^{J_0-1}|v_{i+1}-v_i|_0\\
 &\le \varepsilon^{-\kappa}
       \big(C_2/2+C_{P,J_0}\varepsilon^c\big)
 \le C_2\varepsilon^{-\kappa}
 \end{aligned}
\]
for $k$ sufficiently large. Thus $C_2$ is independent of $P,J_0$.

Now fix $p\ge Q$. If $2p+6<n\le P$, integrating by parts $n$
times in the formula for the Fourier coefficients gives
\[
 |(I-P_L)v_{J_0}|_p\le C_{P,J_0}\varepsilon^{-\kappa}
                  L^{6+2p}(\rho L)^{-n}.
\]
In substituting $P_Lv_{J_0}$ in the finite equation we need this
estimate only for $p=Q$.
The contraction estimate and then \eqref{gev:markov}
give as in \eqref{gev:comparison}
\[
 |g_k-v_{J_0}|_p\le C_{P,J_0}\varepsilon^{-\kappa}L^{2p}
       \left(\varepsilon^{cJ_0}+L^{6+2Q}(\rho L)^{-n}\right).
\]
Apart from the common loss $\kappa+2p\ell$ the powers of $\varepsilon$
on the right are $cJ_0$ and $n(\ell-b)-(6+2Q)\ell$.
Since $\ell>b$, both can be made arbitrarily large after $p$ is fixed.
In \eqref{gev:sum} and \eqref{gev:quadratic} we use the same $J_0$
on both bands of an overlap.

For the two traces take the sum at $c_0L^{-2}$ through $m+2j+3$,
with the additional fixed orders needed in recovering the fields. By \eqref{joint:trace} we have to allow two more derivatives
for each factor $M^{-1}$. At radius $c_0L^{-2}$ this gives
$L^4/M$ by \eqref{gev:markov}. Thus the bound for the two traces is
\[
 C_{m,j}\varepsilon^{-C_m+j(\delta_0-4\ell)}
\]
Here $C_m$ is independent of $j$. Note that $4\ell<\delta_0$.
For the terms containing derivatives of the radial and time
cutoffs we still have exponential decay at every fixed order.
In \eqref{gev:physical} we need only $j+|\alpha|\le m$.
Take $p\ge Q$ large enough to allow also for the differentiations
in $\mathscr D$. We then know how many powers of $\lambda^{-1}$
we lose in \eqref{gev:physical}.
Choose $J_0,n,j$ large enough
to obtain $O(\lambda^N)$ and finally $P\ge n$. This determines
finitely many orders of the data and a common $K$ from which the
estimates hold. Take $\rho_{m,N}\le2^{-K}/4$ with $Q_{\rho_{m,N}}$
in the given neighborhood. Since $\lambda\le\sqrt2 r$ on $Q_r$ for
$r\le\rho_{m,N}$, this proves the assertion.

\refstepcounter{section}
\section*{Appendix \thesection. Proofs of the moment and cone estimates}
\addcontentsline{toc}{section}{Appendix \thesection. Proofs of the moment and cone estimates}
\label{app:technical-proofs}

\subsection{Pressure matching}\label{app:pressure-matching}
\begin{proof}[Proof of Proposition~\ref{middle:pressure-matching}]
We first take \(\delta=0\). Note that to compute the pressure at \(Z\) we need only the value of \(q\) at this same \(Z\). We therefore write \(\mathcal P_0(y_{\rm en},q)(Z)=p(y_{\rm en},Z,q(Z))\).

\smallskip\noindent\emph{The growth length at the pole.} Since \(q(1)=1\), \eqref{growth:velocity-ansatz} gives \(U^\theta(R,1)=U_5^\theta(1)(R/5)^{1/10}\) on the growth interval. Its pressure contribution is
\[
 \frac12\int_5^{R_{\rm en}}(U^\theta(R,1))^2\,\frac{dR}{R}
 =\frac52\bigl(A_{\rm en}^2-[U_5^\theta(1)]^2\bigr),\qquad
 A_{\rm en}=U_5^\theta(1)e^{y_{\rm en}/10}.
\]
For \(R\ge R_{\rm en}\), the pole velocity is \(A_{\rm en}\) times a fixed function of \(R/R_{\rm en}\). Hence
\[
C_p=\frac{5}{2}+\frac{1}{2A_{\mathrm{en}}^2}\int^{\infty}_{R_{\mathrm{en}}}(U^{\theta}(R,1))^2\frac{dR}{R}
\]
is independent of \(y_{\rm en}\). The descent amplitude estimate in Proposition~\ref{middle:descent-existence} and the terminal pressure bound \eqref{middle:terminal-pressure} below give \(C_p\to3\) as \(\mu\downarrow0\).
We first determine \(A_{\rm en}\) from the pressure equation at \(Z=1\). Then we use \(A_{\rm en}=U^\theta_5(1)e^{y_{\rm en}/10}\) to determine \(y_{\rm en}\). Thus
\[
 C_pA_{\rm en}^2=\frac34P_*^2-M_5^p(1)+\frac52[U_5^\theta(1)]^2,\qquad
 y_{\rm en}=10\log\frac{A_{\rm en}}{U_5^\theta(1)}.
\]
By Proposition~\ref{middle:entrance-data}, \(U_5^\theta(1)\asymp_\Lambda C_*^{-1}\) and \(M_5^p(1)=O_\Lambda(C_*^{-2})\). Hence \(A_{\rm en}\asymp P_*\) and \(y_{\rm en}\to\infty\) as \(C_*\to\infty\).

\smallskip\noindent\emph{Determination of \(q(Z)\).} With \(y_{\rm en}\) so chosen, we have \(U^\theta=Aq(Z)\) on the descent interval. Hence the increase in pressure there is \(q(Z)^2\) times that at \(Z=1\). Since \(P_0(Z)/P_0(1)=4/(1+Z^2)^2\) by \eqref{ap:datum}, we first take \(2/(1+Z^2)\) as an approximation to \(q(Z)\).

To eliminate the contribution of the descent interval, we subtract \(q(Z)^2p(y_{\rm en},1,1)\) from \(p(y_{\rm en},Z,q(Z))\). Note that the quantity subtracted is zero.
On the growth interval write \(y=\log(R/5)\) and \(C(Z)=\log[q(Z)U_5^\theta(1)/U_5^\theta(Z)]\). By \eqref{growth:velocity-ansatz},
\[
 \frac{U^\theta(R,Z)}{q(Z)U^\theta(R,1)}
 =\exp\!\bigl[C(Z)(\sigma_{\rm step}(y/y_{\rm en})-1)\bigr].
\]
For \(q\) in a fixed \(C_Z^4\) neighborhood of \(2/(1+Z^2)\) with \(q(1)=1\) and \(q\ge1/2\), endpoint flatness gives, for fixed \(\alpha>0\) and every integer \(n\ge1\),
\begin{equation}\label{middle:growth-convolution}
\bigg\Vert\int^{y_{\mathrm{en}}}_0 e^{-\alpha(y_{\mathrm{en}}-y)}\Big(e^{C(Z)(\sigma_{\rm step}(y/y_{\mathrm{en}})-1)}-1\Big)\,dy\bigg\Vert_{C^4_Z}\le C_{\alpha,n}y_{\mathrm{en}}^{-n}.
\end{equation}
Indeed, changing variables to $u=y_{\rm en}-y$, we have by flatness
\[
 0\le1-\sigma_{\rm step}(1-u/y_{\rm en})\le C_n(u/y_{\rm en})^n .
\]
Put $b=1-\sigma_{\rm step}(1-u/y_{\rm en})$. Writing
\[
 e^{-bC(Z)}-1=-bC(Z)\int_0^1 e^{-tbC(Z)}\,dt,
\]
we can leave $b$ in front of the integral in taking the four
derivatives in $Z$. Thus the left hand side of
\eqref{middle:growth-convolution} is at most
\[
 C_n y_{\rm en}^{-n}\int_0^\infty u^ne^{-\alpha u}\,du
 =\frac{C_n n!}{\alpha^{n+1}y_{\rm en}^n}.
\]
In the pressure we have the square of $U^\theta$, so we take
$2C(Z)$ and $\alpha=1/5$. The error is then
$O_{C_Z^4,n}(A_{\rm en}^2 y_{\rm en}^{-n})$.
For the initial value we have
$M_5^p=O_{C_Z^4,\Lambda}(C_*^{-2})$ by
Proposition~\ref{middle:entrance-data}.

Consider next the part of the pressure from $R_\theta$ to
infinity. At $\delta=0$ replace $q(Z)$ in $U^\theta$ by a
number $r$ and denote the resulting function by $U^\theta(R;r)$.
In varying $r$ we keep the radial parameters fixed.
For $j\ge0$ we have
\begin{equation}\label{middle:terminal-pressure}
 \sup_{1/2\le r\le3}\left|\partial_r^j\left(\frac12\int_{R_\theta}^\infty U^\theta(R;r)^2\,\frac{dR}{R}\right)\right|\le C_j A_\theta^2.
\end{equation}
In fact the part from $R_{\rm ex}$ to infinity is independent of $r$
and equals $h_\infty^2/(2R_{\rm ex})\le CA_\theta^2$. Up to $R_{\rm ex}$
we have by \eqref{connection:eq56} and $W\ge1-\mu$ in \eqref{connection:eq22}
\[
 |\partial_r^j U^\theta(R;r)|\le C_jA_\theta\sqrt{R_\theta/R}.
\]
Hence we need only integrate $R_\theta/R^2$. Dividing now by
$-P_0(1)=3P_*^2/4$, we obtain
\[
 \frac{p(y_{\rm en},Z,q(Z))}{-P_0(1)}
 =q(Z)^2-\frac{4}{(1+Z^2)^2}
 +O_{C^4_Z}\Big(C_{\Lambda}C^{-2}_{\ast} P^{-2}_{\ast}+C_ny_{\mathrm{en}}^{-n}+e^{-c/\mu}\Big).
\]
At $r=2/(1+Z^2)$ the two leading terms cancel. On $1/2\le r\le3$ the
part of $\partial_rp$ from $R_{\rm en}$ to $R_\theta$ is
\[
 r\int_{R_{\rm en}}^{R_\theta} A^2\,\frac{dR}{R}\ge c A_{\rm en}^2 .
\]
Up to $R_{\rm en}$ the integrand is nondecreasing in $r$.
By \eqref{middle:terminal-pressure} we lose at most $CA_\theta^2$
on adding the integral from $R_\theta$ to infinity. Since
$A_\theta^2=o(A_{\rm en}^2)$, we still have
$\partial_rp\ge cA_{\rm en}^2$.

To estimate the error in $q$ put
\[
 r_0(Z)=\frac2{1+Z^2},\qquad
 F(Z,t)=A_{\rm en}^{-2}p(y_{\rm en},Z,r_0(Z)+t).
\]
We have $F_t\ge c$ for $|t|\le1/2$ since $1\le r_0\le2$.
Suppose that $\|F(\cdot,0)\|_\infty<c/2$. For $0\le a\le1$, let
\[
 F(Z,t_a(Z))=(1-a)F(Z,0),\qquad |t_a|\le1/2 .
\]
Note that the right hand side lies strictly between $F(Z,-1/2)$
and $F(Z,1/2)$. Hence, one sees that $t_a$ is uniquely determined,
with $t_0=0$ and $q=r_0+t_1$. By the integral estimates above,
we can take four derivatives in $Z$ and any fixed number in $t$.
Since $F_t\ge c$, by successive differentiation, one obtains
$\|t_a\|_{C_Z^4}\le C$ uniformly in $a$. Now differentiating
in $a$ and integrating from $0$ to $1$, one gets
\[
 q-r_0=-F(\cdot,0)\int_0^1\frac{da}{F_t(\cdot,t_a)},
 \qquad \|q-r_0\|_{C_Z^4}\le C\|F(\cdot,0)\|_{C_Z^4}.
\]
At \(Z=1\) the pole equation gives \(q(1)=1\). Differentiating the pointwise equation gives all higher fixed derivatives.

We first choose \(\eta\), then \(\nu_\infty,\varphi\) and the parameter \(\gamma\) in \eqref{connection:eq21}. Next we choose \(j_0,\epsilon_{\rm odd}\) and finally \(\mu\) as in \eqref{vfour:4.20}.
In this appendix we use \(\varepsilon_{\rm ent}=\mu^4\) as the tolerance for the normalized incoming errors and the pressure-shape error.
Take \(\mu\) small enough that the exponential term in the shape estimate is below \(\varepsilon_{\rm ent}/4\).
Choose $\Lambda$ sufficiently large for the required entrance estimates, including the prescribed $C^4_Z$ axial
tolerance. We now choose $C_*$ large, taking the entrance layers as in
Proposition~\ref{middle:entrance-data}. At $\delta=0$ we require
$y_{\rm en}(0)>Y$ and take both the normalized errors at $R_{\rm en}$
and $\|q-2/(1+Z^2)\|_{C_Z^4}$ less than $\varepsilon_{\rm ent}/2$.
With this choice we have also
$A_\theta\le CA_{\rm en}e^{-1/(2\mu)}\le C\mu^{-C}e^{-c/\mu}$.

\smallskip\noindent\emph{For $\delta>0$.}
Keep $C_*$ and the entrance layers fixed. Since $q(1)=1$, we
first have to solve $\mathcal P_\delta(y_{\rm en},q)(1)=0$ for $y_{\rm en}$.
At $\delta=0$ put
\[
 G_p(Z)=\partial_{y_{\mathrm{en}}}p(y_{\mathrm{en}},Z,q(Z)),\qquad
 B(Z)=\partial_r p(y_{\mathrm{en}},Z,q(Z))\ge cA_{\mathrm{en}}^2.
\]
In the linearized equation, for $g\in C_Z^4$,
\[
 G_p(Z)\dot y_{\rm en}+B(Z)\dot q(Z)=g(Z),
 \qquad \dot q(1)=0,
\]
put $Z=1$. Since we have prescribed $q(1)=1$, we need
only check that $G_p(1)\ne0$ to determine $\dot y_{\rm en}$. In fact,
at $Z=1$ we have to differentiate just
$C_p[U_5^\theta(1)]^2e^{y_{\rm en}/5}$ in $y_{\rm en}$.
Here $C_p$ is independent of $y_{\rm en}$. Hence
\[
 G_p(1)=C_pA_{\rm en}^2/5>0,\qquad
 \dot y_{\rm en}=\frac{5g(1)}{C_pA_{\rm en}^2}.
\]
Now $g-G_p\dot y_{\rm en}$ vanishes at $1$. Taking
$\dot q=(g-G_p\dot y_{\rm en})/B$ gives the required
inverse, with
\[
 |\dot y_{\rm en}|+\|\dot q\|_{C_Z^4}
 \le C\|g\|_{C_Z^4}
\]
by the lower bound for $B$.
The dependence of the pressure on $\delta$ is smooth up to
$\delta=0$ by differentiation under the integral on the finite
intervals and Lemma~\ref{ue:regularized-tail} on the last one.
Thus for small $\delta\ge0$ we obtain by the implicit function
theorem $y_{\rm en}$ and $q$ depending smoothly on $\delta$
in $\mathbb R\times C_Z^4$, with $q(1)=1$. Once $y_{\rm en}$
is fixed we have only the unknown $q(Z)$ at $Z$. Since
$\partial_r p$ remains positive, the scalar implicit function
theorem gives all the higher derivatives in $Z$.
By continuity we may decrease \(\delta_0\) so that \(y_{\rm en}(\delta)\ge Y\), \(A_{\rm en}(\delta)\asymp P_*\), and \(\|q(\delta,\cdot)-q(0,\cdot)\|_{C_Z^4}\le\mu^4/2\) on \([0,\delta_0]\).
\end{proof}

\subsection{The terminal axial and mixed moments}\label{app:terminal-control}
\begin{proof}[Proof of Proposition~\ref{middle:terminal-control}]
By \eqref{connection:eq25}, \(W'=\ell_AW\) and \(A'/A=-1/2-\ell_A\), one has \(\partial_y[2RA(\bar U_0^z+E)]=RA\bar U_0^z\). Since \(\bar U_0^z+E=0\) at \(y=0\), integrating from zero gives \(G=\bar U_0^z+E\). Hence by the moment equations
\begin{equation}\label{connection:eq26}
 G'=\ell_A G-E/2,\quad \bar U_0^z=G-E,\quad
 K'+(1/2-2\ell_A)K=\bar U^\theta\bar U_0^z,
 \quad G(0)=K(0)=0.
\end{equation}
For the reference velocity we therefore have
\begin{equation}\label{connection:eq27}
 M_0^z=2RAG,\quad
 M_0^{\theta z}=R\sqrt{2R}A^2K,\quad
 \frac{2\partial_y(A\bar U_0^z)}{A}=-G+2\ell_A E-2E'.
\end{equation}

To solve for \(f\), set
\begin{equation}\label{connection:eq29}
 \begin{gathered}
 k_1=W^{-1},\qquad k_2=-\frac1{2W(y)}\int_y^{\mu^{-1/2}}
   \frac{\bar U^\theta(t)e^{t/2}}{W(t)}\,dt
   -\frac{\bar U^\theta(y)e^{y/2}}{W(y)^2},\\
 \int_0^{\mu^{-1/2}}Qk_1f\,dy=-2,\qquad
 \int_0^{\mu^{-1/2}}Qk_2f\,dy=2e^{1/(2\sqrt\mu)}/W_1.
 \end{gathered}
\end{equation}
Integrating \eqref{connection:eq26} and changing the order of integration, we see that the last two equations are precisely \eqref{connection:eq28}.
Write \(q_\mu=\mu/(1-\mu)\) in the next calculation and define
\begin{equation}\label{connection:eq30}
 \begin{aligned}
 C_\theta&=\int_0^{\mu^{-1/2}}\bar U^\theta(t)e^{t/2}/W(t)\,dt,\\
 \widehat k_2&=k_2+(C_\theta/2)k_1
   =\frac1{2W(y)}\int_0^y\frac{\bar U^\theta(t)e^{t/2}}{W(t)}\,dt
     -\frac{\bar U^\theta(y)e^{y/2}}{W(y)^2}.
 \end{aligned}
\end{equation}
After this change of rows, we obtain
\begin{equation}\label{connection:eq31}
 L_1=\frac{Qk_1}{q_\mu},\qquad
 L_2=\frac{(1-2\mu)Q}{2\mu q q_\mu}
    \left(\widehat k_2+\frac{q}{1-2\mu}k_1\right).
\end{equation}

We now verify the choice of \(\gamma\) in \eqref{connection:eq21} used in estimating the Gram matrix. Since \((1-\chi_\theta(1/4))/\chi_\theta(1/4)=e^{55/36}>4\) and \(\chi_\theta\) is decreasing, one has \(\chi_\theta\le1/5\) on \([1/4,1]\).
At \(\gamma=\mu=0\) we have \(I\ge9/17>13/25\). Hence by dominated convergence we can take \(I_*=13/25\) by first fixing \(\gamma>0\) small and then taking \(\mu\) small. Note also that \(Q-\mu/(1-\mu)\) is flat at zero and \(e^{\gamma/(1-s)^2}Q\) extends smoothly to \(s=1\) with a positive value there.

To see that \(Q\) first increases and then decreases, with only one maximum, we divide \(\partial_s\log Q\) by \(|\chi_\theta'|>0\) for \(0<s<1\). We obtain
\[
 \frac{3}{\mu/(1-\mu)+3(1-\chi_\theta)}-\frac{\gamma}{(1-s)^2}
   -\frac{2\gamma(1-\chi_\theta)}{|\chi_\theta'|(1-s)^3}.
\]
The displayed expression is strictly decreasing, with opposite endpoint
signs, because
\[
 \frac{1-\chi_\theta}{|\chi_\theta'|(1-s)^3}=\frac{s^3}{2\chi_\theta[s^3+(1-s)^3/64]}
\]
is increasing. All fixed derivatives of \(Q\) are bounded uniformly for
small \(\mu\).

On every fixed \(y\) window, \(Q-q_\mu\), \(W-e^{\mu y}\) and
\(\bar U^\theta-q\) are \(O(e^{-c/\mu})\), with every
fixed derivative. For the constant values \(Q=q_\mu\) and
\(\bar U^\theta=q\), direct integration gives
\begin{equation}\label{connection:eq32}
 \widehat k_2=\frac{2\mu q}{1-2\mu}e^{(1/2-2\mu)y}
             -\frac{q}{1-2\mu}e^{-\mu y}.
\end{equation}
Letting \(\mu\to0\), we have \(L_1\to1\) and \(L_2\to e^{y/2}\) on \([1,2]\). Since \(1,e^{y/2}\) are linearly independent there, one obtains uniformly in \(Z\) for small \(\mu\)
\begin{equation}\label{connection:eq33}
 \int_0^{\mu^{-1/2}}e^{-y-y^{-2}}|v_1L_1+v_2L_2|^2\,dy
 \ge c(|v_1|^2+|v_2|^2).
\end{equation}

The transformed targets are
\begin{equation}\label{connection:eq34}
 -\frac{2}{q_\mu},\qquad
 \frac{1-2\mu}{2\mu q q_\mu}
 \left[\frac{2e^{1/(2\sqrt\mu)}}{W_1}
    -C_\theta-\frac{2q}{1-2\mu}\right].
\end{equation}
Since \(W\ge1-\mu\), the two right hand sides and their derivatives of any fixed order in \(q\) are bounded by \(C\mu^{-2}e^{1/(2\sqrt\mu)}\). Put $l_i=e^{-y-y^{-2}}L_i$. For any $f$ satisfying the two
equations take $c_1,c_2$ such that
$g=f-c_1l_1-c_2l_2$ is orthogonal to $l_1,l_2$.
In fact $(g,l_i)=\int gL_i\,dy=0$. Thus we can drop $g$
without changing either of the prescribed integrals, decreasing
$\|f\|^2$ by $\|g\|^2$. It follows that for the minimum we have
$f=c_1l_1+c_2l_2$, where the matrix for $c_1,c_2$ is
$((l_i,l_j))_{i,j=1,2}$, invertible by \eqref{connection:eq33}.

Note that in $l_i/Q$ the $Q$ cancels by \eqref{connection:eq31}.
In particular the integral in \eqref{connection:eq30} occurs
with the factor $e^{-y}$ and
\[
 e^{-y}\int_0^y e^{t/2}\,dt\le2e^{-y/2}.
\]
Thus $l_i/Q$ and the entries of the matrix are bounded by
powers of $\mu^{-1}$ also after any fixed number of
differentiations. For the inverse we use \eqref{connection:eq33}
after each differentiation. Dividing by $W_1$,
we get for $e_{\rm mid}=f/W_1$
\begin{equation}\label{connection:eq35}
 \left\|\frac{e_{\mathrm{mid}}}{Q}\right\|_{C^m_{y,q}}
   \le C_m\mu^{-C_m}e^{-(I_*-1/2)/\sqrt\mu}.
\end{equation}
So far $1/2\le q\le3$ is a number. On replacing it by $q(Z)$ we can
take any fixed number of derivatives in $y$ and up to four in $Z$ by
Proposition~\ref{middle:pressure-matching}. For $j>4$ we allow the
constant to depend also on $\|q\|_{C_Z^j}$.

Note that $l_i/Q$ is smooth at the right endpoint and flat at zero
because of $e^{-y^{-2}}$. Hence $E/Q^2$ is smooth up to both ends. Both \(f\) and \(E\) are analytic on
\((0,\mu^{-1/2})\) and flat at both endpoints. The control \(f\) and hence \(\bar U_0^z\) depend
smoothly on \(q\). At \(y=0\), the zero initial data in \eqref{connection:eq26}
and the flatness of \(E\) give flatness of \(G,K,\bar U_0^z\). At \(y=\mu^{-1/2}\),
\(E,\ell_A,\bar U^\theta-1\) are flat, so \eqref{connection:eq26} and \eqref{connection:eq28}
give flatness of \(G-1,K-2,\bar U_0^z-1\).

For \(y\le t\), \eqref{connection:eq22} gives \(W(y)/W(t)\le C\). At an interior maximum
of \(W\), one has \(\ell_A=0\) and \(Q\le C\sqrt\mu\), so
\(W/W_1\le1+C\sqrt\mu\). Backward integration gives
\begin{equation}\label{connection:eq36}
 \begin{gathered}
 G=W/W_1+\frac W2\int_y^{\mu^{-1/2}}E(t)/W(t)\,dt,
 \qquad -G+2\ell_A E-2E'=-W/W_1+O_M(\mu^M),\\
 \frac{|\partial_Z^jG|}{Q}=O_M(\mu^M)\quad(1\le j\le4).
 \end{gathered}
\end{equation}
For the last inequality we use \eqref{connection:eq35}. Before the maximum of \(Q\) we have \(Q\ge q_\mu\), and after the maximum \(Q(t)\le Q(y)\) for \(t\ge y\). The proof also gives the last inequality with \(\partial_q^j\) in place of \(\partial_Z^j\) for any fixed \(j\ge1\). Here \(M\) is arbitrary.
\end{proof}

\subsection{Energy matching}\label{app:energy-matching}
\begin{proof}[Proof of Proposition~\ref{middle:energy-matching}]
On the descent interval write \(y=\log(R/R_{\rm en})\). Since $A'/A=-1/2-\mu$
for $1/\log(1/\mu)\le y\le1/\mu$, $e^{2\mu y}RA^2$ is constant
there. Evaluating at $1/\mu$ and using Proposition~\ref{middle:descent-existence}
on the short interval near zero, we have
\[
 e^2R_\theta A_\theta^2=(1+o(1))R_{\rm en}A_{\rm en}^2,\qquad
 RA^2=R_\theta A_\theta^2e^{2-2\mu y}\quad\text{for }y\ge1/\log(1/\mu).
\]

\smallskip\noindent\emph{At the pole.}
We first put $z_{\rm en}=0$. Since the two integrations are in opposite
directions, on subtracting the moments we have just one integral
from $5$ to $R_{\rm ex}$. Namely by \eqref{pr:moments} and
\eqref{ue:right-moments},
\[
 M^{z\theta}(R_\theta,Z)-M_{\leftarrow}^{z\theta}(R_\theta,Z)=
 M_5^{z\theta}+\int_5^{R_{\rm ex}}\big[(U^z)^2-\tfrac12(U^\theta)^2\big]\,dR
       +\epsilon_{\rm em}\mathcal J_{\rm ex}^\theta(R_{\rm ex},Z).
\]
Write $\epsilon_{\rm em}=\delta\widehat\epsilon_{\rm em}$, taking
$\delta\mathcal J_{\rm ex}^\theta$ at $\delta=0$ as in
Lemma~\ref{ue:regularized-tail}. Put \(\mathcal E_h=R_{\rm ex}[U_{\rm ex}^\theta(R_{\rm ex},1)]^2\).
On \([R_\theta,R_{\rm ex}]\), \(q\) and hence \(\bar U_0^z\) are independent of \(\widehat\epsilon_{\rm em}\).
By \eqref{connection:eq56}, \(U^\theta\) is also independent of \(\widehat\epsilon_{\rm em}\), and the prefactor \(\beta\) gives
\[
 U^z=\sqrt{1+\delta\widehat\epsilon_{\rm em}}\,V,\qquad
 V=\left.U^z\right|_{\widehat\epsilon_{\rm em}=0}.
\]
At \(Z=1\), the exterior term is \(\widehat\epsilon_{\rm em}\mathcal E_h/2\). Thus \(M^{z\theta}(R_\theta,1)\) is independent of \(\widehat\epsilon_{\rm em}\), while
\[
 M_{\leftarrow}^{z\theta}(R_\theta,1)
 =\left.M_{\leftarrow}^{z\theta}(R_\theta,1)\right|_{\widehat\epsilon_{\rm em}=0}
 -\widehat\epsilon_{\rm em} S_\delta,\qquad
 S_\delta=\frac{\mathcal E_h}{2}+\delta\int_{R_\theta}^{R_{\mathrm{ex}}}V(R,1)^2\,dR>0.
\]

At $\delta=0$ the angular energy on $[R_{\mathrm{en}},R_\theta]$ is
\[
-\frac{1}{2}\int^{R_{\theta}}_{R_{\mathrm{en}}}\,A^2\,dR=-\frac{e^2-1}{4\mu}R_\theta A_\theta^2+O(R_\theta A_\theta^2),
\]
whereas growth contributes \(O(R_{\rm en}A_{\rm en}^2)\) and the axial energy before the terminal interval is \(O(R_{\rm en})\).
On \([R_\theta,R_{\rm ex}]\) we have \((U^\theta,U^z)=A(\bar U^\theta,\bar U_0^z/\sqrt2)\) at \(\delta=0\).
Both shape factors are bounded by \eqref{connection:eq56} and \eqref{connection:eq35}--\eqref{connection:eq36}.
Since \(RA^2=R_\theta A_\theta^2/W^2\), \(W\ge1-\mu\), and the logarithmic length is \(\mu^{-1/2}\), the finite terminal energy is \(O(R_\theta A_\theta^2/\sqrt\mu)\).
Thus at \(\delta=0\),
\[
 \left.M_{\leftarrow}^{z\theta}(R_\theta,1)\right|_{\widehat\epsilon_{\rm em}=0}
 -\left.M^{z\theta}(R_\theta,1)\right|_{z_{\rm en}=0}
 \asymp R_\theta A_\theta^2/\mu.
\]
Solving the equation at \(Z=1\) for \(\widehat\epsilon_{\rm em}\), we obtain
\begin{equation}\label{middle:pole-energy-parameter}
 \widehat\epsilon_{\rm em}(\delta)=
 \frac{\left.M_{\leftarrow}^{z\theta}(R_\theta,1)\right|_{\widehat\epsilon_{\rm em}=0}
 -\left.M^{z\theta}(R_\theta,1)\right|_{z_{\rm en}=0}
 -e^2R_\theta A_\theta^2/\sqrt\mu}{S_\delta}>0.
\end{equation}
At \(\delta=0\) the numerator is positive. By continuity it remains positive for all sufficiently small \(\delta\ge0\), and
\[
 \widehat\epsilon_{\rm em}(\delta)\asymp R_\theta A_\theta^2/(\mu\mathcal E_h).
\]
We decrease \(\delta>0\), if necessary, so that \(\epsilon_{\rm em}=\delta\widehat\epsilon_{\rm em}(\delta)\) lies in the prescribed interval. This fixes \(\beta=\sqrt{(1+\epsilon_{\rm em})/2}\) in \eqref{connection:eq56}.

\smallskip\noindent\emph{At each latitude.}
We keep \eqref{middle:pole-energy-parameter} fixed as $Z$ varies.
Multiplying \eqref{middle:energy-quadratic} by
$\mu/(e^2R_\theta A_\theta^2)$ we have
\[
 b_\mu z_{\mathrm{en}}^2+2a_\mu(Z)z_{\mathrm{en}}=T_\delta(Z),\qquad
 T_\delta(Z)=\frac{\mu}{e^2R_\theta A_\theta^2}
 \left[M_{\leftarrow}^{z\theta}(R_\theta,Z)-\left.M^{z\theta}(R_\theta,Z)\right|_{z_{\rm en}=0}\right].
\]
Indeed, substituting the corrected axial velocity in \((U^z)^2\) on the descent interval and collecting the two terms containing \(z_{\rm en}\), one obtains
\begin{equation}\label{vfour:4.18}
\begin{gathered}
M^{z\theta}(R_\theta,Z)-\left.M^{z\theta}(R_\theta,Z)\right|_{z_{\rm en}=0}
=\frac{e^2R_\theta A_\theta^2}{\mu}[b_{\mu}z^2_{\mathrm{en}}+2a_{\mu}(Z)z_{\mathrm{en}}], \\
b_{\mu}=\frac{\mu}{e^2R_\theta A_\theta^2}\int^{R_{\theta}}_{R_{\mathrm{en}}}\,\psi^2_{\mathrm{en}}\,dR\longrightarrow b_0=\frac{1}{16}\int^1_0e^{-2s}\varphi^2\,ds>\frac{1}{256}, \\
a_{\mu}(Z)=\frac{\mu U_5^z(Z)}{e^2R_\theta A_\theta^2}\int^{R_{\theta}}_{R_{\mathrm{en}}}\,\nu_{\mathrm{en}}\psi_{\mathrm{en}}\,dR=O_{C^3_Z,N}(\mu^N).
\end{gathered}
\end{equation}

To estimate the product of \(\psi_{\rm en}/A\) and \(\nu_{\rm en}\), we split the interval in \(y=\log(R/R_{\rm en})\) at \(\mu^{-1/4}\). For \(y\le\mu^{-1/4}\), \(\mu y\le\mu^{3/4}\). Hence by the flatness of \(\varphi\) at zero and the formula in Proposition~\ref{middle:descent-existence}, \(\partial_y^m(\psi_{\rm en}/A)=O_{m,N}(\mu^N)\). For \(y\ge\mu^{-1/4}\) we have \(\ell_A=\mu\), and the Gaussian decay of \(\nu_\infty\) gives \(\partial_y^m\nu_{\rm en}=O_{m,N}(\mu^N)\).
For the axial profile, $(1+y)|\nu'_{\mathrm{en}}|\le\eta+O_N(\mu^N)$ by \eqref{vfour:4.12},
the flatness of $1-\chi_{\mathrm{en}}$ at zero and the Gaussian decay of $\nu_\infty$.
The limit for $b_\mu$ follows from the energy calculation in Proposition~\ref{middle:descent-existence}. For $a_\mu$ note that for each fixed $m$,
$|\partial_y^m\Phi|\le C_{m,N}\mu^N(1+y)^N$ by flatness at zero.
In estimating $a_\mu$, a factor $\mu^{-l}|\log\mu|^j$
thus gives at most
\[
 C_N\mu^{N-l}|\log\mu|^j
 \int_0^\infty e^{y/2}(1+y)^N\nu_\infty(y)\,dy .
\]
The integral is finite for every $N$. Thus for a bound
$O(\mu^M)$ we need only take $N>M+l$. The same estimate holds after differentiation in $Z$,
using the corresponding derivatives of the data.

Let us subtract $T_0(1)=\sqrt\mu$ from $T_0(Z)$. We shall compare first the energies at $Z$ and $1$ with
$q$ replaced by its even part divided by its value at $1$. For this
purpose put
\begin{equation}\label{middle:even-shape}
 q_0(Z)=\frac{q(Z)+q(-Z)}{q(1)+q(-1)} .
\end{equation}
Here we have divided by $q(1)+q(-1)$ so that
$q_0(1)=q(1)=1$. By Proposition~\ref{middle:pressure-matching},
$|q(-1)-q(1)|\le C\varepsilon_{\rm ent}$, whence
$q(1)+q(-1)=2+O(\varepsilon_{\rm ent})$. Since $2/(1+Z^2)$ is even,
we have
\[
 \|q-q_0\|_{C_Z^3}
 +\left\|q_0-\frac2{1+Z^2}\right\|_{C_Z^3}
 \le C\varepsilon_{\rm ent}.
\]
For the first derivative of the last difference we gain
a factor $|Z|$ on integrating its second derivative from
$0$ to $Z$.
Thus $q_0'(Z)=-4Z/(1+Z^2)^2+O(\varepsilon_{\rm ent}Z)
\le-cZ$ for $Z\ge0$. In particular $q_0\ge q_0(1)=1$.

Let us calculate the change in the angular integral from
$R_\theta$ to $R_{\rm ex}$ on replacing $1$ by $q$. Put
$y=\log(R/R_\theta)$. By \eqref{connection:eq22},
$A^2\,dR=S\,dy$ with $S=R_\theta A_\theta^2/W^2$. Thus the
change is
\[
 \mathcal F(q)=\int_0^{\mu^{-1/2}}S
 \{q^{2\chi_\theta}(1+b\log q)^2-1\}\,dy,\qquad
 b=(1+Q)\partial_y\chi_\theta .
\]
For $1\le q\le3$ we have
\[
 \partial_{\log q}(\bar U^\theta)^2
 =2q^{2\chi_\theta}(1+b\log q)
       [\chi_\theta(1+b\log q)+b].
\]
In all the terms but $2\chi_\theta q^{2\chi_\theta}$ there is
at least one $b$. Their integrals in absolute value are bounded by
$CS(0)\int_0^{\mu^{-1/2}}(-\partial_y\chi_\theta)\,dy=CS(0)$.
For the integral of $2S\chi_\theta q^{2\chi_\theta}$ we need
only go up to $y=c/\sqrt{\mu\log(1/\sqrt\mu)}$. Taking $c$ small, we see from
the formula for the cutoff that up to this point
$1-\chi_\theta\le\mu^4$. Hence $Q=q_\mu+O(\mu^4)$ and $S\ge c_1S(0)$.
It follows that
\[
 \partial_{\log q}\mathcal F(q)\ge \frac{cS(0)}{\sqrt{\mu\log(1/\sqrt\mu)}}-CS(0)>0.
\]
Thus $\mathcal F(q_0(Z))\ge\mathcal F(1)=0$ and is nonincreasing
for $Z\ge0$.

For $1/2\le q\le3$, $\mathcal F$ and its derivatives of any fixed
order are $O(R_\theta A_\theta^2/\sqrt\mu)$. For the axial integral
we use the independence of $W/W_1$ of $q$. Indeed every positive
order derivative falls on $\bar U_0^z-W/W_1$ when we differentiate
$\bar U_0^z$. In each term of $\partial_q^j(\bar U_0^z)^2$, $j\ge1$,
at least one of the two factors is differentiated. By \eqref{connection:eq35} and \eqref{connection:eq36},
for $i\ge1$, one immediately has
\[
 |\bar U_0^z|\le C,\qquad
 |\partial_q^i\bar U_0^z|\le C_{i,N}\mu^N
\]
for every $N$. Since $S\le CR_\theta A_\theta^2$, we have for $j\ge1$
\[
 \left|\partial_q^j\int_0^{1/\sqrt\mu}
 S(\beta\bar U_0^z)^2\,dy\right|
 \le C_{j,N}R_\theta A_\theta^2\mu^{N-1/2}.
\]
We can take $N>M+1/2$.
Thus in $T_0$ the error on replacing $q$ by $q_0$ from
$R_\theta$ on is bounded in $C_Z^3$ by
\[
 C\frac{\mu}{e^2R_\theta A_\theta^2}
 \frac{R_\theta A_\theta^2}{\sqrt\mu}\|q-q_0\|_{C_Z^3}
 \le C\mu^{9/2}.
\]

For $5\le R\le R_\theta$ put
\[
 U^\theta_{\rm comp}(R,Z)=q_0(Z)
 \begin{cases}
 U_5^\theta(1)(R/5)^{1/10},&5\le R\le R_{\rm en},\\
 A,&R_{\rm en}\le R\le R_\theta .
 \end{cases}
\]
From $R_\theta$ on take the terminal profile with $q=q_0$
and then the exterior. We define $z_0>0$ by
\begin{equation}\label{middle:even-energy-profile}
b_{\mu}z_0(Z)^2=\sqrt{\mu}+\frac{\mu}{2e^2R_\theta A_\theta^2}\int^{\infty}_{5}\{[U^{\theta}_{\mathrm{comp}}(R,Z)]^2-[U^{\theta}_{\mathrm{comp}}(R,1)]^2\}\,dR.
\end{equation}
Since $q_0(1)=1$, up to $R_\theta$ the integrand is
$(q_0^2-1)U^\theta_{\rm comp}(R,1)^2$. From $R_\theta$ on
the integral is just $\mathcal F(q_0)$, the exterior being
independent of $q$ at $\delta=0$. The coefficient of $q_0^2-1$
from $5$ to $R_{\rm en}$ is $O(\mu)$. From $R_{\rm en}$ to
$R_\theta$ it is, by the formula for $RA^2$,
\[
 \frac{\mu}{2e^2R_\theta A_\theta^2}
 \int_0^{1/\mu}RA^2\,dy
 =\frac\mu2\int_0^{1/\mu}e^{-2\mu y}\,dy+O(\mu)
 =\frac{1-e^{-2}}4+O(\mu).
\]
Now $q_0'\le0$ for $Z\ge0$, $|q_0'|\le C|Z|$ and
$\partial_q\mathcal F>0$ for $1\le q\le3$. Using also the
bounds through order three for $\mathcal F$, we obtain
\begin{equation}\label{middle:even-energy-bounds}
\begin{gathered}
b_{\mu}z^2_0\ge\sqrt{\mu},\qquad z'_0\le0 (Z\ge0),\qquad|\partial_Z(b_{\mu}z^2_0)|\le C|Z|, \\
\bigg\Vert b_{\mu}z^2_0-\frac{1-e^{-2}}{4}(q^2_0-1)\bigg\Vert_{C^3_Z}\le C\sqrt{\mu}.
\end{gathered}
\end{equation}

The preparation contribution alone is $[(1-e^{-2})/4+O(\mu)](q^2_0-1)$, so $z_0$ is bounded below on
$|Z|\le1/2$. The axial energy preceding the terminal interval is $O(R_{\mathrm{en}})$ and $R_\theta A_\theta^2\asymp R_{\mathrm{en}}A_{\mathrm{en}}^2$, so its
normalized size is $O(\mu A_{\mathrm{en}}^{-2} )=O(\mu^{3/2})$. By \eqref{middle:growth-convolution} with \(2C\), the growth contribution to the angular-energy error is \(O_{C^4_Z,n}(R_{\rm en}A_{\rm en}^2y_{\rm en}^{-n})\), with normalized size $O(\mu y_{\mathrm{en}}^{-n} )$. Replacing
$q$ by $q_0$ gives errors $O(\varepsilon_{\rm ent})$ on the preparation and $O(\sqrt{\mu}\varepsilon_{\rm ent})$ on the terminal interval. We have already estimated the last interval, where the change of
axial energy with $q$ is $O_N(R_\theta A_\theta^2\mu^N)$.
For $C_*$ sufficiently large the finite terms at $5$ satisfy the
same bound. Adding, we have
\[
\Vert T_0-b_{\mu}z^2_0\Vert_{C^3_Z}\le C\mu^{3/2}.
\]
Fixing $\mu$ small and then taking $\delta$ small we obtain by continuity
\[
 \|T_\delta-T_0\|_{C^3_Z}<\mu^{3/2},\qquad T_\delta(Z)\ge\tfrac12\sqrt\mu.
\]
Since the product of the two roots is $-T_\delta/b_\mu<0$, we take
\begin{equation}\label{vfour:4.19}
z_{\rm en}(Z)=\frac{-a_\mu(Z)+\sqrt{a_\mu(Z)^2+b_\mu T_\delta(Z)}}{b_\mu}.
\end{equation}
This root is smooth in $Z,\delta$.

Subtracting the equation for $z_0$, we have
\[
 b_\mu(z_{\rm en}-z_0)(z_{\rm en}+z_0)
      =T_\delta-b_\mu z_0^2-2a_\mu z_{\rm en}.
\]
The right hand side is $O(\mu^{3/2})$ since $a_\mu$ and $a_\mu'$
are $O_N(\mu^N)$ by \eqref{vfour:4.18}. On $|Z|\le1/2$ we have
$z_{\rm en}+z_0\ge c$. Elsewhere we have only
$z_{\rm en}+z_0\ge c\mu^{1/4}$. In differentiating we use
$|z_0'|\le C\mu^{-1/4}$ and
$b_\mu z_{\rm en}+a_\mu=\sqrt{a_\mu^2+b_\mu T_\delta}\ge c\mu^{1/4}$.
Hence
\begin{equation}\label{middle:energy-root-comparison}
\begin{aligned}
 \|z_{\rm en}-z_0\|_{C^1(|Z|\le1/2)}&\le C\mu^{3/2},\\
 |z_{\rm en}-z_0|\le C\mu^{5/4},\qquad |z'_{\rm en}-z'_0|&\le C\mu^{3/4}\qquad(1/2<|Z|\le1).
\end{aligned}
\end{equation}
Also by \eqref{middle:even-energy-bounds},
\begin{equation}\label{middle:energy-cone-constant}
 \sup_{|Z|\le1}\frac{z_0^2}{q_0^2}\le42+o(1).
\end{equation}
Indeed $1-q_0^{-2}\le3/4+O(\mu^4)$ and
$3(1-e^{-2})/(16b_0)<42$ since $b_0>1/256$.
Finally $q_0^2-1\asymp1-Z^2$, so by comparison with $b_\mu z_0^2$
and the lower bound $\sqrt\mu/2$ we have
$T_\delta\asymp\sqrt\mu+1-Z^2$. This gives the estimate for $z_{\rm en}$
by \eqref{vfour:4.18} and \eqref{vfour:4.19}. On the descent interval $U^\theta=Aq(Z)$. Since \(q(Z)\) is independent of \(R\), the two identities in \eqref{middle:energy-primitives} show that neither \(M^z\) nor \(M^{\theta z}\) at \(R_\theta\) changes under this correction for any such \(\delta\).
\end{proof}

\subsection{Moment defects at \texorpdfstring{\(R_\theta\)}{R theta} and their correction}\label{app:moment-defects}
\begin{proof}[Proof of Proposition~\ref{middle:moment-defects}]
At \(\delta=0\), \eqref{growth:velocity-ansatz} and \eqref{middle:growth-convolution} give the incoming values at \(R_{\rm en}\),
\begin{equation}\label{middle:growth-exit-moments}
\frac{(M^{\theta},M^{\theta z})}{R_{\mathrm{en}}\sqrt{2R_{\mathrm{en}}}A_{\mathrm{en}}q}=\frac{5}{8}(1,U_5^z)+O_{C^4_Z,n}(y_{\mathrm{en}}^{-n} ),\qquad\frac{M^z}{R_{\mathrm{en}}}=U_5^z+O_{C^4_Z}(e^{-y_{\mathrm{en}}}).
\end{equation}
Here the terms at $5$ are exponentially small in $y_{\rm en}$ after
division. From $R_{\rm en}$ on put $y=\log(R/R_{\rm en})$. We may
omit $z_{\rm en}\psi_{\rm en}$ since its contributions to $M^z$
and $M^{\theta z}$ vanish at $R_\theta$. By \eqref{pr:moments} we have
\[
 (\partial_y+1-\ell_A)\frac{(M^\theta,M^{\theta z})}{R\sqrt{2R}Aq}
     =(1,\nu_{\rm en}U_5^z),\qquad
 (\partial_y+1)\frac{M^z}{R}=\nu_{\rm en}U_5^z .
\]
Let $y_0=1/\log(1/\mu)$. For $y\ge y_0$ we have $\ell_A=\mu$.
Subtract $1/(1-\mu)$ from the angular quotient.
The difference at $y$ is $e^{-(1-\mu)(y-y_0)}$ times that at $y_0$. Both remaining equations have right hand side
$\nu_{\rm en}U_5^z$. In writing them as
$\partial_y V+aV=\nu_{\rm en}U_5^z$ we take
\[
 (V,a)=\left(\frac{M^z}{R},1\right)
 \quad\hbox{or}\quad
 \left(\frac{M^{\theta z}}{R\sqrt{2R}Aq},1-\mu\right).
\] Then
\[
 e^{ay}V(y)-e^{ay_0}V(y_0)
 =U_5^z\int_{y_0}^y e^{at}\nu_{\rm en}(t)\,dt .
\]
In either case the integral is at most
$\int_0^\infty e^t\nu_\infty(t)\,dt$. At $R_\theta$ we have
$y=1/\mu$, so that $e^{-ay}\le e\,e^{-1/\mu}$. Thus, up to
$O_{C_Z^3}(\mu^{-C}e^{-1/\mu})$, the normalized angular
moment is $1/(1-\mu)$ and the other two are zero. This
holds also on restoring $z_{\rm en}\psi_{\rm en}$ by
\eqref{middle:energy-primitives}. Dividing the last two moment errors by $A_{\theta}$ and using $A_{\theta}\ge A_{\mathrm{en}}e^{-1/(2\mu)-1}$, we obtain
\begin{equation}\label{middle:forward-exit-moments}
\left\|\frac{M^\theta}{R_\theta\sqrt{2R_\theta}A_{\theta}q}-(1-\mu)^{-1}\right\|_{C^3_Z}+\left\|\frac{M^z}{R_\theta A_{\theta}}\right\|_{C^3_Z}+\left\|\frac{M^{\theta z}}{R_\theta\sqrt{2R_\theta}A_{\theta}^2}\right\|_{C^3_Z}\le C\mu^{-C}e^{-c/\mu}.
\end{equation}

For the moments integrated backward from \eqref{ue:right-moments}, at \(\delta=0\) we have \(\beta=1/\sqrt2\) and
\begin{equation}\label{connection:eq38}
 M_{\leftarrow}^\theta=M_0^\theta+\sqrt2 h_\infty(1-Z^2),\qquad M_{\leftarrow}^z=2\beta RAG+Z,
 \qquad M_{\leftarrow}^{\theta z}=\beta R\sqrt{2R}A^2K.
\end{equation}
Evaluating at $R_\theta$ gives
\begin{equation}\label{connection:eq57}
 \frac{M_{\leftarrow}^\theta(R_\theta)}{R_\theta\sqrt{2R_\theta}A_{\theta}q}
 =\frac1{1-\mu}+O(R_\theta^{-1}),\qquad
 \frac{M_{\leftarrow}^z(R_\theta)}{R_\theta A_{\theta}}=\frac{Z}{R_\theta A_{\theta}},\qquad
 \frac{M_{\leftarrow}^{\theta z}(R_\theta)}{R_\theta\sqrt{2R_\theta}A_{\theta}^2}=0.
\end{equation}
For \(\delta>0\) we have an additional error \(O(C_\mu\delta)\) in these estimates. For the pressure and energy moments, integrating from the right, we obtain
\begin{equation}\label{connection:eq58}
 \begin{aligned}
 M_{\leftarrow}^p(R_\theta)&=P_{\rm ex}(R_{\rm ex},Z)-P_0-\int_{R_\theta}^{R_{\mathrm{ex}}}
   \frac{(U^\theta)^2}{2R}\,dR,\\
 M_{\leftarrow}^{z\theta}(R_\theta)&=-\epsilon_{\mathrm{em}}\mathcal J_{\mathrm{ex}}^\theta(R_{\mathrm{ex}},Z)
  -\int_{R_\theta}^{R_{\mathrm{ex}}}[(U^z)^2-\tfrac12(U^\theta)^2]\,dR.
 \end{aligned}
\end{equation}
These equal \(M^p(R_\theta)\) and \(M^{z\theta}(R_\theta)\) by Propositions~\ref{middle:pressure-matching} and~\ref{middle:energy-matching}, respectively.

\smallskip\noindent\emph{Correction on $I_0$.}
On $I_0$ put $y=\log(R/R_\theta)$. At $\delta=0$ we have
$(U^\theta,U^z)/A_\theta=(qe^{-(1/2+\mu)y},0)+O_{C_Z^3,M}(\mu^M)$
for every fixed $M$. Let us vary first $U^\theta$ and then $U^z$ in
\eqref{pr:moments}, taking $A_\theta$ as unit for both variations.
Since $dR=R_\theta e^y\,dy$, after division as in
\eqref{connection:eq59} we have, apart from the above errors,
\begin{equation}\label{connection:eq60}
 \begin{aligned}
 M^\theta,\ M^{z\theta},\ M^p&\qquad
 e^{3y/2},\quad -qe^{(1/2-\mu)y},\quad qe^{-(1/2+\mu)y},\\
 M^z,\ M^{\theta z}&\qquad e^y,\quad qe^{(1-\mu)y}.
 \end{aligned}
\end{equation}
Write $r_1,\ldots,r_5$ for the full rows in this order.
As in Lemma~\ref{rp:local-correction}, take $A_\theta\chi r_j$
for the $j$-th variation, where $\chi$ is smooth, nonnegative,
supported in the interior of the $y$ interval and positive
on a subinterval. We have to estimate the inverse of
\[
 A_0=\left(\int\chi r_i\cdot r_j\,dy\right)_{1\le i,j\le5}.
\]
In the last line of \eqref{connection:eq60}, on putting
$\mu=0$ we get $e^y$ twice after division of the last row
by $q$. Let us take the difference before putting $\mu=0$.
We have
\[
 \frac{r_4-r_5/q}{\mu}
 =\left(0,e^y\frac{1-e^{-\mu y}}{\mu}\right)+O_M(\mu^{M-1})
 \longrightarrow (0,ye^y).
\]
Denote by $T$ the change from $r_1,\ldots,r_5$ to
$r_1,-r_2/q,r_3/q,r_4,(r_4-r_5/q)/\mu$. The two components
of a linear combination of the limiting rows are
\[
 c_1e^{3y/2}+c_2e^{y/2}+c_3e^{-y/2},\qquad
 (c_4+c_5y)e^y .
\]
Multiplying the first component by $e^{y/2}$ and the
second by $e^{-y}$ we have a polynomial of degree at most
two in $e^y$ and one of degree at most one in $y$. If the
integral of the squared length against $\chi$ is zero, both
polynomials vanish on an interval. Hence $c_1=\cdots=c_5=0$.
Since the convergence to these rows is uniform in
$1/2\le q\le3$, we obtain $TA_0T^t\ge cI$ for small $\mu$.
Since $|T|\le C/\mu$, taking $v=T^tu$ gives
\[
 v^tA_0v\ge c|u|^2\ge c'\mu^2|v|^2.
\]
Thus $\|A_0^{-1}\|_\infty\le C\mu^{-2}$. For each of the
first three derivatives in $Z$ we have at most one more
factor $A_0^{-1}$ by
$\partial_Z A_0^{-1}=-A_0^{-1}(\partial_Z A_0)A_0^{-1}$.
Since $\|A_0\|_{C_Z^3}\le C$, we obtain
$\|A_0^{-1}\|_{C_Z^3}\le C\mu^{-8}$. The quadratic terms
are bounded in $C_Z^3$. Thus for errors at most $\xi=c\mu^{16}$
we can apply Lemma~\ref{pr:quadratic} by taking $c$ small, and
the coefficients are bounded by $C\mu^{-8}\xi\le C\mu^8$.

We first take $\mu$ small so that the exponential errors in
\eqref{middle:forward-exit-moments} and \eqref{connection:eq57}
are together less than $\xi/4$. With $1/\sqrt\mu$ now fixed,
we increase the radius parameter and then take $\delta>0$ small
to make the sum of all the errors less than $\xi/2$. We retain
the lower bound for $A_0$ by continuity, decreasing $c'$ if necessary.
We note for use after \eqref{connection:eq73} that on $0\le y\le2$
we have $R\asymp R_\theta$, $U^\theta\asymp A_\theta$ and, by
\eqref{connection:eq26} and \eqref{connection:eq57},
$\|M_\leftarrow^z/(R_\theta A_\theta)\|_{C_Z^1}\le C$.
\end{proof}
\subsection{Cone estimates for the three middle profiles}\label{app:profile-cone}

\begin{proof}[Proof of Proposition~\ref{middle:profile-cone}\textup{(i)--(ii)}]
In the five moments we integrate from $0$ to $R$. We use
the parameters of Section~\ref{middle:moments}, with
$\varepsilon_{\rm ent}=\mu^4$.

\smallskip\noindent\emph{Part I. Growth and pressure.}
Let $\delta=0$, $5\le R\le R_{\rm en}$ and $y=\log(R/5)$.
Put $m=M^z/R$. Since $U^z=U_5^z$ on this interval,
\[
 (\partial_y+1)(m-4Z)=U_5^z-4Z,\qquad
 (m-4Z)|_{y=0}=M_5^z/5-4Z .
\]
By Proposition~\ref{middle:entrance-data} the odd parts
of both data are bounded by $\epsilon_{\rm odd}$ in $C_Z^4$
and the even parts by $2j_0$. Integrating with the factor
$e^y$ we get the same bounds for $m^o-4Z$ and $m^e$,
respectively. Thus
\[
 1-Zm-(1-Z^2)\partial_Zm
 =1-4Z^2-4(1-Z^2)+O(\epsilon_{\rm odd}+j_0)\le-2 .
\]

Put $H_5=Z/2+(1-Z^2)U_5^z$. For $Z\ne0$ we have also
\[
 \left|\frac{(U_5^z)^o(Z)}Z-4\right|
 \le\|\partial_Z(U_5^z)^o-4\|_\infty
 \le\epsilon_{\rm odd}.
\] Thus
$Z(U_5^z)^o\ge0$ and
\[
 ZH_5\ge Z^2/2-2j_0|Z|\ge-2j_0^2 .
\]
Now by Proposition~\ref{middle:pressure-matching} and the
bound for $H_5$,
\[
 H_5\partial_Z\log q
 =-\frac{2ZH_5}{1+Z^2}+O(\varepsilon_{\rm ent})
 \le 4j_0^2+C\varepsilon_{\rm ent}.
\]
Taking $j_0$ and $\varepsilon_{\rm ent}$ small gives
$H_5\partial_Z\log q\le C(j_0^2+\varepsilon_{\rm ent})\le1/10$.
At $5$ we already have $H_5\partial_Z\log U_5^\theta\le1/10$. Taking the logarithmic derivative in
\eqref{growth:velocity-ansatz} we obtain
\[
 H_5\partial_Z\log U^\theta=(1-s)H_5\partial_Z\log U_5^\theta+sH_5\partial_Z\log q\le1/10.
\]
We substitute this estimate and the one for $m$ in
\[
 \partial_y(\mathcal I^\theta/F)+(1-a/2)\mathcal I^\theta/F
 =-R[1-Zm-(1-Z^2)\partial_Zm](1-a/2)-RH_5\partial_Z\log U^\theta.
\]
Here $7/10<a<9/10$ and $b=0$. If $\mathcal I^\theta/F$ decreased
from its value at $5$ to $3$ for the first time, its derivative would
be nonpositive. But at this point the last equation gives
\[
 \partial_y(\mathcal I^\theta/F)\ge (2R-3)(1-a/2)-R/10
 \ge(R-3)/10>0 .
\]
Since $\mathcal I_5^\theta/F_5>3$, this proves the relaxed cone
conditions on $[5,R_{\rm en}]$.

\paragraph{Part II. The cone for the base pair.}
On putting $y=\log(R/R_{\rm en})$ we have $0\le y\le1/\mu$.
For the moment omit the term $z_{\rm en}\psi_{\rm en}$, i.e.,
take $(U^\theta,U^z)=(Aq,\nu_{\rm en}U_5^z)$. We compare $U_5^z$
with $d_0 Z$, where $d_0=\partial_ZU_5^z(0)$. Since
$\epsilon_{\rm odd}\le1$, Proposition~\ref{middle:entrance-data}
gives $3\le d_0\le5$. For the comparison pair
$U^z=d_0\nu_{\mathrm{en}}Z$, $U^{\theta}=2A/(1+Z^2)$, write $M^z=Rd_2(y)Z$. The axial moment equation gives
\[
 d_2'+d_2=d_0\nu_{\mathrm{en}},\qquad d_2(0)=d_0,\qquad
 d_2(y)=d_0e^{-y}\left(1+\int_0^y e^t\nu_{\mathrm{en}}(t)\,dt\right).
\]
Since $0\le\nu_{\mathrm{en}}\le\nu_\infty\le1$ and $\nu_\infty$ has Gaussian decay,
$d_0e^{-y}\le d_2(y)\le\min\{d_0,C_{\nu_\infty}e^{-y}\}$.
Define $x$ and $v$ by
\[
 \frac{(M^\theta,M^{\theta z})}{R\sqrt{2R}\,U^\theta}=(x,d_0Zv).
\]
Then $x$ and $v$ satisfy
\[
x'=1-(1-\ell_A)x,\qquad v'=\nu_{\mathrm{en}}-(1-\ell_A)v,\qquad x(0)=v(0)=5/8.
\]
Putting $Z=0$ in the expression for the angular inertia we get
$h_0=-1+d_2+x-d_0v$. For general $Z$, by \eqref{pr:moments} and
\eqref{pr:moment-inertia},
\begin{equation}\label{vfour:4.13}
\widetilde{\mathcal I}^{\theta}_{\mathrm{model}}=h_0+\frac{Z^2}{1+Z^2}\{ x+2(1-Z^2)d_0v\},\qquad5/8\le x\le(1-\mu)^{-1},\quad v\ge0.
\end{equation}
In taking the derivative of $d_2-d_0v$ the two terms with
$\nu_{\rm en}$ cancel. Hence
\begin{equation}\label{vfour:4.14}
h'_0+(1-\ell_A)h_0=\ell_A(1-d_2),\qquad h_0(0)=3(d_0-1)/8\ge3/4.
\end{equation}
Fix $L\ge1$ with $C_{\nu_\infty}e^{-L}\le1/2$. If $\ell_A<0$,
we must have $y<1/\log(1/\mu)<1$ by
Proposition~\ref{middle:descent-existence}, whence $d_2\ge3/e>1$. In this case \(\ell_A(1-d_2)\ge0\). Otherwise \(0\le\ell_A\le\mu\) and \(d_2\le5\). Thus on \([0,L]\) the right hand side is at least \(-4\mu\). Integrating the equation for \(h_0\), we obtain
\[
 h_0(y)\ge e^{-y+\int_0^y\ell_A(t)\,dt}\bigl(h_0(0)-C_L\mu\bigr)\ge ce^{-y}
 \qquad(0\le y\le L).
\]
For \(y\ge L\) we have \(\ell_A=\mu\), \(d_2\le1/2\). Integrating \(h_0'+(1-\mu)h_0\ge\mu/2\) from \(L\), we retain \(h_0\ge ce^{-y}\) and obtain also \(h_0\ge c\mu\) for \(y\ge L+1\). On \([0,L+1]\) the latter follows from the former for small \(\mu\). Hence using \(x\ge5/8\) in \eqref{vfour:4.13}, one has
\begin{equation}\label{vfour:4.15}
c(e^{-y}+\mu+Z^2)\le\widetilde{\mathcal I}^{\theta}_{\mathrm{model}}\le C.
\end{equation}
The constants are uniform for $d_0\in[3,5]$ and sufficiently small $\mu$.

We first estimate the axial contribution for \(0\le y\le\mu^{-1/4}\). For the comparison profile we write the energy moment in the form
\[
M^{z\theta}=RVZ^2-\frac{2RA^2J_A}{(1+Z^2)^2},\quad V'=\,d^2_0\nu^2_{\mathrm{en}}-V,\quad J'_A=1+2\ell_A J_A.
\]
The growth profile gives bounded initial values. Hence $V\le C_{\nu_{\infty}}e^{-y}$ and $|J_A|\le C(1+y)$, since
$\mu y\le1$. For the pressure put $r=2/(1+Z^2)$ in the comparison profile.
Up to $R_\theta$ the integral for $-P$ is
$\tfrac12r^2\int_y^{1/\mu}A(t)^2\,dt$. By
Proposition~\ref{middle:descent-existence} the integral is at most
$CA(y)^2$. For the part from $R_\theta$ to infinity we have the
bound $CA_\theta^2\le CA(y)^2$ also after differentiation in $r$
by \eqref{middle:terminal-pressure}. Since $|\partial_Zr|\le4|Z|$,
we have $|P|\le CA^2$, $|\partial_ZP|\le CA^2|Z|$.
Thus $\partial_ZP/Z$ is bounded also at zero by continuity.
By \eqref{pr:moment-inertia},
\begin{equation}\label{vfour:4.16}
\begin{gathered}
\frac{\mathcal I^z}{RF}=\frac{Z(1+Z^2)[(d_2-1)d_0\nu_{\mathrm{en}}-2(1-Z^2)V]}{2A}-\frac{4AJ_AZ(1-Z^2)}{(1+Z^2)^2}+\frac{2ZP-(1-Z^2)\partial_ZP}{2A/(1+Z^2)}, \\
b=\frac{d_0\nu'_{\mathrm{en}}Z(1+Z^2)}{A}.
\end{gathered}
\end{equation}
On multiplying by $b$ we can cancel $A$ in the term with $J_A$
and use $|J_A|\le C(1+y)$. Together with the pressure term this
gives at most $C(\eta+O_N(\mu^N))Z^2$ in absolute value since
$(1+y)|\nu'_{\rm en}|\le\eta+O_N(\mu^N)$. In the first term
we use the Gaussian decay of $\nu'_{\rm en}$ to absorb
$A_{\rm en}^2/A^2$. Its contribution is at most
$C_{\nu_\infty}A_{\rm en}^{-2}Z^2$. Estimating the two expressions in \eqref{vfour:4.16}
separately, we have also
\[
\bigg|\frac{\mathcal I^z}{RF}\bigg|\le C_{\nu_{\infty}}A_{\mathrm{en}}(1+y)e^{-y/2}|Z|,\qquad b^2\le C_{\nu_{\infty}}A_{\mathrm{en}}^{-2} .
\]
We still put $z_{\rm en}=0$, but now take the initial values
in \eqref{middle:growth-exit-moments}. Let $m=d_2/d_0$.
Subtract $mU_5^z,x,vU_5^z$ from the normalized axial,
angular and mixed moments, respectively. Since $m'+m=
\nu_{\rm en}$ and $v'+(1-\ell_A)v=\nu_{\rm en}$, the terms
with $U_5^z$ cancel in both equations. Thus the three
differences are their values at zero multiplied respectively
by $e^{-y}$, $e^{-y+\int_0^y\ell_A}$ and $e^{-y+\int_0^y\ell_A}$.
Using $\ell_A\le\mu$ and $\mu y\le1$, we get also at the
equator the estimates
\[
\begin{gathered}
M^z/R=mU_5^z+r_z,\qquad M^{\theta}/(R\sqrt{2R}Aq)=x+r_{\theta}, \\
M^{\theta z}/(R\sqrt{2R}Aq)=vU_5^z+r_{\theta z}, \\
\Vert r_z\Vert_{C^4_Z}\le C\varepsilon_{\rm ent} e^{-y},\qquad\Vert r_{\theta}\Vert_{C^4_Z}+\Vert r_{\theta z}\Vert_{C^4_Z}\le C\varepsilon_{\rm ent} e^{-(1-\mu)y}\le C\varepsilon_{\rm ent} e^{-y}.
\end{gathered}
\] With
$\zeta=q'/q$, the terms depending on $U_5^z$ in the angular inertia are
\[
m(ZU_5^z+(1-Z^2)\partial_ZU_5^z)-v\{(1-Z^2)\partial_ZU_5^z+[Z+(1-Z^2)\zeta]U_5^z\}.
\]
The angular moment contributes $x(1-Z\zeta/2)$. Using oddness of $U_5^{z,o}-d_0Z$ and evenness of $U_5^{z,e}$
gives
\[
|\widetilde{\mathcal I}^{\theta}-\widetilde{\mathcal I}^{\theta}_{\mathrm{model}}|\le C\epsilon_{\mathrm{odd}}Z^2+C_{\nu_{\infty}}j_0e^{-y}|Z|+C\varepsilon_{\rm ent} e^{-y}+C\varepsilon_{\rm ent}.
\]
Thus $h:=\widetilde{\mathcal I}^{\theta}\ge c(e^{-y}+\mu+Z^2)$ for small $j_0,\epsilon_{\mathrm{odd}}$ and $\varepsilon_{\rm ent}\le\mu^4$. For the axial component it is convenient to write the estimates
separately for the odd and even parts. By \eqref{pr:moment-inertia},
\[
\bigg|\bigg(\frac{\mathcal I^z}{RF}\bigg)_o\bigg|\le C_{\nu_{\infty}}A_{\mathrm{en}}(1+y)e^{-y/2}|Z|,\quad\bigg|\bigg(\frac{\mathcal I^z}{RF}\bigg)_e\bigg|\le C_{\nu_{\infty}}[j_0/A_{\mathrm{en}}+\varepsilon_{\rm ent} A_{\mathrm{en}}(1+y)]e^{-y/2}.
\]
In fact in the even part we have to estimate the odd part of the
axial energy, which is $O(j_0R_{\rm en})$, and the errors from the
initial values and from $q$, bounded by
$C\varepsilon_{\rm ent}R_{\rm en}A_{\rm en}^2(1+y)$.
The two terms in the second estimate are obtained on dividing by
$RAq\asymp R_{\rm en}A_{\rm en}e^{y/2}$. All remaining comparison contributions
are odd and were bounded in \eqref{vfour:4.16}. Since $b=2\nu'_{\mathrm{en}}U_5^z/(Aq)$ and $(1+y)|\nu'_{\mathrm{en}}|\le C_{\nu_{\infty}}e^{-y/2}$, the mixed
parity products are bounded by $C_{\nu_{\infty}}(j_0+A_{\mathrm{en}}^{-2} +\varepsilon_{\rm ent})(e^{-y}+Z^2)$.
As in \eqref{vfour:4.16}, the angular energy and pressure terms in the odd–odd
product are bounded by $C(1+y)|\nu'_{\rm en}|Z^2$, with $C$ independent of
$\nu_\infty$. The axial terms are bounded by $C_{\nu_\infty}A_{\rm en}^{-2}Z^2$.
Combining these estimates gives
\begin{equation}\label{vfour:4.17}
\begin{gathered}
\frac{|b\mathcal I^z|}{RF}\le C\eta Z^2+C_{\nu_{\infty}}(j_0+A_{\mathrm{en}}^{-2} +\varepsilon_{\rm ent})h,\qquad b^2\le C_{\nu_{\infty}}A_{\mathrm{en}}^{-2} , \\
\mu(\mathcal I^{z\theta})^2\le C_{\nu_{\infty}}\big[\mu A_{\mathrm{en}}^2(1+|\log\mu|)^2+j^2_0/A_{\mathrm{en}}^2+\varepsilon_{\rm ent}^2A_{\mathrm{en}}^2(1+|\log\mu|)^2\big].
\end{gathered}
\end{equation}
For the last estimate put $t=e^{-y}+\mu$. In the odd part we use
$Z^2/(t+Z^2)^2\le1/(4t)$. In the even part we use $t\ge e^{-y}$
for $y\le|\log\mu|$ and $t\ge\mu$ for $y\ge|\log\mu|$.

Recall that in Appendix~\ref{app:pressure-matching} we first took
$\eta$ small, then fixed $\nu_\infty$ and the tolerances on the
odd and even parts. Also $\mu P_*^4$ was fixed sufficiently small.
Using $A_{\rm en}\asymp P_*$ from Proposition~\ref{middle:pressure-matching}
in \eqref{vfour:4.17} we thus have, with $w=\mathcal I^{z\theta}$,
\[
2|bw|+b^2/a+(a-2)_{+}w^2\le\frac{1}{2},\qquad4/5\le a=2+2\ell_A\le2+2\mu.
\]
This gives strict inequalities in \eqref{oc:cone-test-conditions}
with uniform margins. Since $Rh\ge cRe^{-y}=cR_{\rm en}$, we can
make $\mathcal I^\theta/F$ as large as we wish by increasing $C_*$.
Lemma~\ref{oc:cone-test} now applies up to $y=\mu^{-1/4}$.

\paragraph{Part II. The cone for the corrected pair.}
We now add $z_{\rm en}\psi_{\rm en}$ to $U^z$, taking $z_{\rm en}$
from Proposition~\ref{middle:energy-matching}. To use the first
primitive in \eqref{middle:energy-primitives} write
\[
H_1=\mu^{-1}[\ell_A(\partial_y+1/2-2\ell_A)\Phi+2\ell_A'\Phi],\qquad\psi_{\mathrm{en}}=A(\partial_y+1/2-\ell_A)H_1.
\]
Using the two primitives in \eqref{middle:energy-primitives}, we obtain for the change in \(h\)
\[
\Delta h=-\frac{A\ell_A^2}{\mu}[Zz_{\mathrm{en}}+(1-Z^2)z'_{\mathrm{en}}]\Phi-A(1-Z^2)\frac{q'}{q}z_{\mathrm{en}}\,\bigg(H_1+\frac{\ell_A^2}{\mu}\Phi\bigg).
\]
The main linear term in $\Delta[\mathcal I^z/(RF)]$ is
\[
\frac{1}{q}\bigg[z_{\mathrm{en}}(\ell_A-\partial_y)-\frac{1}{2}Zz'_{\mathrm{en}}\bigg]H_1.
\]
Denoting by \(M^z_-\) the value of \(M^z\) before the correction, we can write the other linear terms as
\[
\begin{gathered}
\frac{z_{\mathrm{en}}\psi_{\mathrm{en}}}{RAq}[ZM^z_{-}+(1-Z^2)\partial_ZM^z_{-}]+\frac{\nu_{\mathrm{en}}U_5^z}{q}[Zz_{\mathrm{en}}+(1-Z^2)z'_{\mathrm{en}}]H_1 \\
-\frac{2(1-Z^2)}{RAq}\partial_Z\Big[z_{\mathrm{en}}U_5^z\int^R_{R_{\mathrm{en}}}\,\nu_{\mathrm{en}}\psi_{\mathrm{en}}\,d\rho\Big].
\end{gathered}
\]
The quadratic terms are exactly
\[
\frac{z_{\mathrm{en}}[Zz_{\mathrm{en}}+(1-Z^2)z'_{\mathrm{en}}]}{q}\psi_{\mathrm{en}}H_1-\frac{2(1-Z^2)z_{\mathrm{en}}z'_{\mathrm{en}}}{RAq}\int^R_{R_{\mathrm{en}}}\,\psi^2_{\mathrm{en}}\,d\rho.
\]
These formulas also account for the derivative of $q$ in $\Delta h$.

On $0\le y\le\mu^{-1/4}$, the correction and its shears are $O_N(\mu^N)$ in the units used in \eqref{vfour:4.17}. Let $\varepsilon$ bound $|\psi_{\rm en}/A|$ between $0$ and $y$.
In the quadratic integral we have
$\rho\psi_{\rm en}^2\le C R_\theta A_\theta^2\varepsilon^2$.
Integrating in $\log\rho$ gives
\[
\frac{1}{RA}\int^R_{R_{\mathrm{en}}}\,\psi^2_{\mathrm{en}}\,d\rho\le CA_{\mathrm{en}}ye^{-y/2}\varepsilon^2.
\]
For the cross term we have, on putting $\rho=R_{\rm en}e^t$,
\[
 \int_{R_{\rm en}}^R\nu_{\rm en}|\psi_{\rm en}|\,d\rho
 \le\varepsilon R_{\rm en}\int_0^y e^t\nu_{\rm en}(t)A(t)\,dt
 \le C\varepsilon R_{\rm en}A_{\rm en}
       \int_0^\infty e^{t/2}\nu_\infty(t)\,dt .
\]
In the linear terms we need only the values of the two
primitives in \eqref{middle:energy-primitives} at $R$.
Note that $\mu y\le\mu^{3/4}$. Thus by flatness at zero we
can take an arbitrarily high power of $\mu$ in estimating
both $\varepsilon$ and the normalized primitives. In particular
we can allow for the factor $1/h\le C/\mu$. This proves the
assertion up to $y=\mu^{-1/4}$.

Let now $\mu^{-1/4}\le y\le1/\mu$, so that $\ell_A=\mu$.
Consider again the parts of $M^z/R$ and
$M^{\theta z}/(R\sqrt{2R}Aq)$ due to $\nu_{\rm en}U_5^z$.
As at $R_\theta$, on taking out $e^{-y}$ and
$e^{-(1-\mu)y}$, respectively, we have in either integral
at most $\int_0^\infty e^t\nu_\infty(t)\,dt$ apart from the
factor $U_5^z$. But now
\[
 e^{-y}\le e^{-(1-\mu)y}\le e\,e^{-\mu^{-1/4}} .
\]
Thus, also for the derivatives used above, we make an
error $O_N(\mu^N)$ for any $N$ on omitting
$\nu_{\rm en}U_5^z$ in the two moments. In $U^z$ the
error is even $O(e^{-cy^2})$.

In $x(1-Zq'/(2q))-1$ we can now take $x=1/(1-\mu)$ up to
the same error. The terms in $\Delta h$ have in addition
the factor $A\le CA_{\rm en}e^{-\mu^{-1/4}/2}$. Replacing
$q$ by $q_0$ costs $O(\varepsilon_{\rm ent})=O(\mu^4)$.
Hence, putting
\[
 h_0=\frac{\mu-Zq_0'/(2q_0)}{1-\mu},
\]
we have $h=h_0+O(\mu^4)+O_N(\mu^N)$. Since
$-Zq_0'\asymp Z^2$ by the estimate following
\eqref{middle:even-shape}, we have $h_0\asymp\mu+Z^2$
and $0<\mu/h_0\le1$. In estimating the quadratic primitive
we can now use just the boundedness of $\psi_{\rm en}/A$. Indeed
\[
\frac{1}{RA}\int^R_{R_{\mathrm{en}}}\,\psi^2_{\mathrm{en}}\,d\rho\le CA_{\mathrm{en}}ye^{-(1/2-\mu)y},
\]
and the right hand side is $O_N(\mu^N)$. The initial terms satisfy
the same bound. For the pressure from $R_\theta$ on, division by
$A$ gives $O(A_\theta)$. The proof of \eqref{vfour:4.18} for the
cross integral applies also with upper limit $R$.

Recall that $s=\mu y$. We use $\varphi'$ for $d\varphi/ds$ and
$z_0'$ for $\partial_Zz_0$, with $z_0$ as in \eqref{middle:even-energy-profile}. In $H_1$ put $\ell_A=\mu$ and $\partial_y=\mu\partial_s$.
Then, writing $V_1=\varphi'-2\varphi$, we have
\[
 H_1=\tfrac12\varphi+\mu V_1,\qquad
 (\ell_A-\partial_y)H_1
 =\tfrac\mu2(\varphi-\varphi')+\mu^2(V_1-V_1').
\]
In $[z_{\rm en}(\ell_A-\partial_y)-Zz_{\rm en}'/2]H_1$
let us keep only $\varphi/2$ in $H_1$. Since
$\ell_A-\partial_y=\mu(1-\partial_s)$, the error after
division by $qh$ is bounded by
\[
 \frac{\mu}{qh}\left(\mu|z_{\rm en}|\,|V_1-V_1'|
     +\tfrac12|Zz_{\rm en}'|\,|V_1|\right)
 \le C\frac{\mu^2|z_{\rm en}|+\mu|Zz_{\rm en}'|}{h}.
\]
On $|Z|\le1/2$ we have $|z_{\rm en}'|\le C(|Z|+\mu^{3/2})$,
so the numerator is at most $C\mu(\mu+Z^2)$. This gives
$C\mu$ after division. For $|Z|>1/2$ we use $h\ge c$ and
$|z_{\rm en}'|\le C\mu^{-1/4}$, giving $C\mu^{3/4}$.
In replacing $z_{\rm en}'$ by $z_0'$ in the leading term we
use $|Z|/h\le C\mu^{-1/2}$ on the first interval and
$|Z|/h\le C$ on the second. Thus by
\eqref{middle:energy-root-comparison} the errors are again
$O(\mu)$ and $O(\mu^{3/4})$, respectively. Substituting also
$q_0,h_0$ for $q,h$, we obtain
\[
\begin{gathered}
a=2+2\mu,\qquad b=-\frac{z_0\varphi}{4q_0}+O(\mu), \\
w:=\mathcal I^{z\theta}=-\frac{Zz'_0\varphi}{4q_0h_0}+\frac{\mu}{h_0}\frac{z_0(\varphi-\varphi')}{2q_0}+O(\mu^{3/4}).
\end{gathered}
\] By \eqref{middle:even-energy-bounds}, $\mu w^2\le C\sqrt{\mu}$, since $(z'_0)^2\le CZ^2/(b_{\mu}z^2_0)$. The first term of $w$ is nonnegative and the leading $b$ is nonpositive. Using \eqref{middle:energy-cone-constant}, we obtain
\[
\begin{gathered}
\frac{b^2}{2a}+bw+\mu w^2\le\frac{z^2_0}{64q^2_0}\bigg[\bigg(1-\frac{\mu}{h_0}\bigg)\varphi^2+\frac{\mu}{h_0}\{4(\varphi^2)'-7\varphi^2\}\bigg]+o(1) \\
\le\frac{21}{32}+o(1)<\frac{3}{4}.
\end{gathered}
\]
We have $a-bw>1$, and $b^2,a-bw$ are uniformly bounded by $|Zz_0z'_0|/h_0\le C$ and the preceding estimates.
Finally, $\mathcal I^{\theta}/F=Rh\ge c\mu R_{\mathrm{en}}\,\to\infty$ as $C_{\ast}\to\infty$. Since $a=2+2\mu$, the two left hand sides in
\eqref{oc:cone-test-conditions} are respectively greater
than $1$ and less than $2\cdot3/4$. Thus
Lemma~\ref{oc:cone-test} applies also on
$\mu^{-1/4}\le y\le1/\mu$.

Let us now take $\delta>0$. For $\delta=0$ we have proved
on the whole preparation interval, with $w=\mathcal I^{z\theta}$,
\[
 \frac{\mathcal I^\theta}{RF}\ge c\mu,\qquad
 |a|+b^2+|a-bw|\le C,\qquad
 \min\{a-bw,\,2-2bw-b^2/a-(a-2)w^2\}\ge c ,
\]
with $c,C$ independent of $C_*$. Fix $C_*$ sufficiently
large. In comparing with $\delta=0$ keep $Z$ and
$y=\log(R/R_{\rm en})$ fixed. Since $0\le y\le1/\mu$,
$|Z|\le1$, we can take $\delta$ so small that the two
lower bounds still hold with $c/2$ in place of $c$.
In particular $\mathcal I^\theta/F\ge c\mu R_{\rm en}/2$
and we still have both inequalities in
\eqref{oc:cone-test-conditions}. Near $R_\theta$ we have
$a=2+2\ell_A=2+2\mu$.

On $5\le R\le R_{\rm en}$ keep instead
$\log(R/5)/y_{\rm en}(\delta)$ fixed between zero and one.
Here $b=0$ for all $\delta$. Since at $\delta=0$ we had
$7/10<a<9/10$ and $\mathcal I^\theta/F>3$, we can take
$0<a<2$ and $\mathcal I^\theta/F>2$ for $\delta$ small.
These are sufficient for the relaxed cone inequalities.
\end{proof}

\paragraph{Part III. The terminal interval.}
Let $y=\log(R/R_\theta)$. At $\delta=0$ we have
$U^\theta_{\rm ex}=h_\infty/\sqrt R$. Thus by the choice
of $h_\infty$,
\[
 \frac{W_1}W U^\theta_{\rm ex}
 =\frac{W_1h_\infty}{\sqrt{R_\theta}}\,\frac{e^{-y/2}}W
 =\frac{A_\theta e^{-y/2}}W=A .
\]
Thus in \eqref{connection:eq56} the terms with
$\Phi_{\rm ex}^2$ cancel and we have
\[
 (U^\theta,U^z)=A(\bar U^\theta,\beta\bar U_0^z),
 \qquad \beta=1/\sqrt2 .
\]
Writing $\bar U^\theta=q^{\chi_\theta}H$, we obtain
\[
 H=1+(1+Q)\partial_y\chi_\theta\log q\ge1-C\sqrt\mu>0
\]
since $\partial_y\chi_\theta=\sqrt\mu\,\partial_s\chi_\theta$,
$s=\sqrt\mu\,y$. In differentiating $\bar U^\theta$ we have
$\partial_y\log\bar U^\theta=\partial_y\chi_\theta\log q+H_y/H$.
Thus by \eqref{connection:eq23} and \eqref{connection:eq27},
\begin{equation}\label{connection:eq24}
 \begin{aligned}
 h_0&=\frac{M_0^\theta-\tfrac12 Z\partial_ZM_0^\theta}{R\sqrt{2R}U^\theta}-1
 =\frac{Q-(1+Q)\partial_y\chi_\theta\log q-\tfrac12(1+Q)\chi_\theta Zq'/q}{H},\\
 a&=2+2\ell_A-2\partial_y\chi_\theta\log q-2H_y/H,\qquad
 b=\beta\,\frac{-G+2\ell_A E-2E'}{\bar U^\theta}.
 \end{aligned}
\end{equation}
For $q=q_0$ we have $H\le1$, $\log q\ge0$ and $Zq'\le0$. Thus
$h_0\ge Q$. For the given $q$ we have only
$\log q\ge-C\varepsilon_{\rm ent}$, $Zq'/q\le C\varepsilon_{\rm ent}$
by Proposition~\ref{middle:pressure-matching}. Up to the maximum
of $Q$ we can divide these errors by $Q\ge\mu/(1-\mu)$. From the maximum on, both $\chi_\theta/Q$ and
$|\partial_y\chi_\theta|/Q$ are bounded up to $R_{\rm ex}$.
Dividing the numerator in \eqref{connection:eq24} by $Q$ we
thus have on both intervals
$h_0\ge(1-C\varepsilon_{\rm ent}/\mu)Q\ge3Q/4$.

\begin{lemma}[Shear and cone margins]\label{result:4.4}
For the pair at $\delta=0$ we have for $\mu$ small
\begin{equation}\label{connection:eq37}
 19/10<a<4,\qquad |b|<4/5,\qquad a+b^2/a-2\ge c\mu.
\end{equation}
If $|v|\le1/4$, a stress in the direction $(1,v)$ satisfies
the two strict cone inequalities with uniform margins.
\end{lemma}
\begin{proof}
The bounds for $a$ follow from \eqref{connection:eq24}. By
\eqref{connection:eq35} and \eqref{connection:eq36},
\[
 b=-\frac{\beta W}{W_1\bar U^\theta}+O_M(\mu^M).
\]
Thus $|b|\le(1+C\sqrt\mu)/(\sqrt2(1-C\sqrt\mu))+O_M(\mu^M)<4/5$
since $W/W_1\le1+C\sqrt\mu$.

To estimate $a-2$ up to the maximum of $Q$ we use
$\ell_A\ge c_0(\mu+1-\chi_\theta)$. By flatness,
$|\partial_s\chi_\theta|+|\partial_s^2\chi_\theta|\le
C\sqrt{1-\chi_\theta}$. Differentiating $H$ we obtain
\[
 |H_y|\le C\mu\sqrt{1-\chi_\theta}\le C\sqrt\mu(\mu+1-\chi_\theta).
\]
Since $\log q\ge-C\mu^4$, the two terms subtracted from
$2\ell_A$ in $a-2$ have sum at most $C\sqrt\mu(\mu+1-\chi_\theta)$.
Hence $a-2\ge c\mu$.
From the maximum of $Q$ on we have
\[
 H_y=\mu\big[(\partial_s Q)\partial_s\chi_\theta
             +(1+Q)\partial_s^2\chi_\theta\big]\log q=O(\mu).
\] The same proof works for $\ell_A\ge C_0\mu$ with $C_0$ sufficiently
large. Otherwise $Q\le C\sqrt\mu$ and $Q$ stays below this bound up
to the right end. Thus $W/W_1\ge e^{-C}$ and by \eqref{connection:eq36}
we have $|b|\ge c>0$. Since $a-2\ge-C\sqrt\mu$, we obtain the last
inequality in \eqref{connection:eq37} also in this case.

For $|v|\le1/4$ we have $a-bv>19/10-1/5=17/10$. Let $\alpha$
be the angle between $(1,v)$ and $-\mathcal S$, and $\vartheta$
the half-angle of the cone. Since $|b|/a<8/19$,
\[
 \tan\alpha=\frac{|b+av|}{a-bv}<\frac34
 <\frac{\sqrt3}2<\frac9{10}<\sqrt{\frac2{\kappa-2}}=\tan\vartheta .
\]
This proves the lemma.
\end{proof}

Put $\eta=W_1/W$, $F_{\rm m}=A\bar U^\theta/\sqrt{2R}$.
Let $\mathcal L$ denote the part of the model stress linear in
the velocities. Substituting the constants in \eqref{connection:eq38}
in \eqref{pr:moment-inertia} at $\delta=0$ gives
\begin{equation}\label{connection:eq39}
 \frac{\mathcal L^\theta}{F_{\rm m}}=Rh_0+\frac{\eta^{-1}}{\bar U^\theta}
  -1-2\ell_A+\frac{2\partial_y\bar U^\theta}{\bar U^\theta},
 \quad \frac{\mathcal L^z}{F_{\rm m}}
   =\beta\,\frac{R(E-Z\partial_ZG)+(2\ell_A-1)E-2E'}{\bar U^\theta}.
\end{equation}
Note that we have differentiated also the term $Z$ in
$M_\leftarrow^z$. Thus in $M_\leftarrow^z-Z\partial_ZM_\leftarrow^z$
this term cancels. For the heat primitive we have instead
$(1-Z\partial_Z/2)(1-Z^2)=1$. Write
\begin{equation}\label{connection:eq40}
 D=Rh_0-\frac{2\partial_y Q}{1+Q}.
\end{equation}
To see that \(D\ge cRQ\) for large \(R_\theta\), note that \(-\partial_y Q\ge0\) on the decreasing part. On the increasing part we have \(Q\ge\mu/(1-\mu)\), so that \(Rh_0\) absorbs the bounded term \(\partial_y Q\) for large \(R_\theta\). The remaining angular terms in \eqref{connection:eq39} are bounded
by \(C_\mu Q\), and its axial part divided by \(D\) is \(O_M(\mu^M)\),
by \eqref{connection:eq35}--\eqref{connection:eq36}. For the stress and its first three \(Z\) derivatives
we may take \(C_\mu\le C\mu^{-C}e^{C/\sqrt\mu}\).

\paragraph{The exact heat exterior.}
To estimate \eqref{connection:eq56} for positive \(\delta\), first consider the pair
\begin{equation}\label{connection:eq43}
 (U_\Gamma^\theta,U_\Gamma^z)=\eta U^\theta_{\rm ex}(\bar U^\theta,\beta\bar U_0^z),
 \qquad \eta=W_1/W.
\end{equation}
For this pair we integrate the five moment equations from \(R_{\rm ex}\) with the values in \eqref{ue:right-moments}. Putting \(d_{\rm ex}=\log(R_{\rm ex}/R)=\mu^{-1/2}-y\) and \(c_e=\gamma/\mu\), one has \(Q=\rho_0(d_{\rm ex})e^{-c_e/d_{\rm ex}^2}\), where \(\rho_0\) is smooth and \(\rho_0(0)>0\). Thus for smooth \(f\) we have
\begin{equation}\label{connection:eq44}
 \partial_{d_{\rm ex}}(Qd_{\rm ex}^\nu f)=Qd_{\rm ex}^{\nu-3}f_1,\qquad
 \int_0^{d_{\rm ex}}Q(t)t^\nu f(t,Z)\,dt=Q(d_{\rm ex})d_{\rm ex}^{\nu+3}f_2(d_{\rm ex},Z),
\end{equation}
with smooth \(f_1,f_2\). This follows from
\(d_{\rm ex}^3\partial_{d_{\rm ex}}\log Q=2c_e+d_{\rm ex}^3\partial_{d_{\rm ex}}\log\rho_0\) and \eqref{fin:gaussian-smooth-quotient}.

The axial state equations \eqref{connection:eq26} and \eqref{connection:eq36} give, also with their \(Z\) derivatives,
\begin{equation}\label{connection:eq45}
 \eta\bar U_0^z-1=-\eta E+
   \frac12\int_y^{\mu^{-1/2}}\eta E\,dt,\qquad
 (\eta\bar U_0^z)'=-\eta[(1/2-\ell_A)E+E'].
\end{equation}
Thus \(\eta-1\), \(\eta\bar U^\theta-1\) and
\(\eta\bar U_0^z-1\) have smooth quotients by \(Q\) at the
endpoint; the two additional terms from the shape and control are flat
after division by \(Q\). By \eqref{connection:eq35}--\eqref{connection:eq36}, in the
corresponding Gaussian weights we can take
$C_\mu\le C\mu^{-C}e^{C/\sqrt\mu}$ for any fixed number of
derivatives in $y$ and at most four in $Z$. Indeed for $t\ge y$
we have $W(y)/W(t)\le C$. If $y$ is before the maximum of
$Q$, we use $Q(\sqrt\mu\,y)\ge\mu/(1-\mu)$ and the boundedness
of $Q$. From the maximum on we can replace $Q(\sqrt\mu\,t)$
by $Q(\sqrt\mu\,y)$ in an upper bound. Thus in either case
\begin{equation}\label{connection:eq46}
 \int_y^{\mu^{-1/2}}Q(\sqrt\mu\,t)\,dt
    \le C\mu^{-3/2}Q(\sqrt\mu\,y).
\end{equation}

For $\delta>0$ we have $\xi H'_{\rm ex}(\xi)\le0$ by
\eqref{ue:heat-factor}. To get the other inequality put
$w=\xi v$ in the integral for $H_{\rm ex}$ in
Lemma~\ref{ue:regularized-tail}. For $\xi>0$ we get
\[
 \xi^{\delta/2}H_{\rm ex}(\xi)=
 \frac1{\Gamma(\delta/2)}\int_0^\infty
 e^{-w/\xi}w^{\delta/2-1}(1+w)^{-(1+\delta)/2}\,dw .
\]
The derivative in $\xi$ is positive. Hence
$-\delta/2<\xi H'_{\rm ex}/H_{\rm ex}\le0$, also at $\xi=0$.
We now use the expansion of $H_{\rm ex}$.
Its differentiated expansion gives
\begin{equation}\label{connection:eq47}
 \begin{gathered}
 2<a_{\mathrm{ex}}:=1-2\partial_y\log U^\theta_{\mathrm{ex}}\le2+\delta,
 \qquad \|\partial_Z^m\log U^\theta_{\mathrm{ex}}\|\le C_m\delta/R\quad(m\ge1),\\
 \frac{U^\theta_{\mathrm{ex}}(\rho,Z)}{U^\theta_{\mathrm{ex}}(R,Z)}
   =(\rho/R)^{-1/2}[1+O_{C_Z^m}(\delta)]
     \qquad(R\le\rho\le e^{1/\sqrt\mu}R),
 \end{gathered}
\end{equation}
where the constants may depend on \(\mu\) as above. Let \(\Delta\) denote the value for the given pair minus the corresponding exterior value. Integrating the differences of the five densities from the right and using \eqref{connection:eq44}--\eqref{connection:eq47}, one obtains
\begin{equation}\label{connection:eq48}
 \begin{aligned}
 \|\Delta M^\theta\|_{C_Z^m}&\le C_\mu R\sqrt{2R}U^\theta_{\mathrm{ex}}Q,
   &\|\Delta M^z\|_{C_Z^m}&\le C_\mu RU^\theta_{\mathrm{ex}}Q,\\
 \|\Delta M^{\theta z}\|_{C_Z^m}&\le C_\mu R\sqrt{2R}(U^\theta_{\mathrm{ex}})^2Q,
   &\|\Delta M^{z\theta}\|_{C_Z^m}&\le C_\mu R(U^\theta_{\mathrm{ex}})^2Q,\\
 \|\Delta P\|_{C_Z^m}&\le C_\mu(U^\theta_{\mathrm{ex}})^2Q.
 \end{aligned}
\end{equation}
Indeed, dividing each density difference by its exterior scale, we obtain \(Q\) times a function bounded by \(C_\mu\). On this interval the ratio of the values of each scale at any two points is at most \(e^{C/\sqrt\mu}\). We use \eqref{connection:eq46} to estimate the integral and \eqref{connection:eq44} for smoothness of the quotient at the endpoint. We shall use the dependence of $C_\mu$ on $\mu$ in
\eqref{connection:eq48} only through order four in $Z$.
Beyond order four we keep all the parameters fixed.

\begin{proposition}[Exact exterior lift]\label{result:4.5}
Let $U^\theta,U^z$ be given by \eqref{connection:eq43}.
Starting with \eqref{ue:right-moments} at $R_{\rm ex}$,
integrate the five moment equations toward $R_\theta$.
For $\mu$ sufficiently small, $R_\theta$ sufficiently
large and $\delta>0$ sufficiently small, chosen in this
order, we have on $R_\theta\le R<R_{\rm ex}$
\[
 U^\theta>0,\qquad \mathcal S^\theta<0,\qquad
 |\mathcal T|>0 ,
\]
and $\mathcal T$ satisfies the strict cone inequalities. Both velocities
extend smoothly across $R_{\rm ex}$ by the exact exterior.
\end{proposition}
\begin{proof}
Put $u=U^\theta_{\rm ex}$, so that $U^z_{\rm ex}=\beta u$.
By \eqref{connection:eq43},
\[
 \begin{aligned}
 U_\Gamma^\theta-U^\theta_{\rm ex}
 &=u(V^\theta-1),& V^\theta&=\eta\bar U^\theta,\\
 U_\Gamma^z-U^z_{\rm ex}
 &=\beta u(V^z-1),& V^z&=\eta\bar U_0^z .
 \end{aligned}
\]
In forming $\mathcal T$ we can first subtract the exterior
values in \eqref{pr:moment-inertia}, since
$\mathcal I_{\rm ex}+\mathcal S_{\rm ex}=0$. We shall compare
$\mathcal T/F$, $F=uV^\theta/\sqrt{2R}$, with
$\mathcal L/F_{\rm m}$ in \eqref{connection:eq39}, keeping
$q,R_\theta,A_\theta$ fixed. In the latter expression we
have $1/\sqrt2$ in place of $\beta$. Since
$2\beta^2-1=\delta\widehat\epsilon_{\rm em}$, we have by
\eqref{middle:pole-energy-parameter}
\[
 \left|\beta-\frac1{\sqrt2}\right|
 =\frac{\delta|\widehat\epsilon_{\rm em}|}{2(\beta+1/\sqrt2)}
 \le C\delta\mu^{-1}e^{C/\sqrt\mu}\le C_\mu\delta .
\]

Note that in \eqref{pr:moment-inertia} we have $M^z$ in
\[
 (1-\delta)ZM^z+L\partial_ZM^z,\qquad
 M^z-Z\partial_ZM^z .
\]
Write $M^z=Z+(M^z-Z)$. We have $(1-\delta)Z^2+L=1-\delta Z^2$
and $Z-Z\partial_Z Z=0$. Thus the term $Z$ contributes $L_\delta$ to the first expression
and nothing to the second. Integrating the differences from the right
we have
\[
 \left(\frac{\Delta M^\theta}{\sqrt{2R}\,u},\frac{\Delta M^z}{u}\right)
 =-\int_R^{R_{\rm ex}}\frac{u(\rho,Z)}{u(R,Z)}
 \left(\sqrt{\frac{\rho}{R}}\,(V^\theta-1),\beta(V^z-1)\right)(\rho,Z)\,d\rho .
\]
The corresponding model formula has $(\rho/R)^{-1/2}$ and
$1/\sqrt2$ in place of $u(\rho,Z)/u(R,Z)$ and $\beta$. In estimating
the difference we have a factor $Q$ from each of $V^\theta-1,V^z-1$,
also after at most four derivatives in $Z$. Hence by
\eqref{connection:eq46} and \eqref{connection:eq47} the difference
is $O_{C_Z^4}(C_\mu\delta RQ)$. If $\partial_Z$ falls on the $u$
by which we have divided, we use
$\partial_Z\log u=O_{C_Z^3}(\delta/R)$. This gives
$O_{C_Z^3}(C_\mu\delta RQ)$ for the error in the linear inertia
divided by $F$.

For the shear, \eqref{pr:shear} gives
\[
 \frac{\Delta\mathcal S}{F}
 =\frac1{V^\theta}\left(2\partial_yV^\theta-a_{\rm ex}(V^\theta-1),
 \ \beta[2\partial_yV^z+(1-a_{\rm ex})(V^z-1)]\right).
\]
In particular the term \(2\partial_yV^\theta/V^\theta\) is the same in both
normalized expressions. The terms containing \(a_{\rm ex}-2\) are
\begin{equation}\label{connection:eq49}
 (a_{\mathrm{ex}}-2)[(\eta\bar U^\theta)^{-1}-1],\qquad
 (a_{\mathrm{ex}}-2)\beta(1/\eta-\bar U_0^z)/\bar U^\theta.
\end{equation}
Both are \(O(C_\mu\delta Q)\). The change of \(\beta\) gives the same bound
since \(\partial_y V^z=O(C_\mu Q)\) by \eqref{connection:eq45}.
In subtracting the energy moments the constant part of the exterior primitive cancels. We have $M_{\rm ex}^z-Z=O(C_\mu Ru)$. Substituting this and
\eqref{connection:eq48} in the quadratic terms of \eqref{pr:moment-inertia}
gives the bound $C_\mu A_\theta RQ$ after division by $F$.
Note that we use the moments through order four in $Z$ since
\eqref{pr:moment-inertia} takes one derivative and we want three more.
We can now divide by $D$ since each of the errors has
the factor $RQ$ and $D\ge cRQ$. Adding, we get
\begin{equation}\label{connection:eq50}
 \frac1D\left|\frac{\mathcal T}{F}-\frac{\mathcal L}{F_{\rm m}}\right|\le C_\mu(\delta+A_{\theta}),
 \qquad C_\mu\le C\mu^{-C}e^{C/\sqrt\mu}.
\end{equation}
Put $v=\mathcal L^z/(F_{\rm m}D)$. For the angular
component we have by \eqref{connection:eq39} and
\eqref{connection:eq40}
\[
 \left|\frac{\mathcal L^\theta}{F_{\rm m}D}-1\right|
 \le\frac{C_\mu Q}{D}\le\frac{C_\mu}{R_\theta}.
\]
Thus
\begin{equation}\label{connection:eq51}
 \frac{\mathcal T}{FD}=(1,v)+\mathcal R,\qquad |v|=O_M(\mu^M),\qquad
 |\mathcal R|\le C_\mu(\delta+A_{\theta}+R_\theta^{-1}).
\end{equation}
For the shear the error in using \eqref{connection:eq24}
is $O(C_\mu\delta)$. Since $A_\theta\le C\mu^{-C}e^{-c/\mu}$,
we have $C_\mu A_\theta=O_M(\mu^M)$ for every $M$.
We first fix $\mu$ sufficiently small. Then we take \(R_\theta\) large and finally \(\delta\)
small enough that the total error is below the instability margin \(c\mu\).
Lemma~\ref{result:4.4} gives strict admissibility, as well as
\begin{equation}\label{connection:eq52}
 |\mathcal T|\ge\tfrac12 FD>0\qquad(R<R_{\mathrm{ex}}).
\end{equation}
By \eqref{connection:eq44}--\eqref{connection:eq45} the moments and velocities agree with the exterior to all orders at \(R_{\rm ex}\). In dividing \(\mathcal T/F\) by \(Q\), we need only consider the term \(-2\partial_yQ/(1+Q)\) in \(2\partial_y\log V^\theta\). All the other quotients are smooth.
Indeed \((\bar U^\theta-1)/Q\) is flat and \(\partial_yV^z/Q\) is smooth by
\eqref{connection:eq45}. Since \(-2d_{\rm ex}^3(\partial_yQ)/Q\to4c_e\) and
\(F=F_{\rm ex}\) at \(R_{\rm ex}\), we obtain
\begin{equation}\label{connection:eq53}
 \mathcal T=Qd_{\rm ex}^{-3}\mathcal A(d_{\rm ex},Z),\qquad
 \mathcal A(0,Z)=\bigl(4c_eF_{\mathrm{ex}}(R_{\mathrm{ex}},Z),0\bigr),
\end{equation}
where \(\mathcal A\) is smooth.
Consequently the unit stress direction and the relative cone margins extend
to the endpoint.
\end{proof}

Keeping the parameters fixed, we obtain from \eqref{connection:eq53}
near $R_{\rm ex}$, for all $i,k\ge0$,
\begin{equation}\label{connection:eq54}
 |\mathcal T|\ge cd_{\rm ex}^{-3}e^{-c_e/d_{\rm ex}^2},\qquad
 |(R\partial_R)^i\partial_Z^k\mathcal T|\le C_{ik}d_{\rm ex}^{-3i-3}e^{-c_e/d_{\rm ex}^2}.
\end{equation}

\begin{proof}[Proof of Proposition~\ref{middle:profile-cone}\textup{(iii)}]
In \eqref{connection:eq56} we have replaced the factor
$W_1U^\theta_{\rm ex}/W$ of \eqref{connection:eq43} by
\[
 (1-\Phi_{\rm ex}^2)\frac{W_1U^\theta_{\rm ex}}W
       +\Phi_{\rm ex}^2 A .
\]
Since $WA=A_\theta e^{-y/2}$, the change in the velocities is
\[
 (U^\theta,U^z)-(U^\theta_\Gamma,U^z_\Gamma)
 =\frac{\Phi_{\rm ex}^2}{W}
 (A_\theta e^{-y/2}-W_1U^\theta_{\rm ex})
 (\bar U^\theta,\beta\bar U_0^z).
\]
In \eqref{ue:heat-factor} use $R=R_\theta e^y$ and
$W_1 h_\infty R_\theta^{-(1+\delta)/2}=A_\theta$. We obtain
\[
 A_\theta e^{-y/2}-W_1U^\theta_{\rm ex}
 =A_\theta e^{-y/2}\{1-e^{-\delta y/2}H_{\rm ex}(2L/R)\}.
\]
For fixed $\mu$ the expression in braces vanishes at $\delta=0$
and is $O(C_\mu\delta)$ with any fixed number of derivatives.
Since $A_\theta e^{-y/2}/W=A$, on dividing the added pair by
$AQ$ we have still the factor $\Phi_{\rm ex}^2/Q$, smooth and
flat at $s=1$. Thus in repeating the integrations from the
right in \eqref{connection:eq48} we have an error $O(C_\mu\delta)$
in $\mathcal T/(FD)$ and no change in the value of the coefficient
at the endpoint in \eqref{connection:eq53}.

In \eqref{connection:eq51} first take $\mu$ small enough that
$|v|\le1/16$. Then choose $R_\theta$ large and $\delta>0$ small
so that the sum of the two errors, including the one just obtained,
is at most $1/16$. We can decrease $\delta$ further so as to have
\eqref{connection:eq37} with half the lower bound for $\kappa-2$,
since for fixed $\mu$ the shears converge uniformly up to both
ends to those at $\delta=0$. Thus for $R_\theta\le R<R_{\rm ex}$,
\[
 \frac{\mathcal T^\theta}{FD}\ge1-\frac1{16},\qquad
 \frac{|\mathcal T^z|}{FD}\le |v|+\frac1{16}\le\frac18 .
\]
Since $FD>0$, this proves \eqref{middle:terminal-cone-margins}.
Finally in dividing $\mathcal T$ by its length we can first take
out $Qd_{\rm ex}^{-3}$ by \eqref{connection:eq53}. What remains
is smooth with positive angular component at $R_{\rm ex}$, giving
the smooth extension of the direction.
\end{proof}


\end{document}